\documentclass{amsart}%
\usepackage{amsmath}
\usepackage{adjustbox}
\usepackage{amsfonts}
\usepackage{amssymb}
\usepackage{amsthm}
\usepackage{hyperref}
\usepackage{quiver}
\usepackage[all,cmtip]{xy}
\usepackage{tikz}
\usepackage[margin=1.4in]{geometry}
\usepackage{tikz-cd}
\usepackage{graphicx}%
\providecommand{\U}[1]{\protect\rule{.1in}{.1in}}
\usetikzlibrary{nfold}
\newtheorem{theorem}{Theorem}
\numberwithin{theorem}{section}
\theoremstyle{plain}
\newtheorem*{acknowledgement}{Acknowledgement}

\newtheorem{corollary}[theorem]{Corollary}

\newtheorem{definition}[theorem]{Definition}

\newtheorem{thmann}{Theorem}
\newtheorem{lemma}[theorem]{Lemma}

\newtheorem{proposition}[theorem]{Proposition}
\theoremstyle{remark}
\newtheorem{example}[theorem]{Example}
\newtheorem{remark}[theorem]{Remark}

\newtheorem{warning}[theorem]{Warning}
\theoremstyle{remark}

\numberwithin{equation}{section}
\makeatletter
\renewcommand{\l@subsection}{\@tocline{2}{0pt}{2.5pc}{5pc}{}}
\renewcommand{\l@subsubsection}{\@tocline{3}{0pt}{4pc}{7pc}{}}
\makeatother
\begin{document}
\title[Metaplectic covering of loop groups]{Wild metaplectic covering of\linebreak Witt vector loop groups}
\author[O. Braunling]{Oliver Braunling}
\address{Oliver Braunling, Dortmund University of Applied Sciences, Germany}
\author[F. Ren]{Fei Ren}
\address{Fei Ren, Bergische Universit\"{a}t Wuppertal, Germany}

\begin{abstract}
We amplify Bhatt--Scholze's $K$-theoretic construction of the determinant line
bundle on the Witt vector affine Grassmannian to yield the full metaplectic
covering of $\operatorname*{SL}\nolimits_{d}$, including the wild part. We
achieve this in an unexpected way: Decorating the affine Grassmannian to
represent a finer lattice moduli problem, the universal determinant functor on
its (decorated) lattice quotients lands in a richer Picard stack than mere
$\mathbb{Z}$-graded lines: It acquires a graded $W_{n}/\wp W_{n}$-torsor
summand. Forming the central extension incorporating the rescaling in its
$\mathbb{G}_{m}\oplus W_{n}/\wp W_{n}$ fibers recovers a cocycle of
\textquotedblleft Witt vector Contou-Carr\`{e}re\textquotedblright\ type. This
generalizes the Kubota--Matsumoto--Moore central extension from the $p$-adic
setting to Witt vector loop groups.

\end{abstract}
\maketitle

%

\tableofcontents


\section{Introduction}

Let $p$ be an odd prime and consider the site of perfect $\mathbb{F}_{q}%
$-algebras with some topology $\tau$ between the Zariski and the $v$-topology.
Suppose $G$ is a connected, split and simply connected almost simple algebraic
group, or just $G=\operatorname*{SL}_{d}$. Bhatt--Scholze construct the
central extension%
\[
1\longrightarrow\mathbb{G}_{m}\longrightarrow\widehat{LG}\longrightarrow
LG\longrightarrow1
\]
for the Witt vector loop group $LG(R):=G\left(  W_{\mathcal{O}}(R)\left[
\frac{1}{p}\right]  \right)  $ for perfect $\mathbb{F}_{q}$-algebras $R$ and
ramified Witt vectors $W_{\mathcal{O}}$ \cite{MR3674218}.\ Evaluating this
extension on $\mathbb{F}_{q}$-valued points, we get the central extension%
\begin{equation}
1\longrightarrow\mathbb{F}_{q}^{\times}\longrightarrow\widehat{LG}%
(\mathbb{F}_{q})\longrightarrow G(F)\longrightarrow1
\label{l_intro_top_central_extension}%
\end{equation}
for $F:=\mathcal{O}\left[  \frac{1}{p}\right]  $ a $p$-adic field. With this
choice of $F$, the group $G(F)$ is a locally compact topological group and Eq.
\ref{l_intro_top_central_extension} is a continuous central extension of
topological groups. However, by famous work of Kubota, Matsumoto, Moore
\cite{MR244258,MR240214,MR0255490}, Eq. \ref{l_intro_top_central_extension} is
\textit{not} the universal topological central extension as soon as
$\mathcal{O}$ contains a primitive $p$-th root of unity.\textit{ It is too
small}, we would expect%
\begin{equation}
1\longrightarrow\mu(F)\longrightarrow\widehat{LG}(\mathbb{F}_{q}%
)\longrightarrow G(F)\longrightarrow1\text{,} \label{l_maps1}%
\end{equation}
where $\mu(F)$ are all roots of unity. The group $\mathbb{F}_{q}^{\times
}\subseteq\mu(F)$ are just the Teichm\"{u}ller lifts of prime-to-$p$ roots of
unity, and $\mu(F)$ in general could also contain $p$-power roots of unity,
but no such can exist as $R$-valued points of $\mathbb{G}_{m}$ for any perfect
$\mathbb{F}_{p}$-algebra $R$ because $\mathbb{G}_{m}$ never has $p$-torsion
elements in characteristic $p>0$. The main goal of this paper is to show that
Eq. \ref{l_maps1} can be generalized to the full Witt vector loop group
setting. Let $n$ be maximal such that $\mathcal{O}$ contains a primitive
$p^{n}$-th root of unity. For $G=\operatorname*{SL}\nolimits_{d}$ we construct
a central extension%
\[
1\longrightarrow\mathbb{G}_{m}\oplus W_{n}\underset{\tau}{%
{\big/ }%
}\wp W_{n}\longrightarrow\widehat{LG}\longrightarrow LG\longrightarrow1
\]
as sheaves in the $\tau$-topology. For, say, $\tau=\operatorname*{Zar}$,
$\operatorname*{Nis}$ (Zariski or Nisnevich topology), the $\mathbb{F}_{q}%
$-valued points $(W_{n}\left/  _{\tau}\wp W_{n}\right.  )(\mathbb{F}_{q}%
)\cong\mu\lbrack p^{\infty}]$ are isomorphic to precisely those missing
$p$-power roots of unity. In finer topologies\footnote{\'{e}tale or finer},
$W_{n}\left/  _{\tau}\wp W_{n}\right.  $ is zero, and our paper does not see
more than what Bhatt--Scholze already discuss.

We give two very different constructions of the central extension, and prove
that they agree.

\subsection{The conventional solution}

The first construction perhaps anyone would guess: For any perfect
$\mathbb{F}_{q}$-algebra $R$, consider the Steinberg group, the central
extension of rank stabilized elementary matrices $\operatorname*{E}%
:=\operatorname*{colim}\operatorname*{E}\nolimits_{d}$ by $K_{2}$. Now,
instead of pushing out $K_{2}$ by the \textit{tame} \textit{symbol} as in
Bhatt--Scholze, augment it with an additional Artin--Schreier--Witt symbol,
the $\tau$-sheafification of a map%
\begin{equation}
H\colon K_{2}\left(  W_{\mathcal{O}}(R)\left[  \frac{1}{p}\right]  \right)
\longrightarrow\left.  K_{2}\left(  W_{\mathcal{O}}(R)\left[  \frac{1}%
{p}\right]  \right)  \right/  p^{n}\longrightarrow W_{n}(R)/\wp W_{n}%
(R)\text{.} \label{l_blubb1}%
\end{equation}
If $R$ is a perfect \textit{field} over $\mathbb{F}_{q}$, $W_{\mathcal{O}%
}(R)[\tfrac{1}{p}]$ is a complete discrete valuation field and such a map can
be constructed from the boundary map $\partial$ on cohomological\ Brauer
groups:\footnote{See for example \cite[Ch. XII, \S 3, Theorem 2]{MR554237}.}%
\begin{align}
&  K_{2}\left(  W_{\mathcal{O}}(R)\left[  \frac{1}{p}\right]  \right)
\longrightarrow H_{\mathrm{\acute{e}t}}^{2}\left(  W_{\mathcal{O}}(R)\left[
\frac{1}{p}\right]  ,\mathbb{Z}(2)/p^{n}\right)  \overset{\zeta_{p^{n}}%
^{-1}}{\longrightarrow}H_{\mathrm{\acute{e}t}}^{2}\left(  W_{\mathcal{O}%
}(R)\left[  \frac{1}{p}\right]  ,\mathbb{Z}(1)/p^{n}\right)  \label{l_blubb1b}%
\\
&  \qquad\cdots\overset{\sim}{\longrightarrow}\left.  _{p^{n}}%
\operatorname*{Br}\left(  W_{\mathcal{O}}(R)\left[  \frac{1}{p}\right]
\right)  \right.  \overset{\partial}{\longrightarrow}H_{\mathrm{\acute{e}t}%
}^{1}\left(  R,\mathbb{Z}/p^{n}\right)  \longrightarrow W_{n}(R)/\wp
W_{n}(R)\text{.}\nonumber
\end{align}
However, we would need such a map for general perfect $\mathbb{F}_{q}%
$-algebras. An immediate generalization of the above construction is a bit
tricky. The map $\partial$ is the critical step. We give our own construction
of a map as in Eq. \ref{l_blubb1}: If $R$ is a perfect \textit{field}, the
Shafarevich explicit reciprocity law yields such a map and we observe that the
same explicit power series formula can be generalized (with some effort) to
make sense over arbitrary perfect $\mathbb{F}_{q}$-algebras. This requires
replacing some classical arguments of \textquotedblleft Milnor $K$%
-style\textquotedblright\ by novel counterparts in terms of Dennis--Stein
symbols \S \ref{sect_WittVectorLoopGm}-\S \ref{sect_SymbolCalculus}. We then
simply promote this explicit formula to the definition, and it agrees for
$R=\mathbb{F}_{q}$ with the classical wild Hilbert symbol \textit{by
construction.}\footnote{As Shafarevich's formula \textit{is} an explicit way
to express the wild part of the Hilbert symbol. Basically: we generalize that
explicit formula alone instead of trying to generalize the underlying local
class field theory, which usually supplies the Hilbert symbol.}

Probably other explicit reciprocity laws for fields (like
Br\"{u}ckner--Vostokov or Kato, or a modern syntomic cohomology approach)
could have served the same purpose just as well. We have not pursued any of
this and run with our Shafarevich style formulas.

If $\tau$ is at least as fine as the \'{e}tale topology, the sheafification of
the rightmost term in Eq. \ref{l_blubb1} vanishes and we get nothing new.
However, for $\tau\in\{\operatorname*{Zar},\operatorname*{Nis}\}$, this map
genuinely thickens up the tame symbol. Up to sheafification,
$\operatorname*{E}$ agrees with rank stabilized $\operatorname*{SL}$. Then the
sheafification of the pushout
\begin{equation}%
{
\begin{tikzcd}
	1 & {K_{2}\left(  W_{\mathcal{O}}(R)\left[  \frac{1}{p}\right] \right)}
& {\operatorname*{St}\left(  W_{\mathcal{O}}(R)\left[ \frac{1}{p}%
\right]  \right)} & {\operatorname*{SL}\left( W_{\mathcal{O}}(R)\left
[  \frac{1}{p}\right]  \right)} & 1 \\
	\\
	1 & {(\mathbb{G}_m \oplus W_n/\wp W_n)(R)} & {\widehat{ L \operatorname*{SL}
}(R)} & {\operatorname*{SL}\left( W_{\mathcal{O}}(R)\left[  \frac{1}{p}%
\right]  \right)} & 1
	\arrow[from=1-1, to=1-2]
	\arrow[from=1-2, to=1-3]
	\arrow["H"', from=1-2, to=3-2]
	\arrow[from=1-3, to=1-4]
	\arrow[dashed, from=1-3, to=3-3]
	\arrow[from=1-4, to=1-5]
	\arrow[equals, nfold, from=1-4, to=3-4]
	\arrow[from=3-1, to=3-2]
	\arrow[dashed, from=3-2, to=3-3]
	\arrow[dashed, from=3-3, to=3-4]
	\arrow[from=3-4, to=3-5]
\end{tikzcd}
}
\label{l_blubb2}%
\end{equation}
defines a central extension.\footnote{The $K$-theory literature usually
presents this with the elementary group $\operatorname*{E}$ all on the right,
giving presheaf surjectivity, but as we only make a statement about
sheafification, $\operatorname*{E}$ will sheafify to agree with
$\operatorname*{SL}$, so this distinction eventually washes out.} Restricting
to a finite rank $\operatorname*{SL}\nolimits_{d}\subset\operatorname*{SL}$,
this pins down a central extension of the Witt vector loop group
$L\operatorname*{SL}\nolimits_{d}$. Specialized to $R=\mathbb{F}_{q}$, and for
$\tau\in\{\operatorname*{Zar},\operatorname*{Nis}\}$, we obtain the universal
topological central extension of $L\operatorname*{SL}\nolimits_{d}%
(\mathbb{F}_{q})=\operatorname*{SL}\nolimits_{d}(F)$, as desired. This is the
(Witt vector) \emph{wild metaplectic central extension}.

\subsection{The unconventional solution}

The probably much more surprising result of this paper is that we provide an
independent construction which is entirely geometric. We define the new
concept of \emph{pinched} ramified Witt vectors%
\[
W_{\mathcal{O}}^{\left\langle s\right\rangle }(R):=W(R)+V^{s}W_{\mathcal{O}%
}(R)
\]
on perfect $\mathbb{F}_{q}$-algebras, where $W_{\mathcal{O}}$ are ramified
Witt vectors and $W$ the plain unramified Witt vectors, $V$ is Verschiebung.
It leads to pinched positive loop groups%
\[
L^{\left\langle s\right\rangle }G(R):=G(W_{\mathcal{O}}^{\left\langle
s\right\rangle }(R))\subseteq L^{+}G\text{.}%
\]
For $G=\operatorname*{GL}\nolimits_{d}$ the corresponding affine Grassmannian
$LG/L^{\left\langle s\right\rangle }G$ classifies $W_{\mathcal{O}%
}^{\left\langle s\right\rangle }$-lattices inside $W_{\mathcal{O}}(-)\left[
\frac{1}{p}\right]  ^{\oplus d}$, a finer lattice classification problem than
usually considered in the literature. Write $L_{0}:=W_{\mathcal{O}%
}^{\left\langle s\right\rangle }(R)^{\oplus d}$ for the standard lattice. Now,
define on $LG/L^{\left\langle s\right\rangle }G$ at any lattice $L$%
\[
\mathcal{D}(L):=\left(  \operatorname*{Det}(L/L^{\prime})\right)
\otimes\left(  \operatorname*{Det}(L_{0}/L^{\prime})\right)  ^{-1}\text{,}%
\]
where

\begin{itemize}
\item $L^{\prime}$ is any lattice that is sufficiently small such that
$L^{\prime}\subseteq L,L_{0}$, and

\item $\operatorname*{Det}(-)$ is the universal determinant functor of the
category of $p$-power torsion $W_{\mathcal{O}}^{\left\langle s\right\rangle
}(R)$-modules of projective dimension $\leq1$.\footnote{and actually
projective dimension precisely one, as nonzero $p$-power torsion modules
cannot be projective themselves.}
\end{itemize}

For $s=0$ this specializes to the classical construction, but for $s\gg0$ this
produces a genuinely different determinant functor. Write $e$ for the absolute
ramification index of $\mathcal{O}/\mathbb{Z}_{p}$.

A \textit{determinant functor} takes values in a Picard groupoid
$(\mathsf{P},\otimes)$, and every exact category has a universal determinant
functor whose target can be computed from $K$-theory. Sheaves of Picard
groupoids are known as Picard stacks, and we shall work with the
sheafification of the universal determinant functor. For example,
Bhatt--Scholze's determinant line bundle is a section of the Picard stack
$\mathcal{P}ic^{\mathbb{Z}}$ of $\mathbb{Z}$-graded lines. By changing
Bhatt--Scholze's category of perfect complexes of $W_{\mathcal{O}}(R)$-modules
with support in $(\pi)$ to $W_{\mathcal{O}}^{\left\langle s\right\rangle }%
(R)$-modules, the pinched Witt vector ring, the universal determinant functor
becomes genuinely richer. A priori, this thickening could carry all sorts of
data, but we show that it essentially adds a piece containing the wild Hilbert
symbol. There is a reason how one could anticipate this to happen from the
outset, we explain this in \S \ref{subsect_WhyWouldThisEvenWork} below.

The notation $\left[  \mathsf{P}\right]  _{/p^{n}}$ below will be defined in
Definition~\ref{def_Reduce_PicardStack_Pi1Modm}. It is a functorial
construction dividing the automorphism group sheaf of the Picard stack modulo
$p^{n}$.

\begin{thmann}%
\samepage
\label{thmann_Thm_A}Suppose $G=\operatorname*{SL}\nolimits_{d}$ for $d\geq2$,

\begin{itemize}
\item $q\geq6$ is odd,

\item $n\geq0$ is chosen such that $\mathcal{O}$ contains a primitive $p^{n}%
$-th root of unity,

\item $s>\frac{e}{p-1}+ne$ is an integer (or $s\geq0$ if $n=0$).
\end{itemize}

For any perfect $\mathbb{F}_{q}$-algebra $R$, Deligne's universal determinant
functor on those perfect complexes of $W_{\mathcal{O}}^{\left\langle
s\right\rangle }(R)$-modules which are acyclic after inverting $p$,
\[
\operatorname*{Det}\colon\operatorname*{Perf}\nolimits_{\mathcal{M}%
(R)}(W_{\mathcal{O}}^{\left\langle s\right\rangle }(R))^{\times}%
\longrightarrow(\mathsf{P}(R),\otimes)\text{,}%
\]
takes values in a Picard groupoid $(\mathsf{P}(R),\otimes)$. Under $\tau
$-sheafification, the latter defines a Picard stack which splits as a direct
sum of $\mathcal{P}ic^{\mathbb{Z}}\oplus\mathcal{E}$, where%
\[%
\begin{tabular}
[c]{lll}%
$\underline{\pi}_{1}\mathcal{P}ic^{\mathbb{Z}}\cong\mathbb{G}_{m}$ &
$\qquad\qquad$ & (tame symbol)\\
$\underline{\pi}_{1}\left[  \mathcal{E}\right]  _{/p^{n}}\cong W_{n}%
\underset{\tau}{%
{\big/ }%
}\wp W_{n}$ & $\qquad\qquad$ & (wild symbol).
\end{tabular}
\]
Adapting the $K$-theoretic determinant line construction of \cite{MR3674218}
to $LG/L^{\left\langle s\right\rangle }G$ and using the above determinant
functor to the Picard stack $\mathcal{P}ic^{\mathbb{Z}}\oplus\left[
\mathcal{E}\right]  _{/p^{n}}$, one gets the full wild metaplectic central
extension%
\[
1\longrightarrow\mathbb{G}_{m}\oplus W_{n}\underset{\tau}{%
{\big/ }%
}\wp W_{n}\longrightarrow\widehat{LG}\longrightarrow LG\longrightarrow
1\text{.}%
\]

\begin{enumerate}
\item (Thm. \ref{thm_MAIN_Central_Extension_Splits}) It splits over the
subgroup functor $L^{\left\langle s\right\rangle }G$.

\item (Thm. \ref{thm_MAIN_Comparison_Two_Constructions}) It agrees with the
$K_{2}$-pushout of the Steinberg central extension along the sum of the tame
symbol and the Artin--Schreier--Witt symbol\ of Eq. \ref{l_blubb1}.

\item (Thm. \ref{thm_MAIN_Classicality}) If $n$ is chosen
maximal\footnote{i.e., $n$ is maximal such that $\mathcal{O}$ contains a
primitive $p^{n}$-th root of unity. As long as $\tau\in\{\operatorname*{Zar}%
,\operatorname*{Nis}\}$, this happens iff $(\mathbb{G}_{m}\times W_{n}/\wp
W_{n})(\mathbb{F}_{q})\simeq\mu(\mathcal{O})$, the full group of roots of
unity in $\mathcal{O}$.} and $\tau\in\{\operatorname*{Zar},\operatorname*{Nis}%
\}$, it specializes on $\mathbb{F}_{q}$-valued points to the universal
topological central extension of the $p$-adic group $LG(\mathbb{F}_{q})$.
\end{enumerate}
\end{thmann}

The magic is that the $W_{n}\underset{\tau}{%
{\big/ }%
}\wp W_{n}$-summand shows up in the universal determinant functor of
$\operatorname*{Perf}\nolimits_{\mathcal{M}(R)}(W_{\mathcal{O}}^{\left\langle
s\right\rangle }(R))$ and does not need to be constructed by hand. The reader
will find our main results about the wild central extension in
\S \ref{sect_CentralExt}. For $\tau=v$, $W_{n}\underset{v}{%
{\big/ }%
}\wp W_{n}=0$ and we recover the central extension of \cite{MR3674218}%
.\medskip

Along the way, we prove some results of general interest for Witt vector loop
groups. For Laurent loop groups $L^{((t))}G(R):=G\left(  R[[t]][t^{-1}%
]\right)  $, one has a structural decomposition%
\[
L^{((t))}\mathbb{G}_{m}\cong\mathbb{Z}\times\mathbb{G}_{m}\times
\mathbb{W}\times\widehat{\mathbb{W}}%
\]
with $\mathbb{W}$ the big Witt vectors and $\widehat{\mathbb{W}}$ their
Cartier dual, \cite[\S 3.2]{MR1988970}, \cite[Cor. 4.3.5]{MR2332353}. We
obtain the following analogue for Witt vector loop groups:

\begin{thmann}
Suppose $n\geq0$ is chosen such that $\mathcal{O}$ contains a primitive
$p^{n}$-th root of unity. There is an isomorphism of sheaves of groups%
\[
(L\mathbb{G}_{m})/p^{n}\cong\mathbb{Z}/p^{n}\times\underset{(L^{+}%
\mathbb{G}_{m})/p^{n}}{\underbrace{(W_{n}/\wp W_{n})\times W_{n}^{\oplus e}}}%
\]
for any topology $\operatorname*{Zar}\leq\tau\leq v$ and $e$ denotes the
absolute ramification index of $\mathcal{O}/\mathbb{Z}_{p}$. If $\tau$ is
\'{e}tale or finer, $(W_{n}/\wp W_{n})=0$.
\end{thmann}

See Theorem \ref{thm_mod_p_Shafa_basis}. The quotients are to be read as in
the site $\tau$ and not, say, as (fpqc sheaves of) group schemes.

We also show that Shafarevich's explicit reciprocity law from 1950 generalizes
to ramified Witt vectors. In fact, this will be our approach to compare our
central extension to the classical wild Hilbert symbol. Our formulation, going
beyond what Shafarevich could formulate before the conception of $K_{2}%
$-groups, is as follows. Write $E,E^{\ast}$ for the $E$-functions of
\S \ref{subsect_Shafarevich_Efunction},
\S \ref{subsect_Shafarevich_Estarfunction}.

\begin{thmann}
\label{thmann_Thm_C}Suppose $n\geq0$ is chosen such that $\mathcal{O}$
contains a primitive $p^{n}$-th root of unity.

\begin{enumerate}
\item Then for every perfect $\mathbb{F}_{q}$-algebra $R$, the natural map%
\begin{equation}
K_{2}\left(  W_{\mathcal{O}}(R)\right)  /p^{n}\overset{\sim}{\longrightarrow
}K_{2}\left(  W_{\mathcal{O}}(R)\left[  \frac{1}{p}\right]  \right)
/p^{n}\text{,} \label{l_hu_2}%
\end{equation}
is an isomorphism. For any topology at least as fine as the Zariski topology,
its sheafification agrees with the one of $R\mapsto W_{n}(R)/\wp W_{n}(R)$,
where $\wp:=F-1$.

\item Define
\[
I:=\left\{  m\in\mathbb{Z}_{\geq1}\left\vert 1\leq m<\frac{pe}{p-1}%
;(p,m)=1\right.  \right\}  \text{.}%
\]
Let
\[
A=\pi^{a}[u]E^{\ast}(\alpha)\prod_{i\in I}E(\alpha_{i},\pi^{i})\text{,}%
\qquad\qquad B=\pi^{b}[v]E^{\ast}(\beta)\prod_{j\in I}E(\beta_{j},\pi^{j})
\]
be any elements in $W_{\mathcal{O}}(R)[\frac{1}{p}]^{\times}$, where $a,b\in
H_{\mathrm{Zar}}^{0}(\operatorname*{Spec}R,\mathbb{Z})$, $u,v\in R^{\times}$,
$\alpha_{i},\beta_{j},\alpha,\beta\in W(R)$ for all $i,j\in I$. Define
\[
C:=\prod_{\substack{i,j\in I\\p\mid i+j}}E(-i\alpha_{i}\beta_{j},\pi
^{i+j})\text{.}%
\]
Then $C$ can be written in the form $C=E^{\ast}(\gamma)\prod_{l\in I}%
E(\gamma_{l},\pi^{l})$ for suitable $\gamma_{l},\gamma\in W(R)$. Then in
$K_{2}\left(  W_{\mathcal{O}}(R)\left[  \frac{1}{p}\right]  \right)  /p^{n}$
we have%
\[
\{A,B\}=\{\pi,E^{\ast}(a\beta-b\alpha+\gamma)\}\text{.}%
\]

\item In particular, on stalks, in any topology at least as fine as the
Zariski topology, all germs of the sheafification of the right group in Eq.
\ref{l_hu_2} are of the form $\{\pi,E^{\ast}(-)\}$.
\end{enumerate}
\end{thmann}

For $R$ a perfect \textit{field}, parts (2) and (3) are due to Shafarevich
\cite{MR31944}.

\begin{proof}
Part (1)\ is Lemma \ref{lemma_Invert_p_K2_doesnt_change} and Prop.
\ref{prop_EDiamond_Map}. Part (2) is Theorem \ref{thmAB}. Part (3) is Prop.
\ref{prop_EDiamond_Map}.
\end{proof}

Note that (1) can, and will, be used to construct a map as in Eq.
\ref{l_blubb1}. When $R$ is a finite field, the above recovers Shafarevich's
explicit formula for the wild part of the Hilbert symbol. In particular,
constructing Eq. \ref{l_blubb1} through this formula \textit{forces} it to be
compatible with the classical Hilbert symbol. We have no doubt that other
classical explicit reciprocity formulas could have been used for the same
purpose.\footnote{We were set on the track to use Shafarevich's approach as
Kneser's paper \cite{MR46387}, although predating the conception of $K_{2}%
$-groups, is already very much written in a style resembling modern symbol
computations in $K_{2}$. It was truly ahead of its time. Also,
\cite{MR46387,MR42448} both stress that they work for DVRs with infinite
perfect residue fields, a useful hint.}


\subsection{Overview for specialists}

\subsubsection{In lieu of top exterior powers}

We explain our construction in a bit more detail: For the affine Grassmannian
for Laurent loop groups, the construction proceeds as follows: Let $L_{0}$ be
the standard lattice. One can define the fiber of the determinant line bundle
on $(L\operatorname*{SL}\nolimits_{d}/L^{+}\operatorname*{SL}\nolimits_{d}%
)(R)$ at a lattice $L\subset R((t))^{\oplus d}$ as%
\begin{equation}
\mathcal{D}(L):=\left(  \bigwedge\nolimits_{R}^{\operatorname*{top}%
}(L/L^{\prime})\right)  \otimes\left(  \bigwedge\nolimits_{R}%
^{\operatorname*{top}}(L_{0}/L^{\prime})\right)  ^{-1}\text{,} \label{l_hx1}%
\end{equation}
where $L^{\prime}$ is any auxiliary lattice that is sufficiently small such
that $L^{\prime}\subseteq L,L_{0}$. It is needed to render $L/L^{\prime}$ and
$L_{0}/L^{\prime}$ to have finite rank so that the top degree exterior powers
make sense. This definition extends to a neighbourhood of $L$ and glues. Then
one shows that this construction does not depend on the choice of $L^{\prime}%
$, up to canonical isomorphism.\footnote{Replacing $L^{\prime}$ by a smaller
lattice, both quotients $L/L^{\prime}$ and $L_{0}/L^{\prime}$ grow by the same
subquotient, and their exterior power contributions to either side of $\left(
\bigwedge\nolimits^{\operatorname*{top}}(L/L^{\prime})\right)  \otimes\left(
\bigwedge\nolimits^{\operatorname*{top}}(L_{0}/L^{\prime})\right)  ^{-1}$
cancel.} This construction essentially uses the determinant functor of top
exterior powers%
\begin{equation}
\bigwedge\nolimits^{\operatorname*{top}}\colon\text{f.g. projective
}R\text{-modules}\longrightarrow\mathbb{Z}\text{-graded }R\text{-lines}
\label{l_hx1b}%
\end{equation}
and the fact that for Laurent loop groups, lattice quotients $L/L^{\prime}$
are finitely generated projective $R$-modules. For a general connected
reductive $G$, pull back along an embedding $G\hookrightarrow
\operatorname*{SL}\nolimits_{d}$. Bhatt and Scholze adapt this construction to
Witt vector loop groups by working with $W(R)$-modules supported on $(p)$. By
d\'{e}vissage in $K$-theory, these quotients also define unique $\mathbb{Z}%
$-graded lines over $R$. They call this the $K$-theoretic construction of the
determinant line bundle \cite[\S 5]{MR3674218} and, roughly speaking, they
exploit that determinant functors (\`{a} la Deligne or Knudsen
\cite{MR902592,MR1914072}) always factor over $K$-theory, and $K$-theory
renders finite \textit{filtrations} into finite \textit{sums}, e.g., the exact
sequence%
\[
W_{\mathcal{O}}(R)/\pi^{n}\overset{\cdot\pi^{m}}{\longrightarrow
}W_{\mathcal{O}}(R)/\pi^{n+m}\longrightarrow W_{\mathcal{O}}(R)/\pi^{m}%
\]
produces a relation $[W_{\mathcal{O}}(R)/\pi^{n+m}]=[W_{\mathcal{O}}%
(R)/\pi^{n}]+[W_{\mathcal{O}}(R)/\pi^{m}]$, as if the sequence were split. We
suppress many details, but this is the rough idea. Our construction of the
determinant line bundle alongside the $W_{n}/\wp W_{n}$-torsor extends their
philosophy: We show that instead of classifying $W_{\mathcal{O}}(R)$-lattices
inside $W_{\mathcal{O}}(R)\left[  \frac{1}{p}\right]  ^{\oplus d}$, one can
switch to the more intricate problem of classifying $W(R)+\pi^{s}%
W_{\mathcal{O}}(R)$-lattices inside a free\footnote{or projective} rank $d$
module $W_{\mathcal{O}}(R)\left[  \frac{1}{p}\right]  ^{\oplus d}$.

This moduli problem usually has strictly more distinct points: We define a
hierarchy of special closed subgroup schemes%
\begin{equation}
\cdots\subseteq L^{\left\langle 2\right\rangle }G\subseteq L^{\left\langle
1\right\rangle }G\subseteq L^{+}G \label{l_hx2}%
\end{equation}
and the respective quotients $L\operatorname*{SL}\nolimits_{d}/L^{\left\langle
s\right\rangle }\operatorname*{SL}\nolimits_{d}$ are analogues of the affine
$\operatorname*{SL}\nolimits_{d}$-Grassmannian, but we only identify lattices
which lie in the same $L^{\left\langle s\right\rangle }\operatorname*{SL}_{d}%
$-orbit. Now, we mimic Eq. \ref{l_hx1} and define the fiber of a torsor over a
lattice $L$ to be%
\[
\mathcal{D}(L):=\left(  \operatorname*{Det}(L/L^{\prime})\right)
\otimes\left(  \operatorname*{Det}(L_{0}/L^{\prime})\right)  ^{-1}\text{,}%
\]
where now $\operatorname*{Det}(-)$ is the universal determinant functor of the
category of $p$-power torsion $(W(R)+\pi^{s}W_{\mathcal{O}}(R))$-modules of
finite projective dimension, and otherwise $L^{\prime}$ is, as before, any
lattice that is sufficiently small such that $L^{\prime}\subseteq L,L_{0}$.
For $s=0$ this specializes to the construction of Bhatt--Scholze, the Witt
vector analogue of Eq. \ref{l_hx1}. For larger $s$, the universal determinant
functor acquires more structure and becomes genuinely finer than just
providing a rank-one locally free module, a line bundle. The $W_{n}/\wp W_{n}%
$-torsor corresponding to the wild part of the Hilbert symbol naturally pops
up (if $\tau$ is a topology coarse enough not to trivialize the quotient
$W_{n}/\wp W_{n}$ to zero).

To formulate $\mathcal{D}(L)$ in the Witt vector setting, we use that the
central extension already exists on an ind-pro Sato Grassmannian.
Beauville--Laszlo did this analogously for Laurent loop groups in
\cite{MR1289330} with their Fredholm construction, it is analogous to the
Hilbert space embedding in differential-geometric loop groups as in
Segal--Wilson and Pressley--Segal \cite{MR783348, MR900587}\footnote{other
historical precursors stem from embedding the Laurent polynomial loop group
$R\mapsto G(R[t,t^{-1}])$ into an infinite matrix group as in Sato
\cite{MR1013125}, or Kac--Raina \cite[Lec. 4]{MR1021978}.} $-$ and we
complement this picture by adding the Witt vector variant, which is an ind-pro
limit, a Tate object,%
\[
W_{\mathcal{O}}(R)\left[  \frac{1}{p}\right]
=\underset{i}{\underrightarrow{\operatorname*{colim}}}%
\underset{m}{\underleftarrow{\lim}}\left.  \frac{1}{p^{i}}W_{\mathcal{O}%
}^{\left\langle s\right\rangle }(R)\right/  p^{m}W_{\mathcal{O}}^{\left\langle
s\right\rangle }(R)\in\mathsf{Tate}^{el}(\operatorname*{Perf}%
\nolimits_{\mathcal{M}(R)}^{\operatorname*{pd}\leq1}W_{\mathcal{O}%
}^{\left\langle s\right\rangle }(R))
\]
over our pinched Witt vectors. The central extension then can be constructed
by transferring the classical construction, similar to for example
\cite{MR3782417} for Laurent groups. If one tries to do this with un-pinched
ramified Witt vectors, one only obtains the classical determinant bundle and
the group extension $2$-cocycle of the \textit{tame} symbol. The pinched Witt
vectors open the gate to the wild part. The novel part, coming from the
pinching, changes the $K$-theory groups.

\subsubsection{Why would any of this work at
all?\label{subsect_WhyWouldThisEvenWork}}

Start with the classical literature. The tame part of the classical
metaplectic central extension of the $p$-adic group $\operatorname*{SL}%
\nolimits_{d}(F)$ for $F/\mathbb{Q}_{p}$ a finite extension splits over
$\operatorname*{SL}\nolimits_{d}(\mathcal{O})$.\footnote{Translated to our
setting, $\operatorname*{SL}\nolimits_{d}(F)$ turns into $R\mapsto
\operatorname*{SL}\nolimits_{d}(W_{\mathcal{O}}(R)[\frac{1}{p}])$, and
$\operatorname*{SL}\nolimits_{d}(\mathcal{O})$ turns into $R\mapsto
\operatorname*{SL}\nolimits_{d}(W_{\mathcal{O}}(R))$.} However, once we
incorporate the wild part, this can fail. One must restrict the central
extension to a proper finite-index\footnote{in the Witt vector loop group
setting, \textquotedblleft finite-index\textquotedblright\ is tricky to
encode. Perhaps imagine something like scheme-theoretic finite fibers with a
global bound.} clopen subgroup $K\subseteq\operatorname*{SL}\nolimits_{d}%
(\mathcal{O})$. A first realization is that instead of picking $K$ as a
subgroup only, one can do this also on the ring level: one can choose a
finite-index clopen unital subring $\mathcal{R}\subset\mathcal{O}$ such that
the wild metaplectic extension splits over the subgroup $K:=\operatorname*{SL}%
\nolimits_{d}(\mathcal{R})$, see \cite{MR1958068,MR4575940}. This will be
critical! Next, the tame symbol comes from the localization sequence in
$K$-theory. Using the ring $\mathcal{O}$ the picture is%
\begin{equation}%
{
\begin{tikzcd}
	\cdots& {K_2(\mathcal{O})} & {K_2(F)} & {K_{(\pi),1}(\mathcal{O})}
& {K_{1}(\mathcal{O})} \\
	&& {\mu(F)}
	\arrow[from=1-1, to=1-2]
	\arrow[from=1-2, to=1-3]
	\arrow["{(1)}"', from=1-2, to=2-3]
	\arrow["\partial", from=1-3, to=1-4]
	\arrow["{(2)}", two heads, from=1-3, to=2-3]
	\arrow["0", from=1-4, to=1-5]
\end{tikzcd}
}%
\label{l_blubby3}%
\end{equation}
where (2) is the full Hilbert symbol and (1) is the restriction of the Hilbert
symbol exclusively to its wild part. As $K_{2}(\mathcal{O})$ lies in the
kernel of the tame symbol $\partial$, it is clear that on $K_{(\pi
),1}(\mathcal{O})$ we can at best still see the Hilbert symbol \textit{modulo
the wild part} $-$ which is exactly the tame part of the Hilbert symbol (the
tame symbol). However, once we replace $\mathcal{O}$ by $\mathcal{R}$, the
restriction of the Hilbert symbol to $K_{2}(\mathcal{R})$ \textit{must} vanish
(as the corresponding central extension splits). But the counterpart of the
top row in Diagram \ref{l_blubby3} for $\mathcal{R}$ is still exact, so now
the full Hilbert symbol should descend to a well-defined map on $K_{(\pi
),1}(\mathcal{R})$. And indeed, it does. In the present paper, the role of
$\mathcal{R}$ is played by the \textit{pinched} Witt vectors of
\S \ref{sect_PinchedWittVectors}, and the $K$-theory computations \`{a} la
Diagram \ref{l_blubby3} need to be transported to work over arbitrary perfect
$\mathbb{F}_{q}$-algebras. We define the Picard stack which can see the wild
part as the sheafification of the $[0,1]$-truncation of the $K$-theory
spectrum with supports $K_{(\pi)}$ for the pinched Witt vectors. It turns out
that the splittings, which classically exist for the $K$-theory localization
sequence, can be promoted to splittings as a Picard stack.\ This leads to our
Theorem \ref{thmann_Thm_A}.

\section{Ramified Witt vectors\label{section_setup}}


\subsection{Conventions\label{sect_Conventions}}

Fix an odd prime number $p$. Let

\begin{itemize}
\item $F/\mathbb{Q}_{p}$ be a finite field extension,

\item $F^{\operatorname*{sep}}$ a fixed separable closure of $F$,

\item ${\mathcal{O}}$ the ring of integers of $F$,

\item $\mathbb{F}_{q}$ the residue field of the local ring $\mathcal{O}$,

\item $F_{0}/\mathbb{Q}_{p}$ the maximal unramified subextension of
$F/\mathbb{Q}_{p}$,

\item ${\mathcal{O}}_{0}$ the ring of integers of $F_{0}$, so that it is
finite \'{e}tale over $\mathbb{Z}_{p}$,%
\[%
{
\begin{tikzcd}
	{W_{\mathcal{O}}(\mathbb{F}_q)} & {\mathcal{O}} && F \\
	{W(\mathbb{F}_q)} & {\mathcal{O}_0} && {F_0} \\
	& {\mathbb{Z}_p} && {\mathbb{Q}_p}
	\arrow[equals, from=1-1, to=1-2]
	\arrow[hook, from=1-2, to=1-4]
	\arrow[no head, from=1-2, to=2-2]
	\arrow[no head, from=1-4, to=2-4]
	\arrow[equals, from=2-1, to=2-2]
	\arrow[hook, from=2-2, to=2-4]
	\arrow[no head, from=2-2, to=3-2]
	\arrow[no head, from=2-4, to=3-4]
	\arrow[hook, from=3-2, to=3-4]
\end{tikzcd}
}%
\]
Then $F_{0}$ also has residue field $\mathbb{F}_{q}$ and moreover
${\mathcal{O}}_{0}\cong W(\mathbb{F}_{q})$. Let

\item $\pi$ be a uniformizer of ${\mathcal{O}}$,

\item $e\geq1$ denote the ramification degree of $F/\mathbb{Q}_{p}$,

\item $\epsilon\in\mathcal{O}^{\times}$ be the unique unit such that
$p=\epsilon\pi^{e}$ in ${\mathcal{O}}$,

\item $\zeta_{m}$ a primitive $m$-th root of unity in $F^{\operatorname*{sep}%
}$,

\item $\pi_{m}:=1-\zeta_{p^{m}}$.
\end{itemize}

In this text, all rings are unital and commutative, unless explicitly said
otherwise. Ring homomorphisms always preserve the unit.

\begin{remark}
\label{rmk_K_boundary_signs}People often use different normalizations for the
boundary map in $K$-theory. In this text, we follow the convention that
$K_{2}\left(  A[\frac{1}{\pi}]\right)  \overset{\partial}{\rightarrow}%
K_{(\pi),1}(A)$ is%
\[
\partial_{\pi}\{\pi,x\}=[A/\pi,x]
\]
for all $x\in A^{\times}$ when $A$ is a ring and $\pi\in A$ is a
nonzerodivisor, $[A/\pi,x]$ denotes the $K$-theory class of the automorphism
of $x$ acting on $A/\pi\overset{\cdot x}{\longrightarrow}A/\pi$. We write
$K_{(\pi)}$ for the $K$-theory with supports in $(\pi)$. This is the
$K$-theory of the $\infty$-category of perfect complexes which become acyclic
after inverting $\pi$. This convention is compatible with Rost
\cite{MR1418952} and Weibel \cite{MR3076731}, but it has the opposite sign to
\cite{MR349811}.
\end{remark}

\subsection{Perfection}

An $\mathbb{F}_{p}$-algebra is called \emph{perfect} if the Frobenius
$x\mapsto x^{p}$ is bijective. If $k$ is an $\mathbb{F}_{p}$-algebra, we write
$\mathsf{Alg}_{k}^{\operatorname*{perf}}\subseteq\mathsf{Alg}_{k}$ for the
full subcategory of perfect $k$-algebras. There is an adjunction%
\begin{equation}
(-)^{1/p^{\infty}}\colon\mathsf{Alg}_{k}\rightleftarrows\mathsf{Alg}%
_{k}^{\operatorname*{perf}}\colon i \label{l_hx_0}%
\end{equation}
coming from the inclusion of the subcategory and the functor of perfection
$(-)^{1/p^{\infty}}$.

The forgetful functor $U\colon\mathsf{Alg}_{k}\rightarrow\mathsf{Set}$ also
gives rise to a well-known adjunction%
\[
k[-]\colon\mathsf{Set}\rightleftarrows\mathsf{Alg}_{k}\colon U\text{,}%
\]
sending a set to the free commutative $k$-algebra on its elements. This sends
a singleton set $\{t\}$ to the polynomial ring $k[t]$. This adjunction has an
immediate perfect counterpart:%
\begin{equation}
k[-]^{1/p^{\infty}}\colon\mathsf{Set}\rightleftarrows\mathsf{Alg}%
_{k}^{\operatorname*{perf}}\colon U^{\prime}\text{,} \label{l_hx_0_b}%
\end{equation}
arising as the perfection of the free commutative algebra.

\begin{lemma}
\label{lemma_R_is_reduced}Let $R$ be a perfect $\mathbb{F}_{q}$-algebra. Then
$R$ is reduced, so $x^{n}=0$ implies $x=0$ for all positive $n\in
\mathbb{Z}\left[  \frac{1}{p}\right]  $.
\end{lemma}

\begin{proof}
If $n\in\mathbb{Z}_{\geq0}$ and $x^{n}=0$, then $0=x^{p^{m}-n}x^{n}=x^{p^{m}}$
for any $m$ such that $p^{m}\geq n$, and since the Frobenius is bijective,
$x=0$. Analogously, if $x^{1/p^{m}}=0$, it follows that $x=0$.
\end{proof}

\subsection{Ramified Witt vectors}

Note that when ${\mathcal{O}}$ contains a primitive $p$-th root of unity, one
has $e\geq p-1$.\footnote{Once $\zeta_{p}$ is available, $p$ can be factored
as $p=\prod_{0<i<p}(1-\zeta_{p}^{i})$. In this entire paper, we also cover the
case that $\zeta_{p}\notin\mathcal{O}$ in order to provide a general theory,
but in this case there is no wild part of the Hilbert symbol, so the theory is
not any more interesting than what is already in the literature
\cite{MR3674218}.} For any perfect $\mathbb{F}_{q}$-algebra $R$, its canonical
structure map $\mathbb{F}_{q}\rightarrow R$ induces a ring homomorphism of
Witt vectors%
\[
W(\mathbb{F}_{q})\rightarrow W(R)\text{.}%
\]
The inclusion $F_{0}\subseteq F$ renders ${\mathcal{O}}$ a finitely generated
free ${\mathcal{O}}_{0}$-module. Based on these two ring maps, the ramified
Witt vectors can be defined as a tensor product of commutative $W(\mathbb{F}%
_{q})$-algebras%
\begin{equation}
W_{{\mathcal{O}}}(R):={\mathcal{O}}\otimes_{W(\mathbb{F}_{q})}W(R) \label{lf1}%
\end{equation}
using the double nature ${\mathcal{O}}_{0}\cong W(\mathbb{F}_{q})$. In
particular, $W_{{\mathcal{O}}}(R)$ is naturally an ${\mathcal{O}}$-algebra.

\begin{remark}
\label{delicate}There is also an explicit construction of ramified Witt
vectors in terms of actual vectors $W_{{\mathcal{O}}}(R)\simeq\prod_{k\geq0}R$
with a modified addition $\boxplus$ and multiplication $\boxdot$, in the
notation of \cite[\S 1.1, Prop. 1.1.8]{MR3702016}. This construction comes
with its own Frobenius, Verschiebung, Teichm\"{u}ller lift etc. The
composition of $\mathcal{O}$-algebra morphisms
\begin{equation}
\mathcal{O}\otimes_{\mathcal{O}_{0}}W(R)\overset{s}{\hookrightarrow
}W_{\mathcal{O}}(\mathcal{O}\otimes_{\mathcal{O}_{0}}%
W(R))\overset{W_{\mathcal{O}}(\mathrm{pr})}{\longrightarrow}W_{\mathcal{O}}(R)
\label{spr}%
\end{equation}
is an isomorphism by \cite[Proposition 1.1.26]{MR3702016}. Here $\mathrm{pr}%
\colon\mathcal{O}\otimes_{\mathcal{O}_{0}}W(R)\rightarrow(\mathcal{O}%
\otimes_{\mathcal{O}_{0}}W(R))/\pi\cong R$ is the projection map.

\end{remark}

\begin{example}
If $F/\mathbb{Q}_{p}$ is unramified, $W_{{\mathcal{O}}}(R)=W(R)$, i.e., the
ramified Witt vectors agree with the usual Witt vectors.
\end{example}

Illusie \cite[\S 1.5]{MR565469} shows that in any topology $\tau$ such that
$X\mapsto\mathcal{O}_{X}(X)$ is a sheaf for $\tau$, the Witt vectors $X\mapsto
W(\mathcal{O}_{X}(X))$ are also a sheaf for $\tau$.\ In fact, this just uses
that, as a presheaf of \textit{sets}, it is just $W(R)\simeq\prod_{k\geq0}R$
and for checking descent, the ring structure does not matter. It can be
checked on the underlying sets. The description in Eq. \ref{lf1} immediately
generalizes this to ramified Witt vectors. By Bhatt--Scholze \cite[Remark
4.2]{MR3674218} the $v$-topology is subcanonical on $\mathsf{Alg}%
_{\mathbb{F}_{q}}^{\operatorname*{perf}}$, so every representable sheaf (like
the structure sheaf $\mathbb{G}_{a}$) is a $v$-sheaf.

\begin{lemma}
\label{lemma_w}For any topology $\tau$ on $\mathsf{Alg}_{\mathbb{F}_{q}%
}^{\operatorname*{perf}}$ which is at most as fine as the $v$-topology (e.g.,
$\operatorname*{Zar}$, $\operatorname*{Nis}$, $\operatorname*{Et}$,
$\operatorname*{fpqc}$), $W_{{\mathcal{O}}}\colon\mathsf{Alg}_{\mathbb{F}_{q}%
}^{\operatorname*{perf}}\rightarrow\mathsf{Alg}_{{\mathcal{O}}}$ is a sheaf of
${\mathcal{O}}$-algebras.\footnote{We stress that $\mathcal{O}$ is the ring of
integers from \S \ref{sect_Conventions} and not, as one could think, a
structure sheaf of some scheme.} Once the uniformizer $\pi$ is fixed, we can
equip this sheaf with two endomorphisms as sheaves of abelian
groups\footnote{The Frobenius $F$ is actually an endomorphism of sheaves of
$\mathcal{O}$-algebras, but Verschiebung is not. We have $V(1)=\pi$ and $V$ is
only an endomorphism as sheaves of abelian groups.}%
\[
F\colon W_{{\mathcal{O}}}\rightarrow W_{{\mathcal{O}}}\qquad\text{and}\qquad
V\colon W_{{\mathcal{O}}}\rightarrow W_{{\mathcal{O}}}%
\]
such that

\begin{enumerate}
\item $\pi\in W_{{\mathcal{O}}}(R)$ is nonzero and nonzerodivisor,

\item $FV=VF=\pi$,

\item $F(x)\equiv x^{q}\operatorname{mod}\pi W_{{\mathcal{O}}}$ for all $x\in
W_{{\mathcal{O}}}(R)$,

\item the image of the $n$-th iterate of $V$, $V^{n}W_{{\mathcal{O}}}(R)$,
agrees with $\pi^{n}W_{{\mathcal{O}}}(R)$,

\item \label{prop_w_residue_ring_is_R}$W_{{\mathcal{O}}}/\pi W_{{\mathcal{O}}%
}\cong\operatorname*{id}$ as an isomorphism of functors. In other words, for
all $R$ there is a natural isomorphism of rings%
\[
R\cong W_{{\mathcal{O}}}(R)/\pi W_{{\mathcal{O}}}(R)\text{.}%
\]

\item \label{prop_w_write_as_inverse_lim}the natural map of ${\mathcal{O}}%
$-algebras%
\[
W_{{\mathcal{O}}}(R)\longrightarrow\underset{m}{\underleftarrow{\lim}%
}W_{{\mathcal{O}}}(R)/\pi^{m}W_{{\mathcal{O}}}(R)
\]
is an isomorphism.

\item $\bigcap_{n\geq1}V^{n}W_{{\mathcal{O}}}(R)=0$.
\end{enumerate}
\end{lemma}

See \cite[Prop. 1.1.18-.19]{MR3702016}. The morphisms $F,V$ depend on the
choice of the uniformizer $\pi$, but the sheaf $W_{{\mathcal{O}}}$ itself does
not. The last part is clear from our choice of Equation \ref{lf1} as the
definition, but far less so when working with the explicit vector model for
ramified Witt vectors.

If $\pi^{\prime}\in{\mathcal{O}}$ is any uniformizer, $\pi^{\prime}/\pi
\in{\mathcal{O}}^{\times}$ is also a unit in $W_{{\mathcal{O}}}(R)$ and
therefore the ideal $(\pi)$ in $W_{{\mathcal{O}}}(R)$ is independent of the
choice of the uniformizer.

\begin{lemma}
\label{lemma_WittOfLocalIsLocal}Suppose $R$ is a perfect $\mathbb{F}_{q}%
$-algebra. If $R$ is a local ring, $W_{{\mathcal{O}}}(R)$ is a local ring.
\end{lemma}

\begin{proof}
Let $\mathfrak{m}$ be the maximal ideal of $R$. Consider the surjection%
\[
q\colon W_{\mathcal{O}}(R)\twoheadrightarrow W_{\mathcal{O}}(R)/\pi
W_{\mathcal{O}}(R)\cong R
\]
and define the ideal $I:=q^{-1}(\mathfrak{m})$. Since $q$ is surjective, $I$
must be a maximal ideal in $W_{\mathcal{O}}(R)$. Suppose $x\notin I$. Then
$q(x)\in R^{\times}$, but by Lemma \ref{lemma_teichmuller_for_units} it
follows that $x$ is a unit. Thus, all elements outside the maximal ideal $I$
are units. This means that $W_{{\mathcal{O}}}(R)$ is a local ring.
\end{proof}

\begin{lemma}
\label{lemma_WOZariskiStalks}Suppose $R$ is a perfect $\mathbb{F}_{q}$-algebra
and $X:=\operatorname*{Spec}R$. Let $x\in X$ be any point.

\begin{enumerate}
\item Suppose $n\geq0$. Then the Zariski stalk satisfies%
\[
\left(  W_{\mathcal{O}}/V^{n}W_{\mathcal{O}}\right)  _{x}=\underset{U\ni
x}{\underrightarrow{\operatorname*{colim}}}\left(  W_{{\mathcal{O}}%
}(\mathcal{O}_{X}(U))/V^{n}W_{\mathcal{O}}(\mathcal{O}_{X}(U))\right)
=W_{{\mathcal{O}}}(\mathcal{O}_{X,x})/V^{n}W_{\mathcal{O}}(\mathcal{O}%
_{X,x})\text{,}%
\]
i.e., for finite length Witt vectors the Zariski stalk agrees with the finite
length Witt vectors of the (Zariski) local ring.

\item The Zariski stalk%
\[
\left(  W_{\mathcal{O}}\right)  _{x}=\underset{U\ni
x}{\underrightarrow{\operatorname*{colim}}}W_{{\mathcal{O}}}(\mathcal{O}%
_{X}(U))
\]
is a local ring. There is a canonical ring homomorphism\footnote{which should
\textit{not} be expected to be anywhere near an isomorphism}%
\begin{equation}
i_{x}\colon\left(  W_{\mathcal{O}}\right)  _{x}\longrightarrow W_{\mathcal{O}%
}(\mathcal{O}_{X,x})\text{,} \label{l_h40}%
\end{equation}
induced by the maps $W_{\mathcal{O}}(\mathcal{O}_{X}(U))\rightarrow
W_{\mathcal{O}}(\mathcal{O}_{X,x})$ for $U\ni x$.

\item The $\pi$-adic completion of the morphism $i_{x}$ becomes an
isomorphism:%
\begin{equation}
\widehat{i_{x}}\colon\underset{n}{\underleftarrow{\lim}}\left(  W_{\mathcal{O}%
}\right)  _{x}/\left(  \pi^{n}W_{\mathcal{O}}\right)  _{x}\longrightarrow
W_{\mathcal{O}}(\mathcal{O}_{X,x}) \label{l_h4a}%
\end{equation}
and the right side is already $V$-adically complete.
\end{enumerate}
\end{lemma}

\begin{proof}
(1)\ See Illusie \cite[\S 1.5]{MR565469} (or Bloch \cite[I, \S 4, Lemma
5.1]{MR488288}). For Witt vectors of finite length we compute%
\[
\left(  W_{\mathcal{O}}/V^{n}W_{\mathcal{O}}\right)  _{x}=\underset{U\ni
x}{\underrightarrow{\operatorname*{colim}}}\left(  W_{{\mathcal{O}}%
}(\mathcal{O}_{X}(U))/V^{n}W_{\mathcal{O}}(\mathcal{O}_{X}(U))\right)
\]
and \textit{as a set} (ignoring the additive and ring structure) the Witt
vectors of length $n$ can be identified with%
\[
\underset{\text{(}\mathsf{Set}\text{)}}{\cong}\underset{U\ni
x}{\underrightarrow{\operatorname*{colim}}}\prod_{n}\mathcal{O}_{X}%
(U)\cong\prod_{n}\underset{x\ni U}{\underrightarrow{\operatorname*{colim}}%
}\mathcal{O}_{X}(U)=\prod_{n}\mathcal{O}_{X,x}\text{,}%
\]
where swapping the product and colimit is only possible because the indexing
set is finite and this subset corresponds precisely to the Witt vectors
$W_{{\mathcal{O}}}(\mathcal{O}_{X,x})/V^{n}W_{\mathcal{O}}(\mathcal{O}_{X,x}%
)$. This argument does not generalize to Witt vectors without the finite
length truncation.

(2) We use a variation of the proof of Lemma \ref{lemma_WittOfLocalIsLocal}:
The surjection%
\[
q\colon W_{\mathcal{O}}(R)\twoheadrightarrow W_{\mathcal{O}}(R)/\pi
W_{\mathcal{O}}(R)\cong R
\]
is natural in the perfect $\mathbb{F}_{q}$-algebra $R$, so we obtain a
morphism of presheaves which induces a morphism of Zariski stalks%
\[
\left(  W_{\mathcal{O}}\right)  _{x}\twoheadrightarrow\mathcal{O}%
_{X,x}\text{.}%
\]
Since $q$ is an epimorphism of presheaves, so is the map on stalks. Since
$\mathcal{O}_{X,x}$ is a local ring and the ring map surjective, the pre-image
$I:=q^{-1}(\mathfrak{m}_{x})$ is a maximal ideal in $\left(  W_{\mathcal{O}%
}\right)  _{x}$. For any $f\in\left(  W_{\mathcal{O}}\right)  _{x}$ outside
this maximal ideal, $q(f)$ is a unit. Hence, we may pick some (Zariski) open
neighbourhood $U$ of $x$ to which (1) $f$ extends, and (2) $q(f)$ extends to
be a unit (you can pick opens for each and intersect), we still call this
section $f$ for simplicity:%
\[
\underset{\ni f}{W_{\mathcal{O}}(\mathcal{O}_{X}(U))}\twoheadrightarrow
\underset{\ni q(f)}{\mathcal{O}_{X}(U)}%
\]
with $q(f)$ a unit. By Lemma \ref{lemma_teichmuller_for_units} it follows that
$f$ is a unit (here it is crucial that this lemma is true for all perfect
$\mathbb{F}_{q}$-algebras, not just local ones). Restricting $f$ to the stalk,
we conclude that $f\in\left(  W_{\mathcal{O}}\right)  _{x}$ is a unit.
Summarizing, we have shown that all $f$ outside the maximal ideal $I$ are
units, hence $\left(  W_{\mathcal{O}}\right)  _{x}$ is local.

(3) We compute $\widehat{i_{x}}$, as given in Eq. \ref{l_h4a},%
\begin{align*}
\underset{n}{\underleftarrow{\lim}}\left.  \left(  W_{\mathcal{O}}\right)
_{x}\right/  \pi^{n}\left(  W_{\mathcal{O}}\right)  _{x}  &  \cong%
\underset{n}{\underleftarrow{\lim}}\underset{U\ni
x}{\underrightarrow{\operatorname*{colim}}}W_{{\mathcal{O}}}(\mathcal{O}%
_{X}(U))/\pi^{n}W_{{\mathcal{O}}}(\mathcal{O}_{X}(U))\\
&  \cong\underset{n}{\underleftarrow{\lim}}W_{{\mathcal{O}}}(\mathcal{O}%
_{X,x})/V^{n}W_{\mathcal{O}}(\mathcal{O}_{X,x})\qquad\text{by (1)}\\
&  \cong W_{{\mathcal{O}}}(\mathcal{O}_{X,x})
\end{align*}
since Witt vectors are always $V$-adically complete (Lemma \ref{lemma_w}). The
morphism of Eq. \ref{l_h40} is the composite of the natural map from $\left(
W_{\mathcal{O}}\right)  _{x}$ into its $\pi$-adic completion with
$\widehat{i_{x}}$.
\end{proof}

\subsection{Principal units in the ring of ramified Witt vectors}

Let $\alpha=\sum_{j\geq0}V^{j}[\alpha_{j}]\in W_{\mathcal{O}}(R)$, $\alpha
_{j}\in R$. If $\alpha\neq0$, define
\begin{equation}
v(\alpha):=\min\{i\in\mathbb{N}\mid\alpha_{i}\neq0\}. \label{l_valuation}%
\end{equation}
Define $v(0)=+\infty.$ Note that if we write $\alpha=\sum_{j\geq0}\pi
^{j}[\alpha_{j}^{\prime}]$, we can equivalently define
\[
v(\alpha):=\min\{i\in\mathbb{N}\mid\alpha_{i}^{\prime}\neq0\}.
\]
Below we will flexibly switch between these two equivalent definitions.
Compared to \cite{MR1272340}, we remind the reader that for perfect
$\mathbb{F}_{p}$-algebras, there are no nilpotent elements.

The following lemma aims to say that although we are not in the setting of a
valuation ring, one can still regard $v$ as an analog of a discrete valuation.

\begin{lemma}
\label{val}

\begin{enumerate}
\item $v(\alpha\beta)\geq v(\alpha)+v(\beta)$. Write $\alpha=\sum_{j\geq
v(\alpha)}\pi^{j}[\alpha_{j}]$, $\beta=\sum_{j\geq v(\beta)}\pi^{j}[\beta
_{j}]$. Then equality holds if one of $\alpha_{v(\alpha)}$ and $\beta
_{v(\beta)}$ is a nonzerodivisor.

\item $v(\alpha+\beta)\geq\min\{v(\alpha),v(\beta)\}$. The strict inequality
is achieved if and only if the first nonzero leading term of $\alpha$ is the
minus of that of $\beta$.
\end{enumerate}
\end{lemma}

\begin{proof}
(1) $\alpha=\sum_{j\geq v(\alpha)}\pi^{j}[\alpha_{j}]=\pi^{v(\alpha)}%
[\alpha_{v(\alpha)}]+\pi^{v(\alpha)+1}\alpha^{\prime}$, $\beta=\sum_{j\geq
v(\beta)}\pi^{j}[\beta_{j}]=\pi^{v(\beta)}[\beta_{v(\beta)}]+\pi^{v(\beta
)+1}\beta^{\prime}$. Hence $\alpha\beta=\pi^{v(\alpha)+v(\beta)}%
[\alpha_{v(\alpha)}\beta_{v(\beta)}]\,\,\,\operatorname{mod}\,\pi
^{v(\alpha)+v(\beta)+1}W_{\mathcal{O}}(R)$. (2) This follows directly from the definition.
\end{proof}

\begin{remark}
An equality in the first statement is not necessarily true. For example, let
$a,b\in R$ be nonzero with $ab=0$. Then $v(\pi\lbrack a]\cdot(\pi\lbrack
b]+\pi^{2}))=v(\pi^{3}[a])=3$, while $v(\pi\lbrack a])+v(\pi\lbrack b]+\pi
^{2})=1+1=2$.

Let $a\in\mathcal{O}$. Via $\mathcal{O}$-linearity, we have
$v(a)=v_{\mathcal{O}}(a)$, where $v_{\mathcal{O}}(a)$ is the normalized
discrete valuation of $\mathcal{O}$. This follows from the fact that
$V_{W_{\mathcal{O}}}(W_{\mathcal{O}}(R))$ is generated by $\pi$
\cite[Proposition 1.1.19(iii)]{MR3702016}. In particular,

\begin{itemize}
\item $v(p)=e$,

\item $v(1-\zeta_{p})=\frac{e}{p-1}$ if $\zeta_{p}\in\mathcal{O}$, and more generally,

\item $v(1-\zeta_{p^{n}})=\frac{e}{p^{n-1}(p-1)}$ if $\zeta_{p^{n}}%
\in\mathcal{O}$.
\end{itemize}
\end{remark}


\begin{lemma}
\label{UnStr}For $i\geq1$ the map
\begin{align*}
\lambda_{i}:U_{i}(R):=(1+\pi^{i}W_{\mathcal{O}}(R),\cdot)  &  \rightarrow
\mathbb{G}_{a}(R)\\
1-\pi^{i}\alpha &  \mapsto\alpha_{0}%
\end{align*}
induces a group isomorphism $(U_{i}/U_{i+1},\cdot)\simeq\mathbb{G}%
_{a}(R):=(R,+)$. Here and elsewhere we will often simply write $U_{i}$ if the
ring is clear from the context.
\end{lemma}

\begin{proof}
This is straightforward.
\end{proof}


Define the \emph{residual unit} map as the group homomorphism%
\[
\overline{(-)}\colon W_{\mathcal{O}}(R)^{\times}\longrightarrow\mathbb{G}%
_{m}(R):=R^{\times}\text{, }\qquad x\mapsto x\operatorname{mod}\pi
W_{\mathcal{O}}(R)\text{,}%
\]
using that ring morphisms map units to units.

\begin{lemma}
\label{lemma_teichmuller_for_units}Let $R$ be an arbitrary perfect
$\mathbb{F}_{q}$-algebra and $x\in W_{\mathcal{O}}(R)$. Then $x\in
W_{\mathcal{O}}(R)^{\times}$ if and only if $\overline{x}\in R^{\times}$.
\end{lemma}

\begin{proof}
If $x$ is a unit, so is its image $\overline{x}$ under the ring homomorphism
$W_{\mathcal{O}}(R)\rightarrow R$. Conversely, suppose $\overline{x}\in
R^{\times}$. The Teichm\"{u}ller lift $[\overline{x}]$ is a unit of
$W_{\mathcal{O}}(R)$, with inverse $[\overline{x}^{-1}]$, and $x-[\overline
{x}]\in\pi W_{\mathcal{O}}(R)$. Hence $x=[\overline{x}]\cdot(1+\pi\beta)$ for
some $\beta\in W_{\mathcal{O}}(R)$, and $1+\pi\beta$ is invertible with
inverse the geometric series $\sum_{n\geq0}(-\pi\beta)^{n}$, which converges
because $W_{\mathcal{O}}(R)$ is $\pi$-adically complete (Lemma \ref{lemma_w}).
\end{proof}

\begin{proposition}
\label{prop_unit_sequences}Let $R$ be an arbitrary perfect $\mathbb{F}_{q}%
$-algebra. For a locally constant function $f\in H_{\mathrm{Zar}}%
^{0}(\operatorname*{Spec}R,\mathbb{Z})$, with (necessarily finite) level
decomposition $1=\sum_{k}e_{k}$ into orthogonal idempotents $e_{k}\in R$ on
which $f$ takes the value $n_{k}$, write $\pi^{f}:=\sum_{k}[e_{k}]\pi^{n_{k}}%
$. There are split exact sequences%
\begin{align*}
1  &  \longrightarrow W_{\mathcal{O}}(R)^{\times}\longrightarrow
W_{\mathcal{O}}(R)\left[  \tfrac{1}{p}\right]  ^{\times}%
\overset{\operatorname{ord}}{\longrightarrow}H_{\mathrm{Zar}}^{0}%
(\operatorname*{Spec}R,\mathbb{Z})\longrightarrow0\text{,}\\
1  &  \longrightarrow U_{1}(R)\longrightarrow W_{\mathcal{O}}(R)^{\times
}\overset{x\mapsto\overline{x}}{\longrightarrow}\mathbb{G}_{m}%
(R)\longrightarrow0\text{,}%
\end{align*}
i.e., every unit $a$ of the middle term of the first sequence is
\emph{uniquely} of the form $a=\pi^{f}u$ with $f=\operatorname{ord}(a)$ and
$u\in W_{\mathcal{O}}(R)^{\times}$. The first sequence is naturally split by
$f\mapsto\pi^{f}$ if we accept to fix $\pi$. The second sequence is naturally
split without requiring any choices by the Teichm\"{u}ller lift. On units,
$v=\min_{\operatorname*{Spec}R}(\operatorname{ord})$ with $v$ as in Eq.
\ref{l_valuation}. In particular, if $\operatorname*{Spec}R$ is connected,
e.g.,\ if $R$ is local, then $H_{\mathrm{Zar}}^{0}(\operatorname*{Spec}%
R,\mathbb{Z})=\mathbb{Z}$, $\operatorname{ord}=v$, and every unit is uniquely
$\pi^{v(a)}u$.
\end{proposition}

We omit a proof. If $R$ is connected, this is elementary. There seems to be no
easy way to reduce the general claim to the connected case.


\begin{proposition}
\label{3cases}The (set-theoretic) $p$-th power map $(-)^{p}$ maps a higher
unit group to another higher unit group. More precisely,
\[
U_{i}^{p}\subseteq\left\{
\begin{array}
[c]{ll}%
U_{pi} & \text{for }i\leq\frac{e}{p-1}\text{,}\\
U_{i+e} & \text{for }i>\frac{e}{p-1}\text{.}%
\end{array}
\right.
\]
Moreover, the following diagrams commute.

\begin{enumerate}
\item If $i<\frac{e}{p-1}$,
\[%
\xymatrix{
U_i/U_{i+1}\ar[r]^{(-)^p}
\ar[d]_{\simeq}^{\lambda_{i}}
&U_{pi}/U_{pi+1}
\ar[d]_{\simeq}^{\lambda_{pi}}\\
R\ar[r]_{a\mapsto a^p}^{\simeq} &R.
}%
\]
In particular, in this case $(-)^{p}:U_{i}/U_{i+1}\overset{\sim
}{\longrightarrow}U_{pi}/U_{pi+1}$ is an isomorphism.

\item If $i=\frac{e}{p-1}$,
\[%
\xymatrix{
U_i/U_{i+1}\ar[r]^{(-)^p}
\ar[d]_{\simeq}^{\lambda_{i}}
&U_{pi}/U_{pi+1}
\ar[d]_{\simeq}^{\lambda_{pi}}\\
R\ar[r]_{a\mapsto a^p+\epsilon a}&R.
}%
\]

\item If $i>\frac{e}{p-1}$,
\[%
\xymatrix{
U_i/U_{i+1}\ar[r]^{(-)^p}
\ar[d]_{\simeq}^{\lambda_{i}}
&U_{i+e}/U_{i+e+1}
\ar[d]_{\simeq}^{\lambda_{i+e}}\\
R\ar[r]^\simeq_{a\mapsto\epsilon a}&R.
}%
\]
In particular, in this case $(-)^{p}:U_{i}/U_{i+1}\overset{\sim
}{\longrightarrow}U_{i+e}/U_{i+e+1}$ is an isomorphism.
\end{enumerate}
\end{proposition}

\begin{proof}
Let $1+\alpha\in U_{i}$. Then
\[
(1+\alpha)^{p}=1+p\alpha+\frac{p(p-1)}{2}\alpha^{2}+...+p\alpha^{p-1}%
+\alpha^{p}.
\]
By direct computation,
\[
v(p\alpha)\geq e+i,\quad v\left(  \frac{p(p-1)}{2}\alpha^{2}\right)  \geq
e+2i,\quad...,\quad v(p\alpha^{p-1})\geq e+(p-1)i,\quad v(\alpha^{p})\geq pi.
\]
Note that $p=\pi^{e}\epsilon$ is a nonzerodivisor in $W_{\mathcal{O}}(R)$, so
we are not in the danger warned in Lemma~\ref{val} (1). By Lemma~\ref{val}
(2),
\[
v(1-(1+\alpha)^{p})\geq\min\{pi,e+i\}=\left\{
\begin{array}
[c]{ll}%
pi & \text{for }i\leq\frac{e}{p-1}\text{,}\\
e+i & \text{for }i>\frac{e}{p-1}\text{.}%
\end{array}
\right.
\]
For the commutativity statement, write $\alpha\equiv-[a]\pi^{i}%
\,\,\,\operatorname{mod}\,\pi^{i+1}W_{\mathcal{O}}(R)$ with $a\in R$ by
Lemma~\ref{UnStr}. Then
\[
(1-[a]\pi^{i})^{p}\equiv\left\{
\begin{array}
[c]{ll}%
1-[a]^{p}\pi^{ip}\,\,\,\,\,\operatorname{mod}\,U_{pi+1}, & \text{for }%
i<\frac{e}{p-1};\\
1-([a]^{p}+\epsilon\lbrack a])\pi^{ip}\,\,\,\,\,\operatorname{mod}%
\,U_{pi+1}, & \text{for }i=\frac{e}{p-1};\\
1-\epsilon\lbrack a]\pi^{i+e}\,\,\,\,\,\operatorname{mod}\,U_{i+e+1}, &
\text{for }i>\frac{e}{p-1}.
\end{array}
\right.
\]
gives the claim. Here we have used $(-1)^{p}=-1$ since $p$ is odd.
\end{proof}

\begin{corollary}
\label{cor_Us_in_U1pPower_Estimate_HasseStyle}Let $n\geq0$ be any integer. If
$s$ is any integer satisfying $s>\frac{e}{p-1}+ne$ (or $s\geq1$ if $n=0$),
then%
\[
U_{s}(R)\subseteq U_{1}(R)^{p^{n}}\text{.}%
\]

\end{corollary}

\begin{proof}
If $n=0$, the claim is trivial, so assume $n\geq1$. By the last case of Prop.
\ref{3cases}, each time we take $p$-th powers on $U_{s-ne}$ such that
$s-ne>\frac{e}{p-1}$, each map is surjective%
\[
U_{s-ne}\overset{(-)^{p}}{\longrightarrow}\cdots\overset{(-)^{p}%
}{\longrightarrow}U_{s-2e}\overset{(-)^{p}}{\longrightarrow}U_{s-e}%
\overset{(-)^{p}}{\longrightarrow}U_{s}%
\]
by successive approximation\footnote{If $U_{i}/U_{i+1}\longrightarrow
U_{i+e}/U_{i+e+1}$ is surjective, for every $x\in U_{i+e}$ we find a preimage
up to an error in the smaller subgroup $U_{i+e+1}$. Doing an induction along
finding preimages for these error terms in smaller subgroups, the error
eventually converges to $1$ as the ring is $\pi$-adically complete and
$\bigcap_{i}U_{i}=\{1\}$.}, and since $s-ne>\frac{e}{p-1}>0$, we also have
$U_{s-ne}\subseteq U_{1}$.
\end{proof}

\begin{theorem}
\label{PrincUnitDecomp}Set $I=\left\{  m\in\mathbb{Z}_{\geq1}\mid1\leq
m<\frac{pe}{p-1};(p,m)=1\right\}  $. For every $m\in I$, set
\[
s_{0}(m)=\max\left\{  s\geq0\mid mp^{s}\leq\frac{pe}{p-1}\right\}  .
\]
When $\frac{e}{p-1}\in\mathbb{N}$ (e.g. when $\mathcal{O}$ contains a
primitive $p$-th root of unity), set $e_{0}$ to be the prime-to-$p$ part of
$\frac{e}{p-1}$, i.e., $(e_{0},p)=1$ and $\frac{e}{(p-1)e_{0}}$ is some $p$
power. When $\frac{e}{p-1}\notin\mathbb{N}$, we use the symbol $\{e_{0}\}$ to
denote the empty set. Then any element
\[
\eta\in U_{1}=1+\pi W_{\mathcal{O}}(R)
\]
can be written as
\begin{align}
\eta=  &  \prod_{m\in I}\prod_{s\geq0}^{s_{0}(m)-1}(1-[a_{m,s}]\pi^{m}%
)^{p^{s}}\cdot\prod_{m^{\prime}\in I\setminus\{e_{0}\}}\prod_{t\geq
0}(1-[b_{m^{\prime},t}]\pi^{m^{\prime}})^{p^{s_{0}(m^{\prime})+t}%
}\label{PrincUnitDecomp0}\\
&  \cdot\prod_{r\geq0}(1-[c_{r}]\pi^{\frac{pe}{p-1}})^{p^{r}}\nonumber
\end{align}
for some uniquely determined $a_{m,s},b_{m^{\prime},t},c_{r}\in R$. The
factors in the last line only occur when $\frac{e}{p-1}\in\mathbb{N}$.
\end{theorem}

\begin{proof}
For each $n\geq1$, pick $x_{n}\in R$ such that
\[
\eta=\prod_{n\geq1}(1-[x_{n}]\pi^{n}).
\]
This is possible by Lemma~\ref{UnStr}. Note that this infinite product
converges in $W_{\mathcal{O}}(R)$. We discuss in cases how to rewrite the
factors $1-[x_{n}]\pi^{n}$ for different $n$.

\begin{enumerate}
\item $n<\frac{pe}{p-1}$. Write $n=p^{s}m$ with $(p,m)=1$. Then by
Proposition~\ref{3cases} (1), there exists a unique $a_{n}\in R$, such that
\[
1-[x_{n}]\pi^{n}\equiv(1-[a_{n}]\pi^{m})^{p^{s}}\,\,\,\,\,\operatorname{mod}%
\,U_{n+1}.
\]

\item $n>\frac{pe}{p-1}$, and $n-re\neq\frac{pe}{p-1}$ for any $r\in
\mathbb{N}$. Set
\[
t(n):=\max\{r\geq0\mid n-re>\frac{e}{p-1}\}.
\]
Then by Proposition~\ref{3cases} (3), there exists a unique $y_{n}\in R$, such
that
\[
1-[x_{n}]\pi^{n}\equiv(1-[y_{n}]\pi^{n-te})^{p^{t(n)}}%
\,\,\,\,\,\operatorname{mod}\,U_{n+1}.
\]
Write $n-t(n)e=m^{\prime}p^{s^{\prime}}$ with $(p,m^{\prime})=1$. By
Proposition~\ref{3cases} (1), there exists a unique $b_{n}\in R$, such that
\[
1-[y_{n}]\pi^{m^{\prime}p^{s^{\prime}}}\equiv(1-[b_{n}]\pi^{m^{\prime}%
})^{p^{s^{\prime}}}\,\,\,\,\,\operatorname{mod}\,U_{n-te+1}.
\]
Hence
\[
1-[x_{n}]\pi^{n}\equiv(1-[b_{n}]\pi^{m^{\prime}})^{p^{s^{\prime}+t(n)}%
}\,\,\,\,\,\operatorname{mod}\,U_{n+1}.
\]

\item $n\geq\frac{pe}{p-1}$, and $n-re=\frac{pe}{p-1}$ for some $r=r(n)\in
\mathbb{N}$. Then by Proposition~\ref{3cases} (3), there exists a unique
$c_{n}\in R$, such that
\[
1-[x_{n}]\pi^{n}\equiv(1-[c_{n}]\pi^{\frac{pe}{p-1}})^{p^{r}}%
\,\,\,\,\,\operatorname{mod}\,U_{n+1}.
\]

\end{enumerate}

Now we rearrange the indices in the product expression of $\eta$. The set of
natural numbers of the form (1) has the following partition
\begin{align*}
\left\{  n\in\mathbb{N}_{\geq1}\mid n<\frac{pe}{p-1}\right\}  =  &
\underbrace{\{n\in\mathbb{N}_{\geq1}\mid n=p^{s}m\text{ for some }m\in
I,s\in\lbrack0,s_{0}(m)-1]\}}_{=:A}\\
&  \coprod\underbrace{\{n\in\mathbb{N}_{\geq1}\mid n=p^{s_{0}(m)}m\text{ for
some }m\in I\setminus\{e_{0}\}\}}_{=:B}%
\end{align*}
Natural numbers of the form (2) and (3) are precisely all the integers
satisfying $n\geq\frac{pe}{p-1}$. For these numbers we have the following
partition
\begin{align*}
\left\{  n\in\mathbb{N}_{\geq1}\mid n\geq\frac{pe}{p-1}\right\}  =  &
\underbrace{\{n\in\mathbb{N}_{\geq1}\mid n=m^{\prime}p^{s_{0}(m^{\prime}%
)}+te\text{ for some }m^{\prime}\in I\setminus\{e_{0}\},t\geq1\}}_{=:C}\\
&  \coprod\underbrace{\{n\in\mathbb{N}_{\geq1}\mid n=\frac{pe}{p-1}+re\text{
for some }r\geq0\}}_{=:D}.
\end{align*}
The set $A$ corresponds to the index set of the first factor in the theorem.
The set $B\coprod C$ corresponds to the index set of the second factor. The
set $D$ corresponds to the index set of the last factor of Eq.
\ref{PrincUnitDecomp0}. Thus every $n\geq1$ is the index of exactly one factor
of Eq. \ref{PrincUnitDecomp0}. This factor lies in $U_{n}$, and by the three
cases above its class in $U_{n}/U_{n+1}\cong R$ runs bijectively through $R$
as its coefficient runs through $R$. Existence and uniqueness of the
coefficients now follow by successive approximation along $n=1,2,\ldots$,
where in the $n$-th step $\eta$ is divided by the factors already found and
$x_{n}$ is recomputed from this quotient.
\end{proof}

\section{Basis for Witt vector loop $\mathbb{G}_{m}$%
\label{sect_WittVectorLoopGm}}

We shall now work towards establishing the functions entering Theorem
\ref{thmann_Thm_C}. If $R$ is a field, these are due to Shafarevich (building
on the ideas around Artin--Hasse exponentials). The novelty is to adapt
everything to ramified Witt vectors over arbitrary perfect $\mathbb{F}_{q}$-algebras.

\subsection{Shafarevich's $E$-function\label{subsect_Shafarevich_Efunction}}

Define the power series
\begin{align*}
L(-,T)\colon W(R)  &  \rightarrow W(R)[\tfrac{1}{p}][[T]],\\
\alpha &  \mapsto-\sum_{i\geq0}\frac{F^{i}(\alpha)}{p^{i}}T^{p^{i}}.
\end{align*}
Here $F\colon W(R)\rightarrow W(R)$ is the Frobenius. Because $F$ is
$\mathbb{Z}_{p}$-linear, $L(-,T)$ is $\mathbb{Z}_{p}$-linear. Moreover, it is
continuous with respect to the $p$-adic topology on both sides. Define the
Shafarevich $E$-function
\begin{align*}
E(-,T)\colon W(R)  &  \rightarrow(1+TW(R)[\tfrac{1}{p}][[T]],\cdot)\\
\alpha &  \mapsto\exp(L(\alpha,T))=1+\sum_{j\geq1}\frac{L(\alpha,T)^{j}}{j!}%
\end{align*}
This is a group homomorphism, because $\exp\colon(TW(R)[\tfrac{1}%
{p}][[T]],+)\rightarrow(1+TW(R)[\tfrac{1}{p}][[T]],\cdot)$ is a group
homomorphism. It is also continuous with respect to the $p$-adic topology on
both sides, because it is so on the coefficient of every $T$ power term.

Let $a\in\mathbb{Z}_{p}.$ For $f\in TW(R)[\tfrac{1}{p}][[T]]$, define
\[
(1+f)^{a}:=\sum_{i\geq0}\binom{a}{i}f^{i},
\]
where
\[
\binom{a}{i}:=\frac{a(a-1)\cdots(a-i+1)}{i!}\in\mathbb{Q}_{p}.
\]

\begin{lemma}
\label{combZp}We have $\binom{a}{i}\in\mathbb{Z}_{p}$.
\end{lemma}

\begin{proof}
Indeed, for $a\in\mathbb{Z}$, we know that $\binom{a}{i}\in\mathbb{Z}$. For
each fixed $i\in\mathbb{N}$, the function $f: \mathbb{Z}_{p}\rightarrow
\mathbb{Q}_{p}, a\mapsto\binom{a}{i}$ is a polynomial in $a$, hence is
continuous in the $p$-adic topology. It sends $\mathbb{Z}_{p}$, the
topological closure of $\mathbb{Z}$, to a subset of the closure of
$f(\mathbb{Z})$. As $f(\mathbb{Z})\subseteq\mathbb{Z}$, and the closure of
$\mathbb{Z}$ in $\mathbb{Q}_{p}$ is $\mathbb{Z}_{p}$, the image $f(\mathbb{Z}%
_{p})$ must lie in $\mathbb{Z}_{p}$ as well. This proves the claim.
\end{proof}

Define $a\cdot(1+f)$ to be $(1+f)^{a}$. This gives $(1+TW(R)[\tfrac{1}%
{p}][[T]],\cdot)$ a $\mathbb{Z}_{p}$-module structure.
The Shafarevich $E$-function
\[
\alpha\mapsto E(\alpha,T)
\]
is a $\mathbb{Z}_{p}$-linear homomorphism, because $L(-,T)$ is $\mathbb{Z}%
_{p}$-linear. Recall the definition of the \emph{M\"{o}bius function}. For
$m\in\mathbb{Z}_{\geq1}$, define
\[
\mu(m):=\left\{
\begin{array}
[c]{ll}%
(-1)^{\#\text{prime factors of }m}\text{,} & \text{if }m\text{ is
squarefree,}\\
0\text{.} & \text{else.}%
\end{array}
\right.
\]

\begin{lemma}
\label{Eprod}Write $\alpha=\sum_{i\geq0}p^{i}[\alpha_{i}]\in W(R)$, with each
$\alpha_{i}\in R$. (Here $[-]$ denotes the Teichm\"{u}ller lift $[-]_{W}$ for
$W(R)$.) Then in $W(R)[\frac{1}{p}][[T]]$,
\[
E(\alpha,T)=\prod_{i\geq0}\prod_{\substack{m\geq1\\(m,p)=1}}\left(
1-[\alpha_{i}]^{m}T^{m}\right)  ^{\frac{\mu(m)}{m}p^{i}}.
\]
Here the exponents $\frac{\mu(m)}{m}p^{i}$ are interpreted by the
$\mathbb{Z}_{p}$-module structure of $(1+TW(R)[\frac{1}{p}][[T]],\cdot)$.
\end{lemma}

\begin{proof}
The proof here is adapted from \cite{MR1581532}. Since
\[
E(\alpha,T)=\prod_{i\geq0}E([{\alpha_{i}}],T)^{p^{i}}%
\]
as formal power series in $T$, it suffices to show that for all $a\in R$,
\[
E([a],T)=\prod_{\substack{m\geq1\\(m,p)=1}}\left(  1-[a]^{m}T^{m}\right)
^{\frac{\mu(m)}{m}}\text{.}%
\]
Thus, it suffices to establish the identity
\begin{equation}
L([a],T)=\sum_{\substack{m\geq1\\(m,p)=1}}\frac{\mu(m)}{m}\log\left(
1-[a]^{m}T^{m}\right)  \label{Leq}%
\end{equation}
about $L$. We first claim that
\[
\sum_{d\geq1}\left(  \sum_{\substack{m\mid d\\(m,p)=1}}\mu(m)\right)
\frac{[a]^{d}T^{d}}{d}=\frac{[a]^{p^{0}}T^{p^{0}}}{p^{0}}+\sum_{d^{\prime}%
\geq1}\left(  \sum_{\substack{m^{\prime}\mid d^{\prime}\\(m^{\prime},p)=1}%
}\mu(m^{\prime})\right)  \frac{[a]^{pd^{\prime}}T^{pd^{\prime}}}{pd^{\prime}}%
\]
In fact, since $\sum_{m\mid d}\mu(m)=1$ when $d=1$, the left hand side equals
\[
\frac{\lbrack a]^{p^{0}}T^{p^{0}}}{p^{0}}+\sum_{d>1}\left(  \sum
_{\substack{m\mid d\\(m,p)=1}}\mu(m)\right)  \frac{[a]^{d}T^{d}}{d}.
\]
Now for $d>1$, if $p\mid m$ and $m\mid d$, then necessarily $p\mid d$. Write
$d=pd^{\prime}$ and $m=pm^{\prime}$, then $m^{\prime}\mid d^{\prime}$ with
$d^{\prime}\geq1$. The claim follows from the computation:
\[
\sum_{\substack{m\mid d\\(m,p)=1}}\mu(m)\overset{(a)}{=}-\sum_{\substack{m\mid
d\\p\mid m}}\mu(m)=-\sum_{m^{\prime}\mid d^{\prime}}\mu(pm^{\prime
})\overset{(b)}{=}-\sum_{\substack{m^{\prime}\mid d^{\prime}\\(m^{\prime
},p)=1}}\mu(pm^{\prime})\overset{(c)}{=}\sum_{\substack{m^{\prime}\mid
d^{\prime}\\(m^{\prime},p)=1}}\mu(m^{\prime}).
\]
Equality (a) uses $\sum_{m\mid d}\mu(m)=0$ if $d>1$. Equality (b) holds
because $\mu(pm^{\prime})=0$ if $p\mid m^{\prime}$, by the definition of the
M\"{o}bius function. For $m^{\prime}$ coprime to $p$, we have $\mu(pm^{\prime
})=-\mu(m^{\prime})$, giving equality (c). This proves the claim. We now
derive Eq. \ref{Leq} as follows:
\begin{align*}
-\sum_{\substack{m\geq1\\(m,p)=1}}\frac{\mu(m)}{m}\log\left(  1-[a]^{m}%
T^{m}\right)   &  =\sum_{\substack{m\geq1\\(m,p)=1}}\frac{\mu(m)}{m}%
\sum_{n\geq1}\frac{[a]^{mn}T^{mn}}{n}\\
&  =\sum_{d\geq1}\left(  \sum_{\substack{m\mid d\\(m,p)=1}}\mu(m)\right)
\frac{[a]^{d}T^{d}}{d}\\
&  =\sum_{i\geq0}\frac{[a]^{p^{i}}T^{p^{i}}}{p^{i}}=\sum_{i\geq0}\frac
{F^{i}([a])}{p^{i}}T^{p^{i}}=-L([a],T).
\end{align*}
The transition to the sum over $i\geq0$ in the third line follows by induction
using the claim above. This completes the proof.
\end{proof}

\begin{lemma}
\label{Econg} For $\alpha\in W(R)$, one has $E(\alpha,T)\in1+TW(R)[[T]]$.
\end{lemma}

\begin{proof}
This is direct from Lemma~\ref{Eprod}.
\end{proof}

\begin{definition}
\label{def_E_shorthand}We shall frequently use the one-variable short-hand
$E(T):=E(1,T)$ or its evaluation $E(x)$ for any $x\in\pi W_{\mathcal{O}}(R)$.
\end{definition}

\begin{proof}
By Lemma~\ref{Eprod}, $E(T)=\prod_{k}(1-T^{k})^{\frac{\mu(k)}{k}}%
\in1+T\mathbb{Z}_{p}[[T]]$, where $k$ runs through $\mathbb{Z}_{\geq
0}\backslash p\mathbb{Z}_{\geq0}$. In particular, $E(x)$ is defined for all
$x\in\pi W_{\mathcal{O}}(R)$.
\end{proof}

\begin{lemma}
\label{Econg2}For $\alpha\in W(R)$,
\begin{equation}
E(\alpha,T)\equiv1-\alpha T\,\,\,\,\,\operatorname{mod}\,T^{2}.
\label{Econg21}%
\end{equation}
In particular, there exists a formal power series $g(T)\in W(R)[[T]]$ such
that
\[
g(1-E(1,T))=1-E(1,g(T))=T
\]
in $W(R)[[T]]$, and
\begin{equation}
g(T)\equiv T\,\,\,\,\,\operatorname{mod}\,T^{2}.
\end{equation}

\end{lemma}

\begin{proof}%
\begin{align*}
E(\alpha,T)  &  =1+\sum_{j\ge1} \frac{L(\alpha,T)^{j}}{j!}\\
&  =1+\sum_{j\ge1} \frac{( -\sum_{i\ge0} \frac{F^{i}(\alpha)}{p^{i}}T^{p^{i}}
)^{j}}{j!}\\
&  \equiv1+(-\sum_{i\ge0} \frac{F^{i}(\alpha)}{p^{i}}T^{p^{i}})
\,\,\,\,\,\operatorname{mod}\, T^{2}\\
&  \equiv1-\alpha T \,\,\,\,\,\operatorname{mod}\, T^{2}%
\end{align*}
The second statement follows from the following fact: a formal power series
$f=\sum_{n\ge0} a_{n} T^{n}\in A[[T]]$ (for any ring $A$) is invertible with
respect to the composition if and only if $a_{0}=0$ and $a_{1}\in A^{\times}$.
\end{proof}


\begin{proposition}
\label{tildemap}The map
\begin{equation}
VW_{\mathcal{O}}(R)\rightarrow VW_{\mathcal{O}}(R),\quad\beta\mapsto
1-E(1,\beta) \label{tildeinv}%
\end{equation}
is an isomorphism of sets. Denote its inverse map by $(\widetilde{-}%
):VW_{\mathcal{O}}(R)\rightarrow VW_{\mathcal{O}}(R),\beta\mapsto
\widetilde{\beta}$. Then for any $a\in\mathbb{Z}_{p}$,
\begin{equation}
E(a,\widetilde{\beta})=(1-\beta)^{a}. \label{tildemap0}%
\end{equation}
In particular, $v(\beta)=v(\widetilde{\beta})$, and more precisely,
\begin{equation}
\beta\equiv\widetilde{\beta}\,\,\,\,\,\operatorname{mod}\,\beta^{2}.
\label{tildecong}%
\end{equation}

\end{proposition}

\begin{proof}
Let $\beta\in VW_{\mathcal{O}}(R)$. By Lemma~\ref{Econg2}, the map in Eq.
\ref{tildeinv} is well-defined and
\begin{equation}
\label{tildemap1}1-E(1,\beta)\equiv\beta\,\,\,\,\,\operatorname{mod}\,
\beta^{2}.
\end{equation}
By the same lemma,
\[
(\widetilde{-}):VW_{\mathcal{O}}(R)\rightarrow VW_{\mathcal{O}}(R),\quad
\beta\mapsto\widetilde{\beta}:=g(\beta)
\]
is the inverse. By the definition of the inverse map, we get
\begin{equation}
\label{tildemap2}\beta= 1 - E(1, \widetilde{\beta})
\end{equation}
Rearranging this equation and raising both sides to the power of $a$ (where $a
\in\mathbb{Z}_{p}$) gives
\[
(1 - \beta)^{a} = E(1, \widetilde{\beta})^{a}%
\]
The desired formula now follows from the $\mathbb{Z}_{p}$-linearity of the $E$
function in the first input. Combining Eq. \ref{tildemap1} and Eq.
\ref{tildemap2}, we get
\[
\beta\equiv\widetilde{\beta} \,\,\,\,\,\operatorname{mod}\, \beta^{2},
\]
which in particular implies that $v(\beta)=v(\widetilde{\beta}).$
\end{proof}

\subsection{Shafarevich's $E^{\ast}$%
-function\label{subsect_Shafarevich_Estarfunction}}

Let $\zeta_{p^{n}}$ be a fixed primitive $p^{n}$-th root of unity in $F$ for
some $n\geq1$ (\S \ref{sect_Conventions}), so that $\zeta_{p}:=\zeta_{p^{n}%
}^{p^{n-1}}$ is a primitive $p$-th root of unity. Let $F_{0}$ be the maximal
unramified subextension of $F/\mathbb{Q}_{p}$. Let $e_{n}$ be the relative
ramification index of $F/F_{0}[\zeta_{p^{n}}]$ (so this measures the
ramification that accrues after having adjoined the $p$-power roots of unity
present in the field). Set
\[
\pi_{i}=1-\zeta_{p^{i}}\quad\text{for $i=1,\dots,n.$}%
\]
One then has:
\begin{align}
\pi_{n}\cdot\mathcal{O}  &  =\pi^{e_{n}}\cdot\mathcal{O},\quad e=e_{n}%
p^{n-1}(p-1),\label{pi1pin}\\
\quad\pi_{1}\cdot\mathcal{O}  &  =\pi^{e_{1}}\cdot\mathcal{O},\quad
e=e_{1}(p-1),\nonumber
\end{align}
and thus
\[
e_{1}=e_{n}p^{n-1},\quad e_{1}p=e_{1}+e.
\]
Bringing back $\zeta_{p^{n}}=1-\pi_{n}$ to the cyclotomic polynomial gives
\[
\pi_{1}\equiv-(-1)^{p^{n-1}}\pi_{n}^{p^{n-1}}=\pi_{n}^{p^{n-1}}%
\,\,\,\,\,\,(\operatorname{mod}\,\pi^{e_{1}+1}\cdot\mathcal{O})
\]
Moreover,
\[
\pi_{n}^{p^{n}}\equiv-\pi_{n}^{p^{n-1}}p\equiv\pi_{1}^{p}\equiv-\pi
_{1}p\,\,\,\,\,\,(\operatorname{mod}\,\pi^{e_{1}p+1}\cdot\mathcal{O}).
\]
Let $e_{0}$ be the part of $e_{1}$ prime to $p$. One then has:
\[
e_{1}=e_{0}p^{\varkappa-1},\quad e_{n}=e_{0}p^{\varkappa-n}\quad
\text{with}\quad\varkappa\geq n
\]
and can set:
\[
\pi^{e_{1}}=\pi^{e_{0}p^{\varkappa-1}}\equiv\varepsilon_{0}^{p^{\varkappa-1}%
}\pi_{1}\,\,\,\,\,\,(\operatorname{mod}\,\pi^{e_{1}+1}\cdot\mathcal{O}%
)\text{,}%
\]
with a unit $\varepsilon_{0}\in\mathcal{O}^{\times}$, which is uniquely
determined modulo $\pi$. Moreover by Eq. \ref{pi1pin}, the following relation
holds%
\[
\pi^{e_{n}}=\pi^{e_{1}/p^{n-1}}\equiv\varepsilon_{0}^{p^{\varkappa-n}}\pi
_{n}\,\,\,\,\,\,(\operatorname{mod}\,\pi^{e_{n}+1}\cdot\mathcal{O})\text{.}%
\]

\label{Estarpara1}For any perfect $\mathbb{F}_{p}$-algebra $R$, the group
homomorphism (see Lemma~\ref{Econg})
\[
E(-,T):(W(R),+)\rightarrow(1+TW(R)[[T]],\cdot)
\]
induces a group homomorphism
\[
E(-,T):(W_{m}(R),+)\rightarrow((1+TW(R)[[T]])/(1+TW(R)[[T]])^{p^{m}},\cdot)
\]
for any $m\geq1$.

For any $\alpha\in W_{m}(R)$, choose a finite \'{e}tale and faithfully flat
$R$-algebra $R^{\prime}$ and an element $\alpha^{\prime}\in W_{m}(R^{\prime})$
such that
\[
\wp(\alpha^{\prime})=\alpha
\]
holds in $W_{m}(R^{\prime})$ (this is always possible, see e.g.,
\cite[I.3.26]{MR565469}). Here we use the same symbol $\wp$ to denote the
image of $F-1\colon W(R^{\prime})\rightarrow W(R^{\prime})$ mod $p^{m}$. As
described above, we get a group homomorphism
\[
E(-,\widetilde{\pi}_{n})\colon(W_{m}(R^{\prime}),+)\rightarrow\left(
(1+\widetilde{\pi}_{n}W_{\mathcal{O}}(R^{\prime}))/(1+\widetilde{\pi}%
_{n}W_{\mathcal{O}}(R^{\prime}))^{p^{m}},\cdot\right)  .
\]
Here $(1+\widetilde{\pi}_{n}W_{\mathcal{O}}(R^{\prime}))^{p^{m}}$ refers to
the subgroup containing elements of the form $x^{p^{m}}$, where $x\in
1+\widetilde{\pi}_{n}W_{\mathcal{O}}(R^{\prime})$.

\begin{lemma}
\label{Estarcl}Let $m\geq1$ be an integer.

In (\ref{Estarcl1})--(\ref{Estarcl3}), we use the following notation: Let
$\alpha\in W_{m}(R)$, $\alpha^{\prime}\in W_{m}(R^{\prime})$ be as in
\ref{Estarpara1}. Let $\widetilde{\alpha}^{\prime}\in W(R^{\prime})$ be a lift
of $\alpha^{\prime}$ and write $\widetilde{\alpha}:=\wp(\widetilde{\alpha
}^{\prime})$. $\widetilde{\alpha}$ is a lift of $\alpha$ to $W(R^{\prime}).$

\begin{enumerate}
\item \label{Estarcl1}As an identity of formal power series in $W(R^{\prime
})[\frac{1}{p}][[T]]$,
\[
E(\widetilde{\alpha}^{\prime},T)=\exp\left(  -\left(  \sum_{r\geq
0}\widetilde{\alpha}^{\prime}\frac{T^{p^{r}}}{p^{r}}\right)  -\sum_{r\geq
1}\left(  \sum_{\sigma=0}^{r-1}F^{\sigma}(\widetilde{\alpha})\right)
\frac{T^{p^{r}}}{p^{r}}\right)  .
\]

\item \label{Estarcl2}$E(p^{n}\widetilde{\alpha}^{\prime},\widetilde{\pi}%
_{n})$ lies in $W_{\mathbb{Z}_{p}[\zeta_{p^{n}}]}(R^{\prime})$ \footnote{Note
that one cannot expect $E(p^{n}\widetilde{\alpha}^{\prime},\widetilde{\pi}%
_{n})$ to lie in $W_{\mathbb{Z}_{p}[\zeta_{p^{n}}]}(R)[\widetilde{\alpha}]$,
as the Witt vector Frobenius $F$ is not a polynomial map.} and is independent
of the choice of the lift $\widetilde{\alpha}^{\prime}$ satisfying
$\wp(\widetilde{\alpha}^{\prime})=\widetilde{\alpha}$. More precisely, the
argument of the exponential below converges $p$-adically, and we have the
equality
\begin{equation}
E(p^{n}\widetilde{\alpha}^{\prime},\widetilde{\pi}_{n})=\exp\left(  -p^{n}%
\sum_{r\geq1}\left(  \sum_{\sigma=0}^{r-1}F^{\sigma}(\widetilde{\alpha
})\right)  \frac{\widetilde{\pi}_{n}^{p^{r}}}{p^{r}}\right)  .
\label{Estarcl0}%
\end{equation}

\item \label{Estarcl3}$E(p^{n}\widetilde{\alpha}^{\prime},\widetilde{\pi}%
_{n})\in1+\pi_{n}W_{\mathbb{Z}_{p}[\zeta_{p^{n}}]}(R^{\prime}).$

\item \label{Estarcl4}The map
\begin{align*}
E^{\ast}:W_{m}(R)  &  \rightarrow(W_{\mathbb{Z}_{p}[\zeta_{p^{n}}]}%
(R)/p^{m})^{\times}\\
\alpha &  \mapsto E(p^{n}\widetilde{\alpha}^{\prime},\widetilde{\pi}_{n}),
\end{align*}
is a well-defined $\mathbb{Z}_{p}$-linear homomorphism. Here
$\widetilde{\alpha}^{\prime}\in W(R^{\prime})$ is any element from any finite
\'{e}tale and faithfully flat $R$-algebra $R^{\prime}$, whose mod $p^{m}$
reduction, denoted $\alpha^{\prime}$, satisfies $\wp(\alpha^{\prime})=\alpha$.
The image of $E^{\ast}$ is contained in the image of $1+\pi_{n}W_{\mathbb{Z}%
_{p}[\zeta_{p^{n}}]}(R)$ under the natural projection $W_{\mathbb{Z}_{p}%
[\zeta_{p^{n}}]}(R)\rightarrow W_{\mathbb{Z}_{p}[\zeta_{p^{n}}]}(R)/p^{m}$.

\item \label{Estarcl5}Taking the projective limit of the $E^{\ast}$ map from
(\ref{Estarcl4}) with respect to $m$, we get a $\mathbb{Z}_{p}$-linear
homomorphism
\begin{align*}
E^{\ast}:W(R)  &  \rightarrow W_{\mathbb{Z}_{p}[\zeta_{p^{n}}]}(R)^{\times}.\\
\alpha &  \mapsto\underset{m}{\underleftarrow{\lim}}E^{\ast}(\alpha
\,\,\,\,\,\operatorname{mod}\,p^{m})
\end{align*}

\item \label{Estarcl6}Let $R^{\prime}$ be a finite \'{e}tale $R$-algebra. If
$\alpha\in W(R)$, $\alpha^{\prime}\in W(R^{\prime})$ satisfy $\wp
(\alpha^{\prime})=\alpha$, then
\[
E^{\ast}(\alpha)=E(p^{n}\alpha^{\prime},\widetilde{\pi}_{n})\text{.}%
\]

\end{enumerate}
\end{lemma}

\begin{proof}
We will repeatedly use $\widetilde{\pi}_{n}\in W_{\mathbb{Z}_{p}[\zeta_{p^{n}%
}]}(R)$. Indeed, $\widetilde{\pi}_{n}=g(\pi_{n})$ as in Lemma~\ref{Econg2},
and the power series $g$ has coefficients in $W(R)$ and $\pi_{n}\in
\mathbb{Z}_{p}[\zeta_{p^{n}}]$.

(1) For any $r\geq1$, we have
\begin{equation}
F^{r}(\widetilde{\alpha}^{\prime})=\widetilde{\alpha}^{\prime}+\sum_{\sigma
=0}^{r-1}F^{\sigma}(\widetilde{\alpha}). \label{Estarcl(a)}%
\end{equation}
This follows from iterating the defining relation $F(\widetilde{\alpha
}^{\prime})-\widetilde{\alpha}^{\prime}=\widetilde{\alpha}$ in $W(R^{\prime}%
)$. Working with formal power series in variable $T$, we have
\begin{align*}
\log E(\widetilde{\alpha}^{\prime},T)  &  =L(\widetilde{\alpha}^{\prime},T)\\
&  =-\left(  \widetilde{\alpha}^{\prime}T+\sum_{r\geq1}\frac{F^{r}%
(\widetilde{\alpha}^{\prime})}{p^{r}}T^{p^{r}}\right) \\
&  =-\left(  \widetilde{\alpha}^{\prime}T+\sum_{r\geq1}\frac{T^{p^{r}}}{p^{r}%
}\left(  \widetilde{\alpha}^{\prime}+\sum_{\sigma=0}^{r-1}F^{\sigma
}(\widetilde{\alpha})\right)  \right)  \quad\text{(by (\ref{Estarcl(a)})).}%
\end{align*}
Reorganizing the terms yields the formal power series identity in
(\ref{Estarcl1}).

(2) To show (\ref{Estarcl2}), we utilize the formal identity from
(\ref{Estarcl1}). By the $\mathbb{Z}_{p}$-linearity of $E(-,T)$, we have%
\[
E(p^{n}\widetilde{\alpha}^{\prime},T)=E(\widetilde{\alpha}^{\prime},T)^{p^{n}%
}=\exp(p^{n}L(\widetilde{\alpha}^{\prime},T))\text{.}%
\]
Let us analyze the terms of $p^{n}L(\widetilde{\alpha}^{\prime},T)$ when
evaluated at $T=\widetilde{\pi}_{n}$. The first sum in (\ref{Estarcl1})
multiplied by $p^{n}$ yields:
\[
-p^{n}\widetilde{\alpha}^{\prime}\sum_{r\geq0}\frac{\widetilde{\pi}_{n}%
^{p^{r}}}{p^{r}}=p^{n}\widetilde{\alpha}^{\prime}L(1,\widetilde{\pi}%
_{n})=p^{n}\widetilde{\alpha}^{\prime}\log E(1,\widetilde{\pi}_{n}%
)\overset{(\ref{tildemap0})}{=}\widetilde{\alpha}^{\prime}\log((1-\pi
_{n})^{p^{n}})=\widetilde{\alpha}^{\prime}\log(1)=0.
\]
We analyze the remaining sum, namely
\[
-p^{n}\sum_{r\geq1}\left(  \sum_{\sigma=0}^{r-1}F^{\sigma}(\widetilde{\alpha
})\right)  \frac{\widetilde{\pi}_{n}^{p^{r}}}{p^{r}}.
\]
The $r$-th term is a multiple of
\[
c_{r}:=p^{n}\frac{\widetilde{\pi}_{n}^{p^{r}}}{p^{r}}\text{.}%
\]
As calculated via the valuation $v_{p}(\widetilde{\pi}_{n})=\frac{1}%
{p^{n-1}(p-1)}$, we obtain
\[
v_{p}(c_{r})=n-r+\frac{p^{r}}{p^{n-1}(p-1)}.
\]
One can verify that $v_{p}(c_{r})>1$ for all $p\geq3$:

\begin{itemize}
\item {Case $1\leq r\leq n-1$:} The integer part $n-r$ is at least $1$. Since
the fractional part is strictly positive, $v_{p}(c_{r})>1$.

\item {Case $r=n$:} The integer part $n-r$ is $0$, leaving $v_{p}(c_{n}%
)=\frac{p^{n}}{p^{n-1}(p-1)}=\frac{p}{p-1}$. For $p\geq3$, we have $\frac
{p}{p-1}=1+\frac{1}{p-1}>1$.

\item {Case $r=n+k$ for $k\geq1$:} The valuation becomes $v_{p}(c_{n+k}%
)=-k+\frac{p^{k+1}}{p-1}$. Using the standard binomial bound $p^{k}%
=(1+(p-1))^{k}\geq1+k(p-1)$, we obtain:
\[
\frac{p^{k+1}}{p-1}=p\frac{p^{k}}{p-1}\geq p\left(  \frac{1}{p-1}+k\right)
>pk\geq2k\geq k+1.
\]
Thus, $v_{p}(c_{n+k})>-k+(k+1)=1$.
\end{itemize}

In short, for the fixed odd prime $p$,
\[
v_{p}(c_{r}) > 1 > \frac{1}{p-1}.
\]
Lemma~\ref{expconvpadic} therefore guarantees that the $p$-adic exponential
$\exp(p^{n}L(\widetilde{\alpha}^{\prime},\widetilde{\pi}_{n}))$ converges. By
Proposition~\ref{SubstThm}, $E(p^{n}\widetilde{\alpha}^{\prime},
\widetilde{\pi}_{n}) = \exp(p^{n} L(\widetilde{\alpha}^{\prime},
\widetilde{\pi}_{n}))$ and this is precisely (\ref{Estarcl0}). Because this
explicit convergent sum depends only on $\widetilde{\alpha}$ and not on
$\widetilde{\alpha}^{\prime}$, it is independent of the chosen lift.

(3) By Lemma~\ref{Econg}, the formal power series $E(x, Y)$ has coefficients
in $W(R^{\prime})$ and a constant term $E(x, 0) = \exp(0) = 1$. We may
therefore write
\[
E(x, Y) = 1 + Y \cdot H(x, Y)
\]
for some $H \in W(R^{\prime})[[Y]]$. Recall from Lemma~\ref{Econg2} that
$\widetilde{\pi}_{n} = g(\pi_{n})$, where $g(T)$ is a power series with no
constant term and a linear coefficient of 1. It follows that
\[
\widetilde{\pi}_{n} = \pi_{n} \cdot h(\pi_{n})
\]
in $W_{\mathbb{Z}_{p}[\zeta_{p^{n}}]}(R)$, where $h$ is a power series with
constant term 1. Substituting $x = p^{n}\widetilde{\alpha}^{\prime}$ and $Y =
\widetilde{\pi}_{n}$, it immediately follows that $E(p^{n}\widetilde{\alpha
}^{\prime}, \widetilde{\pi}_{n}) \equiv1 \;\,(\operatorname{mod}%
\,\widetilde{\pi}_{n})$, and therefore $E(p^{n}\widetilde{\alpha}^{\prime},
\widetilde{\pi}_{n}) \equiv1 \;\,(\operatorname{mod}\,\pi_{n})$. Hence, it
lies in $1 + \pi_{n} W_{\mathbb{Z}_{p}[\zeta_{p^{n}}]}(R^{\prime})$.

(4) In this proof, we will show a slightly stronger statement: \textit{The
map
\begin{align*}
E^{*}:W_{m}(R)  &  \rightarrow(W_{\mathbb{Z}_{p}[\zeta_{p^{n}}]}%
(R)/p^{m+1})^{\times}\\
\alpha &  \mapsto E(p^{n}\widetilde{\alpha}^{\prime},\widetilde{\pi}_{n}),
\end{align*}
is a well-defined $\mathbb{Z}_{p}$-linear homomorphism. The image of $E^{*}$
is contained in the image of $1+\pi_{n}W_{\mathbb{Z}_{p}[\zeta_{p^{n}}]}(R)$
under the natural projection $W_{\mathbb{Z}_{p}[\zeta_{p^{n}}]}(R)\rightarrow
W_{\mathbb{Z}_{p}[\zeta_{p^{n}}]}(R)/p^{m+1}$.}

\vspace{0.1em}We need to show the map is well-defined. Its $\mathbb{Z}_{p}%
$-linearity follows from that of the $E$-function. For any lift
$\widetilde{\alpha}^{\prime}\in W(R^{\prime})$ of $\alpha^{\prime}$, the
element $\widetilde{\alpha}:=\wp(\widetilde{\alpha}^{\prime})$ is a lift of
$\alpha$ to $W(R^{\prime})$. Although $\widetilde{\alpha}$ may not lie in
$W(R)$, its reduction mod $p^{m}$ is exactly $\alpha\in W_{m}(R)$. As
$E(p^{n}\widetilde{\alpha}^{\prime},\widetilde{\pi}_{n})\in W_{\mathbb{Z}%
_{p}[\zeta_{p^{n}}]}(R^{\prime})$ only depends on $\widetilde{\alpha}$ (rather
than $\widetilde{\alpha}^{\prime}$) by (\ref{Estarcl2}), we must show:

\begin{itemize}
\item The image of $E(p^{n}\widetilde{\alpha}^{\prime},\widetilde{\pi}_{n})$
in $W_{\mathbb{Z}_{p}[\zeta_{p^{n}}]}(R^{\prime})/p^{m+1}$ depends only on
$\alpha$ rather than $\widetilde{\alpha}$.

\item The image of $E(p^{n}\widetilde{\alpha}^{\prime},\widetilde{\pi}_{n})$
in $W_{\mathbb{Z}_{p}[\zeta_{p^{n}}]}(R^{\prime})/p^{m+1}$ descends to an
element in $W_{\mathbb{Z}_{p}[\zeta_{p^{n}}]}(R)/p^{m+1}$.

\item The image of $E(p^{n}\widetilde{\alpha}^{\prime},\widetilde{\pi}_{n})$
in $W_{\mathbb{Z}_{p}[\zeta_{p^{n}}]}(R)/p^{m+1}$ lies in the image of
$1+\pi_{n} W_{\mathbb{Z}_{p}[\zeta_{p^{n}}]}(R)$.
\end{itemize}

First, we show the independence of the choice of the lift $\widetilde{\alpha}%
$. Let $\widetilde{\alpha}_{1},\widetilde{\alpha}_{2}\in W(R^{\prime})$ be two
lifts of $\alpha\in W_{m}(R)$. Then
\[
\widetilde{\alpha}_{1}\equiv\widetilde{\alpha}_{2}%
\,\,\,\,\,\,(\operatorname{mod}\,p^{m}),
\]
so we can write $\widetilde{\alpha}_{1}-\widetilde{\alpha}_{2}=p^{m}\beta$ for
some $\beta\in W(R^{\prime})$. Let $S(x)$ denote the argument of the
exponential in (\ref{Estarcl0}):
\[
S(x)=-p^{n}\sum_{r\geq1}\left(  \sum_{\sigma=0}^{r-1}F^{\sigma}(x)\right)
\frac{\widetilde{\pi}_{n}^{p^{r}}}{p^{r}}\text{.}%
\]
Since $F$ is a ring homomorphism, $S(-)$ is $\mathbb{Z}_{p}$-linear, and we
have $S(\widetilde{\alpha}_{1})-S(\widetilde{\alpha}_{2})=p^{m}S(\beta)$. From
the valuation analysis in part (\ref{Estarcl2}), we know that the coefficients
of $\sum_{\sigma=0}^{r-1}F^{\sigma}(\beta)$ in $S(\beta)$ have $p$-adic
valuation strictly greater than $1$. Thus, $S(\beta)\in pW_{\mathbb{Z}%
_{p}[\zeta_{p^{n}}]}(R^{\prime})$, which implies
\[
S(\widetilde{\alpha}_{1})\equiv S(\widetilde{\alpha}_{2}%
)\,\,\,\,\,\,(\operatorname{mod}\,p^{m+1}).
\]
Using the fact that $\exp(p^{m+1}z)\equiv1\;\,(\operatorname{mod}\,p^{m+1})$
for any $z\in W_{\mathbb{Z}_{p}[\zeta_{p^{n}}]}(R^{\prime})$, we obtain
\[
\exp(S(\widetilde{\alpha}_{1}))\equiv\exp(S(\widetilde{\alpha}_{2}%
))\,\,\,\,\,\,(\operatorname{mod}\,p^{m+1}).
\]
This proves that the mod $p^{m+1}$ reduction of $E(p^{n}\widetilde{\alpha
}^{\prime},\widetilde{\pi}_{n})$ depends only on $\alpha$ and not on the lift
$\widetilde{\alpha}$.

Next, we show that this element descends to $W_{\mathbb{Z}_{p}[\zeta_{p^{n}}%
]}(R)/p^{m+1}$. Let $R^{\prime\prime}=R^{\prime}\otimes_{R}R^{\prime}$, and
let $p_{1},p_{2}:R^{\prime}\rightarrow R^{\prime\prime}$ be the two natural
projections. Since $\alpha^{\prime}\in W_{m}(R^{\prime})$ satisfies
$\wp(\alpha^{\prime})=\alpha\in W_{m}(R)$, we have
\[
\wp(p_{1}(\alpha^{\prime})-p_{2}(\alpha^{\prime}))=p_{1}(\alpha)-p_{2}%
(\alpha)=0\quad\text{in }W_{m}(R^{\prime\prime}).
\]
The kernel of $\wp=F-1$ on $W_{m}(R^{\prime\prime})$ is $W_{m}(B)$, where
$B:=\{x\in R^{\prime\prime}\mid x^{p}=x\}$. Thus,%
\[
p_{1}(\alpha^{\prime})-p_{2}(\alpha^{\prime})=c
\]

for some $c\in W_{m}(B)$. Let $\widetilde{c}\in W(B)$ be a lift of $c$. We can
choose a lift $\widetilde{\alpha}^{\prime}\in W(R^{\prime})$ of $\alpha
^{\prime}$ such that
\[
p_{1}(\widetilde{\alpha}^{\prime})-p_{2}(\widetilde{\alpha}^{\prime}%
)\equiv\widetilde{c}\,\,\,\,\,\,(\operatorname{mod}\,p^{m}).
\]
Applying $\wp$, we get
\[
p_{1}(\widetilde{\alpha})-p_{2}(\widetilde{\alpha})=\wp(p_{1}%
(\widetilde{\alpha}^{\prime})-p_{2}(\widetilde{\alpha}^{\prime}))\equiv
\wp(\widetilde{c})=0\,\,\,\,\,\,(\operatorname{mod}\,p^{m}),
\]
because $\widetilde{c}\in W(B)$ is fixed by the Frobenius $F$. Here
$p_{1},p_{2}$ are finite \'{e}tale morphisms, as they are base changes of the
finite \'{e}tale map $R\rightarrow R^{\prime}$. Then $p_{1}(\widetilde{\alpha
})$ and $p_{2}(\widetilde{\alpha})$ are two different lifts of their shared
mod $p^{m}$ reduction. By the same argument used above for independence of the
lift, $p_{1}(\widetilde{\alpha})\equiv p_{2}(\widetilde{\alpha}%
)\;\,(\operatorname{mod}\,p^{m})$ implies that
\[
\exp(S(p_{1}(\widetilde{\alpha})))\equiv\exp(S(p_{2}(\widetilde{\alpha
})))\,\,\,\,\,\,(\operatorname{mod}\,p^{m+1}).
\]
The morphisms $p_{1}$ and $p_{2}$ induce natural maps
\[
W_{\mathbb{Z}_{p}[\zeta_{p^{n}}]}(R^{\prime})\rightarrow W_{\mathbb{Z}%
_{p}[\zeta_{p^{n}}]}(R^{\prime\prime})
\]
which we again denote by $p_{1}$ and $p_{2}$. Note that $p_{1}$ and $p_{2}$
commute with both $S(-)$ and $\exp$: because $p_{1}$ and $p_{2}$ are ring
homomorphisms over $W_{\mathbb{Z}_{p}[\zeta_{p^{n}}]}(R)$, they commute with
$\widetilde{\pi}_{n}\in W_{\mathbb{Z}_{p}[\zeta_{p^{n}}]}(R)$. Their
functoriality guarantees that they are compatible with the Frobenius $F$ and
with the infinite sum, so $p_{i}(S(x))=S(p_{i}(x))$. Both maps are
$p$-adically continuous, so they also commute with the $p$-adic exponential.
Hence,
\[
p_{1}(E(p^{n}\widetilde{\alpha}^{\prime},\widetilde{\pi}_{n}))\equiv
p_{2}(E(p^{n}\widetilde{\alpha}^{\prime},\widetilde{\pi}_{n}%
))\,\,\,\,\,\,(\operatorname{mod}\,p^{m+1})\text{.}%
\]
By faithfully flat descent for the sheaf $W_{m+1}$, the element $E(p^{n}%
\widetilde{\alpha}^{\prime},\widetilde{\pi}_{n})\;\,(\operatorname{mod}%
\,p^{m+1})$ descends to a unique element in $W_{\mathbb{Z}_{p}[\zeta_{p^{n}}%
]}(R)/p^{m+1}$.

Finally, we verify the claim about the image of $E^{*}$. By part
(\ref{Estarcl3}), $E(p^{n}\widetilde{\alpha}^{\prime}, \widetilde{\pi}_{n})
\in1 + \pi_{n} W_{\mathbb{Z}_{p}[\zeta_{p^{n}}]}(R^{\prime})$. Therefore, its
image in $W_{\mathbb{Z}_{p}[\zeta_{p^{n}}]}(R^{\prime})/p^{m+1}$ lies in the
image of $1 + \pi_{n} W_{\mathbb{Z}_{p}[\zeta_{p^{n}}]}(R^{\prime})$. Since
the element descends to $W_{\mathbb{Z}_{p}[\zeta_{p^{n}}]}(R)/p^{m+1}$, and
the map $W_{\mathbb{Z}_{p}[\zeta_{p^{n}}]}(R)/p^{m+1} \rightarrow
W_{\mathbb{Z}_{p}[\zeta_{p^{n}}]}(R^{\prime})/p^{m+1}$ is faithfully flat so
in particular is injective, it lies in the intersection
\[
W_{\mathbb{Z}_{p}[\zeta_{p^{n}}]}(R)/p^{m+1}\cap\mathrm{Image}(1 + \pi_{n}
W_{\mathbb{Z}_{p}[\zeta_{p^{n}}]}(R^{\prime})\rightarrow W_{\mathbb{Z}%
_{p}[\zeta_{p^{n}}]}(R^{\prime})/p^{m+1}).
\]
Say it differently, the image of $E(p^{n}\widetilde{\alpha}^{\prime},
\widetilde{\pi}_{n})-1$ lies in
\[
W_{\mathbb{Z}_{p}[\zeta_{p^{n}}]}(R)/p^{m+1}\cap\mathrm{Image}(\pi_{n}
W_{\mathbb{Z}_{p}[\zeta_{p^{n}}]}(R^{\prime})\rightarrow W_{\mathbb{Z}%
_{p}[\zeta_{p^{n}}]}(R^{\prime})/p^{m+1}).
\]
As $v_{p}(\pi_{n}) < 1 \le m+1$, $p^{m+1}$ is a multiple of $\pi_{n}$ in
$W_{\mathbb{Z}_{p}[\zeta_{p^{n}}]}(R)$. Thus, the ideal generated by $\pi_{n}$
in the quotient is simply $\pi_{n} W_{\mathbb{Z}_{p}[\zeta_{p^{n}}]}%
(R^{\prime})/p^{m+1}W_{\mathbb{Z}_{p}[\zeta_{p^{n}}]}(R^{\prime})$. Since
$W_{\mathbb{Z}_{p}[\zeta_{p^{n}}]}(R)/p^{m+1}\rightarrow W_{\mathbb{Z}%
_{p}[\zeta_{p^{n}}]}(R^{\prime})/p^{m+1}$ is faithfully flat,
\[
\pi_{n}W_{\mathbb{Z}_{p}[\zeta_{p^{n}}]}(R^{\prime})/p^{m+1} \cap
W_{\mathbb{Z}_{p}[\zeta_{p^{n}}]}(R)/p^{m+1} =\pi_{n} W_{\mathbb{Z}_{p}%
[\zeta_{p^{n}}]}(R)/p^{m+1}.
\]
Thus the image of $E(p^{n}\widetilde{\alpha}^{\prime}, \widetilde{\pi}_{n})$
lies in
\[
\mathrm{Image} \left(  1+\pi_{n} W_{\mathbb{Z}_{p}[\zeta_{p^{n}}%
]}(R)\rightarrow W_{\mathbb{Z}_{p}[\zeta_{p^{n}}]}(R)/p^{m+1} \right)  .
\]
This completes the proof of (\ref{Estarcl4}).

(5) Let $\alpha\in W(R)$, and $\alpha_{m}\in W(R)/p^{m}$ be its image mod
$p^{m}$ for each $m$. Let $\alpha^{\prime}_{m}\in W_{m}(R^{\prime})$ be a root
for $\wp(-)=\alpha_{m}$, and $\alpha^{\prime}_{m-1}\in W_{m-1}(R^{\prime})$ be
a root for $\wp(-)=\alpha_{m-1}$. We need to show the image of $E^{*}%
(\alpha_{m})\,\,\,\operatorname{mod}\, p^{m-1}$ is $E^{*}(\alpha_{m-1})$,
namely
\[
E(p^{n}\alpha_{m}^{\prime},\widetilde{\pi}_{n}
)\,\,\,\,\,\,(\operatorname{mod}\,p^{m-1}) = E(p^{n}\alpha_{m-1}^{\prime
},\widetilde{\pi}_{n} ).
\]
This is clear: As $\alpha^{\prime}_{m}\,\,\,\operatorname{mod}\, p^{m-1}$ is
also a root for $\wp(-)=\alpha_{m-1}$, $E(p^{n}\alpha_{m}^{\prime
},\widetilde{\pi}_{n} )\;\,(\operatorname{mod}\,p^{m-1})$ agrees with
$E(p^{n}\alpha_{m-1}^{\prime},\widetilde{\pi}_{n} )$ by (\ref{Estarcl4}). This
shows $E^{*}$ from (\ref{Estarcl4}) is a map of projective systems, and
therefore the limit map is well-defined.

(6) In this case, we can take $\alpha^{\prime}$ mod $p^{m}$ to be the root for
$\wp(-)=\alpha_{m}$ in $W_{m}(R^{\prime})$. As the mod $p^{m}$ reduction of
$E(p^{n}\alpha^{\prime},\widetilde{\pi}_{n})$ agrees with that of
$E^{*}(\alpha)$, the limit values agree as well.
\end{proof}

\begin{remark}
\begin{enumerate}
\item Starting from an $\alpha\in W(R)$, one cannot find a root $\alpha
^{\prime}$ for the Artin--Schreier map $\wp(-)=\alpha$ in general. This is the
reason why we take this mod $p^{m}$ detour.

\item Note that Lemma~\ref{Estarcl} (\ref{Estarcl1}) cannot be formulated in
the following way: In $W_{\mathbb{Z}_{p}[\zeta_{p^{n}}]}(R^{\prime})$,
\[
E(\widetilde{\alpha}^{\prime},\widetilde{\pi}_{n})=\exp\left(  -\left(
\sum_{r\geq0}\widetilde{\alpha}^{\prime}\frac{\widetilde{\pi}_{n}^{p^{r}}%
}{p^{r}}\right)  -\sum_{r\geq1}\left(  \sum_{\sigma=0}^{r-1}F^{\sigma
}(\widetilde{\alpha})\right)  \frac{\widetilde{\pi}_{n}^{p^{r}}}{p^{r}%
}\right)  .
\]
An identity of formal power series $A(T)=B(C(T))$ does not by itself justify
evaluating the composition at some place. We may well have $A(value)\neq
B(C(value))$ unless the series converges. See Proposition~\ref{SubstThm} for
sufficient conditions avoiding this issue.

If one plugs $T=\widetilde{\pi}_{n}$ into $L(\widetilde{\alpha}^{\prime},T)$,
one gets a well-defined $p$-adic number by Lemma~\ref{Lconvpadic}. Because of
the $p$'s in the denominators of $L$, and because $\widetilde{\pi}_{n}$ has a
small $p$-adic valuation ($v_{p}(\widetilde{\pi}_{n})=\frac{1}{p^{n-1}(p-1)}%
$), $L(\widetilde{\alpha}^{\prime},\widetilde{\pi}_{n})$ also has a small
valuation: $v_{p}(L(\widetilde{\alpha}^{\prime},\widetilde{\pi}_{n}))\leq
\frac{1}{p-1}$ whenever $\widetilde{\alpha}\notin pW(R^{\prime})$. According
to Lemma~\ref{expconvpadic}, the formal sum $\exp(L(\widetilde{\alpha}%
^{\prime},\widetilde{\pi}_{n}))$ then diverges.
\end{enumerate}
\end{remark}

\begin{proposition}
\label{Estarcong}For any $\alpha\in W(R)$
\begin{equation}
E^{\ast}(\alpha)\equiv1-\alpha^{p^{n-1}}\pi_{1}^{p}\equiv1-\alpha^{p^{n-1}%
}\varepsilon_{0}^{-p^{\varkappa}}\pi^{e_{1}p}\,\,\,\,\,\operatorname{mod}%
\,\pi^{e_{1}p+1}\text{.} \label{Estarcong0}%
\end{equation}

\end{proposition}

\begin{proof}
Let $u:=\pi_{n}\pi^{-e_{n}}\in\mathcal{O}^{\times}$, so that $\pi_{n}%
=u\pi^{e_{n}}$ and $u\equiv\varepsilon_{0}^{-p^{\varkappa-n}}$ modulo $\pi$.
Since $p^{2}\in\pi^{e_{1}p+1}\mathcal{O}$, both sides of Eq. \ref{Estarcong0}
only depend on $\alpha$ modulo $p^{2}$ by Lemma \ref{Estarcl} (\ref{Estarcl4}%
). Hence, after passing to a finite \'{e}tale and faithfully flat $R$-algebra
$R^{\prime}$ (note that $W_{\mathcal{O}}(R)/\pi^{e_{1}p+1}\rightarrow
W_{\mathcal{O}}(R^{\prime})/\pi^{e_{1}p+1}$ is injective) and changing
$\alpha$ by an element of $p^{2}W(R^{\prime})$, we may assume $\alpha
=\wp(\alpha^{\prime})$ for some $\alpha^{\prime}\in W(R^{\prime})$. By Lemma
\ref{Estarcl} (\ref{Estarcl6}), we get in $W_{\mathcal{O}}(R^{\prime})$,
\begin{align*}
E^{\ast}(\alpha)  &  =E(\alpha^{\prime},\widetilde{\pi}_{n})^{p^{n}%
}\overset{}{\equiv}(1-\alpha^{\prime}\pi_{n})^{p^{n}}=(1-\alpha^{\prime}%
u\pi^{e_{n}})^{p^{n}}\\
&  \overset{(\ast)}{\equiv}(1-(\alpha^{\prime}u)^{p^{n-1}}\pi^{e_{n}p^{n-1}%
})^{p}\quad\text{(Proposition~\ref{3cases} (1))}\\
&  \overset{(\ast\ast)}{\equiv}1-\left(  (\alpha^{\prime}u)^{p^{n}}\pi
^{e_{n}p^{n}}+p(\alpha^{\prime}u)^{p^{n-1}}\pi^{e_{n}p^{n-1}}\right)
\quad\text{(Proposition~\ref{3cases} (2))}\\
&  =1-\left(  \alpha^{\prime p^{n}}\pi_{1}^{p}-\alpha^{\prime p^{n-1}}\pi
_{1}^{p}\right) \\
&  \equiv1-\wp(\alpha^{\prime})^{p^{n-1}}\pi_{1}^{p}\\
&  =1-\alpha^{p^{n-1}}\pi_{1}^{p}\,\,\,\,\,\operatorname{mod}\,\pi^{e_{1}p+1}%
\end{align*}

\end{proof}

The following theorem shows that the Shafarevich basis, a coordinate-like
description of the units of a $p$-adic field, generalizes entirely to units in
ramified Witt vectors over arbitrary perfect $\mathbb{F}_{q}$-algebras. The
original concept of Shafarevich was for $R$ merely a field extension of
$\mathbb{F}_{q}$. Textbook treatments of the classical theory can be found in
\cite[Ch. 2, \S 6.1, Thm. 2.97]{MR1474965} (but only mod $p^{n}$ and $R$ a
finite field), \cite[Ch. VI, \S 5, Prop. 5.2]{MR1915966} (in a power series
formulation, closer to how Vostokov used Shafarevich's basis). Our treatment
is closest to the review of Hasse in \cite[\S 3]{MR42448} and Kneser
\cite[\S 1]{MR46387}.

\begin{theorem}
\label{ShafaBasis}Recall the following notation from
Theorem~\ref{PrincUnitDecomp}:
\[
I:=\left\{  m\in\mathbb{Z}_{\geq1}\left\vert 1\leq m<\frac{pe}{p-1}\text{,
}(p,m)=1\right.  \right\}  \text{.}%
\]
For every $m\in I$, define
\[
s_{0}(m):=\max\left\{  s\geq0\left\vert mp^{s}\leq\frac{pe}{p-1}\right.
\right\}  \text{.}%
\]
When $\frac{e}{p-1}\in\mathbb{N}$ (e.g. when $\mathcal{O}$ contains a
primitive $p$-th root of unity), set $e_{0}$ to be the prime-to-$p$ part of
$\frac{e}{p-1}$, i.e., $(e_{0},p)=1$ and $\frac{e}{(p-1)e_{0}}$ is some $p$
power. When $\frac{e}{p-1}\notin\mathbb{N}$, we use the symbol $\{e_{0}\}$ to
denote the empty set. Then any $\eta\in U_{1}$ has a unique representation
\[
\eta=E^{\ast}(\alpha)\prod_{m\in I}E(\alpha_{m},\pi^{m})\text{,}%
\]
where $\alpha_{m}\in W(R)$ for $m\in I\setminus\{e_{0}\}$, $\alpha_{e_{0}%
}=\sum_{s=0}^{s_{0}(e_{0})-1}[a_{s}]p^{s}$ with $a_{s}\in R$, and $\alpha\in
W(R)$ are uniquely determined. The factor $E^{\ast}(\alpha)$ only occurs when
$\frac{e}{p-1}\in\mathbb{N}$, and then we assume that $\mathcal{O}$ contains a
primitive $p$-th root of unity.
\end{theorem}

\begin{example}
\label{ex_ShafaBasis_unramified_setting}In the unramified case $e=1$, take
$\pi=p$. Since $p$ is odd, $I=\{1\}$ and $e/(p-1)$ is not an integer. Thus,
there is no exceptional index and no $E^{\ast}$-factor. Every principal unit
is uniquely of the form $E(\alpha,p)$ with $\alpha\in W(R)$.
\end{example}

\begin{proof}
For $a\in R$, $m\in I$, $s\in\lbrack0,s_{0}(m)-1]$,
\begin{equation}
E([a]p^{s},\pi^{m})=E([a],\pi^{m})^{p^{s}}\overset{(\ref{Econg21})}{\equiv
}(1-[a]\pi^{m})^{p^{s}}\,\,\,\,\,\operatorname{mod}\,\pi^{mp^{s}+1}.
\label{ShafaBasis1}%
\end{equation}
For $b\in R$, $t\geq0$, $m^{\prime}\in I\setminus\{e_{0}\}$, $s_{0}^{\prime
}:=s_{0}(m^{\prime})$,
\begin{equation}
E([b]p^{s_{0}^{\prime}+t},\pi^{m^{\prime}})=E([b],\pi^{m^{\prime}}%
)^{p^{s_{0}^{\prime}+t}}\overset{(\ref{Econg21})}{\equiv}(1-[b]\pi^{m^{\prime
}})^{p^{s_{0}^{\prime}+t}}\,\,\,\,\,\operatorname{mod}\,\pi^{m^{\prime
}p^{s_{0}^{\prime}}+te+1}. \label{ShafaBasis2}%
\end{equation}
For $c^{\prime}\in R$, set
\[
c=(c^{\prime}\cdot\overline{\varepsilon}_{0}^{p^{\varkappa}})^{1/p^{n-1}}%
\]
where $\overline{\varepsilon}_{0}$ is the mod $\pi$ reduction of
$\varepsilon_{0}.$ Note that such a $c$ always exists uniquely, as $R$ is
assumed to be perfect. Then
\begin{equation}
E^{\ast}([c])\overset{(\ref{Estarcong0})}{\equiv}(1-[c^{\prime}]\pi^{e_{1}%
p})\,\,\,\,\,\operatorname{mod}\,\pi^{e_{1}p+1} \label{ShafaBasis23}%
\end{equation}

By Proposition \ref{3cases} and Eq. \ref{ShafaBasis1}, \ref{ShafaBasis2},
\ref{ShafaBasis23}, the elements $E([a]p^{s},\pi^{m})$, $E([b]p^{s_{0}%
^{\prime}+t},\pi^{m^{\prime}})$ and $E^{\ast}([c])^{p^{r}}$ have the same
leading terms as the factors $(1-[a]\pi^{m})^{p^{s}}$, $(1-[b]\pi^{m^{\prime}%
})^{p^{s_{0}^{\prime}+t}}$ and $(1-[c^{\prime}]\pi^{\frac{pe}{p-1}})^{p^{r}}$
of Theorem \ref{PrincUnitDecomp}. Hence, the successive approximation in the
proof of Theorem \ref{PrincUnitDecomp} can be carried out with these elements
instead. This yields uniquely determined $a_{m,s},b_{m^{\prime},t},c_{r}\in R$
(in general different from the ones in Theorem \ref{PrincUnitDecomp}) such
that, by the $\mathbb{Z}_{p}$-linearity and continuity of the $E$ and
$E^{\ast}$ functions,
\begin{align*}
\eta=  &  \prod_{m\in I}\prod_{s\geq0}^{s_{0}(m)-1}E([a_{m,s}]p^{s},\pi
^{m})\prod_{m^{\prime}\in I\setminus\{e_{0}\}}\prod_{t\geq0}E([b_{m^{\prime
},t}]p^{s_{0}(m^{\prime})+t},\pi^{m^{\prime}})\prod_{r\geq0}E^{\ast}%
([c_{r}])^{p^{r}}\\
=  &  \prod_{m\in I\setminus\{e_{0}\}}E\left(  \sum_{t\geq0}[b_{m,t}%
]p^{s_{0}(m)+t}+\sum_{s\geq0}^{s_{0}(m)-1}[a_{m,s}]p^{s},\pi^{m}\right)  \cdot
E\left(  \sum_{s\geq0}^{s_{0}(e_{0})-1}[a_{e_{0},s}]p^{s},\pi^{e_{0}}\right)
\\
&  \cdot E^{\ast}\left(  \sum_{r\geq0}[c_{r}]p^{r}\right)
\end{align*}

\end{proof}

The awkward condition on $\alpha_{e_{0}}$ disappears once we only work modulo
$p^{n}$.

\begin{theorem}
\label{thm_mod_p_Shafa_basis}Suppose $n\geq0$ is chosen such that
$\mathcal{O}$ contains a primitive $p^{n}$-th root of unity. There is an
isomorphism of sheaves of groups%
\[
L\mathbb{G}_{m}/_{\tau}p^{n}\cong\mathbb{Z}/p^{n}\oplus(W_{n}/_{\tau}\wp
W_{n})\oplus\prod_{m\in I}W_{n}%
\]
for any topology $\operatorname*{Zar}\leq\tau\leq v$. Concretely,%
\[
\eta=\pi^{v}\cdot E^{\ast}(\alpha)\cdot\prod_{m\in I}E(\alpha_{m},\pi^{m})
\]
with $v\in H_{\mathrm{Zar}}^{0}(\operatorname*{Spec}R,\mathbb{Z}/p^{n})$,
$\alpha_{m}\in W_{n}(R)$ for $m\in I$, and $\alpha\in(W_{n}/_{\tau}\wp
W_{n})(R)$.\footnote{The function $E^{\ast}(-)$ is not defined for $n=0$, but
the claim is trivial for $n=0$, so this is how the fringe case $n=0$ is to be
read.}
\end{theorem}

\begin{proof}
For $n=0$ there is nothing to show, so let $n\geq1$. We prove the claim
already for presheaves, i.e., for every perfect $\mathbb{F}_{q}$-algebra $R$.
By Proposition \ref{prop_unit_sequences}, $W_{\mathcal{O}}(R)\left[  \frac
{1}{p}\right]  ^{\times}\cong H_{\mathrm{Zar}}^{0}(\operatorname*{Spec}%
R,\mathbb{Z})\times R^{\times}\times U_{1}(R)$. Since $R$ is perfect,
$R^{\times}$ is $p$-divisible, and $H_{\mathrm{Zar}}^{0}(\operatorname*{Spec}%
R,\mathbb{Z})/p^{n}=H_{\mathrm{Zar}}^{0}(\operatorname*{Spec}R,\mathbb{Z}%
/p^{n})$. Hence, it suffices to show that%
\begin{align*}
\Psi\colon\prod_{m\in I}W_{n}(R)\times W_{n}(R)/\wp W_{n}(R)  &
\longrightarrow U_{1}(R)/U_{1}(R)^{p^{n}}\\
((\alpha_{m})_{m},\alpha)  &  \longmapsto\prod_{m\in I}E(\alpha_{m},\pi
^{m})\cdot E^{\ast}(\alpha)
\end{align*}
is an isomorphism of groups. It is a well-defined group homomorphism, because
$E(-,\pi^{m})$ and $E^{\ast}$ are $\mathbb{Z}_{p}$-linear and $E^{\ast}%
(\wp(\beta))=E(\beta,\widetilde{\pi}_{n})^{p^{n}}$ for all $\beta\in W(R)$ by
Lemma \ref{Estarcl} (\ref{Estarcl6}). It is surjective by Theorem
\ref{ShafaBasis}.

For the injectivity recall $e_{1}=e_{0}p^{\varkappa-1}$ and $e_{n}%
=e_{0}p^{\varkappa-n}$ with $\varkappa\geq n$, so that $s_{0}(e_{0}%
)=\varkappa$. Let $Q\subseteq U_{1}(R)$ be the subgroup of all elements%
\[
\prod_{m\in I\setminus\{e_{0}\}}E(p^{n}\beta_{m},\pi^{m})\cdot E^{\ast}%
(p^{n}\beta+\wp(\beta^{\prime}))\qquad\text{with }\beta_{m},\beta
,\beta^{\prime}\in W(R)\text{.}%
\]
We claim that $u^{p^{n}}\in Q$ for all $u\in U_{e_{n}}(R)$. Indeed, for $b\in
R$ and $0\leq j\leq n-1$, Lemma \ref{Econg2}, Proposition \ref{tildemap} and
Proposition \ref{3cases} (1) give%
\[
E([b]p^{j},\widetilde{\pi}_{n})\equiv(1-[b]\pi_{n})^{p^{j}}%
\,\,\,\,\,\operatorname{mod}\,\pi^{e_{n}p^{j}+1}\text{,}%
\]
and the class of this element in $U_{e_{n}p^{j}}/U_{e_{n}p^{j}+1}\cong R$
depends bijectively on $b$. The integers $e_{n}p^{j}$ with $0\leq j\leq n-1$
are precisely the integers $e_{0}p^{s}\geq e_{n}$ with $0\leq s\leq
\varkappa-1$. Thus, in the successive approximation of the proof of Theorem
\ref{ShafaBasis}, applied to $u\in U_{e_{n}}(R)$, we may use the elements
$E([b]p^{j},\widetilde{\pi}_{n})$ instead of the elements $E([a]p^{s}%
,\pi^{e_{0}})$. This yields $\beta^{\prime}=\sum_{j=0}^{n-1}[b_{j}]p^{j}$ with
$b_{j}\in R$ and $\beta_{m},\beta\in W(R)$ such that%
\[
u=E(\beta^{\prime},\widetilde{\pi}_{n})\cdot\prod_{m\in I\setminus\{e_{0}%
\}}E(\beta_{m},\pi^{m})\cdot E^{\ast}(\beta)\text{,}%
\]
and taking $p^{n}$-th powers proves the claim.

Now let $\alpha_{m},\alpha\in W(R)$ be such that $\prod_{m\in I}E(\alpha
_{m},\pi^{m})\cdot E^{\ast}(\alpha)=\eta^{p^{n}}$ for some $\eta\in U_{1}(R)$.
We have to show $\alpha_{m}\in p^{n}W(R)$ for all $m\in I$ and $\alpha\in
p^{n}W(R)+\wp W(R)$. Changing $\alpha_{e_{0}}$ by an element of $p^{n}W(R)$,
we may assume $\alpha_{e_{0}}=\sum_{s=0}^{n-1}[a_{s}^{\prime}]p^{s}$ with
$a_{s}^{\prime}\in R$. Write $\eta=\prod_{m\in I}E(\gamma_{m},\pi^{m})\cdot
E^{\ast}(\gamma)$ as in Theorem \ref{ShafaBasis}, with $\gamma_{e_{0}}%
=\sum_{s=0}^{\varkappa-1}[a_{s}]p^{s}$. Then $p^{n}\gamma_{e_{0}}%
=\delta+p^{\varkappa}\gamma^{\prime}$ with%
\[
\delta:=\sum_{s=0}^{\varkappa-n-1}[a_{s}]p^{s+n}\text{,}\qquad\gamma^{\prime
}:=\sum_{s=\varkappa-n}^{\varkappa-1}[a_{s}]p^{s+n-\varkappa}\text{.}%
\]
By Proposition \ref{3cases}, $E(p^{\varkappa-n}\gamma^{\prime},\pi^{e_{0}})\in
U_{e_{0}p^{\varkappa-n}}=U_{e_{n}}$, so $E(p^{\varkappa}\gamma^{\prime}%
,\pi^{e_{0}})=E(p^{\varkappa-n}\gamma^{\prime},\pi^{e_{0}})^{p^{n}}\in Q$ by
the claim. Therefore,%
\[
\prod_{m\in I}E(\alpha_{m},\pi^{m})\cdot E^{\ast}(\alpha)=\prod_{m\in
I\setminus\{e_{0}\}}E(p^{n}\beta_{m},\pi^{m})\cdot E(\delta,\pi^{e_{0}})\cdot
E^{\ast}(p^{n}\beta+\wp(\beta^{\prime}))
\]
for suitable $\beta_{m},\beta,\beta^{\prime}\in W(R)$. Both sides are
representations as in Theorem \ref{ShafaBasis}. By uniqueness, $\alpha
_{m}=p^{n}\beta_{m}$ for $m\neq e_{0}$, $\alpha=p^{n}\beta+\wp(\beta^{\prime
})$ and $\alpha_{e_{0}}=\delta$. Since $\delta\in p^{n}W(R)$, the latter
forces $\alpha_{e_{0}}=\delta=0$. Hence, $\Psi$ is injective. Sheafifying in
the topology $\tau$ gives the claim.
\end{proof}

\section{Generalized Symbol Calculus\label{sect_SymbolCalculus}}

\subsection{Recollection of Dennis--Stein symbols}

Suppose $A$ is a commutative ring and $J$ an ideal contained in the Jacobson
radical of $A$ (for example, the Jacobson radical itself). Then we have a
well-defined map
\[
A^{\times}\otimes_{\mathbb{Z}}A^{\times}\longrightarrow K_{2}(A)
\]
sending $r\otimes s$ to $\{r,s\}$, \cite[Ch.~III, Thm.~5.12.2]{MR3076731}.
That is, $\{r,s\}$ is defined for all $r,s\in A^{\times}$. By properties of
$K_{2}$, we always have
\[
\{r,-r\}=0
\]
for $r\in A^{\times}$ by \cite[Ch.~III, Remark 5.10.4]{MR3076731}. It implies
$0=\{r,r\}+\{r,-1\}$, i.e., the triple equality
\begin{equation}
\{r,r\}=\{r,-1\}=-\{r,-1\}, \label{lgdda2}%
\end{equation}
since $(-1)^{-1}=-1$. In particular,
\begin{equation}
2\{r,r\}=0. \label{l_w6b}%
\end{equation}
If $1-r$ happens to be a unit as well, we also have the \textit{Steinberg
relation}
\[
\{r,1-r\}=0
\]
for all $r,1-r\in A^{\times}$. See \cite[Ch.~III, Lemma 5.10.2 \textit{and}
Remark 5.10.4]{MR3076731}.

We will use the Dennis--Stein symbols using the notational conventions of
Weibel \cite[III, Def. 5.11.]{MR3076731}, i.e., there is a well-defined
element
\[
\left\langle r,s\right\rangle \in K_{2}(A)
\]
for all $r,s\in A$ with $1-rs\in A^{\times}$. The following properties hold as
soon as one of the sides of the equations are defined:

\begin{itemize}
\item[(D1)] $\left\langle r,s\right\rangle =-\left\langle s,r\right\rangle $,

\item[(D2)] $\left\langle r,s\right\rangle +\left\langle r,t\right\rangle
=\left\langle r,s+t-rst\right\rangle $,

\item[(D3)] $\left\langle r,st\right\rangle =\left\langle rs,t\right\rangle
+\left\langle rt,s\right\rangle $,

\item[(D4)] (assuming $r\in A^{\times}$) $\left\langle r,s\right\rangle
=\{r,1-rs\}$.
\end{itemize}

For (D1) note that if $\left\langle r,s\right\rangle $ is defined, we must
have $1-rs\in A^{\times}$, and so $\left\langle s,r\right\rangle $ is also
defined. If $\left\langle r,s\right\rangle $ and $\left\langle
r,t\right\rangle $ in (D2) are both defined, $1-rs$ and $1-rt$ are units, and
so is their product, i.e.,%
\[
(1-rs)(1-rt)=1-rs-rt+r^{2}st=1-r(s+t-rst)\text{,}%
\]
showing that $\left\langle r,s+t-rst\right\rangle $ is defined. Conversely,
once the latter is defined, both $1-rs$ and $1-rt$ must be units, as their
product is. In (D3) each individual symbol exists once $1-rst$ is a unit, so
once one symbol is defined, so are all. In (D4) once $\left\langle
r,s\right\rangle $ is defined, as we assume $r\in A^{\times}$, both arguments
of $\{-,-\}$ are units.

There is a lesser known relation slightly reminiscent of the high school
calculus fact $(x^{n})^{\prime}=nx^{n-1}$:

\begin{lemma}
\label{lemma_MultiplicativeDennisSteinSymbol} Suppose $r,s\in A$ and $n\geq1$.
Assume $1-rs^{m}\in A^{\times}$ for all $m\geq1$ (for example, if either $r$
or $s$ lies in the Jacobson radical of $A$). Then $\left\langle r,s^{n}%
\right\rangle =n\left\langle rs^{n-1},s\right\rangle $.
\end{lemma}

\begin{proof}
Note that the assumptions imply that the symbols $\left\langle r,s^{n}%
\right\rangle $ and $\left\langle rs^{n-1},s\right\rangle $ are defined.

We prove the lemma by induction in $n$. For $n=1$ the claim is obvious. Assume
the lemma holds for $n$. Then we find%
\[
\left\langle r,s^{n+1}\right\rangle \underset{\text{(D3)}}{=}\left\langle
rs^{n},s\right\rangle +\left\langle rs,s^{n}\right\rangle =\left\langle
rs^{n},s\right\rangle +n\left\langle rs^{n},s\right\rangle =(n+1)\left\langle
rs^{n},s\right\rangle
\]
since the assumptions of the lemma are also true for $r^{\prime}:=rs$ instead
of $r$ since $1-r^{\prime}s^{m}=1-rs^{m+1}\in A^{\times}$, and we only use it
for exponent $n$, for which we had considered the claim settled.
\end{proof}

We collect a few more computations which, to the best of our knowledge, are
not recorded in the standard literature on Dennis--Stein symbols. We took
inspiration from Kneser's paper \cite{MR46387}, who operates in the
significantly simpler setting, where $A$ is a \textit{field}. He had no need
for Dennis--Stein symbols, could entirely work with $\{-,-\}$ and below,
whenever we need to be careful to check whether an element is a unit, he just
had to check that it be non-zero.

\begin{lemma}
The Dennis--Stein symbols satisfy the following properties.

\begin{enumerate}
\item[L1] Suppose $x\in A$. Then $\langle x,0\rangle=\langle0,x\rangle=0$.

\item[L2] Suppose $y\in J$. Then $\left\langle y,1\right\rangle =\left\langle
1,y\right\rangle =0$.

\item[L3] Suppose $x\in A$, $y\in J$. Then $\left\langle x,y\right\rangle
=\left\langle y,\frac{1-x}{1-xy}\right\rangle $.

\item[L4] Suppose $x,y\in J$. Then%
\begin{equation}
\{1-x,1-y\}=\{1-x,1-xy\}+\{1-xy,1-y\}-\{1-xy,1-xy\}-\left\langle
x,y\right\rangle \text{.} \label{lgdda2a}%
\end{equation}

\end{enumerate}
\end{lemma}

\begin{proof}
Below, we shall write $(\flat)$ when we collect terms for a common denominator.

\begin{enumerate}
\item $\langle x, 0 \rangle= \langle x, 0+0-x(0)(0) \rangle
\underset{\text{(D2)}}{=} \langle x, 0 \rangle+ \langle x, 0 \rangle
\implies\langle x, 0 \rangle= 0$.

\item Since $1-y\in A^{\times}$, the Dennis--Stein symbol $\left\langle
y,1\right\rangle $ exists and we get%
\[
\left\langle y,1\right\rangle =\left\langle y,1\cdot1\right\rangle
\underset{\text{(D3)}}{=}\left\langle y\cdot1,1\right\rangle +\left\langle
y\cdot1,1\right\rangle =2\left\langle y,1\right\rangle \text{,}%
\]
so $\left\langle y,1\right\rangle =0$ and (D1) yields the claim for swapped slots.

\item As $y\in J$, we have $1-xy\in A^{\times}$, so $\frac{1-x}{1-xy}\in A$.
Moreover, the Dennis--Stein symbol $\left\langle y,\frac{1-x}{1-xy}%
\right\rangle $ exists since $1-y\frac{1-x}{1-xy}\in A^{\times}$, again thanks
to $y\in J$. We compute%
\begin{align*}
&  \left\langle y,x\right\rangle +\left\langle y,\frac{1-x}{1-xy}\right\rangle
\underset{\text{(D2)}}{=}\left\langle y,x+\frac{1-x}{1-xy}-yx\frac{1-x}%
{1-xy}\right\rangle \\
&  \qquad\underset{(\flat)}{=}\left\langle y,\frac{x-x^{2}y+1-x-xy+x^{2}%
y}{1-xy}\right\rangle =\left\langle y,\frac{1-xy}{1-xy}\right\rangle
=\left\langle y,1\right\rangle \underset{\text{(L2)}}{=}0\text{.}%
\end{align*}
Now use (D1) to switch the slots in $\left\langle y,x\right\rangle $.

\item Our assumptions are stronger than in (L3). Now $1-x\in A^{\times}$, so
that $\frac{1-x}{1-xy}\in A^{\times}$, and we may use (D4). We get
\begin{align*}
&  \left\langle y,\frac{1-x}{1-xy}\right\rangle \underset{\text{(D1)}%
}{=}-\left\langle \frac{1-x}{1-xy},y\right\rangle \underset{\text{(D4)}%
}{=}-\left\{  \frac{1-x}{1-xy},1-y\frac{1-x}{1-xy}\right\}  \underset{(\flat
)}{=}-\left\{  \frac{1-x}{1-xy},\frac{1-y}{1-xy}\right\} \\
&  =-\{1-x,1-y\}+\{1-x,1-xy\}+\{1-xy,1-y\}-\{1-xy,1-xy\}\text{,}%
\end{align*}
where the second line follows from bilinearity. Finally, use (L3) for the
left-side of this computation.
\end{enumerate}
\end{proof}

\subsection{Twisted Multiplication}

\begin{definition}
For $x\in A$ and $y,y^{\prime}\in A$ define an addition
\begin{equation}
y\overset{x}{\oplus}y^{\prime}:=y+y^{\prime}-xyy^{\prime}\text{.}
\label{l_TwistedMultiplicativeGm}%
\end{equation}
If $x\in J$, we may further define a negation
\[
\overset{x}{\ominus}y:=\frac{-y}{1-xy}%
\]
as $1-xy$ is a unit in $A$ then.
\end{definition}

This is the evaluation on $A$-valued points of a family of affine commutative
group schemes $\mathbb{\tilde{G}}_{m}(x):=\operatorname*{Spec}A\left[
y,(1-xy)^{-1}\right]  $, see \cite[Ch. I]{MR1011987}. For $x\in A^{\times}$ it
is isomorphic to $\mathbb{G}_{m}$ via $y\mapsto1-xy$. For $x=0$ it is
$\mathbb{G}_{a}$. Whenever $x\in J$, its group of $A$-valued points has
underlying set $A$.

In this paper, we interpret the Dennis--Stein relation (D2), i.e.,%
\[
\left\langle r,s\right\rangle +\left\langle r,t\right\rangle =\left\langle
r,s+t-rst\right\rangle \text{,}%
\]
as the group law in the fiber over $r$ of this family of groups:%
\[
\left\langle r,s\right\rangle +\left\langle r,t\right\rangle =\left\langle
r,s\overset{r}{\oplus}t\right\rangle \text{.}%
\]
Regarded from this viewpoint, the Dennis--Stein symbols resemble the symbols
of Milnor $K$-theory remarkably closely.

\begin{lemma}
\label{semigp}For any $x\in A$, $(A,\overset{x}{\oplus})$ is an abelian monoid
with neutral element $0$. If $x\in J$, it is an abelian group with inversion
$y\mapsto\overset{x}{\ominus}y$.
\end{lemma}

\begin{proof}
We leave associativity, commutativity and the existence of neutral element to
the reader. If $x\in J$, we check that $\overset{x}{\ominus}y$ is indeed the
inverse element of $y\in A$. We compute
\begin{align*}
y\overset{x}{\oplus}\left(  \frac{-y}{1-xy}\right)   &  =y+\left(  \frac
{-y}{1-xy}\right)  -xy\left(  \frac{-y}{1-xy}\right)  =\frac{y-xy^{2}%
-y+xy^{2}}{1-xy}\\
&  =\frac{(y-y)+(-xy^{2}+xy^{2})}{1-xy}=\frac{0}{1-xy}=0\text{.}%
\end{align*}
Due to the commutativity, $(\overset{x}{\ominus}y)\overset{x}{\oplus}y=0$ is
also true. Thus, every element has an inverse.
\end{proof}

For any $x\in A$, we define the \textit{set}%
\begin{equation}
U(x):=\{1-xy\mid y\in A\}\text{.} \label{def_U_set}%
\end{equation}
This set often has more structure:

\begin{lemma}
\label{groupJ}Let $A$ be a ring and $J$ be an ideal contained in the Jacobson
radical of $A$.

\begin{enumerate}
\item If $x\in J$, then $U(x)$ is a subgroup of $A^{\times}$.

\item If $x\in A^{\times}$, then $U(x)=A$ and is therefore an abelian monoid
under multiplication.

\item Always $1\in U(x)$.
\end{enumerate}
\end{lemma}

\begin{proof}
(1) If $x\in J$, it is clear that $U(x)$ is a subset of $A^{\times}$. We show
that it is a subgroup. Suppose $1-xy$ and $1-xy^{\prime}$ lie in $U(x)$, then
$(1-xy)(1-xy^{\prime})=1-x(y+y^{\prime}-xyy^{\prime})$, so the product lies in
$U(x)$. For inverses, note that since $x\in J$, the element $1-xy$ is a unit
in $A$ by assumption. Hence, some $u\in A$ exists with $(1-xy)u=1$. Write
$t:=1-u$. Then
\[
1=(1-xy)(1-t)=1-xy-t+xyt
\]
implies $xyt-xy-t=0$, i.e., $t=x(yt-y)$. This shows that $u=1-t=1-x(yt-y)$
lies in $U(x)$ as well. (2) Suppose $x\in A^{\times}$. For any $y\in A$, we
may write $y=1-(1-y)=1-x\left(  \frac{1}{x}(1-y)\right)  \in U(x)$, so
$A\subseteq U(x)$ and the converse inclusion is trivial. (3) $1=1-x\cdot0$.
\end{proof}

\begin{definition}
If $x\in J\cup A^{\times}$ is a nonzerodivisor, define the bijections%
\[%
{
\begin{tikzcd}
	{e_{x}(y):=1-xy} & A && {U(x)} & {\ell_{x}(u):=\frac{1}{x}(1-u),}
	\arrow["{e_{x }}", curve={height=-6pt}, from=1-2, to=1-4]
	\arrow["{\ell_{x }}", curve={height=-6pt}, from=1-4, to=1-2]
\end{tikzcd}
}%
\]
vaguely resembling an exponential map $e_{x}$ and its logarithm $\ell_{x}$.
\end{definition}

The definition of $U(x)$ was chosen to ensure that $e_{x}$ is well-defined and
surjective. The condition that $x$ is a nonzerodivisor is needed to render
$\ell_{x}$ well-defined.\footnote{Once $x$ is a nonzerodivisor, the map
$A\rightarrow A$, $a\mapsto xa$ is injective, so if we know something can be
written as $xa$ at all, the $a$ is unique, so for all $u\in U(x)$ there is a
unique meaning to $\frac{1}{x}(1-u)$. Our notation $\frac{1}{x}$ is
\textit{not} meant to suggest that $x\in A^{\times}$.} As evidently $\ell
_{x}\circ e_{x}=\operatorname*{id}\nolimits_{A}$ and $e_{x}\circ\ell
_{x}=\operatorname*{id}\nolimits_{U(x)}$, both maps are bijections. We can do better.

\begin{lemma}
\label{homouppercross}Suppose $x$ is a nonzerodivisor. Then $e_{x}$ and
$\ell_{x}$ are

\begin{enumerate}
\item isomorphisms of abelian monoids if $x\in A^{\times}$, and

\item isomorphisms of abelian groups if $x\in J$.
\end{enumerate}
\end{lemma}

\begin{proof}
We find
\[
e_{x}(y)e_{x}(y^{\prime})=(1-xy)(1-xy^{\prime})=1-x(y+y^{\prime}-xyy^{\prime
})=1-x(y\overset{x}{\oplus}y^{\prime})=e_{x}(y\overset{x}{\oplus}y^{\prime}),
\]
and $e_{x}(0)=1$. Thus, $e_{x}$ is a morphism of abelian monoids if $x\in
A^{\times}$ (resp. abelian groups if $x\in J$). As we already know that it is
a bijection with inverse $\ell_{x}$, it is a classical fact that the inverse
must also be a morphism of monoids (resp. abelian groups).
\end{proof}

\subsection{Definition and properties of the $\ell$-symbol}

\begin{definition}
Let $x\in A^{\times}\cup J$ be a nonzerodivisor. Define $U^{\times
}(x):=U(x)\cap A^{\times}$. For $u\in U^{\times}(x)$, we define
\[
\ell\langle x,u\rangle:=\langle x,\ell_{x}(u)\rangle
\]
as an element in $K_{2}(A)$.
\end{definition}

The condition $u\in U^{\times}(x)$ ensures that the Dennis--Stein symbol is
defined, since $1-x\ell_{x}(u)=u\in A^{\times}$.

\begin{theorem}
\label{thmlsymbol}Suppose $x,x^{\prime}\in A^{\times}\cup J$ are
nonzerodivisors. Then

\begin{enumerate}
\item \label{thmlsymbol1} (Right multiplicative) If $u,u^{\prime}\in
U^{\times}(x)$, then $uu^{\prime-1}\in U^{\times}(x)$ and
\begin{align*}
\ell\langle x,uu^{\prime}\rangle &  =\ell\langle x,u\rangle+\ell\langle
x,u^{\prime}\rangle,\\
\ell\langle x,u^{-1}\rangle &  =-\ell\langle x,u\rangle.
\end{align*}

\item \label{thmlsymbol2} (Left multiplicative) If $u\in U^{\times}%
(xx^{\prime})$,
\[
\ell\langle xx^{\prime},u\rangle=\ell\langle x,u\rangle+\ell\langle x^{\prime
},u\rangle
\]

\item \label{thmlsymbol3} (Steinberg relation) If $1-x\in A^{\times}$,
\[
\ell\langle x,1-x\rangle=0
\]

\item \label{thmlsymbol5} (Reduction to Milnor K-theory) If $x,u\in A^{\times
}$,
\[
\ell\langle x,u\rangle=\{x,u\}.
\]

\end{enumerate}
\end{theorem}

\begin{proof}
By Lemmas~\ref{groupJ} and~\ref{homouppercross}, $U^{\times}(x)$ is a group
and
\[
\ell_{x}(uu^{\prime})=\ell_{x}(u)\overset{x}{\oplus}\ell_{x}(u^{\prime}).
\]
Thus (D2) gives right multiplicativity, including the assertion about
inverses. For left multiplicativity, write $u=1-xx^{\prime}y$. Then (D1) and
(D3) give $\ell\langle xx^{\prime},u\rangle=\langle xx^{\prime},y\rangle
=\langle x,x^{\prime}y\rangle+\langle x^{\prime},xy\rangle=\ell\langle
x,u\rangle+\ell\langle x^{\prime},u\rangle$. The Steinberg relation follows
from $\ell\langle x,1-x\rangle=\langle x,1\rangle=-\langle1,x\rangle
=-\{1,1-x\}=0$. Finally, for $x\in A^{\times}$, (D4) yields $\ell\langle
x,u\rangle=\{x,1-x\ell_{x}(u)\}=\{x,u\}$.
\end{proof}

Consider the group $\operatorname*{SL}\nolimits_{2}(\mathbb{Z})$ and its
elements%
\[
\mathsf{L}:=%
\begin{pmatrix}
1 & \\
1 & 1
\end{pmatrix}
\qquad\mathsf{R}:=%
\begin{pmatrix}
1 & 1\\
& 1
\end{pmatrix}
\text{.}%
\]
We write $\Gamma_{+}\subset\operatorname*{SL}\nolimits_{2}(\mathbb{Z})$ for
the sub-monoid generated by $\{\mathsf{L},\mathsf{R}\}$, i.e., the subset
given by finite (possibly empty) words in the letters $\{\mathsf{L}%
,\mathsf{R}\}$.

\begin{lemma}
\label{lemma_GammaPlusMonoid}The monoid $\Gamma_{+}$ is free, i.e., every
element can be written as a finite word in $\mathsf{L},\mathsf{R}$ in one
unique way, the two-sided identity corresponds to the empty word. Moreover, it
agrees with the subset%
\begin{equation}
H:=\left\{  \left.
\begin{pmatrix}
a & b\\
c & d
\end{pmatrix}
\in\operatorname*{SL}\nolimits_{2}(\mathbb{Z})\right\vert a,b,c,d\geq
0\right\}  \text{.} \label{l_w1}%
\end{equation}

\begin{enumerate}
\item Matrices in $H$ with $a\leq c$ and $b\leq d$ correspond to words
beginning in $\mathsf{L}$.

\item Matrices in $H$ with $a\geq c$ and $b\geq d$ correspond to words
beginning in $\mathsf{R}$.

\item The only matrix in $H$ with $a>c$ and $b<d$ is the identity matrix.
\end{enumerate}
\end{lemma}

\begin{proof}
From%
\begin{equation}
\mathsf{L}%
\begin{pmatrix}
a & b\\
c & d
\end{pmatrix}
=%
\begin{pmatrix}
a & b\\
a+c & b+d
\end{pmatrix}
\qquad\text{and}\qquad\mathsf{R}%
\begin{pmatrix}
a & b\\
c & d
\end{pmatrix}
=%
\begin{pmatrix}
a+c & b+d\\
c & d
\end{pmatrix}
\label{l_LRLeftActionOnMatrices}%
\end{equation}
it follows that $\Gamma_{+}\subseteq H$. Conversely, whenever the two rows of
a matrix in $H$ are comparable componentwise, subtracting the smaller row from
the larger removes a uniquely determined initial letter and strictly decreases
the sum of the entries.

The case $a<c$, $b>d$ contradicts $ad-bc=1$. In the remaining incomparable
case $a>c$, $b<d$, we have
\[
1=(a-c)d+c(d-b)\geq d+c.
\]
Consequently $d=1$, $c=0$, $b=0$, $a=1$. Thus the algorithm terminates at the
identity, and the uniqueness of each reduction proves freeness.
\end{proof}


\begin{definition}
Assume $A$ is a commutative ring and $J$ its Jacobson radical. Suppose $x,y\in
J$. Define two set-theoretic maps%
\[%
\begin{tabular}
[c]{c}%
$\Theta\colon\Gamma_{+}\longrightarrow K_{2}(A)$\\
$\Theta%
\begin{pmatrix}
a & b\\
c & d
\end{pmatrix}
:=\left\langle x^{a}y^{b},x^{c}y^{d}\right\rangle $%
\end{tabular}
\ \qquad\text{and}\qquad%
\begin{tabular}
[c]{c}%
$\Phi\colon\Gamma_{+}\longrightarrow K_{2}(A)$\\
$\Phi%
\begin{pmatrix}
a & b\\
c & d
\end{pmatrix}
:=\{1-x^{a}y^{b},1-x^{c}y^{d}\}$.
\end{tabular}
\
\]
As a mnemonic: The left (resp. right) column stores the exponents for $x$
(resp. $y$).
\end{definition}

Since $x,y\in J$, we indeed have $1-x^{a+c}y^{b+d}\in A^{\times}$, so
$\left\langle x^{a}y^{b},x^{c}y^{d}\right\rangle $ is a sensible Dennis--Stein symbol.

\begin{lemma}
\label{lemma_phi_theta_identity}Assume $A$ is a commutative ring and $J$ its
Jacobson radical. Suppose $x,y\in J$. Then for every $N\geq0$ we have%
\[
\{1-x,1-y\}=\sum_{X\in\{\text{words in }\mathsf{L},\mathsf{R}\text{ of length
}N+1\}}\Phi(X)-\sum_{X\in\{\text{words in }\mathsf{L},\mathsf{R}\text{ of
length }\leq N\}}\Theta(X)
\]
in $K_{2}(A)$ up to a strict $2$-torsion error term (i.e., the difference of
both sides of the equation is annihilated by multiplication with $2$). In
particular, in any quotient of $K_{2}(A)$ without non-trivial $2$-torsion we
have genuine equality.
\end{lemma}

\begin{proof}
(1) Let $X:=%
\begin{pmatrix}
a & b\\
c & d
\end{pmatrix}
\in\Gamma_{+}$ be given. Consider $u:=x^{a}y^{b}$ and $v:=x^{c}y^{d}$. Since
$x,y\in J$, we always have $u,v\in J$ (\textit{Proof:} it suffices to see that
at least one exponent of $x^{a}y^{b}$ is $\geq1$. But if both were zero, the
corresponding matrix in $\Gamma_{+}$ would have determinant zero, which is
impossible). Plug these $u,v$ into the relation%
\[
\{1-u,1-v\}=\{1-u,1-uv\}+\{1-uv,1-v\}-\{1-uv,1-uv\}-\left\langle
u,v\right\rangle
\]
of Eq. \ref{lgdda2a}. The term $\{1-uv,1-uv\}$ is $2$-torsion by Eq.
\ref{l_w6b}. Hence, up to a $2$-torsion error term, we obtain%
\[
\{1-x^{a}y^{b},1-x^{c}y^{d}\}=\{1-x^{a}y^{b},1-x^{a+c}y^{b+d}\}+\{1-x^{a+c}%
y^{b+d},1-x^{c}y^{d}\}-\left\langle x^{a}y^{b},x^{c}y^{d}\right\rangle
\text{.}%
\]
Upon inspecting the computation in Eq. \ref{l_LRLeftActionOnMatrices}, we note
that this identity can be rewritten as (still up to a $2$-torsion error term)%
\begin{equation}
\Phi(X)=\Phi(\mathsf{L}X)+\Phi(\mathsf{R}X)-\Theta(X)\text{.} \label{l_w6c}%
\end{equation}
(2) We take the sum of $\Phi$ over all words in $\Gamma_{+}$ in the letters
$\mathsf{L},\mathsf{R}$ of precise total length $N\geq0$,%
\begin{equation}
w_{N}:=\sum_{X\in\{\text{words in }\mathsf{L},\mathsf{R}\text{ of length }%
N\}}\Phi(X)\text{.} \label{lw_6d}%
\end{equation}
For $N=0$ this is a sum with a single summand and $X$ solely the identity
matrix. Summing Eq. \ref{l_w6c} accordingly, we obtain
\[
w_{N}=\sum_{X\in\{\text{words in }\mathsf{L},\mathsf{R}\text{ of length }%
N\}}\left(  \Phi(\mathsf{L}X)+\Phi(\mathsf{R}X)\right)  -\sum_{X\in
\{\text{words in }\mathsf{L},\mathsf{R}\text{ of length }N\}}\Theta(X)\text{.}%
\]
Clearly the inner sum runs over all words of precise length $N+1$, i.e., we
obtain the recursive formula%
\[
w_{N}=w_{N+1}-\sum_{X\in\{\text{words in }\mathsf{L},\mathsf{R}\text{ of
length }N\}}\Theta(X)\text{.}%
\]
Inductively, it follows that for all $N\geq0$,%
\[
w_{0}=w_{N+1}-\sum_{X\in\{\text{words in }\mathsf{L},\mathsf{R}\text{ of
length }\leq N\}}\Theta(X)\text{,}%
\]
summing over words of length $\leq N$, where all identities in (2) are
understood up to $2$-torsion error terms. As $w_{0}=\{1-x,1-y\}$, this settles
our claim.
\end{proof}

\begin{remark}
Suppose we are in the situation of Lemma \ref{lemma_phi_theta_identity} and
additionally $A$ is a domain with field of fractions $Q:=\operatorname*{Frac}%
A$. Suppose $x,y\neq0$. Define%
\[
\Lambda\left(  M\right)  :=\{x^{a}y^{b},1-x^{c}y^{d}\}\in K_{2}(Q)\qquad
\text{for}\qquad M:=%
\begin{pmatrix}
a & b\\
c & d
\end{pmatrix}
\in\Gamma_{+}\text{.}%
\]
By the assumption $x,y\in J$, $1-x^{c}y^{d}$ must be non-zero and thus a unit
as well. We compute%
\[
\Lambda\left(  \mathsf{R}\cdot M\right)  =\{x^{a+c}y^{b+d},1-x^{c}%
y^{d}\}=\{x^{a}y^{b},1-x^{c}y^{d}\}+\{x^{c}y^{d},1-x^{c}y^{d}\}=\Lambda\left(
M\right)
\]
thanks to the Steinberg relation. Thus,%
\begin{equation}
\Theta\left(  M\right)  =\left\langle x^{a}y^{b},x^{c}y^{d}\right\rangle
\underset{\text{\textrm{(D4)}}}{=}\{x^{a}y^{b},1-x^{a+c}y^{b+d}\}=\Lambda
\left(  \mathsf{L}\cdot M\right)  =\Lambda\left(  \mathsf{R}^{m}%
\mathsf{L}\cdot M\right)  \label{lcbbb5t}%
\end{equation}
holds for any $m\geq0$. The set of matrices $\{\mathsf{R}^{m}\mathsf{L}\cdot
M\mid m\geq0\}$ can alternatively be characterized as follows: Writing
$(c^{\prime},d^{\prime}):=(a+c,b+d)$ for the bottom row of $\mathsf{L}\cdot
M$, so that $c^{\prime},d^{\prime}\geq1$ and $(c^{\prime},d^{\prime})=1$, it
is the set of all matrices $%
\begin{pmatrix}
\iota & \varkappa\\
c^{\prime} & d^{\prime}%
\end{pmatrix}
$ such that $\iota,\varkappa\geq0$ are chosen such that the determinant is
one. This links up our computations with various sums that appear in Kneser's
work \cite[\S 3]{MR46387}. However, the reformulation of $\Theta$ through
$\Lambda$ in Eq. \ref{lcbbb5t} is only valid if $x^{a}y^{b}$ is a unit and
there is no reason why this should be true for the elements we consider in the
present text. This is the reason why we cannot proceed just along Kneser's path.
\end{remark}

\begin{lemma}
\label{1-x1-y0} Suppose $R$ is a perfect $\mathbb{F}_{q}$-algebra, $p$ odd and
$r\geq1$. Suppose $x,y\in VW_{\mathcal{O}}(R)$. Then%
\[
\{1-x,1-y\}= - \sum_{\tbinom{a\quad b}{c\quad d}\in\Gamma_{+}}\left\langle
x^{a}y^{b},x^{c}y^{d}\right\rangle
\]
holds in $K_{2}\left(  W_{\mathcal{O}}(R)\right)  /p^{r}$, and all but
finitely many summands on the right side are zero. Moreover, each slot of each
summand in the Dennis--Stein symbols $\left\langle -,-\right\rangle $ in the
sum on the right lies in the Jacobson radical of $W_{\mathcal{O}}(R)$.
\end{lemma}

\begin{proof}
This mostly follows from Lemma \ref{lemma_phi_theta_identity}. We return to
the notation used \textit{loc. cit}. Suppose $X\in\Gamma_{+}$ is a word of
length $\geq N$ in $\mathsf{L},\mathsf{R}$. By Eq.
\ref{l_LRLeftActionOnMatrices}, each left multiplication by $\mathsf{L}$ or
$\mathsf{R}$ replaces one row with the sum of both rows. Since the initial
identity matrix has row sums $1$ and $1$, the total sum of the matrix entries
$a+b+c+d$ grows by at least $1$ with every multiplication. Thus, for a word
$X:=%
\begin{pmatrix}
a & b\\
c & d
\end{pmatrix}
$ of length $N$, we have $a+b+c+d\geq N+2$. Consequently, we must have
$\max(a+b,c+d)>\frac{1}{2}N$. Thus, in $\Phi(X)=\{1-x^{a}y^{b},1-x^{c}y^{d}\}$
at least one slot lies in $U_{i}$ for $i\geq\frac{1}{2}N$. Thus, {by Corollary
\ref{cor_Us_in_U1pPower_Estimate_HasseStyle} (for $n:=r$),} for large enough
$N$, at least one of the slots must be a $p^{r}$-th power, and then so is
$\Phi(X)$. Hence, it is zero in $K_{2}(-)/p^{r}$. As this argument applies to
all summands of $w_{N}$ in (\ref{lw_6d}), Lemma \ref{lemma_phi_theta_identity}
yields our claim once we unravel the meaning of $\Phi$. Finally, fix an
integer $h>\frac{e}{p-1}+re$. We have $\left\langle u,v\right\rangle =0$ in
$K_{2}(-)/p^{r}$ whenever $u$ lies in the Jacobson radical of $W_{\mathcal{O}%
}(R)$ and $v\in\pi^{h}W_{\mathcal{O}}(R)$: Then $1-v$ and $1-uv$ lie in
$U_{h}$ and thus are $p^{r}$-th powers, so all four symbols $\{-,-\}$ in Eq.
\ref{lgdda2a} for these $u,v$ vanish. Hence, by (D1), $\Theta(X)$ is zero in
$K_{2}(-)/p^{r}$ as soon as $\max(a+b,c+d)\geq h$, which fails only for
finitely many $X\in\Gamma_{+}$.
\end{proof}

\subsection{Pairing calculus}

In this section we will make heavy use of the $\ell$-symbol. It will be a
recurring nuisance that $\ell\left\langle x,-\right\rangle $ is only available
when $x$ is a nonzerodivisor, but it will also never be a serious problem:

\subsubsection{Universal domain lifts for $R$%
\label{subsect_Universal_Domain_for_R}}

Suppose we wish to prove a formula where variables $\{x_{i}\}_{i}$ lie in $R$
and variables $\{y_{j}\}_{j}$ lie in $R^{\times}$ (the index sets can have any
cardinality). Then we form the ring%
\[
H:=\mathbb{F}_{q}[X_{1},X_{2},\ldots,Y_{1},Y_{2},\ldots]\text{.}%
\]
The indexing is not intended to imply that the index sets are at most
countable. As a polynomial ring, this is an integrally closed domain and
$\mathbb{F}_{q}$-algebra. Thus, its localization%
\[
\tilde{H}:=\mathbb{F}_{q}[X_{1},X_{2},\ldots,Y_{1},Y_{2},\ldots][Y_{1}%
^{-1},Y_{2}^{-1},\ldots]
\]
is also an integrally closed domain. Its perfection $\tilde{H}^{1/p^{\infty}}$
is a colimit over copies of $\tilde{H}$ under the maps $X_{i}\mapsto X_{i}%
^{p}$ (and same for $Y_{j}$). This is also an integrally closed domain as
checking this for any element reduces to checking it on some of the finite
layers of the colimit $\tilde{H}^{1/p^{\infty}}=\operatorname*{colim}%
_{X_{i}\mapsto X_{i}^{p},Y_{j}\mapsto Y_{j}^{p}}\tilde{H}$. Since the
perfection of $H$ is a free perfect $\mathbb{F}_{q}$-algebra object, there is
a unique morphism of $\mathbb{F}_{q}$-algebras%
\begin{equation}
\iota\colon\tilde{H}^{1/p^{\infty}}\longrightarrow R\text{.} \label{l_hu_5}%
\end{equation}
Now, if we want to prove that some power series expression $f(x_{1}%
,\ldots,y_{1},\ldots)$ vanishes, it is enough to prove this for $R$ an
integrally closed $\mathbb{F}_{q}$-algebra which is a domain. It is enough to
show that $f(X_{1},\ldots,Y_{1},\ldots)=0_{\tilde{H}^{1/p^{\infty}}}$ in
$\tilde{H}^{1/p^{\infty}}$, and since the ring morphism $\iota$ maps this
identity to $f(x_{1},\ldots,y_{1},\ldots)=0_{R}$, we get the claim for
arbitrary perfect $\mathbb{F}_{q}$-algebras.

\subsubsection{Universal domain lifts for $W_{\mathcal{O}}(R)$%
\label{subsect_Universal_Domain_for_WOR}}

This construction can be lifted to Witt vectors. Every Witt vector $\xi\in
W_{\mathcal{O}}(R)$ can be written as%
\begin{equation}
\xi:=\sum_{k=0}^{\infty}[x^{(k)}]\pi^{k} \label{l_hu_6}%
\end{equation}
with $x^{(k)}\in R$ and $x^{(0)}\in R^{\times}$ iff $\xi\in W_{\mathcal{O}%
}(R)^{\times}$. Thus, if we wish to prove a formula where variables $\{\xi
_{i}\}_{i}$ lie in $W_{\mathcal{O}}(R)$ and variables $\{\zeta_{j}\}_{j}$ lie
in $W_{\mathcal{O}}(R)^{\times}$, we make their respective Witt vector
components $\xi_{i}:=\sum_{k\geq0}[X_{i}^{(k)}]\pi^{k}$ in Eq. \ref{l_hu_6}
variables as in \S \ref{subsect_Universal_Domain_for_R}, and the condition to
be a unit in $W_{\mathcal{O}}(R)$ is equivalent to whether $X^{(0)}$ is a unit
in $R^{\times}$. By the universal property for Witt vectors, $\iota$ of Eq.
\ref{l_hu_5} lifts to a ring morphism%
\[
\iota\colon W(\tilde{H}^{1/p^{\infty}})\longrightarrow W(R)
\]
and tensoring with $\mathcal{O}$, we get a ring morphism%
\[
W_{\mathcal{O}}(\tilde{H}^{1/p^{\infty}})\longrightarrow W_{\mathcal{O}%
}(R)\text{,}%
\]
sending $\sum_{k\geq0}[X_{i}^{(k)}]\pi^{k}\mapsto\sum_{k\geq0}[x_{i}^{(k)}%
]\pi^{k}$. The elements $\sum_{k\geq0}[X_{i}^{(k)}]\pi^{k}$ are
nonzerodivisors in $W_{\mathcal{O}}(\tilde{H}^{1/p^{\infty}})$. Again, if we
want to prove that some power series expression $f(x_{1},\ldots,y_{1},\ldots)$
vanishes, it is enough to prove this for $W_{\mathcal{O}}(R)$ for an
integrally closed $\mathbb{F}_{q}$-algebra $R$ which is a domain, and the
variables can be assumed to be nonzerodivisors.

Recall our one-variable short-hand $E(-)$ from Definition
\ref{def_E_shorthand}.

\begin{lemma}
\label{EEexpansion}Assume $p$ is an odd prime. Then for any nonzerodivisors
$x,y\in\pi W_{\mathcal{O}}(R)$, we have
\begin{align*}
-\{E(x),E(y)\}=\sum_{\gamma}\sum_{l,m,n}\mu(m)\mu(n)  &  \left(  \frac{a_{0}%
}{ml}\ell\left\langle x,E\left(  x^{(a_{0}+b_{0})nl}y^{(c_{0}+d_{0}%
)ml}\right)  \right\rangle \right. \\
&  \left.  +\frac{c_{0}}{nl}\ell\left\langle y,E\left(  x^{(a_{0}+b_{0}%
)nl}y^{(c_{0}+d_{0})ml}\right)  \right\rangle \right)
\end{align*}
in $K_{2}(W_{\mathcal{O}}(R))/p^{r}$ for every $r\geq1$. Here $\gamma=%
\begin{pmatrix}
a_{0} & b_{0}\\
c_{0} & d_{0}%
\end{pmatrix}
$ runs through $\operatorname{SL}_{2}(\mathbb{Z}_{\geq0})$, and $l,m,n$ run
through $\mathbb{Z}_{\geq0}\backslash p\mathbb{Z}_{\geq0}$.
\end{lemma}

\begin{proof}
As $x,y$ are nonzerodivisors, any $x^{a_{0}}y^{c_{0}}$ in the sum below is
also a nonzerodivisor, so the $\ell$-symbol calculus is available. We have
\begin{align*}
-\{1-x,1-y\}  &  =\sum_{\gamma}\left\langle x^{a_{0}}y^{c_{0}},x^{b_{0}%
}y^{d_{0}}\right\rangle \quad\text{(Lemma~\ref{1-x1-y0} and substituting
$\gamma\mapsto\gamma^{T}$)}\\
&  =\sum_{\gamma}\ell\left\langle x^{a_{0}}y^{c_{0}},1-x^{a_{0}+b_{0}}%
y^{c_{0}+d_{0}}\right\rangle \\
&  =\sum_{\gamma}\left(  a_{0}\ell\left\langle x,1-x^{a_{0}+b_{0}}%
y^{c_{0}+d_{0}}\right\rangle +c_{0}\ell\left\langle y,1-x^{a_{0}+b_{0}%
}y^{c_{0}+d_{0}}\right\rangle \right)  .
\end{align*}
Using the identity $1-X=\prod_{l}E(X^{l})^{\frac{1}{l}}$, we can pull the
fractional power $\frac{1}{l}$ out of the second argument of the $\ell$-symbol
(well-defined as the target group is $p$-power torsion and $l$ is coprime to
$p$):
\begin{align*}
-\{1-x,1-y\}=\sum_{\gamma}\sum_{l}\frac{1}{l}  &  \left(  a_{0}\ell
\left\langle x,E\left(  x^{(a_{0}+b_{0})l}y^{(c_{0}+d_{0})l}\right)
\right\rangle \right. \\
&  \left.  +c_{0}\ell\left\langle y,E\left(  x^{(a_{0}+b_{0})l}y^{(c_{0}%
+d_{0})l}\right)  \right\rangle \right)  .
\end{align*}
Substituting $x$ by $x^{n}$ and $y$ by $y^{m}$, multiplying the result by
$\frac{\mu(m)\mu(n)}{mn}$ and then summing up over $m$ and $n$, we get the
claim. Here we use $\ell\left\langle x^{n},-\right\rangle =n\ell\left\langle
x,-\right\rangle $ and $\ell\left\langle y^{m},-\right\rangle =m\ell
\left\langle y,-\right\rangle $. In $K_{2}(W_{\mathcal{O}}(R))/p^{r}$ all sums
above have only finitely many nonzero terms and the infinite products may be
truncated: For $h$ as in the proof of Lemma~\ref{1-x1-y0}, $\ell\left\langle
x,u\right\rangle =\left\langle x,\ell_{x}(u)\right\rangle $ vanishes for all
$u\in1+x\pi^{h}W_{\mathcal{O}}(R)$, analogously for $y$, and $\{1-x^{n}%
,1-y^{m}\}$ vanishes as soon as $\max(n,m)\geq h$. This finishes the proof.
\end{proof}

\begin{lemma}
\label{KeyLem}Let $l,m\geq1$ be integers. For any nonzerodivisor $y\in
W_{\mathcal{O}}(R)$ that is a $p^{m}$-th power, and any $u\in U^{\times}%
(y\pi^{l})$, we have
\[
\ell\langle y\pi^{l},u\rangle\equiv l\ell\langle\pi,u\rangle
\]
in $K_{2}(W_{\mathcal{O}}(R))/p^{m}$.
\end{lemma}

\begin{proof}
As $y$ is a nonzerodivisor, $y\pi^{l}$ is also a nonzerodivisor, since $\pi$
is always a nonzerodivisor, Lemma \ref{lemma_w}. Write $y=z^{p^{m}}$. Since
$\pi$ lies in the Jacobson radical of $W_{\mathcal{O}}(R)$, the $\ell$-symbol
is well-defined. By definition, $\ell\langle z^{p^{m}}\pi^{l},u\rangle=\langle
z^{p^{m}}\pi^{l},b\rangle$, where $b=\ell_{z^{p^{m}}\pi^{l}}(u)$. Applying
(D3) yields
\[
\langle z^{p^{m}}\pi^{l},b\rangle=\langle z^{p^{m}},\pi^{l}b\rangle+\langle
\pi^{l},z^{p^{m}}b\rangle
\]
For the first term, applying (D1) and
Lemma~\ref{lemma_MultiplicativeDennisSteinSymbol} gives $\langle z^{p^{m}}%
,\pi^{l}b\rangle=p^{m}\langle z,z^{p^{m}-1}\pi^{l}b\rangle\equiv
0\;\,(\operatorname{mod}\,p^{m})$. For the second term,
Lemma~\ref{lemma_MultiplicativeDennisSteinSymbol} yields:
\[
\langle\pi^{l},z^{p^{m}}b\rangle=l\langle\pi,\pi^{l-1}z^{p^{m}}b\rangle
=l\langle\pi,\pi^{l-1}yb\rangle
\]
By the definition of the $\ell$-symbol with base $\pi$, this is exactly
$l\ell\langle\pi,1-\pi(\pi^{l-1}yb)\rangle=l\ell\langle\pi,u\rangle$.
\end{proof}

\begin{corollary}
\label{KeyCor}Let $\theta\in R$ and $P,m\in\mathbb{Z}_{>0}$. Then
\[
P\cdot\ell\langle\pi,1-[\theta]\pi^{P}\rangle=0\qquad\text{and}\qquad
P\cdot\ell\langle\pi,E([\theta]\pi^{P})\rangle=0
\]
in $K_{2}(W_{\mathcal{O}}(R))/p^{m}$. In particular, both symbols vanish if
$p\nmid P$.
\end{corollary}

\begin{proof}
Suppose $R$ is a domain and $\theta\neq0$. Since $R$ is perfect, $[\theta]$ is
a $p^{m}$-th power. Hence Lemma~\ref{KeyLem} and Theorem~\ref{thmlsymbol}
(\ref{thmlsymbol3}) yield
\[
P\cdot\ell\langle\pi,1-[\theta]\pi^{P}\rangle\equiv\ell\langle\lbrack
\theta]\pi^{P},1-[\theta]\pi^{P}\rangle=0\text{.}%
\]
For the second symbol we use the identity $E(X)=\prod_{k}(1-X^{k})^{\frac
{\mu(k)}{k}}$, where $k$ runs through $\mathbb{Z}_{\geq0}\backslash
p\mathbb{Z}_{\geq0}$. It gives
\[
\ell\langle\pi,E([\theta]\pi^{P})\rangle=\sum_{k}\frac{\mu(k)}{k}\ell
\langle\pi,1-[\theta^{k}]\pi^{Pk}\rangle.
\]
By the first part, the $k$-th summand is annihilated by $Pk$, and hence by
$P$, because $k$ is prime to $p$. In general, use
\S \ref{subsect_Universal_Domain_for_WOR} to run the above proof in a
universal domain mapping to our $W_{\mathcal{O}}(R)$.
\end{proof}

\begin{lemma}
\label{EElem2} Assume $p$ is an odd prime. Let $i,j,r\in\mathbb{Z}_{>0}$ and
$\alpha,\beta\in R$. Then in $K_{2}(W_{\mathcal{O}}(R))/p^{r}$,
\begin{align*}
\{E([\alpha]\pi^{i}),E([\beta]\pi^{j})\}  &  =-i\sum_{k\geq0}\ell\left\langle
\pi,E\left(  [\alpha^{p^{k}}\beta]\pi^{ip^{k}+j}\right)  \right\rangle \\
&  \quad+j\sum_{k\geq1}\ell\left\langle \pi,E\left(  [\alpha\beta^{p^{k}}%
]\pi^{i+jp^{k}}\right)  \right\rangle .
\end{align*}
If $i$ and $j$ are prime to $p$, then
\[
\{E([\alpha]\pi^{i}),E([\beta]\pi^{j})\}=-i\ell\left\langle \pi,E\left(
[\alpha\beta]\pi^{i+j}\right)  \right\rangle ,
\]
and this symbol vanishes unless $p\mid i+j$.
\end{lemma}

\begin{proof}
Suppose first that $R$ is a domain and $\alpha,\beta\neq0$. Put $x=[\alpha
]\pi^{i}$ and $y=[\beta]\pi^{j}$. For $e_{1},e_{2}\in\mathbb{Z}_{>0}$ we
write
\begin{align*}
P(e_{1},e_{2})  &  :=ie_{1}+je_{2},\\
\sigma(e_{1},e_{2})  &  :=\ell\left\langle \pi,E\left(  x^{e_{1}}y^{e_{2}%
}\right)  \right\rangle =\ell\left\langle \pi,E\left(  [\alpha^{e_{1}}%
\beta^{e_{2}}]\pi^{P(e_{1},e_{2})}\right)  \right\rangle .
\end{align*}
By Corollary~\ref{KeyCor} (applied with $m=r$) we have
\begin{equation}
P(e_{1},e_{2})\cdot\sigma(e_{1},e_{2})=0. \label{EEeqKill}%
\end{equation}
Moreover, $\sigma(e_{1},e_{2})=0$ as soon as $P(e_{1},e_{2})-1\geq h$ for $h$
as in the proof of Lemma~\ref{1-x1-y0}, so all sums below and in the statement
of the lemma are finite. Since $R$ is perfect, $[\alpha]$ and $[\beta]$ are
$p^{r}$-th powers. Hence Lemma~\ref{KeyLem} (applied with $m=r$) gives
$\ell\left\langle x,-\right\rangle =i\ell\left\langle \pi,-\right\rangle $ and
$\ell\left\langle y,-\right\rangle =j\ell\left\langle \pi,-\right\rangle $,
and Lemma~\ref{EEexpansion} becomes
\begin{equation}
-\{E(x),E(y)\}=\sum_{\gamma}\sum_{l,m,n}\mu(m)\mu(n)\phi\sigma(e_{1}%
,e_{2})\text{,} \label{EEeqSum}%
\end{equation}
where we write $u:=a_{0}+b_{0}$, $v:=c_{0}+d_{0}$ and
\[
e_{1}:=unl,\qquad e_{2}:=vml,\qquad\phi:=\frac{ia_{0}}{ml}+\frac{jc_{0}}%
{nl}\text{.}%
\]
Using $a_{0}v-c_{0}u=a_{0}d_{0}-b_{0}c_{0}=1$, a direct computation shows
\[
e_{2}\phi=i+\frac{c_{0}}{nl}P(e_{1},e_{2})\text{,}\qquad\qquad e_{1}%
\phi=-j+\frac{a_{0}}{ml}P(e_{1},e_{2})\text{.}%
\]
Together with Eq. \ref{EEeqKill} we get
\[
e_{2}\phi\sigma(e_{1},e_{2})=i\sigma(e_{1},e_{2}),\qquad e_{1}\phi\sigma
(e_{1},e_{2})=-j\sigma(e_{1},e_{2})\text{.}%
\]
As $u$ and $v$ are coprime and $l,m,n$ are prime to $p$, the prime $p$ does
not divide both $e_{1}$ and $e_{2}$. So the summand of Eq. \ref{EEeqSum}
equals
\[
\mu(m)\mu(n)\frac{i}{e_{2}}\sigma(e_{1},e_{2})\text{ if }p\nmid e_{2}%
,\qquad\text{and}\qquad-\mu(m)\mu(n)\frac{j}{e_{1}}\sigma(e_{1},e_{2})\text{
if }p\mid e_{2}.
\]
In both cases it depends on $(\gamma,l,m,n)$ only through $\mu(m)\mu(n)$ and
the pair $(e_{1},e_{2})$. Collecting the summands with the same pair
$(e_{1},e_{2})$, we obtain
\begin{equation}
-\{E(x),E(y)\}=\sum_{p\nmid e_{2}}\frac{i}{e_{2}}N(e_{1},e_{2})\sigma
(e_{1},e_{2})-\sum_{\substack{p\mid e_{2}\\p\nmid e_{1}}}\frac{j}{e_{1}%
}N(e_{1},e_{2})\sigma(e_{1},e_{2}). \label{EEeqCollect}%
\end{equation}
Here the sums run over pairs $(e_{1},e_{2})$ of positive integers, and
$N(e_{1},e_{2})$ denotes the sum of $\mu(m)\mu(n)$ over all quadruples
$(\gamma,l,m,n)$ with $unl=e_{1}$ and $vml=e_{2}$.

We compute $N(e_{1},e_{2})$. The map $\gamma\mapsto(u,v)$ is a bijection from
$\operatorname{SL}_{2}(\mathbb{Z}_{\geq0})$ onto the set of pairs of coprime
positive integers. Indeed, the row sums $u,v$ of $\gamma$ are positive, and
they are coprime because $a_{0}v-c_{0}u=1$. Conversely, let $u,v$ be coprime
positive integers. A matrix $\gamma$ with row sums $u,v$ is determined by
$(a_{0},c_{0})$, which has to satisfy $a_{0}v-c_{0}u=1$, $0\leq a_{0}\leq u$
and $0\leq c_{0}\leq v$. The integer solutions of $a_{0}v-c_{0}u=1$ form one
class modulo $\mathbb{Z}(u,v)$. Exactly one of them satisfies $0<a_{0}\leq u$,
and it also satisfies $0\leq c_{0}<v$ because $c_{0}=\frac{a_{0}v-1}{u}$.
Finally, there is no solution with $a_{0}=0$.

Hence, for given $m$ and $n$, a quadruple $(\gamma,l,m,n)$ with $unl=e_{1}$
and $vml=e_{2}$ exists only if $n\mid e_{1}$, $m\mid e_{2}$ and the integer
$l=\gcd(\frac{e_{1}}{n},\frac{e_{2}}{m})$ is prime to $p$, and then it is
unique. As $m$ and $n$ are prime to $p$, the last condition means $p\nmid
\gcd(e_{1},e_{2})$. So $N(e_{1},e_{2})=0$ if $p\mid\gcd(e_{1},e_{2})$, and
otherwise
\[
N(e_{1},e_{2})=\left(  \sum_{n\mid e_{1},\,p\nmid n}\mu(n)\right)  \left(
\sum_{m\mid e_{2},\,p\nmid m}\mu(m)\right)  .
\]
The first factor is $1$ if $e_{1}$ is a power of $p$, and $0$ otherwise. And
likewise for the second factor. Therefore $N(e_{1},e_{2})=1$ if $(e_{1}%
,e_{2})$ is of the form $(p^{k},1)$ or $(1,p^{k})$ with $k\geq0$, and
$N(e_{1},e_{2})=0$ otherwise. Inserting this into Eq. \ref{EEeqCollect} proves
the first formula.

Now let $i$ and $j$ be prime to $p$. For $k\geq1$ the integers $P(p^{k}%
,1)=ip^{k}+j$ and $P(1,p^{k})=i+jp^{k}$ are prime to $p$, so $\sigma
(p^{k},1)=\sigma(1,p^{k})=0$ by Eq. \ref{EEeqKill}. Only the term
$-i\sigma(1,1)$ remains, and $\sigma(1,1)=0$ if $p\nmid i+j$. This settles the
claim if $R$ is a domain. In general, use
\S \ref{subsect_Universal_Domain_for_WOR} to run the above proof in a
universal domain mapping to our $W_{\mathcal{O}}(R)$.
\end{proof}

\begin{lemma}
\label{EElem3} Assume $p$ is an odd prime. Let $i,j\in\mathbb{Z}_{>0}$ be
prime to $p$, let $r\in\mathbb{Z}_{>0}$ and let $\alpha,\beta\in W(R)$. Then
in $K_{2}(W_{\mathcal{O}}(R))/p^{r}$,
\[
\{E(\alpha,\pi^{i}),E(\beta,\pi^{j})\}=-i\ell\left\langle \pi,E(\alpha
\beta,\pi^{i+j})\right\rangle ,
\]
and this symbol vanishes unless $p\mid i+j$.
\end{lemma}

\begin{proof}
Write
\[
\alpha=\sum_{k\geq0}[\alpha_{k}]p^{k},\quad\beta=\sum_{k^{\prime}\geq0}%
[\beta_{k^{\prime}}]p^{k^{\prime}}%
\]
with $\alpha_{k},\beta_{k^{\prime}}\in R$. Then $\alpha\beta=\sum
_{k,k^{\prime}\geq0}[\alpha_{k}\beta_{k^{\prime}}]p^{k+k^{\prime}}$. The
$E$-function turns sums in the first variable into products, and
$E([\theta],T)=E([\theta]T)$ for $\theta\in R$ because $F([\theta
])=[\theta]^{p}$. Hence
\[
E(\alpha,\pi^{i})=\prod_{k\geq0}E([\alpha_{k}]\pi^{i})^{p^{k}},\qquad
E(\alpha\beta,\pi^{i+j})=\prod_{k,k^{\prime}\geq0}E([\alpha_{k}\beta
_{k^{\prime}}]\pi^{i+j})^{p^{k+k^{\prime}}},
\]
and similarly for $E(\beta,\pi^{j})$. By the bilinearity of the pairing
$\{-,-\}$ and Lemma~\ref{EElem2}, we get
\begin{align*}
\{E(\alpha,\pi^{i}),E(\beta,\pi^{j})\}  &  =\sum_{k,k^{\prime}\geq
0}p^{k+k^{\prime}}\{E([\alpha_{k}]\pi^{i}),E([\beta_{k^{\prime}}]\pi^{j})\}\\
&  =-i\sum_{k,k^{\prime}\geq0}p^{k+k^{\prime}}\ell\left\langle \pi,E\left(
[\alpha_{k}\beta_{k^{\prime}}]\pi^{i+j}\right)  \right\rangle \\
&  =-i\ell\left\langle \pi,E(\alpha\beta,\pi^{i+j})\right\rangle ,
\end{align*}
and all summands in the second line vanish unless $p\mid i+j$. The $\ell
$-symbol was available since $\pi$ is always a nonzerodivisor, Lemma
\ref{lemma_w}.
\end{proof}

The following proposition is our generalization of the fact that
$K_{2}(\mathcal{O}_{0})$ is divisible for $p$ odd \cite[Corollary
4.13]{MR4575940}. As $\mathcal{O}_{0}$ is unramified over $\mathbb{Z}_{p}$, it
is itself of the form $W(\mathbb{F}_{p^{r}})$ for some $r$, leading directly
to the following broader formulation.

\begin{proposition}
[Vanishing theorem]\label{prop_Vanishing_K2WRModpn}Suppose $R$ is a perfect
$\mathbb{F}_{q}$-algebra and $p$ odd. Then every symbol $\{u,v\}$ with $u,v\in
W(R)^{\times}$ vanishes in $K_{2}(W(R))/p^{m}$ for every $m\geq1$. In
particular, if $R$ is local, then $K_{2}(W(R))/p^{m}=0$.
\end{proposition}

\begin{proof}
By Proposition~\ref{prop_unit_sequences} and the Shafarevich basis in the
unramified setting (Example \ref{ex_ShafaBasis_unramified_setting}), it
suffices to check%
\[
\{[r],u\}\qquad\text{and}\qquad\{v,w\}
\]
with $r\in R^{\times}$, $u\in W(R)^{\times}$ and $v,w\in U_{1}$. Since $R$ is
perfect, we get $r=r_{0}^{p^{m}}$ for some $r_{0}\in R^{\times}$ and thus
$\{[r],u\}=p^{m}\{[r_{0}],u\}$ is zero in $K_{2}(W(R))/p^{m}$. Secondly, for
$\{v,w\}$ with $v,w\in U_{1}$ we observe that by Lemma \ref{EElem3} for
$i=j=1$ and the uniformizer $p$, we get%
\[
\{E(\alpha,p),E(\beta,p)\}=0
\]
in $K_{2}(W(R))/p^{m}$ since $p\nmid2$ (as $p$ is odd).

If $R$ is local, then $W(R)$ is local by Lemma~\ref{lemma_WittOfLocalIsLocal},
so $K_{2}(W(R))$ is generated by symbols of units.
\end{proof}

\begin{example}
For $p=2$ the corresponding statement is decidedly false. The symbol
$\{-1,-1\}$ is a non-zero $2$-torsion class in $K_{2}(W(\mathbb{F}_{2}))$.
\end{example}

\begin{lemma}
\label{pairing[a]sth}Let $m\in\mathbb{Z}_{>0}$, $\alpha\in R^{\times}$ and
$u\in W_{\mathcal{O}}(R)[\frac{1}{p}]^{\times}$. Then
\[
\{[\alpha],u\}=0
\]
in $K_{2}(W_{\mathcal{O}}(R)[\frac{1}{p}])/p^{m}$.
\end{lemma}

\begin{proof}
Since $R$ is perfect,
\[
\{[\alpha],u\}=p^{m}\{[\alpha^{\frac{1}{p^{m}}}],u\}=0\text{.}%
\]

\end{proof}

\begin{lemma}
\label{pairingpiE} Let $m\in\mathbb{Z}_{>0}$, $\alpha\in W(R)$ and
$i\in\mathbb{Z}_{\ge0}\backslash p\mathbb{Z}_{\ge0}$. Then
\[
\{\pi,E(\alpha,\pi^{i})\}=0
\]
in $K_{2}(W_{\mathcal{O}}(R)[\frac{1}{p}])/p^{m}$.
\end{lemma}

\begin{proof}
Write $\alpha=\sum_{k\geq0}[\alpha_{k}]p^{k}$ with $\alpha_{k}\in R$. Then
$E(\alpha,\pi^{i})$ is the product of the units $E([\alpha_{k}]\pi^{i}%
)^{p^{k}}$, and
\[
\{\pi,E([\alpha_{k}]\pi^{i})\}=\ell\langle\pi,E([\alpha_{k}]\pi^{i})\rangle=0
\]
by Theorem~\ref{thmlsymbol} (\ref{thmlsymbol5}) and Corollary~\ref{KeyCor},
because $p\nmid i$ and $\pi$ is a nonzerodivisor, so the $\ell$-symbol is available.
\end{proof}

\begin{lemma}
\label{pairingpipi} Let $a,b\in H_{\mathrm{Zar}}^{0}(\operatorname*{Spec}%
R,\mathbb{Z})$. Then in $K_{2}(W_{\mathcal{O}}(R)[\frac{1}{p}])$,
\[
\{\pi^{a},\pi^{b}\}=ab\{\pi,-1\}.
\]
In particular, $\{\pi^{a},\pi^{b}\}=0$ in $K_{2}(W_{\mathcal{O}}(R)[\frac
{1}{p}])/p^{m}$ for every $m\geq1$, if $p$ is odd.
\end{lemma}

\begin{proof}
The first claim follows from the linearity of the Milnor symbol and the
following computation:
\[
\{\pi,\pi\}=\{\pi,-\pi\}+\{\pi,-1\}=\{\pi,-1\}.
\]
The second claim follows because $2\{\pi,-1\}=\{\pi,1\}=0$.
\end{proof}

\begin{lemma}
\label{pairingEstar} Let $p$ be an odd prime. Let $m,n$ be integers with
$1\leq m\leq n$ and fix a primitive $p^{n}$-th root of unity in $\mathcal{O}$
for the definition of $E^{*}$ (we take $n=m$ in Theorem~\ref{thmAB}). Let
$\alpha\in W(R)$, $\gamma\in1+\pi W_{\mathcal{O}}(R)$. Then in $K_{2}%
(W_{\mathcal{O}}(R)[\frac{1}{p}])/p^{m}$,
\[
\{E^{*}(\alpha),\gamma\}=0.
\]
In particular, for $\beta\in W(R)$, $j\in I$, we have
\[
\{ E^{*}(\alpha), E^{*}(\beta)\}= \{ E^{*}(\alpha),E(\beta,\pi^{j})\} =0.
\]

\end{lemma}

\begin{proof}
Let $\overline{\alpha}$ be the reduction of $\alpha\operatorname{mod} p^{m}$
in $W(R)/p^{m}$. Let $\operatorname{Spec}R^{\prime}$ be the
Artin--Schreier--Witt torsor over $R$ with universal solution $\wp
(\overline{\alpha}^{\prime})=\overline{\alpha}$ in $W_{m}(R^{\prime})$. Its
successive coordinate equations are monic of degree $p$ with derivative $-1$,
so $R^{\prime}$ is finite free of rank $p^{m}$, faithfully flat and \'{e}tale
over $R$. Let $\alpha^{\prime}\in W(R^{\prime})$ be any lift of $\overline
{\alpha}^{\prime}$. Because $\alpha$ and $\wp(\alpha^{\prime})$ reduce to the
same element modulo $p^{m}$, we have $\alpha= \wp(\alpha^{\prime})+p^{m}%
\delta$ in $W(R^{\prime})$ for some element $\delta\in W(R^{\prime})$. By
Lemma~\ref{Estarcl} (\ref{Estarcl6}), $E^{*}(\wp(\alpha^{\prime}%
))=E(p^{n}\alpha^{\prime}, \widetilde{\pi}_{n})$. Therefore
\[
E^{*}(\alpha) = E^{*}(\wp(\alpha^{\prime})) \cdot E^{*}(\delta)^{p^{m}} =
E(\alpha^{\prime}, \widetilde{\pi}_{n})^{p^{n}} \cdot E^{*}(\delta)^{p^{m}}%
\]
is a $p^{m}$-th power in $W_{\mathcal{O}}(R^{\prime})[\frac{1}{p}]^{\times}$,
because $n\ge m$. Hence $\{E^{*}(\alpha), \gamma^{\prime}\} =0$ in
$K_{2}(W_{\mathcal{O}}(R^{\prime})[\frac{1}{p}])/p^{m}$ for every unit
$\gamma^{\prime}$.

Lifts of an $R$-basis of $R^{\prime}$ form a $W_{\mathcal{O}}(R)$-basis of
$W_{\mathcal{O}}(R^{\prime})$ by $\pi$-adic completeness and $\pi
$-torsion-freeness. Since the reduction modulo $\pi$ is \'{e}tale and $\pi$
lies in the Jacobson radical of $W_{\mathcal{O}}(R)$, $W_{\mathcal{O}%
}(R^{\prime})/W_{\mathcal{O}}(R)$ is finite \'{e}tale and faithfully flat. Its
norm restricts to
\[
\operatorname{Nm} : 1 + \pi W_{\mathcal{O}}(R^{\prime}) \to1 + \pi
W_{\mathcal{O}}(R).
\]
For every $k\geq1$ we have $\operatorname{Nm}(1+\pi^{k}\beta)\equiv1+\pi
^{k}\operatorname{Tr}_{W_{\mathcal{O}}(R^{\prime})/W_{\mathcal{O}}(R)}(\beta)$
modulo $\pi^{k+1}$. The trace is surjective since $W_{\mathcal{O}}(R^{\prime
})/W_{\mathcal{O}}(R)$ is finite \'{e}tale and faithfully flat. Thus
successive approximation gives $\gamma^{\prime}\in1+\pi W_{\mathcal{O}%
}(R^{\prime})$ with $\operatorname{Nm}(\gamma^{\prime})=\gamma$.
Multiplication by $\gamma^{\prime}$ has matrix congruent to the identity
modulo $\pi$, so elementary elimination over $W_{\mathcal{O}}(R)$ identifies
its $K_{1}$-class with that of its determinant $\operatorname{Nm}%
(\gamma^{\prime})$. After inverting $p$ this gives $f_{*}\gamma^{\prime
}=\gamma$ in $K_{1}(W_{\mathcal{O}}(R)[1/p])$ for $f\colon\operatorname{Spec}%
W_{\mathcal{O}}(R^{\prime})[1/p]\to\operatorname{Spec}W_{\mathcal{O}}%
(R)[1/p]$. By the projection formula we obtain
\[
\{E^{*}(\alpha), \gamma\} = \{E^{*}(\alpha), f_{*}\gamma^{\prime}\} =
f_{*}(\{f^{*}(E^{*}(\alpha)), \gamma^{\prime}\}) =0
\]
in $K_{2}(W_{\mathcal{O}}(R)[\frac{1}{p}])/p^{m}$.
\end{proof}

\subsection{Shafarevich Reciprocity Law for Witt vectors}

\begin{theorem}
\label{thmAB}Let $p$ be an odd prime and suppose $n\geq1$ is an integer such
that $\mathcal{O}$ contains a primitive $p^{n}$-th root of unity. Recall the
following notation from Theorem~\ref{PrincUnitDecomp}:
\[
I:=\left\{  m\in\mathbb{Z}_{\geq1}\mid1\leq m<\frac{pe}{p-1};(p,m)=1\right\}
\text{.}%
\]
Let
\[
A=\pi^{a}[u]\prod_{i\in I}E(\alpha_{i},\pi^{i})E^{\ast}(\alpha)\text{,}%
\qquad\qquad B=\pi^{b}[v]\prod_{j\in I}E(\beta_{j},\pi^{j})E^{\ast}(\beta)
\]
be two general elements in $W_{\mathcal{O}}(R)[\frac{1}{p}]^{\times}$, where
$a,b\in H_{\mathrm{Zar}}^{0}(\operatorname*{Spec}R,\mathbb{Z})$, $u,v\in
R^{\times}$, $\alpha_{i},\beta_{j},\alpha,\beta\in W(R)$ for all $i,j\in I$.
Put
\[
C:=\prod_{\substack{i,j\in I\\p\mid i+j}}E(-i\alpha_{i}\beta_{j},\pi
^{i+j})\text{.}%
\]
Then in $K_{2}(W_{\mathcal{O}}(R)[\frac{1}{p}])/p^{n}$,
\[
\{A,B\}=\{\pi,E^{\ast}(a\beta-b\alpha)\cdot C\}.
\]
If we write $C=E^{\ast}(\gamma)\prod_{l\in I}E(\gamma_{l},\pi^{l})$ with
$\gamma_{l},\gamma\in W(R)$ as in Theorem~\ref{ShafaBasis}, this means that
\[
\{A,B\}=\{\pi,E^{\ast}(a\beta-b\alpha+\gamma)\}\text{.}%
\]

\end{theorem}

For $R$ a perfect field, this result is due to Shafarevich and the main
theorem of \cite{MR31944}.

\begin{proof}
We expand $\{A,B\}$ by bilinearity. All symbols involving $[u]$ or $[v]$
vanish by Lemma~\ref{pairing[a]sth}. We have $\{\pi^{a},\pi^{b}\}=0$ by
Lemma~\ref{pairingpipi}, and $\{\pi^{a},E(\beta_{j},\pi^{j})\}=\{E(\alpha
_{i},\pi^{i}),\pi^{b}\}=0$ by Lemma~\ref{pairingpiE}. Moreover, all symbols of
$E^{\ast}(\alpha)$ or $E^{\ast}(\beta)$ with one of the factors $E(\alpha
_{i},\pi^{i})$, $E(\beta_{j},\pi^{j})$, $E^{\ast}(\alpha)$, $E^{\ast}(\beta)$
vanish by Lemma~\ref{pairingEstar}. Hence
\begin{align*}
\{A,B\}  &  =\{\pi^{a},E^{\ast}(\beta)\}+\{E^{\ast}(\alpha),\pi^{b}%
\}+\sum_{i,j\in I}\{E(\alpha_{i},\pi^{i}),E(\beta_{j},\pi^{j})\}\\
&  =\{\pi,E^{\ast}(a\beta-b\alpha)\}+\sum_{i,j\in I}\{E(\alpha_{i},\pi
^{i}),E(\beta_{j},\pi^{j})\}.
\end{align*}
By Lemma~\ref{EElem3} (applied with $r=n$) and Theorem~\ref{thmlsymbol}
(\ref{thmlsymbol5}),
\[
\{E(\alpha_{i},\pi^{i}),E(\beta_{j},\pi^{j})\}=-i\{\pi,E(\alpha_{i}\beta
_{j},\pi^{i+j})\}=\{\pi,E(-i\alpha_{i}\beta_{j},\pi^{i+j})\},
\]
and this symbol vanishes unless $p\mid i+j$. This proves the first formula.
For the second formula note that $\{\pi,E(\gamma_{l},\pi^{l})\}=0$ for all
$l\in I$ by Lemma~\ref{pairingpiE}, so that $\{\pi,C\}=\{\pi,E^{\ast}%
(\gamma)\}$.
\end{proof}

\section{Pinched Witt vectors\label{sect_PinchedWittVectors}}

Now we define \textquotedblleft pinched Witt vectors\textquotedblright. The
picture is as follows: Regarding the right hand side as a locally compact
group, for a reductive group scheme $G$ over $\mathcal{O}_{0}$ (e.g.
$G=\operatorname*{SL}\nolimits_{d}$) the closed subgroup%
\[
G(W_{\mathcal{O}}(\mathbb{F}_{q}))\subset G\left(  W_{\mathcal{O}}%
(\mathbb{F}_{q})\left[  \frac{1}{p}\right]  \right)
\]
is a maximal compact subgroup. The positive loop group $L^{+}%
G(R):=G(W_{\mathcal{O}}(R))$ is modelled after this maximal compact. Unlike a
general maximal compact subgroup (there are many others), this group can be
defined conveniently by taking $R$-valued points of $G$ on a specific subring.
For pinched Witt vectors, we attempt to do the same:\ We single out special
subgroups in terms of constraining a ring, instead of constraining merely a
group. This comes with a special luxury: We only know how to define $K$-theory
of rings, so anything relating to rings might offer an interpretation in terms
of $K$-theory.

We offer three perspectives how to motivate pinched Witt vectors:

\begin{itemize}
\item Already if $R=\mathbb{F}_{q}$ is a field, it is well-known that the
Kubota--Matsumoto--Moore metaplectic central extension need \textit{not} split
over the standard positive loop group $L^{+}G$ \cite[Prop. 0.1.2]{MR743816},
\cite[\S 2.5 Tame Covers]{MR5032972}. Equivalently, the wild Hilbert symbol
can be non-trivial on $K_{2}(\mathcal{O})$. However, if we replace the
standard positive loop group $L^{+}G$ by its counterpart over pinched Witt
vectors $L^{\left\langle s\right\rangle }G(R):=G(W_{\mathcal{O}}^{\left\langle
s\right\rangle }(R))$, with all these terms defined below, we can restore
trivialization. This takes up an idea of Toshiaki Suzuki
\cite{MR1958068,MR2293361,MR2774311,MR3052658}.

\item The usual boundary map in $K$-theory%
\[
K_{2}\left(  W_{\mathcal{O}}(R)\left[  \frac{1}{p}\right]  \right)
\overset{\partial}{\longrightarrow}K_{(\pi),1}(W_{\mathcal{O}}(R))
\]
only yields the tame part of the Hilbert symbol. However, by replacing
$W_{\mathcal{O}}(R)$ with pinched Witt vectors, we can make $\partial$ agree
with the full Hilbert symbol, including the wild part. This idea continues the
approach of \cite{MR4575940}. In fact, large parts of this paper are about
generalizing that paper to arbitrary perfect $\mathbb{F}_{q}$-algebras.

\item Pinched Witt vectors could be regarded as an arithmetic analogue of cusp
singularities of relative curves. If we, temporarily, think about the
situation in terms of geometric loop groups, pinched Witt vectors resemble%
\[
R[[t^{e}]]+t^{n}R[[t]]
\]
for certain positive integers $e\geq1$ and $n$ large. There is a general
picture in the $K$-theory of singular schemes that the singularities
\textquotedblleft add fat\textquotedblright\ to $K$-theory, as if it could
\textquotedblleft see more things\textquotedblright.\footnote{For example, for
the classical Contou-Carr\`{e}re symbol, one finds a lot of structure in
nilpotents \cite{MR2332353}. Even if this is not very precise, we took
inspiration from the picture that the introduction of a singularity appears to
permit to see more local structure than the desingularized counterpart.
Oftentimes, the pullback of classes along the desingularization of a singular
point kills classes. The curious mind must wonder, whether there is
\textit{something} to these classes...}
\end{itemize}

Fix $s\geq0$ an integer.

\begin{definition}
For any perfect $\mathbb{F}_{q}$-algebra $R$, we define the \emph{pinched Witt
vectors}%
\begin{align}
W_{\mathcal{O}}^{\left\langle s\right\rangle }(R)  &  :=W(R)+V^{s}%
W_{\mathcal{O}}(R)\subseteq W_{\mathcal{O}}(R)\label{l_h1}\\
\mathcal{M}(R)  &  :=\left\{
\begin{array}
[c]{ll}%
pW(R)+V^{s}W_{\mathcal{O}}(R) & \text{for }s\geq1\\
VW_{\mathcal{O}}(R) & \text{for }s=0\text{.}%
\end{array}
\right. \nonumber
\end{align}
Since $\mathcal{M}(R)$ will only ever appear in this manuscript as an ideal in
$W_{\mathcal{O}}^{\left\langle s\right\rangle }(R)$, the value of $s$ will
always be clear from the context. Both $W_{\mathcal{O}}^{\left\langle
s\right\rangle }$ and $\mathcal{M}$ are natural in $R$.
\end{definition}

Based on this ring, we can formulate a finer analogue of the standard positive
loop group $L^{+}G$ in the Witt vector setting.

\begin{definition}
\label{def_pinched_loop_group}We define the \emph{Witt vector loop group} of a
smooth affine group scheme\footnote{or really any group functor defined on all
$\mathcal{O}_{0}$-algebras, e.g., a Chevalley--Demazure integral model of a
root system. Affine group schemes have the advantage that $LG$ and
$L^{\left\langle s\right\rangle }G$ will have reasonable representability
properties. We will not explore this deeper here.} over $\mathcal{O}_{0}$ as%
\[
LG(R):=G\left(  W_{\mathcal{O}}(R)\left[  \frac{1}{p}\right]  \right)
\qquad\qquad\qquad L^{\left\langle s\right\rangle }G(R):=G\left(
W_{\mathcal{O}}^{\left\langle s\right\rangle }(R)\right)
\]
so that we get a hierarchy $\cdots\subseteq L^{\left\langle 2\right\rangle
}G\subseteq L^{\left\langle 1\right\rangle }G\subseteq L^{+}G$ and
$L^{\left\langle 0\right\rangle }G=L^{+}G$ corresponds to the positive loop
group as in Zhu \cite[\S 1.1.1]{MR3612002} or Bhatt--Scholze \cite[\S 9, Def.
9.1]{MR3674218}.
\end{definition}

The deeper hierarchy of subgroups inside $LG$, finer than just $L^{+}G$, is
needed as (even classically) the wild metaplectic covering does not split over
$L^{+}G$ if $\mathcal{O}$ contains a primitive $p$-th root of
unity.\footnote{but the tame one does, which is why people are usually happy
with $L^{+}G$} See Theorem \ref{thm_MAIN_Central_Extension_Splits} for our use
of the groups $L^{\left\langle s\right\rangle }G(R)$.

\begin{example}
\label{ex_Topology_on_Groups}Suppose $G$ is an affine algebraic group so that
it admits a closed immersion $j\colon G\hookrightarrow\mathbb{A}^{m}$ for some
big enough $m$. If $R:=\mathbb{F}_{q^{r}}$ is a finite field, $F_{r}%
:=W_{\mathcal{O}}(R)\left[  \frac{1}{p}\right]  $ is a finite extension of
$\mathbb{Q}_{p}$ so that $LG(\mathbb{F}_{q^{r}})\subseteq\mathbb{A}^{m}%
(F_{r})$, equipped with its subspace topology, is a (locally compact) $p$-adic
topological group and each $L^{\left\langle s\right\rangle }G(\mathbb{F}%
_{q^{r}})$ is a compact open subgroup. This topology is unique in the sense
that it does not depend on the choice of the embedding $j$. This is the
construction allowing us to treat $\mathbb{F}_{q^{r}}$-valued points of loop
groups as $p$-adic groups that we use in the discussion of the introduction
around Eq. \ref{l_intro_top_central_extension}. Scheme morphisms induce
continuous maps, and closed immersions become closed continuous maps.
Bouthier--\v{C}esnavi\v{c}ius has a very interesting general discussion of the
wider phenomena \cite[\S 2.2]{MR4553656}.
\end{example}

We write $\left\lceil x\right\rceil $ for an integer, possibly rounding up if
$x$ is not already integral and otherwise $x$ itself, e.g. $\left\lceil
0\right\rceil =0$ and $\left\lceil \varepsilon\right\rceil =1$ for all
$0<\varepsilon<1$.

\begin{lemma}
\label{lemma_BasicPropsWOs}Suppose $R$ is an arbitrary perfect $\mathbb{F}%
_{q}$-algebra.

\begin{enumerate}
\item The subset $W_{\mathcal{O}}^{\left\langle s\right\rangle }(R)\subseteq
W_{\mathcal{O}}(R)$ is a unital commutative subring of $W_{\mathcal{O}}(R)$.

\item $W_{\mathcal{O}}^{\left\langle s\right\rangle }(R)$ is a $W(R)$-algebra.

\item $V^{t}W_{\mathcal{O}}(R)$ is an ideal in $W_{\mathcal{O}}^{\left\langle
s\right\rangle }(R)$ for any $t\geq s$.

\item Alternatively, $W_{\mathcal{O}}^{\left\langle s\right\rangle }(R)$ can
be described as the pullback ring, appearing in the upper left of the Milnor
square\footnote{See \cite[Ch. I, Example 2.6]{MR3076731}.}%
\begin{equation}%
{
\begin{tikzcd}
	{W_{\mathcal{O}}^{\left\langle s\right\rangle}(R)} && {W_{\mathcal{O}}(R)} \\
	\\
	{\frac{W(R)}{W(R) \cap V^{s}W_{\mathcal{O}}(R)}} && {\frac{W_{\mathcal{O}%
}(R)}{V^{s}W_{\mathcal{O}}(R)}.}
	\arrow["i", hook, from=1-1, to=1-3]
	\arrow["\rho"', two heads, from=1-1, to=3-1]
	\arrow[two heads, from=1-3, to=3-3]
	\arrow["{i'}"', hook, from=3-1, to=3-3]
\end{tikzcd}
}
\label{l_h1_0}%
\end{equation}

\item $\mathcal{M}(R)$ is an ideal in $W_{\mathcal{O}}^{\left\langle
s\right\rangle }(R)$.

\item $W(R)\cap V^{s}W_{\mathcal{O}}(R)=p^{\left\lceil \frac{s}{e}\right\rceil
}W(R)$, where $e$ is the (total) ramification index of $p$ in $\mathcal{O}$.

\item $W(R)\cap\left(  pW(R)+V^{s}W_{\mathcal{O}}(R)\right)  =p^{\min
(1,\left\lceil \frac{s}{e}\right\rceil )}W(R)$

\item $pW(R)\cap V^{s}W_{\mathcal{O}}(R)=p^{\max(1,\left\lceil \frac{s}%
{e}\right\rceil )}W(R)$.

\item $W_{\mathcal{O}}^{\left\langle s\right\rangle }(R)/\mathcal{M}(R)\cong
R$.

\item $W_{\mathcal{O}}^{\left\langle s\right\rangle }(R)\left[  \frac{1}%
{p}\right]  \cong W_{\mathcal{O}}^{\left\langle s\right\rangle }(R)\left[
\frac{1}{\pi}\right]  \cong W_{\mathcal{O}}(R)\left[  \frac{1}{p}\right]
\cong W_{\mathcal{O}}(R)\left[  \frac{1}{\pi}\right]  $. Here $W_{\mathcal{O}%
}^{\left\langle s\right\rangle }(R)\left[  \frac{1}{\pi}\right]  $ denotes the
subring of $W_{\mathcal{O}}(R)\left[  \frac{1}{\pi}\right]  $ generated by
$W_{\mathcal{O}}^{\left\langle s\right\rangle }(R)$ and $\pi^{-1}$. Note that
$\pi\notin W_{\mathcal{O}}^{\left\langle s\right\rangle }(R)$ if $e\geq2$ and
$s\geq2$.

\item $\mathcal{M}(R)$ is a radical ideal in $W_{\mathcal{O}}^{\left\langle
s\right\rangle }(R)$.
\end{enumerate}
\end{lemma}

\begin{proof}
(1)-(2) Direct.

(3) True, because $V^{t}W_{\mathcal{O}}(R)$ is also an ideal in the bigger
ring $W_{\mathcal{O}}(R)$. Starting from $t\geq s$, it is also contained in
$W_{\mathcal{O}}^{\left\langle s\right\rangle }(R)$.

(4) The injectivity of $i$ is clear because Eq. \ref{l_h1} defines
$W_{\mathcal{O}}^{\left\langle s\right\rangle }(R)$ as a subring inside
$W_{\mathcal{O}}(R)$. The map $\rho$ sends a representative $x_{0}+\pi^{s}x$
in $W_{\mathcal{O}}^{\left\langle s\right\rangle }(R)$ to $x_{0}$. The element
$x_{0}$ is not well-defined in $W(R)$, but can at worst differ by addition of
an element from $V^{s}W_{\mathcal{O}}(R)$, so its image is indeed well-defined
in the codomain of the map $\rho$. The injectivity of $W(R)\rightarrow
W_{\mathcal{O}}(R)$ is clear, and immediately implies that $i^{\prime}$ is
injective as well. The map $i$ sends the ideal $V^{s}W_{\mathcal{O}}(R)$
isomorphically to itself inside $W_{\mathcal{O}}(R)$.

(5) For $s=0$ we have $W_{\mathcal{O}}^{\left\langle 0\right\rangle
}(R)=W(R)+W_{\mathcal{O}}(R)=W_{\mathcal{O}}(R)$, and the claim reduces to
Lemma \ref{lemma_w} and%
\[
W_{\mathcal{O}}^{\left\langle 0\right\rangle }(R)/\mathcal{M}%
(R)=W_{\mathcal{O}}(R)/VW_{\mathcal{O}}(R)\cong R
\]
via the Teichm\"{u}ller lift. For $s>0$ and $x_{0},y_{0}\in W(R)$ as well as
$x,y\in W_{\mathcal{O}}(R)$, we obtain%
\[
(x_{0}+\pi^{s}x)\cdot(py_{0}+\pi^{s}y)=\underset{\in pW(R)}{\underbrace{px_{0}%
y_{0}}}+\underset{\in\pi^{s}W_{\mathcal{O}}(R)}{\underbrace{\pi^{s}%
(x_{0}y+py_{0}x)+\pi^{2s}xy}}\text{,}%
\]
showing that $\mathcal{M}(R)$ is an ideal.

(6) As $\pi$ is a uniformizer of $\mathcal{O}$, we have $\mathcal{O}%
=\mathcal{O}_{0}\left\langle 1_{\mathcal{O}},\pi,\ldots,\pi^{e-1}\right\rangle
$ as a free $\mathcal{O}_{0}$-module. Moreover, $p=\pi^{e}u$ for some unit
$u\in\mathcal{O}^{\times}$. By Remark \ref{delicate}, we have%
\[
W_{\mathcal{O}}(R)\cong W(R)\otimes_{\mathcal{O}_{0}}\mathcal{O}\cong
W(R)\otimes_{\mathcal{O}_{0}}\mathcal{O}_{0}\left\langle 1_{\mathcal{O}}%
,\pi,\ldots,\pi^{e-1}\right\rangle
\]
and the embedding%
\begin{align}
\iota\colon W(R)  &  \longrightarrow W_{\mathcal{O}}(R)\label{l_h3}\\
x  &  \longmapsto x\cdot1_{\mathcal{O}}\nonumber
\end{align}
sends $W(R)$ to the $W(R)$-scalar multiples of the generator $1_{\mathcal{O}}$
alone. The reduction modulo $V$ is compatible, i.e., the diagram%
\begin{equation}%
{
\begin{tikzcd}
	{W(R)} && {W_{\mathcal{O}}(R)} \\
	{W(R)/VW(R)} & R & {W_{\mathcal{O}}(R)/VW_{\mathcal{O}}(R)}
	\arrow["\iota", hook, from=1-1, to=1-3]
	\arrow[from=1-1, to=2-1]
	\arrow[from=1-3, to=2-3]
	\arrow[equals, from=2-1, to=2-2]
	\arrow[equals, from=2-3, to=2-2]
\end{tikzcd}
}
\label{l_h3b}%
\end{equation}

commutes. Write $s=qe+l$ with $l\in\{0,1,2,\ldots,e-1\}$ (only in this part of
the proof, $q$ denotes this quotient and not the cardinality of the residue
field). Consider $x\in W(R)$.

\begin{itemize}
\item (Case $l=0$) Then $s=qe$, so%
\[
x\in V^{s}W_{\mathcal{O}}(R)\Leftrightarrow x\in(\pi^{e})^{q}W_{\mathcal{O}%
}(R)\Leftrightarrow x\in p^{q}W_{\mathcal{O}}(R)
\]
since $p=\pi^{e}u$ and $u\in\mathcal{O}^{\times}\subseteq W_{\mathcal{O}%
}(R)^{\times}$. By the description of the embedding in Eq. \ref{l_h3} we have%
\begin{equation}
p^{q}W_{\mathcal{O}}(R)=W(R)\otimes_{\mathcal{O}_{0}}\mathcal{O}%
_{0}\left\langle p^{q}\cdot1_{\mathcal{O}},p^{q}\cdot\pi,\ldots,p^{q}\cdot
\pi^{e-1}\right\rangle \label{l_h4}%
\end{equation}
so that the intersection $p^{q}W_{\mathcal{O}}(R)\cap W(R)$ consists precisely
of those elements in the free $W(R)$-module spanned by the right tensor factor
$p^{q}\cdot1_{\mathcal{O}}$. Hence, for an $x\in W(R)$, the property $x\in
V^{s}W_{\mathcal{O}}(R)$ is equivalent to $x\in p^{q}W(R)$.

\item (Case $l>0$) Then $s=qe+l$, so by mimicking the same argument as before,
we obtain%
\[
x\in V^{s}W_{\mathcal{O}}(R)\Leftrightarrow x\in p^{q}\pi^{l}W_{\mathcal{O}%
}(R)\text{.}%
\]
Since $p$ is a nonzerodivisor in $W_{\mathcal{O}}(R)$ (because $R$ is
perfect), $p$ is cancellable under multiplication. Hence, $x=p^{q}c$ for
$c\in\pi^{l}W_{\mathcal{O}}(R)$ implies that $c\in W_{\mathcal{O}}(R)$ is
uniquely determined. By the case $l=0$, $x\in p^{q}W_{\mathcal{O}}(R)\cap
W(R)=p^{q}W(R)$, so cancellation gives $c\in W(R)$. Since $l>0$, the reduction
of $\iota(c)$ modulo $\pi$ is zero. By commutativity of Diagram \ref{l_h3b},
we get $c\in VW(R)=pW(R)$. Thus,%
\[
x\in V^{s}W_{\mathcal{O}}(R)\Rightarrow x\in p^{q+1}W(R)\text{.}%
\]
The converse direction is clear: If $x\in p^{q+1}W(R)$, we get $x\in(\pi
^{e}u)^{q+1}W_{\mathcal{O}}(R)=\pi^{eq+e}W_{\mathcal{O}}(R)$, but
$eq+e>eq+l=s$ (since $l<e$), so $x\in V^{s}W_{\mathcal{O}}(R)$.
\end{itemize}

Combining both cases, we observe that for $x\in W(R)$, we have $x\in
V^{s}W_{\mathcal{O}}(R)$ if and only if%
\begin{equation}
x\in\left\{
\begin{array}
[c]{ll}%
p^{q}W(R) & \text{if }e\mid s\\
p^{q+1}W(R) & \text{if }e\nmid s
\end{array}
\right.  \label{l_h4b}%
\end{equation}
and this can be summarized as $x\in p^{\left\lceil \frac{s}{e}\right\rceil
}W(R)$, proving our claim.

(7) This also follows from Eq. \ref{l_h4b}. Write $x\in W(R)$ as%
\[
x=px_{0}+v\qquad\text{with }x_{0}\in W(R)\text{ and }v\in V^{s}W_{\mathcal{O}%
}(R)\text{.}%
\]
If $s>0$, it follows from (6) that $v=x-px_{0}\in W(R)$ lies in $pW(R)$. And
conversely, $pW(R)$ is obviously contained in $W(R)\cap\left(  pW(R)+V^{s}%
W_{\mathcal{O}}(R)\right)  $, so%
\[
W(R)\cap\left(  pW(R)+V^{s}W_{\mathcal{O}}(R)\right)  =pW(R)\text{.}%
\]
Only for $s=0$ the intersection is $W(R)$.

(8) This is also just a minimal variation of (6).\ For $s=0$ both sides of the
claimed formula read%
\[
pW(R)\cap V^{0}W_{\mathcal{O}}(R)\qquad\text{resp.}\qquad p^{\max
(1,\left\lceil \frac{0}{e}\right\rceil )}W(R)
\]
and it is clear that both sides evaluate to be $pW(R)$, so they agree. For
$s>0$ we already have $\max(1,\left\lceil \frac{s}{e}\right\rceil
)=\left\lceil \frac{s}{e}\right\rceil $, so we get one inclusion%
\[
pW(R)\cap V^{s}W_{\mathcal{O}}(R)\subseteq W(R)\cap V^{s}W_{\mathcal{O}%
}(R)\underset{\text{(6)}}{=}p^{\left\lceil \frac{s}{e}\right\rceil }W(R)
\]
by having used (6). It remains to show the reverse inclusion. To this end,
observe that%
\[
p^{\left\lceil \frac{s}{e}\right\rceil }W(R)\subseteq p^{\left\lceil \frac
{s}{e}\right\rceil }W_{\mathcal{O}}(R)=\pi^{e\left\lceil \frac{s}%
{e}\right\rceil }W_{\mathcal{O}}(R)=\pi^{t}W_{\mathcal{O}}(R)\text{,}%
\]
where $t:=e\left\lceil \frac{s}{e}\right\rceil $ is the smallest multiple of
$e$ that is $\geq s$. Whatever this is, it is certainly $\geq s$, so $\pi
^{t}W_{\mathcal{O}}(R)\subseteq\pi^{s}W_{\mathcal{O}}(R)$. This finishes
showing both inclusions and hence the equality of both sides in (8).

(9) For $s=0$ we find%
\[
\frac{W_{\mathcal{O}}^{\left\langle s\right\rangle }(R)}{\mathcal{M}(R)}%
=\frac{W_{\mathcal{O}}(R)}{VW_{\mathcal{O}}(R)}\cong R\text{.}%
\]
Suppose $s>0$. Unravelling definitions, the standard isomorphism theorems show
that%
\begin{align*}
\frac{W_{\mathcal{O}}^{\left\langle s\right\rangle }(R)}{\mathcal{M}(R)}  &
=\frac{W(R)+V^{s}W_{\mathcal{O}}(R)}{pW(R)+V^{s}W_{\mathcal{O}}(R)}\cong%
\frac{W(R)}{W(R)\cap\left(  pW(R)+V^{s}W_{\mathcal{O}}(R)\right)  }\\
&  \underset{\text{(7)}}{\cong}\frac{W(R)}{p^{\min(1,\left\lceil \frac{s}%
{e}\right\rceil )}W(R)}=\frac{W(R)}{pW(R)}\cong R
\end{align*}
since $s>0$ so that $\min(1,\left\lceil \frac{s}{e}\right\rceil )=1$.

(10) The inclusion%
\[
W_{\mathcal{O}}^{\left\langle s\right\rangle }(R)\left[  \frac{1}{\pi}\right]
\subseteq W_{\mathcal{O}}(R)\left[  \frac{1}{\pi}\right]
\]
is clear by definition, so it remains to show that every element $x\in
W_{\mathcal{O}}(R)$ lies in $W_{\mathcal{O}}^{\left\langle s\right\rangle
}(R)\left[  \frac{1}{\pi}\right]  $. But this is clear: $\pi^{s}x\in
V^{s}W_{\mathcal{O}}(R)\subseteq W_{\mathcal{O}}^{\left\langle s\right\rangle
}(R)$, so%
\[
x=\frac{1}{\pi^{s}}\cdot(\pi^{s}x)\in W_{\mathcal{O}}^{\left\langle
s\right\rangle }(R)\left[  \frac{1}{\pi}\right]  \text{.}%
\]
Since $p=\pi^{e}u$ with $u\in\mathcal{O}^{\times}$ and $e\geq1$, we definitely
also have $p^{s}x\in V^{s}W_{\mathcal{O}}(R)\subseteq W_{\mathcal{O}%
}^{\left\langle s\right\rangle }(R)$, so the same trick works with powers of
$p$ as well.\newline

(11) Since $R$ is perfect, it is reduced by Lemma \ref{lemma_R_is_reduced}, so
the isomorphism $W_{\mathcal{O}}^{\left\langle s\right\rangle }(R)/\mathcal{M}%
(R)\cong R$ implies that $\mathcal{M}(R)$ is a radical ideal.
\end{proof}

The ring $W_{\mathcal{O}}^{\left\langle s\right\rangle }(R)$ now has two
meaningful filtrations:%
\[
\left\{  p^{t}W_{\mathcal{O}}^{\left\langle s\right\rangle }(R)\right\}
_{t\geq0}\qquad\text{and}\qquad\left\{  V^{t}W_{\mathcal{O}}(R)\right\}
_{t\geq s}\text{.}%
\]

\begin{lemma}
\label{lemma_cofinal_filtrations}Each filtration is co-final in the other. In particular,

\begin{enumerate}
\item $\bigcap_{t\geq1}p^{t}W_{\mathcal{O}}^{\left\langle s\right\rangle
}(R)=0$.

\item $W_{\mathcal{O}}^{\left\langle s\right\rangle }$ is complete with
respect to either filtration.
\end{enumerate}
\end{lemma}

\begin{proof}
We first observe that%
\[
\bigcap_{t\geq1}p^{t}W_{\mathcal{O}}^{\left\langle s\right\rangle
}(R)\subseteq\bigcap_{t\geq1}V^{t}W_{\mathcal{O}}(R)=0\text{.}%
\]
Moreover, we observe that%
\[
V^{s+et}W_{\mathcal{O}}(R)\subseteq\underset{p^{t}W_{\mathcal{O}%
}^{\left\langle s\right\rangle }(R)}{\underbrace{p^{t}W(R)+p^{t}\pi
^{s}W_{\mathcal{O}}(R)}}\subseteq V^{et}W_{\mathcal{O}}(R)
\]
but $p^{t}\pi^{s}W_{\mathcal{O}}(R)=V^{s+et}W_{\mathcal{O}}(R)$ and
$p^{t}W_{\mathcal{O}}(R)=V^{et}W_{\mathcal{O}}(R)$. Then both inclusions are
evident. The completeness with respect to $\left\{  V^{t}W_{\mathcal{O}%
}(R)\right\}  _{t\geq s}$ reduces to the $V$-adic completeness of
$W_{\mathcal{O}}(R)$ in the pullback square of rings in Eq. \ref{l_h1_0}. It
realizes $W_{\mathcal{O}}^{\left\langle s\right\rangle }(R)$ as the kernel
with respect to $V$-adically continuous maps into two complete rings
($W_{\mathcal{O}}(R)$ is complete by Lemma \ref{lemma_w}, the other inverse
system is constant). Kernels are always closed and closed subgroups inside
complete groups are themselves complete.
\end{proof}

The following is the analogue of Lemma \ref{lemma_teichmuller_for_units} for
the rings $W_{\mathcal{O}}^{\left\langle s\right\rangle }(R)$.

\begin{lemma}
\label{lemma_units_WOs}Let $R$ be an arbitrary perfect $\mathbb{F}_{q}%
$-algebra, $s\geq0$, and write $q\colon W_{\mathcal{O}}^{\left\langle
s\right\rangle }(R)\twoheadrightarrow W_{\mathcal{O}}^{\left\langle
s\right\rangle }(R)/\mathcal{M}(R)\cong R$ for the quotient map of Lemma
\ref{lemma_BasicPropsWOs}. For $f\in W_{\mathcal{O}}^{\left\langle
s\right\rangle }(R)$ the following are equivalent:

\begin{enumerate}
\item $f\in W_{\mathcal{O}}^{\left\langle s\right\rangle }(R)^{\times}$,

\item $f\in W_{\mathcal{O}}(R)^{\times}$,

\item $q(f)\in R^{\times}$.
\end{enumerate}

In particular, $W_{\mathcal{O}}^{\left\langle s\right\rangle }(R)^{\times
}=W_{\mathcal{O}}^{\left\langle s\right\rangle }(R)\cap W_{\mathcal{O}%
}(R)^{\times}$. Moreover, for $s>0$,
\[
W_{\mathcal{O}}^{\langle s\rangle}(R)^{\times}=W(R)^{\times}\cdot U_{s}(R).
\]
If $R$ is local with maximal ideal $\mathfrak{m}$, then $W_{\mathcal{O}%
}^{\langle s\rangle}(R)$ is local with maximal ideal $q^{-1}(\mathfrak{m})$.
\end{lemma}

\begin{proof}
This generalizes \cite[Lemma 4.1]{MR4575940} to pinched Witt vectors. The
implications (1) $\Rightarrow$ (2) $\Rightarrow$ (3) are immediate. For the
converse, the case $s=0$ follows from Lemma~\ref{lemma_teichmuller_for_units}.
Suppose $s>0$ and write
\[
f=w+\pi^{s}b,\qquad w\in W(R),\quad b\in W_{\mathcal{O}}(R).
\]
If $q(f)$ is a unit, then $w\in W(R)^{\times}$. Hence
\[
f=w(1+\pi^{s}w^{-1}b),
\]
and the second factor and its inverse belong to $U_{s}(R)$. This proves both
the equivalence and the factorization. If $R$ is local, the nonunits are
precisely the elements of $q^{-1}(\mathfrak{m})$, proving the final assertion.
\end{proof}

Next, we develop a version of Lemma \ref{lemma_WOZariskiStalks} for the rings
$W_{\mathcal{O}}^{\left\langle s\right\rangle }(R)$.

\begin{lemma}
\label{lemma_WOsZariskiStalks}Suppose $R$ is a perfect $\mathbb{F}_{q}%
$-algebra and $X:=\operatorname*{Spec}R$. Let $x\in X$ be any point.

\begin{enumerate}
\item Suppose $n\geq s$. Then the Zariski stalk satisfies%
\[
\left(  W_{\mathcal{O}}^{\left\langle s\right\rangle }/V^{n}W_{\mathcal{O}%
}\right)  _{x}=\underset{x\ni U}{\underrightarrow{\operatorname*{colim}}%
}\left(  W_{\mathcal{O}}^{\left\langle s\right\rangle }(\mathcal{O}%
_{X}(U))/V^{n}W_{\mathcal{O}}(\mathcal{O}_{X}(U))\right)  =W_{\mathcal{O}%
}^{\left\langle s\right\rangle }(\mathcal{O}_{X,x})/V^{n}W_{\mathcal{O}%
}(\mathcal{O}_{X,x})\text{.}%
\]

\item The Zariski stalk%
\[
\left(  W_{\mathcal{O}}^{\left\langle s\right\rangle }\right)  _{x}%
=\underset{x\ni U}{\underrightarrow{\operatorname*{colim}}}W_{\mathcal{O}%
}^{\left\langle s\right\rangle }(\mathcal{O}_{X}(U))
\]
is a local ring. There is a canonical ring homomorphism\footnote{which we
cannot expect to be anywhere near an isomorphism}%
\begin{equation}
i_{x}\colon\left(  W_{\mathcal{O}}^{\left\langle s\right\rangle }\right)
_{x}\longrightarrow W_{\mathcal{O}}^{\left\langle s\right\rangle }%
(\mathcal{O}_{X,x})\text{,} \label{l_h40s}%
\end{equation}
induced by the maps $W_{\mathcal{O}}^{\left\langle s\right\rangle
}(\mathcal{O}_{X}(U))\rightarrow W_{\mathcal{O}}^{\left\langle s\right\rangle
}(\mathcal{O}_{X,x})$ for $U\ni x$.

\item The $p$-adic completion of the morphism $i_{x}$ becomes an isomorphism:%
\[
\widehat{i_{x}}\colon\underset{n}{\underleftarrow{\lim}}\left(  W_{\mathcal{O}%
}^{\left\langle s\right\rangle }\right)  _{x}/\left(  p^{n}W_{\mathcal{O}%
}^{\left\langle s\right\rangle }\right)  _{x}\longrightarrow W_{\mathcal{O}%
}^{\left\langle s\right\rangle }(\mathcal{O}_{X,x})
\]
and the right side is already $V$-adically complete.
\end{enumerate}
\end{lemma}

\begin{proof}
(1)\ We find%
\begin{align*}
\left(  W_{\mathcal{O}}^{\left\langle s\right\rangle }/V^{n}W_{\mathcal{O}%
}\right)  _{x}  &  =\underset{x\ni U}{\underrightarrow{\operatorname*{colim}}%
}\left(  \frac{W(R)+\pi^{s}W_{\mathcal{O}}(R)}{\pi^{n}W_{\mathcal{O}}%
(R)}\right)  =\left(  \frac{W(\mathcal{O}_{X,x})+\pi^{s}W_{\mathcal{O}%
}(\mathcal{O}_{X,x})}{\pi^{n}W_{\mathcal{O}}(\mathcal{O}_{X,x})}\right) \\
&  =W_{\mathcal{O}}^{\left\langle s\right\rangle }(\mathcal{O}_{X,x}%
)/V^{n}W_{\mathcal{O}}(\mathcal{O}_{X,x})
\end{align*}
where $R$ in the colimit denotes $\mathcal{O}_{X}(U)$. Indeed, writing
$B=W_{\mathcal{O}}(R)$, the quotient $(W(R)+\pi^{s}B)/\pi^{n}B$ is the image
of the natural map
\[
W(R)/p^{n}W(R)\oplus B/\pi^{n-s}B\longrightarrow B/\pi^{n}B,\qquad
(a,b)\longmapsto a+\pi^{s}b.
\]
All three terms commute with filtering colimits by the finite-length Witt
vector calculation in the proof of Lemma~\ref{lemma_WOZariskiStalks}. Since
filtering colimits of abelian groups preserve images, the assertion follows.

(2) We adapt the proof of Lemma \ref{lemma_WOZariskiStalks} here. The
surjection%
\[
q\colon W_{\mathcal{O}}^{\left\langle s\right\rangle }(R)\twoheadrightarrow
W_{\mathcal{O}}^{\left\langle s\right\rangle }(R)/\mathcal{M}(R)\cong R
\]
(this time supplied by Lemma \ref{lemma_BasicPropsWOs}) is natural in the
perfect $\mathbb{F}_{q}$-algebra $R$, so we obtain a morphism of presheaves
which induces a morphism of Zariski stalks%
\[
\left(  W_{\mathcal{O}}^{\left\langle s\right\rangle }\right)  _{x}%
\twoheadrightarrow\mathcal{O}_{X,x}\text{.}%
\]
Since $q$ is an epimorphism of presheaves, so is the map on stalks. Since
$\mathcal{O}_{X,x}$ is a local ring and the ring map surjective, the pre-image
$I:=q^{-1}(\mathfrak{m}_{x})$ is a maximal ideal in $\left(  W_{\mathcal{O}%
}^{\left\langle s\right\rangle }\right)  _{x}$. Choosing some $f\notin I$,
$q(f)$ must be a unit, so the germ $f$ extends to a local section on some open
neighbourhood $U\ni x$ such that $q(f)$ is still a unit. By Lemma
\ref{lemma_units_WOs}, applied to the perfect ring $\mathcal{O}(U)$, the
section $f$ is a unit of $W_{\mathcal{O}}^{\left\langle s\right\rangle
}(\mathcal{O}(U))$. Restricting to the stalk, the germ of $f$ is invertible in
$\left(  W_{\mathcal{O}}^{\left\langle s\right\rangle }\right)  _{x}$.
Summarizing, all elements outside the maximal ideal $I$ are units, so the
stalk is a local ring.

(3) As in the proof of Lemma \ref{lemma_WOZariskiStalks}, we compute%
\begin{align*}
\underset{n}{\underleftarrow{\lim}}\left.  \left(  W_{\mathcal{O}%
}^{\left\langle s\right\rangle }\right)  _{x}\right/  \left(  p^{n}%
W_{\mathcal{O}}^{\left\langle s\right\rangle }\right)  _{x}  &  \cong%
\underset{n}{\underleftarrow{\lim}}\left.  \left(  W_{\mathcal{O}%
}^{\left\langle s\right\rangle }\right)  _{x}\right/  \left(  V^{n}%
W_{\mathcal{O}}\right)  _{x}\\
&  \cong\underset{n}{\underleftarrow{\lim}}\,W_{\mathcal{O}}^{\left\langle
s\right\rangle }(\mathcal{O}_{X,x})/V^{n}W_{\mathcal{O}}(\mathcal{O}%
_{X,x})\qquad\text{by (1)}\\
&  \cong W_{\mathcal{O}}^{\left\langle s\right\rangle }(\mathcal{O}%
_{X,x})\text{.}%
\end{align*}
Here the first isomorphism holds because the two filtrations are co-final in
one another over every open $U$ (Lemma \ref{lemma_cofinal_filtrations}) and
this interleaving is preserved by the filtering colimit defining the stalk.
The second uses that filtering colimits are exact so that $\left(
W_{\mathcal{O}}^{\left\langle s\right\rangle }\right)  _{x}/\left(
V^{n}W_{\mathcal{O}}\right)  _{x}$ is the stalk of the quotient presheaf, as
computed in (1). The last isomorphism is the completeness statement of Lemma
\ref{lemma_cofinal_filtrations}, applied to the perfect ring $\mathcal{O}%
_{X,x}$. For the same reason the right side is $V$-adically complete.
\end{proof}

\section{Picard Stacks\label{sect_PicardStacks}}

\subsection{Section Overview}

We now set up a formalism of Picard stacks, i.e., sheaves with values in
Picard groupoids. As is common with monoidal categories, one can fill pages
over pages with diagrams and structures all of which appear banal, until
suddenly something frightening happens. We will only run into scares that are
well-known and classical for specialists, but perhaps still startling to
passers-by. The key unsettling effect is seen in the form of Theorem
\ref{thm_Cancel_XXinv_incompat_with_symmetry_constraint} below, telling us
that $XX^{-1}$ and $X^{-1}X$ can happen to cancel incompatibly. This already
happens for the classical stack of \textit{graded\footnote{In this text,
\textit{graded lines} always refer to a $\mathbb{Z}$-grading. However, for the
similarly popular convention of \textit{super-lines} with a mere
$\mathbb{Z}/2$-grading (as in \cite[\S 2.1]{MR1988970}, \cite{MR3177367}), the
sign effects are exactly the same as $\pm1$ only depends on the parity of the
grading.}} Picard lines $\mathcal{P}ic^{\mathbb{Z}}$: If $\mathcal{L}$ is a
line bundle (graded degree\footnote{This has nothing to do with the degree of
a line bundle on a curve. The degree of a genuine (non-virtual) line is
defined to be $+1$ by convention and then extended so as to be additive under
tensoring.} $1$ and rank $1$), its dual $\mathcal{L}^{\vee}$ still has rank
$1$, but sits in graded degree $-1$, and so by the Koszul sign rule, the
evaluation diagram
\[%
{
\begin{tikzcd}
	{\mathcal{L}\otimes\mathcal{L}^{\vee}} &&&& \\
	&& {\mathcal{O}_{X}} && {\otimes=\text{graded (Koszul sign) tensor}} \\
	{\mathcal{L}^{\vee}\otimes\mathcal{L}}
	\arrow["{x\otimes x^{\vee}\mapsto x^{\vee}(x)}", from=1-1, to=2-3]
	\arrow["{s_{\mathcal{L},\mathcal{L}^{\vee}}}"', from=1-1, to=3-1]
	\arrow["{-1}", shift left=3, draw=none, from=1-1, to=3-1]
	\arrow["{x^{\vee}  \otimes x \mapsto x^{\vee}(x)}"', from=3-1, to=2-3]
\end{tikzcd}
}%
\]
does \textit{not} commute. The arrows differ by a sign. In ungraded lines
$\mathcal{P}ic\simeq\operatorname*{B}\mathbb{G}_{m}$, the analogous diagram
would indeed commute. This issue is also visible in Bhatt--Scholze
\cite[\S 5]{MR3674218} and is the underlying reason why $(\mathcal{P}%
ic^{\mathbb{Z}},\otimes)\rightarrow(\mathcal{P}ic,\otimes)$ exists as a
monoidal functor, but \textit{not} as a symmetric monoidal functor. Our
construction of the Hilbert Picard stack also exhibits a non-trivial symmetry
constraint, but a priori we get an even richer grading than just by degree.
Or, summarized for specialist readers, the homotopy sheaf $\underline{\pi}%
_{0}$ of our Picard stack is richer than just $\mathbb{Z}$.

\subsection{Invertible Objects in Monoidal
Categories\label{sect_InvertibleObjectsInMonoidalCategories}}

Suppose $\mathsf{P}$ is a category. A \emph{unital monoidal structure}
$(\mathsf{P},\otimes)$ is (A) a functor%
\[
\otimes\colon\mathsf{P}\times\mathsf{P}\longrightarrow\mathsf{P}\text{,}%
\]
along with (B) an\emph{ associativity constraint}, i.e., a fixed collection of
isomorphisms\emph{ }%
\[
a_{X,Y,Z}\colon X\otimes(Y\otimes Z)\overset{\sim}{\longrightarrow}(X\otimes
Y)\otimes Z\text{,}%
\]
natural in $X,Y,Z$ and such that for all objects $X,Y,Z,T\in\mathsf{P}$ the
\emph{pentagon diagram}%
\[%
\xymatrix{
& (X \otimes Y) \otimes(Z \otimes T) \ar[dr]^{a_{X\otimes Y,Z,T}} \\
X \otimes(Y \otimes(Z \otimes T)) \ar[d]_{1 \otimes a_{Y,Z,T}} \ar
[ur]^{a_{X,Y,Z\otimes T}} & & ((X \otimes Y) \otimes Z) \otimes T \\
X \otimes((Y \otimes Z) \otimes T) \ar[rr]_{a_{X,Y\otimes Z,T}} & & (X \otimes
(Y \otimes Z)) \otimes T \ar[u]_{a_{X,Y,Z} \otimes1}
}%
\]
commutes. Moreover, (C), there is a fixed object $1_{\mathsf{P}}$ in
$\mathsf{P}$ such that $1_{\mathsf{P}}\otimes1_{\mathsf{P}}=1_{\mathsf{P}}$
and we are given isomorphisms%
\begin{equation}
g_{X}\colon X\overset{\sim}{\longrightarrow}1_{\mathsf{P}}\otimes
X\qquad\text{and}\qquad d_{X}\colon X\overset{\sim}{\longrightarrow}%
X\otimes1_{\mathsf{P}}\text{,} \label{lwup5d}%
\end{equation}
natural in $X$, such that $g_{1_{\mathsf{P}}}=\operatorname*{id}%
_{1_{\mathsf{P}}}=d_{1_{\mathsf{P}}}$, and%
\[%
\xymatrix{
{1_{\mathsf{P}}} \otimes(X \otimes Y) \ar[rr]^{a_{1,X,Y}} & & ({1_{\mathsf{P}%
}} \otimes X) \otimes Y \\
& X \otimes Y \ar[ul]^{g_{X\otimes Y} } \ar[ur]_{g_X \otimes1}
}%
\]
as well as%
\[%
\xymatrix{
X \otimes({1_{\mathsf{P}}} \otimes Y) \ar[rr]^{a_{X,1,Y}} & & (X \otimes
{1_{\mathsf{P}}}) \otimes Y \\
& X \otimes Y \ar[ul]^{1 \otimes g_Y } \ar[ur]_{d_X \otimes1}
}%
\]
as well as%
\[%
\xymatrix{
X \otimes(Y \otimes{1_{\mathsf{P}}}) \ar[rr]^{a_{X,Y,1}} & & (X \otimes
Y) \otimes{1_{\mathsf{P}}} \\
& X \otimes Y \ar[ul]^{1 \otimes d_Y } \ar[ur]_{d_{X\otimes Y}}
}%
\]
must commute for all objects $X,Y\in\mathsf{P}$. We call the pair
$(\mathsf{P},\otimes)$ a \emph{unital monoidal category}. Call $(\mathsf{P}%
,\otimes)$ \emph{unit-strict} if $1_{\mathsf{P}}\otimes X=X$ and
$X\otimes1_{\mathsf{P}}=X$ hold for each object $X$ and the isomorphisms of
Eq. \ref{lwup5d} are the identity. For us, a monoidal functor $F\colon
(\mathsf{P}^{\prime},\otimes^{\prime})\rightarrow(\mathsf{P},\otimes)$ comes
with \textit{isomorphisms}%
\begin{equation}
\kappa_{X,Y}\colon F(X\otimes^{\prime}Y)\overset{\sim}{\longrightarrow
}F(X)\otimes F(Y)\text{,} \label{l_kappa_of_monoidal_functor}%
\end{equation}
natural in $X$ and $Y$, that satisfy the axioms as in \cite[Definition
2.4.1]{MR3242743} or \cite[\S 1]{MR1250465} (\textit{loc. cit.} orient these
arrows oppositely. As they are isomorphisms, this is immaterial). We shall
still often write \textit{strong monoidal} because some literature uses the
term \textquotedblleft monoidal functor\textquotedblright\ for lax monoidal
functors (e.g., Mac Lane or M. Kelly).

\begin{remark}
\label{rmk_UnitStrict}Some authors use a slightly more flexible definition
where $1_{\mathsf{P}}\otimes1_{\mathsf{P}}$ only needs to be isomorphic to
$1_{\mathsf{P}}$ such that $g_{1_{\mathsf{P}}}=d_{1_{\mathsf{P}}}$, for
example \cite[\S 3, Def. 9]{sinh}, \cite[\S 1.3]{MR338002}. It is always
possible, through a (strong) monoidal equivalence, to replace any such
$(\mathsf{P},\otimes)$ by one satisfying our definitions. Similarly (and
simultaneously), unit-strictness can always be achieved. Both constructions
are baby cases of Mac Lane strictification.
\end{remark}

\begin{definition}
Given $(\mathsf{P},\otimes)$, the \emph{reverse unital monoidal category} is
$(\mathsf{P},\otimes^{\operatorname*{op}})$, i.e., the underlying category
remains unchanged, but we define%
\[
X\otimes^{\operatorname*{op}}Y:=Y\otimes X
\]
with the associativity constraint%
\[
a_{X,Y,Z}^{\operatorname*{op}}\colon X\otimes^{\operatorname*{op}}%
(Y\otimes^{\operatorname*{op}}Z)\overset{\sim}{\longrightarrow}(X\otimes
^{\operatorname*{op}}Y)\otimes^{\operatorname*{op}}Z
\]
given by%
\[
a_{X,Y,Z}^{\operatorname*{op}}:=a_{Z,Y,X}^{-1}\text{.}%
\]
Take $1_{\mathsf{P}}$ as before, and $g_{X}^{\operatorname*{op}}:=d_{X}$,
$d_{X}^{\operatorname*{op}}:=g_{X}$.
\end{definition}

See \cite[Def. 2.1.5, Rmk. 2.1.6]{MR3242743}. Also note the warning
\textit{loc. cit.} that one can also equip the opposite category
$\mathsf{P}^{\operatorname*{op}}$ (i.e., where formally all arrows are
reversed) with the monoidal structure without reversing the order of the
tensor factors, and without swapping $g_{X}$ and $d_{X}$. This gives yet
another construction, which is often similarly named, but plays no role in the
present text.

\begin{example}
\label{ex1}Note that doubly reversing a unital monoidal category yields the
original category, on the nose, i.e., $(\mathsf{P},\otimes^{\operatorname*{op}%
,\operatorname*{op}})=(\mathsf{P},\otimes)$.
\end{example}

A \emph{right inverse} to $X\in\mathsf{P}$ is a pair $(A,p_{X})$ of an object
$A\in\mathsf{P}$ along with an isomorphism%
\[
p_{X}\colon X\otimes A\overset{\sim}{\longrightarrow}1_{\mathsf{P}}\text{,}%
\]
and correspondingly a \emph{left inverse} is a pair $(B,t_{X})$ of an object
$B\in\mathsf{P}$ along with an isomorphism%
\[
t_{X}\colon B\otimes X\overset{\sim}{\longrightarrow}1_{\mathsf{P}}\text{.}%
\]
We will soon want to denote either concept of inverse merely by
\textquotedblleft$X^{-1}$\textquotedblright. However, then one can run into
expressions where inverses can be cancelled in different orders. We want to
ensure utmost compatibility between such cancellation processes.

\begin{definition}
\label{def_AU_Inverse}A \emph{(two-sided)} \emph{inverse} to $X\in\mathsf{P}$
is a triple $(X^{-1},t_{X},p_{X})$ rendering $X^{-1}$ simultaneously a left
and right inverse and such that

\begin{enumerate}
\item the pentagon%
\[%
\xymatrix{
{X^{-1}} \otimes(X \otimes{X^{-1}}) \ar[rr]^{a_{{X^{-1}},X,{X^{-1}}}}
\ar[d]_{1 \otimes p_X} & & ({X^{-1}} \otimes X) \otimes{X^{-1}} \ar
[d]^{t_X \otimes1} \\
{X^{-1}} \otimes{1_{\mathsf{P}}} & & {1_{\mathsf{P}}} \otimes{X^{-1}} \\
& {X^{-1}} \ar[ul]^{d_{{X^{-1}}} } \ar[ur]_{g_{{X^{-1}}}}
}%
\]

\item and the pentagon%
\[%
\xymatrix{
X \otimes({X^{-1}} \otimes X) \ar[rr]^{a_{X,{X^{-1}},X}} \ar[d]_{1 \otimes
t_X} & & (X \otimes{X^{-1}}) \otimes X \ar[d]^{p_X \otimes1} \\
X \otimes{1_{\mathsf{P}}} & & {1_{\mathsf{P}}} \otimes X \\
& X \ar[ul]^{d_{{X}} } \ar[ur]_{g_{{X}}}
}%
\]
commute.
\end{enumerate}

We call $X$ \emph{invertible} if some two-sided inverse to $X$ exists.
\end{definition}

\begin{definition}
Let $(\mathsf{P},\otimes)$ be a unital monoidal groupoid.

\begin{enumerate}
\item Let $\pi_{0}(\mathsf{P},\otimes)$ be the set of isomorphism classes of
objects in $\mathsf{P}$, i.e., $[X]\sim\lbrack Y]$ if there exists some
isomorphism $X\overset{\sim}{\rightarrow}Y$. This set becomes a monoid with
neutral element $[1_{\mathsf{P}}]$ by defining $[X]\cdot\lbrack Y]:=[X\otimes
_{\mathsf{P}}Y]$.

\item Let $\pi_{1}(\mathsf{P},\otimes):=\operatorname*{Aut}_{\mathsf{P}%
}(1_{\mathsf{P}})$.
\end{enumerate}
\end{definition}

The associativity constraint yields the associativity of the composition in
$\pi_{0}(\mathsf{P},\otimes)$. If all objects in $(\mathsf{P},\otimes)$ are
invertible, $\pi_{0}(\mathsf{P},\otimes)$ is a group. The inverse of $[X]$ is
given by any two-sided inverse $[X^{-1}]$, and by Prop. \ref{prop_sinh} (2)
the isomorphism class does not depend on the choice of the two-sided inverse.
Clearly, $\pi_{1}(\mathsf{P},\otimes)$ is always a group, the identity on
$1_{\mathsf{P}}$ being the neutral element. If $(\mathsf{P},\otimes)$ is
additionally braided monoidal, $\pi_{0}(\mathsf{P},\otimes)$ is an abelian
group. The group $\pi_{1}(\mathsf{P},\otimes)$ is always abelian (by an
Eckmann--Hilton argument).

\begin{proposition}
[S\'{\i}nh]\label{prop_sinh}Let $(\mathsf{P},\otimes)$ be a unital monoidal
category and $X\in\mathsf{P}$ any object.

\begin{enumerate}
\item (\cite[\S 5, Prop. 31]{sinh}) In Definition \ref{def_AU_Inverse},
Condition (1) holds if and only if Condition (2) holds.

\item (\cite[\S 5, Prop. 32]{sinh}) If $(X^{-1},t_{X},p_{X})$ and $(X^{\prime
},t_{X}^{\prime},p_{X}^{\prime})$ are two-sided inverses for $X$, then there
exists a unique isomorphism $k\colon X^{-1}\overset{\sim}{\longrightarrow
}X^{\prime}$ such that both%
\[%
\xymatrix{
X \otimes X^{-1} \ar[rr]^{1 \otimes k} \ar[dr]_{p_X} & & X \otimes X^{\prime}
\ar[dl]^{p^{\prime}_X} \\
& 1_{\mathsf{P} }
}%
\]
and%
\[%
\xymatrix{
X^{-1} \otimes X \ar[rr]^{k \otimes1} \ar[dr]_{t_X} & & X^{\prime} \otimes
X \ar[dl]^{t^{\prime}_X} \\
& 1_{\mathsf{P} }
}%
\]
commute. If the two-sided inverses are given in reverse order, the same
construction yields $k^{-1}$. Thus, there is a method to pick a unique
isomorphism between any two-sided inverses of $X$, such that reversal of their
order yields precisely the inverse morphism.

\item (\cite[\S 5, Prop. 30]{sinh}) The object $X$ is invertible if and only
if the functors%
\[
X\otimes-\colon\mathsf{P}\longrightarrow\mathsf{P}\qquad\text{and}%
\qquad-\otimes X\colon\mathsf{P}\longrightarrow\mathsf{P}%
\]
are both equivalences of categories.
\end{enumerate}
\end{proposition}

Even though the previous proposition shows that inverses are unique up to a
unique isomorphism, one might wish to rigidify this structure a little more
and choose well-defined inverses:

\begin{definition}
\label{def_AUInverseStructure}An\emph{ AU inverse structure} for
$(\mathsf{P},\otimes)$ is a unital (strong) monoidal functor%
\[
(-)^{-1}\colon(\mathsf{P},\otimes)\longrightarrow(\mathsf{P},\otimes
^{\operatorname*{op}})\text{,}%
\]
sending $1_{\mathsf{P}}$ to $1_{\mathsf{P}}$, along with natural isomorphisms
of functors%
\begin{align*}
&  (-)^{-1}\otimes\operatorname*{id}\nolimits_{(\mathsf{P},\otimes
)}\overset{t}{\longrightarrow}1_{\mathsf{P}}\text{,}\\
&  \operatorname*{id}\nolimits_{(\mathsf{P},\otimes)}\otimes(-)^{-1}%
\overset{p}{\longrightarrow}1_{\mathsf{P}}\text{,}%
\end{align*}
where the right side is understood as a constant functor, such that

\begin{enumerate}
\item each $(X^{-1},t_{X},p_{X})$ is a two-sided inverse in the sense of
Definition \ref{def_AU_Inverse},

\item the monoidal functor respects $t$ and $p$, i.e., the diagrams%
\[%
{
\begin{tikzcd}
	{(X\otimes Y)^{-1} \otimes(X \otimes Y)} && {(Y^{-1} \otimes X^{-1}%
) \otimes(X \otimes Y)} \\
	{1_{\mathsf{P} }} && {Y^{-1} \otimes Y,}
	\arrow["{\kappa_{X,Y} \otimes1}", from=1-1, to=1-3]
	\arrow["{t_{X\otimes Y }}"', from=1-1, to=2-1]
	\arrow["{1 \otimes t_X \otimes1}", from=1-3, to=2-3]
	\arrow["{t_Y}", from=2-3, to=2-1]
\end{tikzcd}
}%
\]%
\[%
{
\begin{tikzcd}
	{ (X \otimes Y) \otimes(X\otimes Y)^{-1} } && {(X \otimes Y)  \otimes(Y^{-1}
\otimes X^{-1})} \\
	{1_{\mathsf{P} }} && {X \otimes X^{-1}}
	\arrow["{ 1 \otimes\kappa_{X,Y} }", from=1-1, to=1-3]
	\arrow["{p_{X\otimes Y }}"', from=1-1, to=2-1]
	\arrow["{1 \otimes p_Y \otimes1}", from=1-3, to=2-3]
	\arrow["{p_X}", from=2-3, to=2-1]
\end{tikzcd}
}%
\]
commute, where $\kappa_{X,Y}\colon(X\otimes Y)^{-1}\overset{\sim
}{\longrightarrow}Y^{-1}\otimes X^{-1}$ is the natural isomorphism of Eq.
\ref{l_kappa_of_monoidal_functor} belonging to the monoidal structure of the
functor (recall that the target carries $\otimes^{\operatorname*{op}}$, so
that $X^{-1}\otimes^{\operatorname*{op}}Y^{-1}=Y^{-1}\otimes X^{-1}$),

\item $(1_{\mathsf{P}}^{-1},t_{1_{\mathsf{P}}},p_{1_{\mathsf{P}}%
})=(1_{\mathsf{P}},\operatorname*{id},\operatorname*{id})$.
\end{enumerate}

Specifically, for any $f\colon X\rightarrow Y$, the diagrams%
\begin{equation}%
\xymatrix{
X^{-1} \otimes X \ar[dr]^{t_X} \ar[dd]_{f^{-1} \otimes f } &  \\
& 1_{\mathsf{P} } \\
Y^{-1} \otimes Y \ar[ur]_{t_Y} &
}%
\qquad\qquad\qquad%
\xymatrix{
X \otimes X^{-1} \ar[dr]^{p_X} \ar[dd]_{f \otimes f^{-1} } &  \\
& 1_{\mathsf{P} } \\
Y \otimes Y^{-1} \ar[ur]_{p_Y} &
}
\label{lwup1}%
\end{equation}
both commute.
\end{definition}

\begin{remark}
For readers of S\'{\i}nh, this is the principal concept of inversion. However,
for readers of Saavedra Rivano, this agrees with the concept of
\textsl{AU\ inverses}, which only gets introduced after a different concept of
inversion (\cite[\S 2.5.5.2]{MR338002}). Both Saavedra Rivano in
\cite[\S 2.5.4.3f]{MR338002} and Knudsen's inverse structures
(\cite[Definition A.16]{MR1914072}) focus their presentation on an inversion
operation such that%
\[
(X\otimes Y)^{-1}\overset{\sim}{\longrightarrow}X^{-1}\otimes Y^{-1}%
\qquad\qquad(-)^{-1}\colon(\mathsf{P},\otimes)\longrightarrow(\mathsf{P}%
,\otimes)
\]
which exists in symmetric monoidal categories, but is evidently quite
different from an AU\ inverse structure. Their inversion preserves the order
of tensor factors, the AU\ inversion reverses them.
\end{remark}

The above definition is motivated by a natural construction of inverses for
tensor products:

\begin{proposition}
[{S\'{\i}nh \cite[\S 5, Prop. 31]{sinh}}]\label{prop_AU_inversion}Let
$(\mathsf{P},\otimes)$ be a unital monoidal category. Suppose $X,Y\in
\mathsf{P}$ are objects and we are given two-sided inverses $(X^{-1}%
,t_{X},p_{X})$ resp. $(Y^{-1},t_{Y},p_{Y})$ for them.

\begin{enumerate}
\item Then $(X,p_{X},t_{X})$ and $(Y,p_{Y},t_{Y})$ are two-sided inverses for
$X^{-1}$ resp. $Y^{-1}$.

\item There exist unique choices for arrows $t$, $p$ such that the diagrams%
\begin{equation}%
\xymatrix{
(({Y^{-1}} \otimes{X^{-1}}) \otimes X) \otimes Y & \ar[l]_-{a \otimes1}
({Y^{-1}} \otimes({X^{-1}} \otimes X)) \otimes Y \ar[r]^-{(1\otimes
t_X) \otimes1} & ({Y^{-1}} \otimes{1_{\mathsf{P}}}) \otimes Y \\
({Y^{-1}} \otimes{X^{-1}}) \ar[u]_{a} \otimes(X \otimes Y) \ar[r]_-{t}
& {1_{\mathsf{P}}} & {Y^{-1}} \otimes{Y} \ar[u]_{d_{Y^{-1}} \otimes1}
\ar[l]^-{t_Y}
}
\label{lwup4b}%
\end{equation}
and%
\[%
\xymatrix{
((X \otimes Y) \otimes{Y^{-1}}) \otimes{X^{-1}} & \ar[l]_{a \otimes1}
(X \otimes(Y \otimes{Y^{-1}})) \otimes{X^{-1}} \ar[r]^{(1\otimes
p_Y) \otimes1} & (X \otimes{1_{\mathsf{P}}}) \otimes{X^{-1}} \\
(X \otimes Y) \otimes({Y^{-1}} \otimes{X^{-1}}) \ar[u]_{a} \ar[r]_-{p}
& {1_{\mathsf{P}}} & X \otimes X^{-1} \ar[u]_{d_X \otimes1} \ar[l]^-{p_X}
}%
\]
commute, where $a$ is our short-hand for the associativity constraints in
question. Renaming them $t_{X\otimes Y}:=t$ and $p_{X\otimes Y}:=p$, they
render $(Y^{-1}\otimes X^{-1},t_{X\otimes Y},p_{X\otimes Y})$ a two-sided
inverse for $X\otimes Y$. In particular, the pentagon diagrams in Definition
\ref{def_AU_Inverse} hold for this choice.
\end{enumerate}
\end{proposition}

\begin{theorem}
[S\'{\i}nh]\label{thm_AUInverseStructuresExist}Suppose $(\mathsf{P},\otimes)$
is a unital monoidal groupoid in which all objects are invertible. Then an
AU\ inverse structure exists.
\end{theorem}

\begin{proof}
For any object $X\in\mathsf{P}\setminus\{1_{\mathsf{P}}\}$ we choose some
two-sided inverse once and for all and call it $(X^{-1},t_{X},p_{X})$. These
exist, as we assume that all objects are invertible. For $1_{\mathsf{P}}$ we
note that $(1_{\mathsf{P}},\operatorname*{id},\operatorname*{id})$ is a
two-sided inverse. This defines the functor%
\[
(-)^{-1}\colon(\mathsf{P},\otimes)\longrightarrow(\mathsf{P},\otimes
^{\operatorname*{op}})
\]
on objects. To define it on morphisms, use S\'{\i}nh \cite[\S 5, Prop.
35]{sinh} and the fact that every morphism in $\mathsf{P}$ is an isomorphism.
The diagrams \cite[p. 59, (38) and (39)]{sinh} correspond to the two diagrams
in Eq. \ref{lwup1}. To render $(-)^{-1}$ a monoidal functor, we need to
exhibit the functorial isomorphisms of Eq. \ref{l_kappa_of_monoidal_functor},%
\begin{equation}%
{
\begin{tikzcd}
	{Y^{-1} \otimes X^{-1}} & {(X \otimes Y)^{-1}} \\
	{Y^{\prime-1} \otimes X^{\prime-1}} & {(X^{\prime} \otimes Y^{\prime})^{-1}}.
	\arrow["{\kappa_{X,Y}}"', from=1-2, to=1-1]
	\arrow[from=1-1, to=2-1]
	\arrow[from=1-2, to=2-2]
	\arrow["{\kappa_{X',Y'}}", from=2-2, to=2-1]
\end{tikzcd}
}
\label{lwup0b}%
\end{equation}
We define each horizontal arrow as the canonical arrow, defined by the
uniqueness of two-sided inverses up to unique isomorphism, Prop.
\ref{prop_sinh} (2), between our choice for $(X\otimes Y)^{-1}$ [resp.
$(X^{\prime}\otimes Y^{\prime})^{-1}$], as chosen at the beginning of this
proof, and the explicit two-sided inverse given by Prop.
\ref{prop_AU_inversion} for $Y^{-1}\otimes X^{-1}$ [resp. $Y^{\prime-1}\otimes
X^{\prime-1}$], depending on our choices of two-sided inverses for $X$ and $Y$
individually. The commutativity of Diagram \ref{lwup0b} follows from the
naturality of Prop. \ref{prop_AU_inversion} in both $X$ and $Y$. Both
composites in the associativity diagram preserve the evaluation obtained by
successively cancelling $X^{-1}\otimes X$, $Y^{-1}\otimes Y$ and
$Z^{-1}\otimes Z$. Thus, they agree by the uniqueness in Prop. \ref{prop_sinh}
(2). The unit diagrams follow in the same fashion from our choice
$(1_{\mathsf{P}},\operatorname*{id},\operatorname*{id})$.
\end{proof}

\begin{example}
\label{ex_reverse_AU_inverse_structure}An AU inverse structure for
$(\mathsf{P},\otimes)$ induces an AU inverse structure for $(\mathsf{P}%
,\otimes^{\operatorname*{op}})$ by swapping the functors $t_{(-)},p_{(-)}$. If
we apply this remark to the AU\ inverse structure on $(\mathsf{P}%
,\otimes^{\operatorname*{op}})$, we recover the original AU\ inverse structure
on $(\mathsf{P},\otimes^{\operatorname*{op}\operatorname*{op}})=(\mathsf{P}%
,\otimes)$ on the nose, not just up to equivalence, Example \ref{ex1}.
\end{example}

\subsubsection{Double Inversion}

There is a natural equivalence of functors between the identity and double
inversion,%
\[
\left(  (-)^{-1}\right)  ^{-1}\colon(\mathsf{P},\otimes)\longrightarrow
(\mathsf{P},\otimes^{\operatorname*{op}})\longrightarrow(\mathsf{P}%
,\otimes)\text{,}%
\]
where the second arrow is the AU inverse structure of Example
\ref{ex_reverse_AU_inverse_structure} (with target identified via Example
\ref{ex1}), and the natural isomorphism is the unique isomorphism of Prop.
\ref{prop_sinh} (2) between the two-sided inverses $((X^{-1})^{-1},t_{X^{-1}%
},p_{X^{-1}})$ and $(X,p_{X},t_{X})$ of $X^{-1}$, the latter by Prop.
\ref{prop_AU_inversion} (1).

In general, double inversion has no reason to be strictly an identity on objects.

\begin{definition}
\label{def_StrictlyReflexive_AU_inverse_structure}We call an AU inverse
structure \emph{strictly reflexive} if this natural isomorphism is the
identity, i.e., if $\left(  (-)^{-1}\right)  ^{-1}$ is the identity functor
and $t_{X^{-1}}=p_{X}$ for all objects $X$.
\end{definition}

Applying the latter to $X^{-1}$ yields $p_{X^{-1}}=t_{X}$ as well. Said
differently, the two-sided inverse $(X,t_{X^{-1}},p_{X^{-1}})$ of $X^{-1}$
provided by the AU\ inverse structure is literally the one of Prop.
\ref{prop_AU_inversion} (1).

We can do better, as strict reflexivity can always be achieved by replacing
$(\mathsf{P},\otimes)$ by a monoidally equivalent category.

\begin{theorem}
\label{thm_Strictification_of_AU_inverse_structure}Suppose $(\mathsf{P}%
,\otimes)$ is a unital monoidal groupoid in which all objects are invertible.
Then there is a (strong) monoidal equivalence $(\widetilde{\mathsf{P}%
},\widetilde{\otimes})\longrightarrow(\mathsf{P},\otimes)$, where objects of
$\widetilde{\mathsf{P}}$ are tuples $(X,X^{-1},t_{X},p_{X})$ such that
$(X^{-1},t_{X},p_{X})$ is a two-sided inverse of $X$,%
\[
(X,X^{-1},t_{X},p_{X})\widetilde{\otimes}(Y,Y^{-1},t_{Y},p_{Y}):=(X\otimes
Y,X^{-1}\otimes^{\operatorname*{op}}Y^{-1},t_{X\otimes Y},p_{X\otimes Y})
\]
with $t_{X\otimes Y},p_{X\otimes Y}$ as in Prop. \ref{prop_AU_inversion}, and
the remaining structures of a monoidal structure are induced from $\otimes$
and $\otimes^{\operatorname*{op}}$ in the first two slots. Then the swapping
functor%
\begin{align*}
(-)^{-1}\colon(\widetilde{\mathsf{P}},\widetilde{\otimes})  &  \longrightarrow
(\widetilde{\mathsf{P}},\widetilde{\otimes}^{\operatorname*{op}})\\
(X,X^{-1},t_{X},p_{X})  &  \longmapsto(X^{-1},X,p_{X},t_{X})
\end{align*}
is an AU\ inverse structure for $(\widetilde{\mathsf{P}},\widetilde{\otimes}%
)$, and swapping once more is the AU\ inverse structure of Example
\ref{ex_reverse_AU_inverse_structure} for $(\widetilde{\mathsf{P}%
},\widetilde{\otimes}^{\operatorname*{op}})$. In particular,
$(\widetilde{\mathsf{P}},\widetilde{\otimes})$ is strictly reflexive. If
$(\mathsf{P},\otimes)$ was unit-strict, so is $(\widetilde{\mathsf{P}%
},\widetilde{\otimes})$.
\end{theorem}

\begin{proof}
Morphisms $(X,X^{-1},t_{X},p_{X})\rightarrow(Y,Y^{-1},t_{Y},p_{Y})$ in
$\widetilde{\mathsf{P}}$ are just the morphisms $X\rightarrow Y$, as they
exist in $\mathsf{P}$. Firstly, we check that $(\widetilde{\mathsf{P}%
},\widetilde{\otimes})$ has the claimed properties: This follows from Prop.
\ref{prop_AU_inversion}, observing that if $(X^{-1},t_{X},p_{X})$ is a
two-sided inverse of $X$, then $(X,p_{X},t_{X})$ is a two-sided inverse of
$X^{-1}$, so we can really reduce the construction to interchanging objects
$X\leftrightarrow X^{-1}$ and swapping the roles of $t_{X}$ and $p_{X}$. On
any morphism $f$, the swapping functor is the unique $f^{-1}\colon
X^{-1}\rightarrow Y^{-1}$ making the diagrams of Eq. \ref{lwup1} commute,
\cite[\S 5, Prop. 35]{sinh}. By uniqueness it is functorial, $(f^{-1})^{-1}=f$
and $(f\otimes g)^{-1}=g^{-1}\otimes f^{-1}$. Its structure maps $t,p$ are
$t_{X}$ and $p_{X}$ themselves. As the second slot of the output of
$\widetilde{\otimes}$ is (by definition) the two-sided inverse as produced by
Prop. \ref{prop_AU_inversion}, we get $(\widetilde{X}\widetilde{\otimes
}\widetilde{Y})^{-1}=\widetilde{Y}^{-1}\widetilde{\otimes}\widetilde{X}^{-1}$
on the nose, with $\kappa=\operatorname*{id}$ and the $t$-map of
$\widetilde{X}^{-1}=(X^{-1},X,p_{X},t_{X})$ is $p_{X}$, i.e.,
$t_{\widetilde{X}^{-1}}=p_{\widetilde{X}}$. The compatibility of
$\kappa=\operatorname*{id}$ with the associativity and unit constraints is
checked exactly as in the proof of Theorem \ref{thm_AUInverseStructuresExist}:
both sides preserve the evaluation obtained by successively cancelling
$X^{-1}\otimes X$, $Y^{-1}\otimes Y$ and $Z^{-1}\otimes Z$, resp., use
$1_{\mathsf{P}}^{-1}=(1_{\mathsf{P}},\operatorname*{id},\operatorname*{id})$,
hence agree by the uniqueness in Prop. \ref{prop_sinh} (2). Hence, this
AU\ inverse structure is strictly reflexive. Secondly, we observe that the
forgetful functor $(X,X^{-1},t_{X},p_{X})\mapsto X$ is a strict monoidal
functor by construction, fully faithful by our choice of morphisms and
essentially surjective as all objects are invertible, hence a monoidal
equivalence of monoidal categories.
\end{proof}

\subsubsection{Picard groupoids}

A \emph{groupoid} is a $1$-category $\mathsf{P}$ where all morphisms are isomorphisms.

\begin{definition}
\label{def_PicardGroupoid}A \emph{Picard groupoid} $(\mathsf{P},\otimes)$ is a
groupoid $\mathsf{P}$, equipped with a symmetric unital monoidal structure
$\otimes\colon\mathsf{P}\times\mathsf{P}\longrightarrow\mathsf{P}$ such that
all objects are invertible. A \emph{morphism of Picard groupoids} is a
symmetric (strong) monoidal functor $(\mathsf{P}^{\prime},\otimes^{\prime
})\rightarrow(\mathsf{P},\otimes)$.
\end{definition}

The symmetry constraint of the symmetric monoidal structure then commutes with
the unit structure.%

\[%
\xymatrix{
X \otimes1_{\mathsf{P}} \ar[rr]^{s_{X,1}} & & 1_{\mathsf{P}} \otimes X  \\
& X. \ar[ul]^{d_X} \ar[ur]_{g_X}
}%
\]
Define $\mathsf{P}\times\mathsf{P}$ as the product category, objects are pairs
$(X^{\prime},X)$ with both objects in $\mathsf{P}$, and morphisms are
slot-wise morphisms. We may equip $\mathsf{P}\times\mathsf{P}$ with the
product monoidal structure, i.e., we swap the two middle factors and then
tensor slot-wise,%
\[%
{
\begin{tikzcd}
	{(\mathsf{P} \times\mathsf{P}) \times(\mathsf{P} \times\mathsf{P})}
&& {\mathsf{P} \times\mathsf{P} \times\mathsf{P} \times\mathsf{P}}
&& {(\mathsf{P} \times\mathsf{P})}
	\arrow["{\operatorname{id}_{\mathsf{P} } \times\operatorname{swap}
\times\operatorname{id}_{\mathsf{P} }}", from=1-1, to=1-3]
	\arrow["{\otimes\times\otimes}", from=1-3, to=1-5]
\end{tikzcd}
}%
\]
so that
\begin{align*}
\otimes_{\mathsf{P}\times\mathsf{P}}\colon(\mathsf{P}\times\mathsf{P}%
)\times(\mathsf{P}\times\mathsf{P})  &  \longrightarrow\mathsf{P}%
\times\mathsf{P}\\
(X^{\prime},X)\times(Y^{\prime},Y)  &  \longmapsto(X^{\prime}\otimes
Y^{\prime},X\otimes Y)\text{.}%
\end{align*}
Then%
\begin{align*}
\Phi\colon\mathsf{P}\times\mathsf{P}  &  \longrightarrow\mathsf{P}\\
(X,Y)  &  \longmapsto X\otimes Y
\end{align*}
is a symmetric monoidal functor. The isomorphisms of Eq.
\ref{l_kappa_of_monoidal_functor} are provided (up to inverting the arrows) by
\cite[Prop. 5.2]{MR1250465}.

If $(\mathsf{P},\otimes)$ is symmetric, so is $(\widetilde{\mathsf{P}%
},\widetilde{\otimes})$ of Theorem
\ref{thm_Strictification_of_AU_inverse_structure}: as morphisms in
$\widetilde{\mathsf{P}}$ are morphisms between the first slots, $s_{X,Y}$
serves as the symmetry constraint, and the forgetful functor becomes a
symmetric monoidal equivalence. In particular, $(\widetilde{\mathsf{P}%
},\widetilde{\otimes})$ is again a Picard groupoid.

\begin{proposition}
\label{prop_Inversion_strictification_as_a_kernel}For a Picard groupoid
$(\mathsf{P},\otimes)$ there is a fiber sequence%
\[
(\widetilde{\mathsf{P}},\widetilde{\otimes})\longrightarrow(\mathsf{P}%
\times\mathsf{P},\otimes_{\mathsf{P}\times\mathsf{P}})\overset{\Phi
}{\longrightarrow}(\mathsf{P},\otimes)
\]
intrinsic to the $\infty$-category of Picard groupoids (and also intrinsic to
spectra), where the first functor is $(X,X^{-1},t_{X},p_{X})\mapsto(X,X^{-1})$.
\end{proposition}

\begin{proof}
An explicit model for the kernel of a morphism is provided by Vitale
\cite[\S 2]{MR1935985} or \cite{MR2511036}. It identifies objects in
$\ker(\Phi)$ with objects $(X,Y)\in\mathsf{P}\times\mathsf{P}$ along with an
isomorphism $\Phi(X,Y)=X\otimes Y\overset{\sim}{\longrightarrow}1_{\mathsf{P}%
}$ in $\mathsf{P}$, but this amounts to the datum to render $X$ a left inverse
of $Y$, and $Y$ a right inverse of $X$. Such a datum $p_{X}$ determines
$t_{X}$ uniquely through Condition (2) of Def. \ref{def_AU_Inverse}, as
$X\otimes-$ is an equivalence by Prop. \ref{prop_sinh} (3), and Prop.
\ref{prop_sinh} (1) then provides Condition (1). Since moreover a morphism
$(f,g)$ in $\ker(\Phi)$ is determined by $f$, we get $\ker(\Phi)\simeq
\widetilde{\mathsf{P}}$ via $(X,X^{-1},t_{X},p_{X})\mapsto(X,X^{-1})$. As
$\widetilde{\otimes}$ reverses the order in the second slot, this
identification is monoidal only up to the symmetry constraint $s_{Y^{-1}%
,X^{-1}}$ in that slot, which is compatible with $p_{X\otimes Y}=p_{X}%
\circ(1\otimes p_{Y}\otimes1)$ by the hexagon axiom and the naturality of $s$.
A priori, in spectra, the fiber could have a non-trivial $\pi_{-1}$, but the
induced morphism%
\[
\pi_{0}(\mathsf{P}\times\mathsf{P},\otimes_{\mathsf{P}\times\mathsf{P}%
})\overset{\Phi}{\longrightarrow}\pi_{0}(\mathsf{P},\otimes)
\]
is the addition map, and surjective since $[X]=[X]\cdot\lbrack1_{\mathsf{P}}]$.
\end{proof}

\begin{remark}
This alternative description of $(\widetilde{\mathsf{P}},\widetilde{\otimes})$
still has a counterpart for braided monoidal categories, but not in more
general contexts, as without some kind of braiding, one cannot render $\Phi$ a
monoidal functor. This is explored in detail in Joyal--Street \cite[\S 5]%
{MR1250465}.
\end{remark}

\begin{definition}
\label{def_Stable_k_invariant_of_a_point}Let $(\mathsf{P},\otimes)$ be a
Picard groupoid. For every object $X\in\mathsf{P}$, the self-symmetry
$s_{X,X}\colon X\otimes X\overset{\sim}{\longrightarrow}X\otimes X$ will
always satisfy\footnote{This is literally an axiom required for symmetric
monoidal structures.} $s_{X,X}\circ s_{X,X}=\operatorname*{id}_{X\otimes X}$.
Multiplying from the right with the identity $(X\otimes X)^{-1}\overset{\sim
}{\longrightarrow}(X\otimes X)^{-1}$ induces an isomorphism%
\begin{equation}
s_{X,X}\otimes X^{-1}\otimes X^{-1}\colon1_{\mathsf{P}}\overset{\sim
}{\longrightarrow}1_{\mathsf{P}}\text{.} \label{lwup6a}%
\end{equation}
This induces a well-defined group homomorphism%
\begin{equation}
\varepsilon\colon\pi_{0}(\mathsf{P},\otimes)\longrightarrow\left.  _{2}\pi
_{1}(\mathsf{P},\otimes)\right.  \label{lwup6ab}%
\end{equation}
to the $2$-torsion elements of $\pi_{1}(\mathsf{P},\otimes
)=\operatorname*{Aut}_{\mathsf{P}}(1_{\mathsf{P}})$. This is the \emph{stable
}$k$\emph{-invariant} of $(\mathsf{P},\otimes)$, and $\varepsilon_{X}$ is
called the \emph{signature} of $X$. It is independent of the choice of
inverses, or an AU inverse structure.
\end{definition}

\begin{definition}
\label{def_TransportOfMaps}Let $(\mathsf{P},\otimes)$ be a Picard groupoid.
Then for every choice of $f\in\operatorname*{Aut}_{\mathsf{P}}(1_{\mathsf{P}%
})$ and object $X\in\mathsf{P}$, there is an arrow, denoted by
$X\overset{f}{\longrightarrow}X$, defined as the unique arrow making the
diagram%
\[%
{\begin{tikzcd}
	X && X \\
	\\
	{1_{\mathsf{P} } \otimes X} && {1_{\mathsf{P} } \otimes X}
	\arrow["{f \otimes\operatorname{id}_X}"', from=3-1, to=3-3]
	\arrow["{g_X}"', from=1-1, to=3-1]
	\arrow["{g_X}", from=1-3, to=3-3]
	\arrow["f", dashed, from=1-1, to=1-3]
\end{tikzcd}}%
\]
commutative. We call this \emph{transport of maps}.
\end{definition}

\begin{example}
Transporting the automorphism in Eq. \ref{lwup6a} to $X\otimes X$ in the sense
of Definition \ref{def_TransportOfMaps} recovers $s_{X,X}$.
\end{example}

\begin{warning}
\label{warn1}Once given a right inverse $p_{X}\colon X\otimes X^{-1}%
\overset{\sim}{\longrightarrow}1_{\mathsf{P}}$, it is tempting to consider the
triple $(X^{-1},t_{X},p_{X})$, where the left inverse $t_{X}$ is defined by
the composition%
\[%
\xymatrix{
X^{-1} \otimes X \ar[r]^-{s_{X^{-1},X} } & X\otimes X^{-1} \ar[r]^-{p_{X} }
& 1_{\mathsf{P}}\text{.}
}%
\]
We warn the reader that this construction, in general, is not a two-sided
inverse in the sense of Definition \ref{def_AU_Inverse}.
\end{warning}

In the presence of a symmetry constraint, it will usually interact
non-trivially with the formation of two-sided inverses:

\begin{theorem}
[{Saavedra Rivano \cite[\S 2.5.5.3]{MR338002}}]%
\label{thm_Cancel_XXinv_incompat_with_symmetry_constraint}Suppose
$(\mathsf{P},\otimes)$ is a Picard groupoid, $X\in\mathsf{P}$ an object and
$(X^{-1},t_{X},p_{X})$ a two-sided inverse of $X$ in the sense of Definition
\ref{def_AU_Inverse}. Then the diagram%
\begin{equation}%
{\begin{tikzcd}
	{X \otimes X^{-1}} && {X^{-1} \otimes X} \\
	\\
	{1_{\mathsf{P} }} && {1_{\mathsf{P} }}
	\arrow["{\varepsilon_X}"', from=3-1, to=3-3]
	\arrow["{p_X}"', from=1-1, to=3-1]
	\arrow["{t_X}", from=1-3, to=3-3]
	\arrow["{s_{X,X^{-1}}}", from=1-1, to=1-3]
\end{tikzcd}}
\label{lwup2}%
\end{equation}
commutes, where $s_{X,X^{-1}}$ is the symmetry constraint and $\varepsilon
_{X}$ is the signature of $X$/the value of the stable $k$-invariant of $[X]$.
\end{theorem}

\begin{proof}
This follows from Diagram \cite[(2.5.5.4)]{MR338002}, noting that our concept
of two-sided inverses agrees with the AU\ inverses \textit{loc. cit,} and
$\gamma,\delta$ agree with our $t_{X}$ and $p_{X}$ respectively. The core of
the proof is the huge diagram on \cite[p. 50]{MR338002}.
\end{proof}

\begin{remark}
Suppose $(\mathsf{P},\otimes)$ is a Picard groupoid. Returning to the
temptation in Warning \ref{warn1}, one can also choose the maps $t_{X}$ and
$p_{X}$ in $(X^{-1},t_{X},p_{X})$ in a different (natural) fashion so that
they still define a left (resp. right) inverse, but so that%
\[%
\xymatrix{
X \otimes X^{-1} \ar[rr]^{s_{X,X^{-1}}} \ar[dr]_{p_X} & & X^{-1} \otimes
X \ar[dl]^{t_X} \\
& 1_{\mathsf{P} }
}%
\]
\emph{always} commutes on the nose (note that unlike in Diagram \ref{lwup2},
the factor $\varepsilon_{X}$ is not present here). See \cite[\S 2.5.4]%
{MR338002}. However, this convention comes with the price that the two
pentagon diagrams in Definition \ref{def_AU_Inverse} need not commute anymore.
Now one would have to introduce signature factors $\varepsilon_{(-)}$ in them
to salvage this. This can be done, and is for example discussed in Knudsen
\cite[Appendix A]{MR1914072}. For us, this is a less useful path and so this
alternative construction of inversion plays no role in this text.
\end{remark}

\subsection{Determinant Functors}

Given a category $\mathcal{C}$, we write $\mathcal{C}^{\times}$ for the same
category, except that we only keep isomorphisms as morphisms. This renders
$\mathcal{C}^{\times}$ a groupoid. Call $\mathcal{C}$ \emph{zero-strict} if it
has a unique zero object.\footnote{so: a truly unique zero object, not just
unique up to unique isomorphism.}

\begin{definition}
[{\cite[\S 4.3]{MR902592}}]\label{def_DeterminantFunctor}Let $\mathcal{C}$ be
an exact category and let $(\mathsf{P},\otimes)$ be a Picard groupoid. A
\emph{determinant functor} on $\mathcal{C}$ is a functor%
\[
\mathcal{D}\colon\mathcal{C}^{\times}\longrightarrow\mathsf{P}%
\]
along with the following extra structure and axioms:

\begin{enumerate}
\item For any exact sequence $\Sigma\colon G^{\prime}\hookrightarrow
G\twoheadrightarrow G^{\prime\prime}$ in $\mathcal{C}$, we are given an
isomorphism%
\begin{equation}
\mathcal{D}(\Sigma)\colon\mathcal{D}(G)\overset{\sim}{\longrightarrow
}\mathcal{D}(G^{\prime})\underset{\mathsf{P}}{\otimes}\mathcal{D}%
(G^{\prime\prime}) \label{lrio1}%
\end{equation}
in $\mathsf{P}$. This isomorphism is required to be functorial in isomorphisms
of exact sequences.

\item For every zero object $Z$ of $\mathcal{C}$, we are provided with an
isomorphism $z\colon\mathcal{D}(Z)\overset{\sim}{\rightarrow}1_{\mathsf{P}}$
to the neutral object of the Picard groupoid.

\item Suppose $f\colon G\rightarrow G^{\prime}$ is an isomorphism in
$\mathcal{C}$. We write%
\[
\Sigma_{l}\colon0\hookrightarrow G\twoheadrightarrow G^{\prime}\qquad
\text{and}\qquad\Sigma_{r}\colon G\hookrightarrow G^{\prime}\twoheadrightarrow
0
\]
for the depicted exact sequences. We demand that the composition%
\begin{equation}
\mathcal{D}(G)\underset{\mathcal{D}(\Sigma_{l})}{\overset{\sim
}{\longrightarrow}}\mathcal{D}(0)\underset{\mathsf{P}}{\otimes}\mathcal{D}%
(G^{\prime})\underset{z\otimes1}{\overset{\sim}{\longrightarrow}}%
1_{\mathsf{P}}\underset{\mathsf{P}}{\otimes}\mathcal{D}(G^{\prime
})\underset{g_{\mathcal{D}(G^{\prime})}}{\overset{\sim}{\longleftarrow}%
}\mathcal{D}(G^{\prime}) \label{l_CDetFunc1}%
\end{equation}
and the natural map $\mathcal{D}(f)\colon\mathcal{D}(G)\overset{\sim
}{\rightarrow}\mathcal{D}(G^{\prime})$ agree. We further require that
$\mathcal{D}(f^{-1})$ agrees with a variant of Equation \ref{l_CDetFunc1}
using $\Sigma_{r}$ instead of $\Sigma_{l}$.

\item If a two-step filtration $G_{1}\hookrightarrow G_{2}\hookrightarrow
G_{3}$ is given, we demand that the diagram%
\begin{equation}%
\xymatrix{
\mathcal{D}(G_3) \ar[r]^-{\sim} \ar[d]_{\sim} & \mathcal{D}(G_1) \otimes
\mathcal{D}(G_3/G_1) \ar[d]^{\sim} \\
\mathcal{D}(G_2) \otimes\mathcal{D}(G_3/G_2) \ar[r]_-{\sim} & \mathcal
{D}(G_1) \otimes\mathcal{D}(G_2/G_1) \otimes\mathcal{D}(G_3/G_2)
}
\label{l_CDetA}%
\end{equation}
commutes.

\item Given objects $G,G^{\prime}\in\mathcal{C}$ consider the exact sequences%
\[
\Sigma_{1}\colon G\hookrightarrow G\oplus G^{\prime}\twoheadrightarrow
G^{\prime}\qquad\text{and}\qquad\Sigma_{2}\colon G^{\prime}\hookrightarrow
G\oplus G^{\prime}\twoheadrightarrow G
\]
with the natural inclusion and projection morphisms. Then the diagram%
\[%
\xymatrix{
& \mathcal{D}(G \oplus G^{\prime}) \ar[dl]_{\mathcal{D}(\Sigma_1)}
\ar[dr]^{\mathcal{D}(\Sigma_2)} \\
\mathcal{D}(G) \otimes\mathcal{D}(G^{\prime}) \ar[rr]_{s_{G,G^{\prime}}}
& & \mathcal{D}(G^{\prime}) \otimes\mathcal{D}(G)
}%
\]
commutes, where $s_{G,G^{\prime}}$ denotes the symmetry constraint of
$\mathsf{P}$.
\end{enumerate}

If $\mathcal{C}$ is zero-strict and $(\mathsf{P},\otimes)$ is unit-strict, we
call a determinant functor \emph{unit-strict} if $\mathcal{D}(0)=1_{\mathsf{P}%
}$ and $z\colon\mathcal{D}(0)\overset{\sim}{\longrightarrow}1_{\mathsf{P}}$ is
the identity map for the unique zero object $0$.
\end{definition}

At the end of \cite[\S 4.3]{MR902592}, Deligne considers the \emph{category of
determinant functors} $\det(\mathcal{C},\mathsf{P})$:

\begin{enumerate}
\item objects are determinant functors in the sense of the above definition, and

\item morphisms are natural transformations of determinant functors,

\item and for a fixed exact sequence, Eq. \ref{lrio1} is natural in
$\mathcal{D}$.\footnote{One could wonder whether we should also demand
naturality for Diagram \ref{l_CDetA} or $z$ in $\mathcal{D}$, but both are
automatic once we have naturality in $\mathcal{D}$ for Eq. \ref{lrio1}, as
Diagram \ref{l_CDetA} is built from these, and the exact sequence
$0\hookrightarrow0\twoheadrightarrow0$ settles it for $z$.}
\end{enumerate}

Details for this are spelled out in \cite[\S 2.3]{MR2842932}, especially a
full description of a morphism of determinant functors is found in
\cite[Definition 2.5]{MR2842932}.

\begin{definition}
\label{def_UnivDetFunctor}A determinant functor $\mathcal{D\colon C}^{\times
}\longrightarrow\mathsf{P}$ is called \emph{universal} if for every given
Picard groupoid $\mathsf{P}^{\prime}$ the functor%
\[
\operatorname*{Hom}\nolimits^{\otimes}(\mathsf{P},\mathsf{P}^{\prime
})\longrightarrow\det\left(  \mathcal{C},\mathsf{P}^{\prime}\right)
\,\text{,}\qquad\varphi\mapsto\varphi\circ\mathcal{D}%
\]
is an equivalence of categories. Here $\operatorname*{Hom}\nolimits^{\otimes
}(\mathsf{P},\mathsf{P}^{\prime})$ denotes the groupoid of symmetric (strong)
monoidal functors $\mathsf{P}\rightarrow\mathsf{P}^{\prime}$ and monoidal
natural isomorphisms. For any such $\varphi$, the composite $\varphi
\circ\mathcal{D}$ is again a determinant functor.
\end{definition}

This is detailed in \cite[\S 4.1]{MR2842932}.

\begin{theorem}
[Deligne \cite{MR902592}]\label{thm_deligne_universal_characterization}For any
idempotent complete exact category $\mathcal{C}$, the universal determinant
functor is%
\[
\mathcal{D}\colon\mathcal{C}^{\times}\longrightarrow(\mathsf{P},\otimes
)\text{,}%
\]
where $(\mathsf{P},\otimes)$ is the Picard groupoid corresponding to the
truncation $K(\mathcal{C})_{[0,1]}$ of $K$-theory.

\begin{enumerate}
\item An object $X\in\mathcal{C}^{\times}$ gets mapped to its $K_{0}$-class
$[X]$ in $K_{0}(\mathcal{C})\cong\pi_{0}K(\mathcal{C})\cong\pi_{0}%
(\mathsf{P},\otimes)$.

\item An isomorphism $\alpha\colon X\overset{\sim}{\rightarrow}X$ gets mapped
to its $K_{1}$-class (see \cite[Ch. IV, \S 7, Ex. 7.9]{MR3076731})
$[X,\alpha]\in K_{1}(\mathcal{C})\cong\pi_{1}K(\mathcal{C})\cong\pi
_{1}(\mathsf{P},\otimes)$.
\end{enumerate}
\end{theorem}

\begin{proof}
This is proven in Deligne \cite[\S 4.2-4.6]{MR902592} for exact categories
and\ Quillen $K$-theory. In the present paper, $K$ denotes non-connective
$K$-theory, but these agree once truncated to degrees $[0,1]$, thanks to the
assumption that $\mathcal{C}$ is idempotent complete. A different proof is in
Muro--Tonks--Witte \cite[Thm. 1.5.4, Thm. 1.6.3]{MR3302579}, giving a
particularly clear description of (1), (2). See also \cite[Theorem
4.3]{MR4695965} for a discussion with a geometric background.
\end{proof}

\begin{example}
\label{ex_DeterminantFunctors}Some categories have well-known universal
determinant functors:

\begin{enumerate}
\item For $R$ a local ring, send a finitely generated free $R$-module $M$ to
its top exterior power, regarded as a $\mathbb{Z}$-graded line of degree
$\operatorname*{rk}M$, i.e., $F_{f}(R)^{\times}\rightarrow\mathcal{P}%
ic^{\mathbb{Z}}(R)$, $M\mapsto(\bigwedge\nolimits_{R}^{\operatorname*{top}%
}M,\operatorname*{rk}M)$ is the universal determinant functor of the exact
category of finite rank free $R$-modules $F_{f}(R)$. This determinant functor
is the one from the introduction, Eq. \ref{l_hx1b}. See \cite{MR902592}.

\item Sending a locally compact abelian (LCA) group $A$ to its $\mathbb{R}%
_{>0}$-torsor of Haar measures $\operatorname*{Ha}(A):=\{\mu\mid$Haar measure
for the Borel $\sigma$-algebra of $A\}$ is the universal determinant functor
of $\mathsf{LCA}$. Restricting to LCA groups without real factors, one can
isolate a $\mathbb{Q}_{>0}$-subtorsor of rational multiples \cite{lcavf_lines}%
, and this again is the universal determinant.
\end{enumerate}

Our computations in \S \ref{sect_Construction_of_Hilbert_Picard_Stack} will
explore the universal determinant functor of perfect complexes of
$W_{\mathcal{O}}^{\left\langle s\right\rangle }(R)$-modules, supported on
$\mathcal{M}(R)$.
\end{example}

\subsubsection{Ind-Pro Grassmannian}

Suppose $\mathcal{C}$ is an exact category with a unique zero object. The
\emph{admissible Ind-category} $\mathsf{Ind}^{a}\left(  \mathcal{C}\right)  $
is like the usual Ind-category, but we only consider inductive systems such
that all transition morphisms are admissible monomorphisms in the exact
structure of $\mathcal{C}$. A\ precise definition is given in \cite[\S 3]%
{MR3510209}. Define the \emph{admissible Pro-category }by $\mathsf{Pro}%
^{a}\left(  \mathcal{C}\right)  :=\mathsf{Ind}^{a}\left(  \mathcal{C}%
^{\operatorname*{op}}\right)  ^{\operatorname*{op}}$. Equivalently, this
amounts to the usual Pro-category, but only containing objects which we may
represent through an inverse system with admissible epimorphisms as transition
maps. The assignments are $2$-functors from exact categories to exact
categories. In particular, we can consider the square of fully faithful
embeddings of exact categories%
\begin{equation}%
\xymatrix{
\mathcal{C} \ar[r] \ar[d] & \mathsf{Pro}^{a}(\mathcal{C}) \ar[d] \\
\mathsf{Ind}^{a}(\mathcal{C}) \ar[r] & \mathsf{Ind}^{a}\mathsf{Pro}%
^{a}(\mathcal{C})\text{.}
}
\label{lcip4}%
\end{equation}
Suppose $X\in\mathsf{Ind}^{a}\mathsf{Pro}^{a}\mathcal{C}$. Then a
\emph{lattice} in $X$ is a subobject $L$ such that the sequence%
\begin{equation}
L\hookrightarrow X\twoheadrightarrow X/L \label{lcip4b}%
\end{equation}
is exact\footnote{with respect to the exact structure of $\mathsf{Ind}%
^{a}\mathsf{Pro}^{a}\mathcal{C}$}, $L\in\mathsf{Pro}^{a}\mathcal{C}$ and
$X/L\in\mathsf{Ind}^{a}\mathcal{C}$. So, by definition, $L$ is in particular
an admissible subobject of $X$. The category $\mathsf{Tate}^{el}\mathcal{C}$
is the full subcategory of objects $X$ which possess a lattice. Equivalently,
$\mathsf{Tate}^{el}\mathcal{C}$ is the smallest subcategory of $\mathsf{Ind}%
^{a}\mathsf{Pro}^{a}\mathcal{C}$ which contains $\mathsf{Ind}^{a}\mathcal{C}$,
$\mathsf{Pro}^{a}\mathcal{C}$ and is closed under extensions. Extension-closed
full subcategories of an exact category carry an induced exact structure. In
particular, $\mathsf{Tate}^{el}\mathcal{C}$ is an exact category in a natural
way. Define the \emph{Tate category} as $\mathsf{Tate}\left(  \mathcal{C}%
\right)  :=(\mathsf{Tate}^{el}\mathcal{C})^{\operatorname*{ic}}$, which
denotes the idempotent completion. For proofs for the facts which we have just
summarized we refer to \cite[\S 5]{MR3510209}.

\begin{definition}
Suppose $\mathcal{C}$ is an idempotent complete exact category and
$V\in\mathsf{Tate}^{el}(\mathcal{C})$. Let $\operatorname*{Gr}(V)$ be the set
of lattices in $V$, i.e., each element is represented by an admissible monic
$L\hookrightarrow V$. This set is known as the \emph{semi-infinite
Sato(--Tate) Grassmannian}\footnote{or \emph{Sato Grassmannian}, it can also
be regarded as a very loose version of an affine Grassmannian.}.
\end{definition}

\begin{theorem}
[\cite{MR3510209}]\label{thm_tatecatprops}Suppose $\mathcal{C}$ is an
idempotent complete exact category and $V\in\mathsf{Tate}^{el}(\mathcal{C})$.

\begin{enumerate}
\item The set $\operatorname*{Gr}(V)$ is non-empty.

\item The set $\operatorname*{Gr}(V)$ is partially ordered, writing
$L^{\prime}\leq L$ once the inclusions to $V$ factor in $\mathsf{Tate}%
^{el}\mathcal{C}$ as%
\[%
{
\begin{tikzcd}
	{L'} && L \\
	& V.
	\arrow[dashed, from=1-1, to=1-3]
	\arrow[hook, from=1-1, to=2-2]
	\arrow[hook, from=1-3, to=2-2]
\end{tikzcd}
}%
\]
Once a dashed arrow exists, it is evidently unique.

\item For any $L^{\prime}\leq L$, the morphism $L^{\prime}\rightarrow L$ is an
admissible monic in $\mathsf{Tate}^{el}\mathcal{C}$ and the quotient
$L/L^{\prime}$ lies in $\mathcal{C}$.

\item The poset $\operatorname*{Gr}(V)$ is directed and codirected: For any
lattices $L_{1},L_{2}$, there exists a joint overlattice $L^{\prime}$, i.e.
$L_{i}\leq L^{\prime}$ for $i=1,2$, and a joint sublattice.
\end{enumerate}
\end{theorem}

\begin{proof}
(1) follows directly from the definition of $\mathsf{Tate}^{el}\mathcal{C}$.
(2) is immediate. (3) \cite[Prop. 6.6]{MR3510209} (4) \cite[Theorem
6.7]{MR3510209}.
\end{proof}

Regarding (4) it is noteworthy that while we can ensure the existence of joint
overlattices (resp. sublattices), there is no statement about a canonical
choice thereof. This is intentional: It is sure tempting to try to take $L\cap
L^{\prime}$ as a joint sublattice of $L,L^{\prime}$ (resp. $L+L^{\prime}$ for
joint overlattice), but making the meaning of these a priori set-theoretic
operations precise within category theory leads to%
\begin{equation}
L\cap L^{\prime}:=\ker\left(  L\oplus L^{\prime}\overset{-}{\longrightarrow
}V\right)  \qquad\text{resp.}\qquad L+L^{\prime}:=\operatorname*{im}\left(
L\oplus L^{\prime}\overset{-}{\longrightarrow}V\right)  \text{,}
\label{lcip15a}%
\end{equation}
and as $\mathsf{Tate}^{el}(\mathcal{C})$ is merely an exact category, there is
no general reason why this kernel/image should exist.\footnote{One can analyze
this to a much deeper level: The works \cite{MR4535277,MR4231549} essentially
simultaneously showed that admissible intersections exist in an exact category
$\mathcal{C}$ precisely when $\mathcal{C}$ is the maximal exact structure in a
quasi-abelian category. In particular, this implies that all morphisms must
have kernels and cokernels. Once one also assumes sums $L+L^{\prime}$ to exist
such that $L$ and $L^{\prime}$ map via admissible monics into the sum,
$\mathcal{C}$ must be an abelian category. So, for all practical purposes, one
cannot assume the availability of \textquotedblleft$\cap,+$\textquotedblright%
\ operations, except perhaps when only working over a single point
$\operatorname*{Spec}\mathbb{F}_{q}$.}

The following proposition is directly inspired from the symbol $(A\mid B)$ of
Kac--Peterson \cite[\S 5a]{MR619827}, Arbarello--de Concini--Kac
\cite[\S 4]{MR1013132}. We chose to formulate it as close as possible to
Brylinski \cite[Prop. 2.3]{MR1474565}.

We impose some conditions which are not visible in the literature antecedents:
When working with classical determinant lines, one can always form a dual line
$(-)^{\vee}:=\mathcal{H}om(-,\mathcal{O}_{X})$ and use the Hom-tensor
adjunction to let $\otimes$ interact with duals. However, for a general Picard
groupoid a systematic formation of Picard inverses is a little subtle. Thanks
to Theorem \ref{thm_Strictification_of_AU_inverse_structure} we may however
without loss of generality assume that a strictly reflexive AU\ inverse
structure exists\footnote{We may replace $(\mathsf{P},\otimes)$ by
$(\widetilde{\mathsf{P}},\widetilde{\otimes})$, which is again a unit-strict
Picard groupoid, and $\mathcal{D}$ by its composite with a quasi-inverse of
the forgetful functor sending $1_{\mathsf{P}}$ to $(1_{\mathsf{P}%
},1_{\mathsf{P}},\operatorname*{id},\operatorname*{id})$, which is again a
unit-strict determinant functor.}. Quotients pose a further issue:
Technically, given $A\rightarrow B$ such that a cokernel exists, $B\rightarrow
B/A$ \textit{exists and is unique up to unique isomorphism}, but in order to
evaluate a determinant functor, we should evaluate it on an actual object, not
just an object up to isomorphism. It is common to cheat a bit with these
concepts, the literature hardly ever tries to be too precise
here.\footnote{One can easily get excessively bureaucratic with these
concepts. Note, for example, that the direct sum in an abelian category
$\mathsf{A}$ is, a priori, not a monoidal structure as the biproduct $A\oplus
B$ (with maps $\rightarrow A,B$) is only well-defined up to unique
isomorphism. Only after choosing a concrete representative, one can write down
an actual monoidal structure $\mathsf{A}\times\mathsf{A}\rightarrow\mathsf{A}%
$.} We tried to find a reasonable compromise.

\begin{proposition}
\label{prop_AdCKFunction}Suppose $\mathcal{C}$ is a zero-strict, idempotent
complete, exact category and $\mathcal{D}\colon\mathcal{C}^{\times}%
\rightarrow(\mathsf{P},\otimes)$ a unit-strict determinant functor to a
unit-strict Picard groupoid $(\mathsf{P},\otimes)$. Let $V\in\mathsf{Tate}%
^{el}(\mathcal{C})$. Fix

\begin{itemize}
\item a strictly reflexive AU inverse structure on $(\mathsf{P},\otimes)$ as
in Definition \ref{def_AUInverseStructure} and Definition
\ref{def_StrictlyReflexive_AU_inverse_structure},

\item for all admissible monics $A\hookrightarrow B$ in $\mathsf{Tate}%
^{el}(\mathcal{C})$ a quotient $B\longrightarrow B/A$ such that if $B/A$ is
isomorphic to an object in $\mathcal{C}$, the representative is taken from
$\mathcal{C}$. In particular, if the quotient is zero, it is the unique
$0\in\mathcal{C}$.
\end{itemize}


Then there exists a function%
\begin{equation}
(-\mid-)\colon\operatorname*{Gr}(V)\times\operatorname*{Gr}(V)\longrightarrow
\mathsf{P} \label{lwup5a0}%
\end{equation}
and isomorphisms%
\begin{equation}
\omega(L_{1},L_{2},L_{3})\colon(L_{1}\mid L_{2})\otimes_{\mathsf{P}}(L_{2}\mid
L_{3})\overset{\sim}{\longrightarrow}(L_{1}\mid L_{3}) \label{lcip14c}%
\end{equation}
for any $L_{1},L_{2},L_{3}\in\operatorname*{Gr}(V)$ such that

\begin{enumerate}
\item[$(\operatorname*{T1})$] For $L_{1}\leq L_{2}$, we have%
\begin{equation}
(L_{1}\mid L_{2})=\mathcal{D}\left(  \frac{L_{2}}{L_{1}}\right)
\label{lcip14a}%
\end{equation}
and $(L\mid L)=1_{\mathsf{P}}$ for all $L\in\operatorname*{Gr}(V)$.

\item[$(\operatorname*{T2})$] If $L_{1}\leq L_{2}\leq L_{3}$, then the map
$\omega(L_{1},L_{2},L_{3})$ agrees with the map%
\[
\mathcal{D}\left(  \frac{L_{2}}{L_{1}}\right)  \otimes\mathcal{D}\left(
\frac{L_{3}}{L_{2}}\right)  \overset{\sim}{\longrightarrow}\mathcal{D}\left(
\frac{L_{3}}{L_{1}}\right)
\]
inverse to what $\mathcal{D}$ attaches to the exact sequence%
\begin{equation}
\Sigma\colon\frac{L_{2}}{L_{1}}\hookrightarrow\frac{L_{3}}{L_{1}%
}\twoheadrightarrow\frac{L_{3}}{L_{2}}\text{.} \label{lcip14b}%
\end{equation}

\item[$(\operatorname*{T3})$] Given $L_{1},L_{2},L_{3},L_{4}\in
\operatorname*{Gr}(V)$, the diagram%
\begin{equation}%
\xymatrix@=7em{
(L_1 \mid L_2) \otimes(L_2 \mid L_3) \otimes(L_3 \mid L_4) \ar[r]^-{\omega
(L_1,L_2,L_3) \otimes1} \ar[d]_-{1 \otimes\omega(L_2,L_3,L_4)} & (L_1 \mid
L_3) \otimes(L_3 \mid L_4) \ar[d]^-{\omega(L_1,L_3,L_4) } \\
(L_1 \mid L_2) \otimes(L_2 \mid L_4) \ar[r]_-{\omega(L_1,L_2,L_4)} & (L_1 \mid
L_4)
}
\label{lwup0a}%
\end{equation}
commutes.

\item[$(\operatorname*{T4})$] Given $L_{1},L_{2}\in\operatorname*{Gr}(V)$, the
diagrams%
\[%
{\adjustbox{scale=0.8}{\begin{tikzcd}
	{(L_1 \mid L_1) \otimes(L_1 \mid L_2)} && {} \\
	&& {(L_1 \mid L_2)} \\
	{1_{\mathsf{P} } \otimes(L_1 \mid L_2)}
	\arrow["{(T1)\otimes1}"', from=1-1, to=3-1]
	\arrow["{\omega(L_1,L_1,L_2)}"{pos=0.7}, from=1-1, to=2-3]
	\arrow["{g_{(L_1 \mid L_2)}}"{pos=0.4}, from=2-3, to=3-1]
\end{tikzcd}}}%
\qquad%
{\adjustbox{scale=0.8}{\begin{tikzcd}
	{(L_1 \mid L_2) \otimes(L_2 \mid L_2)} && {} \\
	&& {(L_1 \mid L_2)} \\
	{(L_1 \mid L_2) \otimes1_{\mathsf{P} }}
	\arrow["{1 \otimes(T1)}"', from=1-1, to=3-1]
	\arrow["{\omega(L_1,L_2,L_2)}"{pos=0.7}, from=1-1, to=2-3]
	\arrow["{d_{(L_1 \mid L_2)}}"{pos=0.4}, from=2-3, to=3-1]
\end{tikzcd}}}%
\]
commute.

\item[$(\operatorname*{T5})$] The objects $(L_{1}\mid L_{2})$ and $(L_{2}\mid
L_{1})$ are of the form $X^{-1}\otimes Y$ and $Y^{-1}\otimes X$ respectively,
so that $\kappa$ and strict reflexivity identify $(L_{2}\mid L_{1})^{-1}$ with
$(L_{1}\mid L_{2})$. Under this identification, $\omega(L_{1},L_{2}%
,L_{1})\colon(L_{1}\mid L_{2})\otimes(L_{2}\mid L_{1})\rightarrow
1_{\mathsf{P}}$ is the map $t_{(L_{2}\mid L_{1})}$ and $\omega(L_{2}%
,L_{1},L_{2})$ is the map $p_{(L_{2}\mid L_{1})}$ of the chosen AU\ inverse
structure. In particular, $(L_{1}\mid L_{2})$ with these two maps is a
two-sided inverse of $(L_{2}\mid L_{1})$.
\end{enumerate}

Our function $(-\mid-)$ is well-defined in the following sense: For any other
function $(-\mid-)^{\prime}$ and $\omega^{\prime}$ which our construction may
output, there exists a family of isomorphisms $\eta_{L_{1},L_{2}}\colon
(L_{1}\mid L_{2})\rightarrow(L_{1}\mid L_{2})^{\prime}$ such that%
\[
\eta_{L_{1},L_{3}}\circ\omega(L_{1},L_{2},L_{3})=\omega^{\prime}(L_{1}%
,L_{2},L_{3})(\eta_{L_{1},L_{2}}\otimes\eta_{L_{2},L_{3}})
\]
holds for all $L_{1},L_{2},L_{3}$.\footnote{There is probably a variation of
this result for the non-commutative determinant functors of Muro--Tonks--Witte
\cite[\S 4.4]{MR3302579}. We have not pursued this. Either way, a braiding or
symmetry constraint seems to play no essential role for this mechanism.}
\end{proposition}

\begin{example}
The function $(-\mid-)$ in \cite[\S 3.3]{MR2332353} can be constructed using
this proposition.
\end{example}

For the proof, we can follow \cite[\S 4]{MR1013132}, but some modifications
are necessary. \textit{Loc. cit.} defines%
\begin{equation}
(A\mid B):=\mathcal{D}\left(  \frac{A}{A\cap B}\right)  ^{-1}\otimes
_{\mathsf{P}}\mathcal{D}\left(  \frac{B}{A\cap B}\right)  \text{.}
\label{lwup2a1}%
\end{equation}
This is fine within vector spaces (as in \textit{loc. cit.}), but it would not
work already if $A,B$ are supposed to be projective $R$-modules for a general
ring $R$ (since $A\cap B$ has no reason to be projective), and more broadly
does not work in a general exact category. We therefore adapt the construction
so that we merely \textit{choose} some common sublattice. However, then the
weight of this having been an additional choice stays with us.

In the following, we suppress associativity and unit constraints. We also
identify chosen inverses of tensor products with the product inverses of Prop.
\ref{prop_AU_inversion} through $\kappa$, and use the same notation for the
corresponding $t$- and $p$-maps. Thus, whenever an inverse tensor product is
expanded in a diagram, the arrow includes the appropriate $\kappa$-map. This
is compatible with both evaluations by Definition \ref{def_AUInverseStructure}%
. Identifications between iterated quotients and the corresponding chosen
quotients are always the canonical ones. We use the naturality of
$\mathcal{D}$ for these identifications.

\begin{proof}
(Step 1) Let $L_{1},L_{2}\in\operatorname*{Gr}(V)$. For any $B\in
\operatorname*{Gr}(V)$ with $B\leq L_{i}$ (for $i=1,2$), we define%
\begin{equation}
(L_{1}\mid L_{2})_{B}:=\mathcal{D}\left(  \frac{L_{1}}{B}\right)  ^{-1}%
\otimes\mathcal{D}\left(  \frac{L_{2}}{B}\right)  \text{.} \label{lwup1a}%
\end{equation}
Let us give a few more details: By our assumption $B\leq L_{i}$, there are
uniquely determined admissible monics%
\begin{equation}
B\hookrightarrow L_{1}\qquad\text{resp.}\qquad B\hookrightarrow L_{2}
\label{lwup2b}%
\end{equation}
and therefore, by our choice of quotients in $\mathsf{Tate}^{el}\mathcal{C}$,
uniquely determined objects $\frac{L_{1}}{B}$, $\frac{L_{2}}{B}$ in
$\mathsf{Tate}^{el}\mathcal{C}$. By Thm. \ref{thm_tatecatprops} (3), these two
quotients must lie in the image of $\mathcal{C}\hookrightarrow\mathsf{Tate}%
^{el}\mathcal{C}$, and therefore $\mathcal{D}$ can be evaluated on them. As we
have fixed an AU\ inverse structure, $(-)^{-1}$ yields a well-defined object,
not just up to canonical isomorphism.\newline We shall next study how this
construction depends on $B$. Suppose $A\in\operatorname*{Gr}(V)$ with $A\leq
B$. Then, we obtain a unique admissible monic $A\hookrightarrow B$ and the
admissible filtrations\footnote{In an exact category an \emph{admissible
filtration} is a filtration by admissible monics.}%
\begin{equation}
A\hookrightarrow B\hookrightarrow L_{i}\qquad\text{(for }i=1,2\text{).}
\label{lwup2a0}%
\end{equation}
This in turn determines unique exact sequences%
\begin{equation}
\Sigma_{ABi}\colon\frac{B}{A}\hookrightarrow\frac{L_{i}}{A}\twoheadrightarrow
\frac{L_{i}}{B}\qquad\text{(for }i=1,2\text{).} \label{lwup2a}%
\end{equation}
The determinant functor equips us with the associated canonical isomorphism%
\[
\mathcal{D}(\Sigma_{ABi})\colon\mathcal{D}\left(  \frac{L_{i}}{A}\right)
\overset{\sim}{\longrightarrow}\mathcal{D}\left(  \frac{B}{A}\right)
\otimes\mathcal{D}\left(  \frac{L_{i}}{B}\right)  \text{.}%
\]
We may apply the AU\ inverse structure $(-)^{-1}\colon(\mathsf{P}%
,\otimes)\rightarrow(\mathsf{P},\otimes^{\operatorname*{op}})$ to this, giving%
\[
\kappa_{\mathcal{D}\left(  \frac{B}{A}\right)  ,\mathcal{D}\left(  \frac
{L_{i}}{B}\right)  }\circ\mathcal{D}(\Sigma_{ABi})^{-1}\colon\mathcal{D}%
\left(  \frac{L_{i}}{A}\right)  ^{-1}\overset{\sim}{\longrightarrow
}\mathcal{D}\left(  \frac{L_{i}}{B}\right)  ^{-1}\otimes\mathcal{D}\left(
\frac{B}{A}\right)  ^{-1}\text{.}%
\]
The notation $\mathcal{D}(\Sigma_{ABi})^{-1}$ is a little ambiguous. It refers
to the inverse structure functor $(-)^{-1}$ applied to $\mathcal{D}%
(\Sigma_{ABi})$, and not, as one could believe, to the inverse morphism of
$\mathcal{D}(\Sigma_{ABi})$. Define%
\begin{equation}
\Phi_{A}^{B}\colon(L_{1}\mid L_{2})_{A}\overset{\sim}{\longrightarrow}%
(L_{1}\mid L_{2})_{B} \label{lwup3a1}%
\end{equation}
by $(1\otimes t_{\mathcal{D}\left(  \frac{B}{A}\right)  }\otimes1)\circ\left(
(\kappa\mathcal{D}(\Sigma_{AB1})^{-1})\otimes\mathcal{D}(\Sigma_{AB2})\right)
$. In other words, $\Phi_{A}^{B}$ is the unique arrow to make
\begin{equation}%
{\scalebox{.87}{\xymatrix{
(L_1 \mid L_2)_A \ar@{=}[d] \ar[rr]^{\Phi_{A}^{B}} & & (L_1 \mid
L_2)_B \ar@{=}[d] \\
\mathcal{D}\left(  \frac{L_{1}}{A}\right)^{-1}\otimes\mathcal{D}\left(
\frac{L_{2}}{A}\right)  \ar[dr]_{{\mathcal{D}(\Sigma_{AB1})^{-1}%
\otimes\mathcal{D}(\Sigma_{AB2})}\qquad\qquad} & &
\mathcal{D}\left(\frac{L_{1}}{B}\right)^{-1}\otimes\mathcal{D}\left
(  \frac{L_{2}}{B}\right) \\
& \mathcal{D}\left(\frac{L_{1}}{B}\right)^{-1}\otimes\mathcal{D}\left
(  \frac{B}{A}\right)^{-1}\otimes\mathcal{D}\left(  \frac{B}{A}\right
)  \otimes\mathcal{D}\left(\frac{L_{2}}{B}\right) \ar[ur]_{\qquad
{t_{\mathcal{D}\left(  \frac{B}{A}\right)  }}}
}}}
\label{lwup3b}%
\end{equation}
commute, where $t_{\mathcal{D}\left(  \frac{B}{A}\right)  }$ is the left
inverse map of the two-sided inverse (Def. \ref{def_AU_Inverse}).

(Step 2 -- \textquotedblleft The $\Phi$-maps are
monodromy-free\textquotedblright) What happens if we have a finite stretch of
descending lattices%
\begin{equation}
\ldots\leq X_{3}\leq X_{2}\leq X_{1}\leq X_{0}\leq L_{i}\qquad\text{(for
}i=1,2\text{)} \label{lwup3}%
\end{equation}
and use the morphisms $\Phi_{X_{j}}^{X_{i}}$ for some subsequences of indices
$i\leq j$, perhaps omitting various intermediate steps $-$ say $\Phi_{X_{2}%
}^{X_{0}}\circ\Phi_{X_{4}}^{X_{2}}$ vs. $\Phi_{X_{3}}^{X_{0}}\circ\Phi_{X_{4}%
}^{X_{3}}$. Will these compositions be the same map? In this step, we will
prove that any such composition will only depend on the lattices we start from
and go to, i.e.,%
\begin{equation}
\Phi_{X_{i_{2}}}^{X_{i_{1}}}\circ\cdots\circ\Phi_{X_{i_{n-1}}}^{X_{i_{n-2}}%
}\Phi_{X_{i_{n}}}^{X_{i_{n-1}}}=\Phi_{X_{i_{n}}}^{X_{i_{1}}} \label{lwup3d}%
\end{equation}
for any subsequence $i_{1}\leq\ldots\leq i_{n}$ among the indices occurring in
Eq. \ref{lwup3}. By induction, it is sufficient to show this when
adding/removing a single intermediate step. Hence, let $A,B,C\in
\operatorname*{Gr}(V)$ such that $A\leq B\leq C\leq L_{i}$ for $i=1,2$. We get
unique admissible monics%
\[
A\hookrightarrow B\hookrightarrow C\hookrightarrow L_{i}\qquad\text{(for
}i=1,2\text{),}%
\]
and we can choose to omit each of the terms in $\{A,B,C,L_{i}\}$ to obtain
two-step admissible filtrations. Alongside $\Sigma_{ABi}$ from Eq.
\ref{lwup2a}, Noether's Lemma for exact categories \cite[Lemma 3.5]{MR2606234}
pins down unique exact sequences%
\begin{equation}
\Sigma_{ABC}\colon\frac{B}{A}\hookrightarrow\frac{C}{A}\twoheadrightarrow
\frac{C}{B} \label{lwup3e}%
\end{equation}%
\[
\Sigma_{ACi}\colon\frac{C}{A}\hookrightarrow\frac{L_{i}}{A}\twoheadrightarrow
\frac{L_{i}}{C}\qquad\qquad\text{and}\qquad\qquad\Sigma_{BCi}\colon\frac{C}%
{B}\hookrightarrow\frac{L_{i}}{B}\twoheadrightarrow\frac{L_{i}}{C}\text{.}%
\]
As explained under Eq. \ref{lwup2b}, these are exact sequences living in the
full subcategory $\mathcal{C}\subset\mathsf{Tate}^{el}\mathcal{C}$. Now we
shall construct a commutative diagram of the shape%
\begin{equation}%
\xymatrix{
(L_1 \mid L_2)_A \ar[r]^{\Phi_{A}^{C}} \ar[d]_{\Phi_{A}^{B}} & (L_1 \mid
L_2)_C \ar[d]^{\delta_{ABC} } \\
(L_1 \mid L_2)_B \ar[r]^{\Phi_{B}^{C}} & (L_1 \mid L_2)_C,
}
\label{lwup3a}%
\end{equation}
where the four arrows are those determined by%
\begin{equation}%
{\scalebox{.74}{\xymatrix{
{\mathcal{D}\left(  \frac{L_{1}}{A}\right)^{-1}\otimes\mathcal{D}\left
(\frac{L_{2}}{A}\right)} &
{\mathcal{D}\left(  \frac{L_{1}}{C}\right)^{-1}\otimes\mathcal{D}\left
(\frac{L_{2}}{C}\right)} \\
\ar@{=}[u]^{1} {\mathcal{D}\left(  \frac{L_{1}}{A}\right)^{-1}\otimes
\underline{\mathcal{D}\left(\frac{L_{2}}{A}\right)  }} \ar[r]^-{\mathcal
{D}(\Sigma_{AC1})^{-1}\otimes\mathcal{D}(\Sigma_{AC2})} \ar[d]_-{\mathcal
{D}(\Sigma_{AB1})^{-1}\otimes\mathcal{D}(\Sigma_{AB2})} &
\ar[u]_{1 \otimes t \otimes1} \mathcal{D}\left(  \frac{L_{1}}{C}\right
)^{-1}\otimes\mathcal{D}\left(  \frac{C}{A}\right)^{-1}\otimes\underline
{\mathcal{D}\left(  \frac{C}{A}\right)  \otimes\mathcal{D}\left(\frac{L_{2}%
}{C}\right)  }
\ar[d]^-{1\otimes\mathcal{D}(\Sigma_{ABC})^{-1}\otimes\mathcal{D}(\Sigma
_{ABC})\otimes1} \\
\ar[d]_{1 \otimes t \otimes1} \mathcal{D}\left(  \frac{L_{1}}{B}\right
)^{-1}\otimes\mathcal{D}\left(\frac{B}{A}\right)^{-1}\otimes\underline
{\mathcal{D}\left(  \frac{B}{A}\right)  \otimes\mathcal{D}\left(\frac{L_{2}%
}{B}\right)  }
\ar[r]_-*!/_11pt/{\labelstyle{\mathcal{D}(\Sigma_{BC1})^{-1}\otimes
1\otimes1\otimes\mathcal{D}(\Sigma_{BC2})}} &
\ar[d]^{(1 \otimes t \otimes1) \circ(1\otimes1 \otimes t \otimes1 \otimes1)}
\mathcal{D}\left(  \frac{L_{1}}{C}\right)^{-1}\otimes\mathcal{D}\left(\frac
{C}{B}\right)^{-1}\otimes\mathcal{D}\left(  \frac{B}{A}\right)^{-1}%
\otimes\underline{\mathcal{D}\left(  \frac{B}{A}\right)  \otimes\mathcal
{D}\left(  \frac{C}{B}\right)  \otimes\mathcal{D}\left(  \frac{L_{2}}{C}%
\right)  } \\
\mathcal{D}\left(  \frac{L_{1}}{B}\right)^{-1}\otimes\mathcal{D}\left
(\frac{L_{2}}{B}\right) &
{\mathcal{D}\left(  \frac{L_{1}}{C}\right)^{-1}\otimes\mathcal{D}\left
(\frac{L_{2}}{C}\right)},
}}}
\label{lwup3c}%
\end{equation}
and we temporarily ignore the underlined terms. Describing this setup in other
words: Upon ignoring the middle square, the above diagram simplifies to
Diagram \ref{lwup3a}. The horizontal arrows and the left vertical arrow are
just unravelling the definition of the maps $\Phi$ as given in Diagram
\ref{lwup3b}. The maps $t$ are left inverse maps of several two-sided inverses
(Definition \ref{def_AU_Inverse}) and come from our fixed AU\ inverse
structure. We omit the subscripts of the $t$-maps for brevity.

(Commutativity of inner square in Diagram \ref{lwup3c}) For this, only
consider the underlined terms. This individual commutativity stems from Axiom
(4), see Eq. \ref{l_CDetA}, of Def. \ref{def_DeterminantFunctor}, notably for
the filtration\footnote{Readers familiar with Waldhausen's $\operatorname*{S}%
$-construction will notice that this is $\partial_{0}[0\hookrightarrow
A\hookrightarrow B\hookrightarrow C\hookrightarrow L_{i}]$ (omitting choices
of quotients).} $\operatorname*{Fil}\nolimits_{2}$,%
\[
\operatorname*{Fil}\nolimits_{i}\colon\frac{B}{A}\hookrightarrow\frac{C}%
{A}\hookrightarrow\frac{L_{i}}{A}\text{,}%
\]
as $G_{1}\hookrightarrow G_{2}\hookrightarrow G_{3}$ so that $G_{1}=\frac
{B}{A}$, $\frac{G_{2}}{G_{1}}=\frac{C}{B}$ and $\frac{G_{3}}{G_{2}}%
=\frac{L_{2}}{C}$. Now consider the terms in the inner square which are not
underlined. These again line up individually to a commutative square by Axiom
(4), this time applied to $\operatorname*{Fil}\nolimits_{1}$, and then
post-composed with applying the AU\ inverse structure as a monoidal functor.

(Conclusion of Step 2) Finally, we claim that $\delta_{ABC}=\operatorname*{id}%
$ in Diagram \ref{lwup3a}, or equivalently that if we add an identity map from
the upper right $\mathcal{D}\left(  \frac{L_{1}}{C}\right)  ^{-1}%
\otimes\mathcal{D}\left(  \frac{L_{2}}{C}\right)  $ with its lower right
counterpart in Diagram \ref{lwup3c}, the diagram still commutes. To see this,
we apply the left diagram of Eq. \ref{lwup1} (as a slogan: \textquotedblleft%
$\mathcal{D}(\Sigma_{ABC})$ and $\mathcal{D}(\Sigma_{ABC})^{-1}$ cancel each
other out\textquotedblright)%
\begin{equation}%
\xymatrix{
X^{-1} \otimes X \ar[dr]^{t_X} \ar[dd]_{f^{-1} \otimes f } &  \\
& 1_{\mathsf{P} } \\
Y^{-1} \otimes Y \ar[ur]_{t_Y} &
}%
\qquad\quad%
\xymatrix{
{\mathcal{D}\left(  \frac{C}{A}\right)}^{-1} \otimes{\mathcal{D}\left
(  \frac{C}{A}\right)} \ar[dr]^-{ \qquad t_{\mathcal{D}\left(  \frac{C}%
{A}\right)}} \ar[dd]_{f^{-1} \otimes f } &  \\
& 1_{\mathsf{P} } \\
{\left( {\mathcal{D}\left(  \frac{B}{A}\right)} \otimes{\mathcal{D}%
\left(  \frac{C}{B}\right)} \right)}^{-1} \otimes{{\mathcal{D}\left(  \frac
{B}{A}\right)} \otimes{\mathcal{D}\left(  \frac{C}{B}\right)}} \ar
[ur]_-{\qquad\qquad t_{{\mathcal{D}\left(  \frac{B}{A}\right)} \otimes
{\mathcal{D}\left(  \frac{C}{B}\right)}}} &
}
\label{lwup4a}%
\end{equation}
to the arrow $f:=\mathcal{D}(\Sigma_{ABC})$. The result of this is spelled out
above on the right. The lower diagonal arrow in Eq. \ref{lwup4a}, $t_{\left(
\mathcal{D}\left(  B/A\right)  \otimes\mathcal{D}(C/B)\right)  }$ is not a
priori the same as occurs in Diagram \ref{lwup3c}. However, now use that
Diagram \ref{lwup4b} commutes, i.e.,%
\begin{equation}%
{
\begin{tikzcd}
	{((Y^{-1}\otimes X^{-1})\otimes X)\otimes Y} & {(Y^{-1}\otimes(X^{-1}\otimes
X))\otimes Y} & {(Y^{-1}\otimes1_{\mathsf P})\otimes Y} \\
	{(Y^{-1}\otimes X^{-1})\otimes(X\otimes Y)} & {1_{\mathsf P}} & {Y^{-1}%
\otimes Y} \\
	{(X \otimes Y)^{-1}\otimes(X\otimes Y)} & {1_{\mathsf P}}
	\arrow["{a\otimes1}"', from=1-2, to=1-1]
	\arrow["{(1\otimes t_X)\otimes1}", from=1-2, to=1-3]
	\arrow["a"', from=2-1, to=1-1]
	\arrow["{t_Y \circ(1 \otimes t_X \otimes1)}"', from=2-1, to=2-2]
	\arrow[equals, nfold, from=2-2, to=3-2]
	\arrow["{d_{Y^{-1}}\otimes1}"', from=2-3, to=1-3]
	\arrow["{t_Y}", from=2-3, to=2-2]
	\arrow["{\kappa\otimes1_{X \otimes Y}}"', from=3-1, to=2-1]
	\arrow["{t_{X \otimes Y}}"', from=3-1, to=3-2]
\end{tikzcd}
}
\label{lwup4c}%
\end{equation}
for $X:=\mathcal{D}\left(  \frac{B}{A}\right)  $ and $Y:=\mathcal{D}\left(
\frac{C}{B}\right)  $. The arrow $t_{\left(  \mathcal{D}\left(  B/A\right)
\otimes\mathcal{D}(C/B)\right)  }$ of Eq. \ref{lwup4a} occurs as the lower
left horizontal arrow here. If we follow Diagram \ref{lwup4c} in the other
direction, and suppress the associativity constraints which we had nonetheless
swept under the rug in the previous diagrams, we arrive at first cancelling
the middle pair $\mathcal{D}\left(  \frac{B}{A}\right)  ^{-1}\otimes
\mathcal{D}\left(  \frac{B}{A}\right)  $ via $t_{\mathcal{D}\left(  \frac
{B}{A}\right)  }$ and then the outer pair via $t_{\mathcal{D}\left(  \frac
{C}{B}\right)  }$, as in the lower right downward arrow $(1\otimes
t\otimes1)\circ(1\otimes1\otimes t\otimes1\otimes1)$ in Diagram \ref{lwup3c}.
Here the upper polygon in Diagram \ref{lwup4c} comes from Prop.
\ref{prop_AU_inversion}, while its lower square is the compatibility with $t$
in Definition \ref{def_AUInverseStructure}. We also record that $\Phi_{A}%
^{A}=\operatorname*{id}$ by the normalization of the determinant functor and
the unit coherence of the AU inverse structure. This concludes the proof that
$\delta_{ABC}=\operatorname*{id}$, i.e.,%
\begin{equation}
\Phi_{B}^{C}\circ\Phi_{A}^{B}=\Phi_{A}^{C}\text{,} \label{lwup7c}%
\end{equation}
\newline and by induction Eq. \ref{lwup3d} follows in general. Slogan:
\textquotedblleft Compositions of $\Phi$-maps only depend on where we start
and end, but not on the intermediate steps we may or may not
take.\textquotedblright

(Step 3) We are ready to construct $(L_{1}\mid L_{2})$. As we had explained
around Eq. \ref{lwup2a1} the lack of an object resembling \textquotedblleft%
$L_{1}\cap L_{2}$\textquotedblright\ forces us to \textit{choose} some joint
sublattice. Our preparations in Step 1 and Step 2 will allow us to see that
these choices, once made, allow us to copy the proof of \cite[\S 4]%
{MR1013132}. Suppose $m\geq2$. We choose a function%
\[
\cap_{m}\colon\operatorname*{Gr}(V)^{\times m}\longrightarrow
\operatorname*{Gr}(V)
\]
as follows

\begin{itemize}
\item If the input can, up to permutation, be arranged as%
\begin{equation}
L_{1}\leq L_{2}\leq\cdots\leq L_{m}\text{,} \label{lcip15b}%
\end{equation}
define%
\begin{equation}
\cap_{m}(L_{1},\ldots,L_{m}):=L_{1}\text{.} \label{lcip15d}%
\end{equation}

\item If the input cannot be arranged as in Eq. \ref{lcip15b}, pick a lattice
inclusion $L\hookrightarrow V$ in $\operatorname*{Gr}(V)$ such that $L\leq
L_{i}$ for all $i=1,\ldots,m$. This is always possible: By Thm.
\ref{thm_tatecatprops} (4), $\operatorname*{Gr}(V)$ is partially ordered and
any two lattices have a common sublattice. One can build a binary tree from
all the possible pairs $L_{i},L_{j}$ among the input and use transitivity to
find one lattice $L$ such that for all $i=1,\ldots,m$, we have $L\leq L_{i}$.
Then, we can always pick one possible representing admissible monic for such a
common sublattice, getting $L$ in $\operatorname*{Gr}(V)$. Define $\cap
_{m}(L_{\sigma(1)},\ldots,L_{\sigma(m)}):=L$ for \textit{all} permutations
$\sigma$.
\end{itemize}

Of course, our $\cap_{m}$ need not satisfy any properties like $(A\cap B)\cap
C=A\cap(B\cap C)$, as would be used in \cite[\S 4]{MR1013132}. For reference,
we record however: We have%
\[
\cap_{m}(L_{1},\ldots,L_{m})\leq L_{i}\qquad\text{for all}\qquad1\leq i\leq m
\]
\newline and%
\[
\cap_{m}(L_{1},\ldots,L_{m})=\cap_{m}(L_{\sigma(1)},\ldots,L_{\sigma
(m)})\qquad\text{for all permutations }\sigma\text{,}%
\]
i.e., $\cap_{m}$ only depends on its input as a multiset/bag. We now define%
\begin{equation}
(A\mid B):=(A\mid B)_{\cap_{2}(A,B)}\text{.} \label{lcib1}%
\end{equation}
As $\cap_{2}(A,B)\leq A,B$, all conditions needed for Eq. \ref{lwup1a} are
met. In particular, $(\operatorname*{T1})$ holds on the nose: for $A\leq B$,
Eq. \ref{lcip15d} gives $\cap_{2}(A,B)=A$, the quotient $A/A$ is the unique
zero object of $\mathcal{C}$ by our choice of quotients, $\mathcal{D}%
(0)=1_{\mathsf{P}}$ as $\mathcal{D}$ is unit-strict, $1_{\mathsf{P}}%
^{-1}=1_{\mathsf{P}}$ by Condition (3) of Definition
\ref{def_AUInverseStructure}, and $1_{\mathsf{P}}\otimes Z=Z$ as $\mathsf{P}$
is unit-strict, so that $(A\mid B)=\mathcal{D}(B/A)$. It follows that $(L\mid
L)=1_{\mathsf{P}}$.

(Step 4) Next, we need to set up%
\[
\omega(A,B,C)\colon(A\mid B)\otimes(B\mid C)\overset{\sim}{\longrightarrow
}(A\mid C)
\]
for any $A,B,C\in\operatorname*{Gr}(V)$. We define this in one go instead of
using the \textsl{Case 0/Case 1/Case 2} preparatory steps in \cite[\S 4, after
(4.3), p. 178]{MR1013132}. The general case \textit{loc. cit.} proceeds by
working over a triple intersection, and this idea we can mimic in our setting.
Define%
\begin{equation}
\widehat{\cap}_{3}(A,B,C):=\cap_{3}(\cap_{2}(A,B),\cap_{2}(B,C),\cap_{2}(A,C))
\label{lwup5e}%
\end{equation}
(running through all $2$-element subsets of $\{A,B,C\}$). Then%
\begin{align}
\widehat{\cap}_{3}(A,B,C)  &  \leq\cap_{2}(A,B)\nonumber\\
\widehat{\cap}_{3}(A,B,C)  &  \leq\cap_{2}(B,C)\label{lwup5a}\\
\widehat{\cap}_{3}(A,B,C)  &  \leq\cap_{2}(A,C)\nonumber
\end{align}
is clear. We pick for $\omega(A,B,C)$ the composition of maps%
\begin{align}
(A  &  \mid B)\otimes(B\mid C)=(A\mid B)_{\cap_{2}(A,B)}\otimes(B\mid
C)_{\cap_{2}(B,C)}\nonumber\\
&  \qquad\qquad\overset{\sim}{\longleftarrow}(A\mid B)_{\widehat{\cap}%
_{3}(A,B,C)}\otimes(B\mid C)_{\widehat{\cap}_{3}(A,B,C)}\nonumber\\
&  \qquad=\mathcal{D}\left(  \frac{A}{\widehat{\cap}_{3}(A,B,C)}\right)
^{-1}\otimes\mathcal{D}\left(  \frac{B}{\widehat{\cap}_{3}(A,B,C)}\right)
\label{lwup5c}\\
&  \qquad\qquad\qquad\otimes\mathcal{D}\left(  \frac{B}{\widehat{\cap}%
_{3}(A,B,C)}\right)  ^{-1}\otimes\mathcal{D}\left(  \frac{C}{\widehat{\cap
}_{3}(A,B,C)}\right) \nonumber\\
&  \qquad\qquad\qquad\qquad\qquad\qquad\qquad\overset{\sim}{\longrightarrow
}(A\mid C)_{\cap_{2}(A,C)}\text{,}\nonumber
\end{align}
where the arrows are $\Phi_{\widehat{\cap}_{3}(A,B,C)}^{\cap_{2}(A,B)}%
\otimes\Phi_{\widehat{\cap}_{3}(A,B,C)}^{\cap_{2}(B,C)}$, $1\otimes
p_{\mathcal{D}\left(  \frac{B}{\widehat{\cap}_{3}(A,B,C)}\right)  }\otimes1$
of the AU inverse structure, $\Phi_{\widehat{\cap}_{3}(A,B,C)}^{\cap_{2}%
(A,C)}$. The relations in Eq. \ref{lwup5a} ascertain that all our assumptions
for constructing the $\Phi$-maps are satisfied.\ We need to prove that Claim
$(\operatorname*{T2})$ indeed holds for this definition. To this end, we
assume $A\leq B\leq C$. Then, by Eq. \ref{lcip15d} we must have%
\[
\cap_{2}(A,B)=A\qquad\cap_{2}(A,C)=A\qquad\cap_{2}(B,C)=B
\]
\newline and, again by Eq. \ref{lcip15d} and Eq. \ref{lwup5e}, $\widehat{\cap
}_{3}(A,B,C)=A$. Thus, Eq. \ref{lwup5c} specializes to the case%
\begin{align*}
(A  &  \mid B)\otimes(B\mid C)=(A\mid B)_{A}\otimes(B\mid C)_{B}\\
&  \overset{\sim}{\longleftarrow}(A\mid B)_{A}\otimes(B\mid C)_{A}\\
&  =\mathcal{D}\left(  \frac{A}{A}\right)  ^{-1}\otimes\mathcal{D}\left(
\frac{B}{A}\right)  \otimes\mathcal{D}\left(  \frac{B}{A}\right)  ^{-1}%
\otimes\mathcal{D}\left(  \frac{C}{A}\right) \\
&  \qquad\qquad\overset{\sim}{\longrightarrow}(A\mid C)_{A}\text{,}%
\end{align*}
where the arrows are $\Phi_{A}^{A}\otimes\Phi_{A}^{B}=1\otimes\Phi_{A}^{B}$,
$1\otimes p_{\mathcal{D}\left(  B/A\right)  }\otimes1$, $\Phi_{A}^{A}=1$. In
conjunction with $(\operatorname*{T1})$, this simplifies to the inverse of the
isomorphism $1_{\mathsf{P}}\otimes\mathcal{D}(\Sigma_{ABC})$ of Eq.
\ref{lwup3e}%
\[
1_{\mathsf{P}}\otimes\mathcal{D}\left(  \frac{B}{A}\right)  \otimes
1_{\mathsf{P}}\otimes\mathcal{D}\left(  \frac{C}{B}\right)  \overset{\sim
}{\longleftarrow}1_{\mathsf{P}}\otimes\mathcal{D}\left(  \frac{C}{A}\right)
\text{,}%
\]
\newline intertwined with unit maps. To spell out the cancellation in
$(\operatorname*{T2})$, put $X:=\mathcal{D}(B/A)$. The inverse of the $t_{X}%
$-map entering $\Phi_{A}^{B}$ cancels the $p_{X}$-map by
\[
(p_{X}\otimes1_{X})\circ(1_{X}\otimes t_{X}^{-1})=\operatorname*{id}%
\nolimits_{X}\text{,}%
\]
where $t_{X}^{-1}$ means the inverse arrow. This is Condition (2) of Def.
\ref{def_AU_Inverse}. The two diagrams in $(\operatorname*{T4})$ similarly
follow from Conditions (1) and (2).

For $(\operatorname*{T5})$, put $M:=\cap_{2}(L_{1},L_{2})=\cap_{2}(L_{2}%
,L_{1})$, $X:=\mathcal{D}(L_{1}/M)$ and $Y:=\mathcal{D}(L_{2}/M)$, so that%
\[
(L_{1}\mid L_{2})=X^{-1}\otimes Y\qquad\text{and}\qquad(L_{2}\mid
L_{1})=Y^{-1}\otimes X\text{.}%
\]
By Eq. \ref{lcip15d}, $\widehat{\cap}_{3}(L_{1},L_{2},L_{1})=\cap
_{3}(M,M,L_{1})=M$, and as for $(\operatorname*{T4})$ the map $\Phi_{M}%
^{L_{1}}\colon(L_{1}\mid L_{1})_{M}=X^{-1}\otimes X\rightarrow1_{\mathsf{P}}$
is $t_{X}$. Hence Eq. \ref{lwup5c} gives%
\[
\omega(L_{1},L_{2},L_{1})=t_{X}\circ(1\otimes p_{Y}\otimes1)\qquad
\text{and}\qquad\omega(L_{2},L_{1},L_{2})=t_{Y}\circ(1\otimes p_{X}%
\otimes1)\text{.}%
\]
On the other hand, Condition (2) of Def. \ref{def_AUInverseStructure}, applied
to the objects $Y^{-1}$ and $X$, reads%
\[
t_{Y^{-1}\otimes X}=t_{X}\circ(1\otimes t_{Y^{-1}}\otimes1)\circ(\kappa
\otimes1)\qquad\text{and}\qquad p_{Y^{-1}\otimes X}=p_{Y^{-1}}\circ(1\otimes
p_{X}\otimes1)\circ(1\otimes\kappa)\text{.}%
\]
Strict reflexivity gives $(Y^{-1})^{-1}=Y$, so that%
\[
\kappa\colon(L_{2}\mid L_{1})^{-1}\rightarrow X^{-1}\otimes Y=(L_{1}\mid
L_{2})\text{,}%
\]
and moreover $t_{Y^{-1}}=p_{Y}$ and $p_{Y^{-1}}=t_{Y}$. Substituting, we
obtain $t_{(L_{2}\mid L_{1})}=\omega(L_{1},L_{2},L_{1})\circ(\kappa\otimes1)$
and $p_{(L_{2}\mid L_{1})}=\omega(L_{2},L_{1},L_{2})\circ(1\otimes\kappa)$,
which is $(\operatorname*{T5})$. This is the only place where strict
reflexivity enters. Without it, one must use the canonical isomorphism
$(Y^{-1})^{-1}\overset{\sim}{\longrightarrow}Y$ to identify $t_{Y^{-1}}$ with
$p_{Y}$ and $p_{Y^{-1}}$ with $t_{Y}$.

(Step 5) We need to check the commutativity%
\begin{equation}%
\xymatrix@=7em{
(A \mid B) \otimes(B \mid C) \otimes(C \mid D) \ar[r]^-{\omega(A,B,C) \otimes
1} \ar[d]_-{1 \otimes\omega(B,C,D)} & (A \mid C) \otimes(C \mid D) \ar
[d]^-{\omega(A,C,D) } \\
(A \mid B) \otimes(B \mid D) \ar[r]_-{\omega(A,B,D)} & (A \mid D)
}
\label{lbigdiag0}%
\end{equation}
for all $A,B,C,D\in\operatorname*{Gr}(V)$. Define%
\[
\widehat{\cap}_{4}(A,B,C,D):=\cap_{4}\left(  \widehat{\cap}_{3}%
(A,B,C),\widehat{\cap}_{3}(A,B,D),\widehat{\cap}_{3}(A,C,D),\widehat{\cap}%
_{3}(B,C,D)\right)
\]
(running through all $3$-element subsets of $\{A,B,C,D\}$). Then, analogously
to Eq. \ref{lwup5a}, $\widehat{\cap}_{4}(A,B,C,D)$ is less or equal to any
triple intersection. Now we proceed basically as in \cite[\S 4, p.
179]{MR1013132}, reducing everything to $4$-fold intersections:%
\begin{equation}%
{\adjustbox{scale=0.5224}{
\begin{tikzcd}
	&& {} &&& \\
	\begin{array}{c} \begin{array}{c} (A \mid B)_{\cap_2(A,B)} \\  \otimes(B \mid
C)_{\cap_2(B,C)}    \\  \otimes(C \mid D)_{\cap_2(C,D)} \end{array}
\end{array} &&&&& \begin{array}{c} \begin{array}{c} (A \mid C)_{\cap_2(A,C)}
\\ \otimes(C \mid D)_{\cap_2(C,D)} \end{array} \end{array} \\
	& \begin{array}{c} \begin{array}{c} (A \mid B)_{\widehat{\cap}_3(A,B,C)}
\\ \otimes(B \mid C)_{\widehat{\cap}_3(A,B,C)} \\ \otimes(C \mid
D)_{\cap_2(C,D)} \end{array} \end{array} &&& \begin{array}{c} \begin{array}{c}
(A \mid C)_{\widehat{\cap}_3(A,B,C)} \\ \otimes(C \mid D)_{\cap_2(C,D)}
\end{array} \end{array} \\
	\\
	&& \begin{array}{c} \begin{array}{c} (A \mid B)_{\widehat{\cap}_4(A,B,C,D)}
\\ \otimes(B \mid C)_{\widehat{\cap}_4(A,B,C,D)}  \\ \otimes(C \mid
D)_{\widehat{\cap}_4(A,B,C,D)} \end{array} \end{array} & \begin{array}{c}
\begin{array}{c} (A \mid C)_{\widehat{\cap}_4(A,B,C,D)}  \\ \otimes(C \mid
D)_{\widehat{\cap}_4(A,B,C,D)} \end{array} \end{array} \\
	& \begin{array}{c} \begin{array}{c} (A \mid B)_{\cap_2(A,B)} \\ \otimes
(B \mid C)_{\widehat{\cap}_3(B,C,D)} \\ \otimes(C \mid D)_{\widehat{\cap
}_3(B,C,D)} \end{array} \end{array} &&& \begin{array}{c} \begin{array}{c}
(A \mid C)_{\widehat{\cap}_3(A,C,D)}  \\ \otimes(C \mid D)_{\widehat{\cap
}_3(A,C,D)}  \end{array} \end{array} \\
	& \begin{array}{c} \begin{array}{c} (A \mid B)_{\cap_2(A,B)} \\ \otimes
(B \mid D)_{\widehat{\cap}_3(B,C,D)} \end{array} \end{array} &&& {(A \mid
D)_{\widehat{\cap}_3(A,C,D)}} \\
	&& \begin{array}{c} \begin{array}{c} (A \mid B)_{\widehat{\cap}_4(A,B,C,D)}
\\ \otimes(B \mid D)_{\widehat{\cap}_4(A,B,C,D)} \end{array} \end{array}
& {(A \mid D)_{\widehat{\cap}_4(A,B,C,D)}} \\
	\\
	& \begin{array}{c} \begin{array}{c} (A \mid B)_{\widehat{\cap}_3(A,B,D)}
\\ \otimes(B \mid D)_{\widehat{\cap}_3(A,B,D)} \end{array} \end{array}
&&& {(A \mid D)_{\widehat{\cap}_3(A,B,D)}} \\
	\begin{array}{c} \begin{array}{c} (A \mid B)_{\cap_2(A,B)} \\ \otimes(B \mid
D)_{\cap_2(B,D)}
	\end{array} \end{array} &&&&& {(A \mid D)_{\cap_2(A,D)}}
	\arrow["{\omega(A,B,C) \otimes1}"{description}, from=2-1, to=2-6]
	\arrow["{1 \otimes\omega(B,C,D)}"{description}%
, shift right=5, from=2-1, to=11-1]
	\arrow["{\omega(A,C,D)}"{description}, shift left=5, from=2-6, to=11-6]
	\arrow["\Phi"{description}, from=3-2, to=2-1]
	\arrow[""{name=0, anchor=center, inner sep=0}, dashed, from=3-2, to=3-5]
	\arrow["\Phi"{description}, from=3-5, to=2-6]
	\arrow["\Phi"{description}, from=5-3, to=3-2]
	\arrow[""{name=1, anchor=center, inner sep=0}, from=5-3, to=5-4]
	\arrow["\Phi"{description}, from=5-3, to=6-2]
	\arrow[""{name=2, anchor=center, inner sep=0}, from=5-3, to=8-3]
	\arrow["{(\mathsf{U})}"{description}, draw=none, from=5-3, to=8-4]
	\arrow["\Phi"{description}, from=5-4, to=3-5]
	\arrow["\Phi"{description}, from=5-4, to=6-5]
	\arrow[""{name=3, anchor=center, inner sep=0}, from=5-4, to=8-4]
	\arrow["\Phi"{description}, from=6-2, to=2-1]
	\arrow[dashed, from=6-2, to=7-2]
	\arrow["\Phi"{description}, from=6-5, to=2-6]
	\arrow[dashed, from=6-5, to=7-5]
	\arrow["\Phi"{description}, from=7-2, to=11-1]
	\arrow["\Phi"{description}, from=7-5, to=11-6]
	\arrow["\Phi"{description}, from=8-3, to=7-2]
	\arrow[""{name=4, anchor=center, inner sep=0}, from=8-3, to=8-4]
	\arrow["\Phi"{description}, from=8-3, to=10-2]
	\arrow["\Phi"{description}, from=8-4, to=7-5]
	\arrow["\Phi"{description}, from=8-4, to=10-5]
	\arrow[""{name=5, anchor=center, inner sep=0}, dashed, from=10-2, to=10-5]
	\arrow["\Phi"{description}, from=10-2, to=11-1]
	\arrow["\Phi"{description}, from=10-5, to=11-6]
	\arrow["{\omega(A,B,D)}"{description}, from=11-1, to=11-6]
	\arrow["{(\mathsf{H})}"{description}, draw=none, from=1, to=0]
	\arrow["{(\mathsf{H})}"{description}, draw=none, from=7-2, to=2]
	\arrow["{(\mathsf{H})}"{description}, draw=none, from=7-5, to=3]
	\arrow["{(\mathsf{H})}"{description}, draw=none, from=5, to=4]
\end{tikzcd}
}}
\label{lbigdiag}%
\end{equation}
Imagine an empty paper on which we will now set up each arrow in Diagram
\ref{lbigdiag} step by step. Firstly, we set up the middle square
$(\mathsf{U})$. It resembles Diagram \ref{lbigdiag0}, except that we form each
term $(-\mid-)_{\widehat{\cap}_{4}(A,B,C,D)}$ with respect to the single joint
sublattice%
\[
\widehat{\cap}_{4}(A,B,C,D)\leq A,B,C,D\,\text{.}%
\]
The commutativity of $(\mathsf{U})$ amounts solely to cancelling two-sided
inverses, which by our discussion in
\S \ref{sect_InvertibleObjectsInMonoidalCategories} can be done in any order.
Next, we attach the latches/wings $(\mathsf{H})$. There are four of them in
the diagram. They commute as $\Phi$ commutes with the cancellation of
two-sided inverses. Explicitly, let $K\leq K^{\prime}\leq L_{i}$ for
$i=1,2,3$. The compatibility in question is
\[
\Phi_{K}^{K^{\prime}}\circ(1\otimes p_{\mathcal{D}(L_{2}/K)}\otimes
1)=(1\otimes p_{\mathcal{D}(L_{2}/K^{\prime})}\otimes1)\circ(\Phi
_{K}^{K^{\prime}}\otimes\Phi_{K}^{K^{\prime}})\text{,}%
\]
as maps from $(L_{1}\mid L_{2})_{K}\otimes(L_{2}\mid L_{3})_{K}$ to
$(L_{1}\mid L_{3})_{K^{\prime}}$, where each $\Phi$ applies to the respective
pair of lattices. Put $U:=\mathcal{D}(K^{\prime}/K)$ and $X_{i}:=\mathcal{D}%
(L_{i}/K^{\prime})$. The determinant decompositions and $\kappa$ expand the
source into
\[
X_{1}^{-1}\otimes U^{-1}\otimes U\otimes X_{2}\otimes X_{2}^{-1}\otimes
U^{-1}\otimes U\otimes X_{3}\text{.}%
\]
By naturality and tensor compatibility of $p$, both composites first cancel
$X_{2}\otimes X_{2}^{-1}$. Bifunctoriality allows the disjoint cancellations
to be interchanged. The remaining equality is
\[
t_{U}\circ(1_{U^{-1}}\otimes p_{U}\otimes1_{U})=t_{U}\otimes t_{U}\text{,}%
\]
which follows by tensoring Condition (1) of Def. \ref{def_AU_Inverse} with $U$
and then applying $t_{U}$. This proves the commutativity of all four wings.
The central square $(\mathsf{U})$ only involves two disjoint $p$-cancellations
and therefore commutes by bifunctoriality.

Next, we attach further latches. These commute trivially by the definition of
the $\omega$-maps: $\omega$ is defined in Eq. \ref{lwup5c} and the four
quadrangles just spell out the constituents entering that construction of
$\omega$. We have now arrived at the center square $(\mathsf{U})$, surrounded
by four big latches. It follows that the entire Diagram \ref{lbigdiag} will
commute if the four remaining corner quadrangles (bounded exclusively by
$\Phi$-maps) commute. However, these are exclusively built from $\Phi$-maps,
and using Step 2, $\Phi$ maps agree whenever their source and target agree,
irrespective of what intermediate steps are taken. This finishes the
construction of $(-\mid-)$ with all required properties.

(Step 6) For the uniqueness statement, let $\cap_{m}^{\prime}$, $\widehat{\cap
}_{3}^{\prime}$ denote the choices underlying $(-\mid-)^{\prime}$ and
$\omega^{\prime}$. Put $M:=\cap_{2}(L_{1},L_{2})$ and $N:=\cap_{2}^{\prime
}(L_{1},L_{2})$, choose $K\leq M,N$ and define%
\[
\eta_{L_{1},L_{2}}:=\Phi_{K}^{N}\circ(\Phi_{K}^{M})^{-1}\text{,}%
\]
where the superscript $-1$ means the inverse arrow. Given two choices of $K$,
pass to a common sublattice. Then Eq. \ref{lwup7c} shows that they give the
same map. For a triple of lattices, choose a common sublattice below the three
comparison lattices $K$ and below the two actual choices of $\widehat{\cap
}_{3}$ and $\widehat{\cap}_{3}^{\prime}$. The compatibility established for
the wings $(\mathsf{H})$, together with Eq. \ref{lwup7c}, then gives exactly
the required compatibility of $\eta$ with $\omega$.
\end{proof}

For any lattice $L\hookrightarrow V$ and $g\in\operatorname*{Aut}(V)$,
$g\cdot(L\overset{i}{\hookrightarrow}V):=(L\overset{gi}{\hookrightarrow}V)$.
This defines a left action of $\operatorname*{Aut}(V)$ on $\operatorname*{Gr}%
(V)$.\footnote{Brylinski \cite[\S 2]{MR1474565} proposes the following
viewpoint: Treat $\operatorname*{Gr}(V)$ as a $1$-category: the lattices are
the objects, and for any lattices $L_{1},L_{2}$, $\operatorname*{Hom}%
\nolimits_{\operatorname*{Gr}(V)}(L_{1},L_{2}):=(L_{1}\mid L_{2}%
)\setminus\{0\}$ (where $(L_{1}\mid L_{2})$ is defined via determinant lines
so that speaking of a $0$-section is sensible) are the morphisms. Use $\omega$
to define the composition of morphisms. In this setting, the left action of
$\operatorname*{Aut}(V)$ on $\operatorname*{Gr}(V)$ is a group action on a
$1$-category.} For any $g\in\operatorname*{Aut}(V)$ we write%
\[
g\cdot(L_{1}\mid L_{2}):=(gL_{1}\mid gL_{2})\text{.}%
\]
Moreover, there is an isomorphism%
\[
t_{g}\colon(L_{1}\mid L_{2})\overset{\sim}{\longrightarrow}g(L_{1}\mid L_{2})
\]
which is defined as follows: We return to the auxiliary construction
$(L_{1}\mid L_{2})_{B}$ as in Eq. \ref{lwup1a}. Then, for any lattice
$B\in\operatorname*{Gr}(V)$ with $B\leq L_{i}$ (for $i=1,2$) we get, firstly,
that $gB\leq gL_{i}$, and furthermore isomorphisms%
\[
g\colon\frac{L_{i}}{B}\overset{\sim}{\longrightarrow}\frac{gL_{i}}{gB}%
\]
which, applying the determinant functor $\mathcal{D}$, determine the maps in
the bottom row of%
\begin{equation}%
{\adjustbox{scale=0.89}{\begin{tikzcd}
	& {(L_1 \mid L_2)} && {(gL_1 \mid gL_2)} \\
	{(L_1 \mid L_2)_{C}} &&&& {(gL_1 \mid gL_2)_{C}} \\
	& {(L_1 \mid L_2)_{B}} && {(gL_1 \mid gL_2)_{gB}} \\
	& {\mathcal{D}\left(  \frac{L_{1}}{B}\right)^{-1} \otimes\mathcal{D}%
\left(  \frac{L_{2}}{B} \right)} && {\mathcal{D}\left(  \frac{gL_{1}}%
{gB}\right)^{-1} \otimes\mathcal{D}\left(  \frac{gL_{2}}{gB} \right)}
	\arrow["\sim", from=3-2, to=3-4]
	\arrow[Rightarrow, no head, from=3-2, to=4-2]
	\arrow[Rightarrow, no head, from=3-4, to=4-4]
	\arrow["{\mathcal{D}(g)^{-1}\otimes\mathcal{D}(g)}"', from=4-2, to=4-4]
	\arrow["\Phi"{description}, from=2-1, to=3-2]
	\arrow["\Phi"{description}, from=2-5, to=3-4]
	\arrow["\Phi"{description}, from=2-1, to=1-2]
	\arrow["\Phi"{description}, from=2-5, to=1-4]
	\arrow["\sim"', from=1-2, to=1-4]
\end{tikzcd}}}
\label{l_Diag_Transport}%
\end{equation}
For brevity, we just wrote $\mathcal{D}(g)$, but these apply to $i=1,2$
respectively in the two $\otimes$-factors.\ This sets up the entire lower
square. Now let $C\in\operatorname*{Gr}(V)$ be any lattice such that%
\begin{equation}
C\leq B\qquad C\leq gB\qquad C\leq\cap_{2}(L_{1},L_{2})\qquad C\leq\cap
_{2}(gL_{1},gL_{2})\text{.} \label{lwup8c}%
\end{equation}
Such lattices exist by Theorem \ref{thm_tatecatprops}, and the maps $\Phi$ are
as in Eq. \ref{lwup3a1}. For the top row $(L_{1}\mid L_{2})$ is taken with
respect to whatever lattices we have chosen for $\cap_{2}(L_{1},L_{2})$ in the
proof of Prop. \ref{prop_AdCKFunction}. This definition is independent of the
choice of $C$, in the sense that%
\[%
{\begin{tikzcd}
	&&& {(L_1 \mid L_2)} \\
	{(L_1 \mid L_2)_{D}} && {(L_1 \mid L_2)_{C}} \\
	&&& {(L_1 \mid L_2)_{B}} \\
	&& {}
	\arrow["\Phi"{description}, from=2-3, to=3-4]
	\arrow["\Phi"{description}, from=2-3, to=1-4]
	\arrow["\Phi"{description}, from=2-1, to=1-4]
	\arrow["\Phi"{description}, from=2-1, to=3-4]
	\arrow["\Phi"{description}, from=2-1, to=2-3]
\end{tikzcd}}%
\]
commutes by Eq. \ref{lwup7c}. The definition is also independent of the choice
of $B$: write $t_{g}^{B}:=\mathcal{D}(g)^{-1}\otimes\mathcal{D}(g)\colon
(L_{1}\mid L_{2})_{B}\rightarrow(gL_{1}\mid gL_{2})_{gB}$ for the horizontal
arrow in the third row of Diagram \ref{l_Diag_Transport}. For $B^{\prime}\leq
B$ one has $t_{g}^{B}\circ\Phi_{B^{\prime}}^{B}=\Phi_{gB^{\prime}}^{gB}\circ
t_{g}^{B^{\prime}}$, because $g$ carries the exact sequences $\Sigma
_{B^{\prime}Bi}$ of Eq. \ref{lwup2a} isomorphically onto the corresponding
sequences for $gB^{\prime}\leq gB\leq gL_{i}$, so that Axiom (1) of Definition
\ref{def_DeterminantFunctor}, the naturality of $\kappa$ and Eq. \ref{lwup1}
apply. Together with Eq. \ref{lwup7c} this shows that the top arrow does not
depend on $B$ (for incomparable $B,B^{\prime}$ pass to a common sublattice).

\begin{lemma}
\label{lemma_Transport}For all $g,h\in\operatorname*{Aut}(V)$ and $L_{1}%
,L_{2},L_{3}\in\operatorname*{Gr}(V)$ the following diagrams commute:

\begin{enumerate}
\item The function $\omega$ respects transport by $t_{g}$:%
\[%
{
\begin{tikzcd}
	{(L_1 \mid L_2) \otimes(L_2 \mid L_3)} &&& {(L_1 \mid L_3)} \\
	\\
	{(gL_1 \mid gL_2) \otimes(gL_2 \mid gL_3)} &&& {(gL_1 \mid gL_3)}
	\arrow["{\omega(L_1,L_2,L_3)}", from=1-1, to=1-4]
	\arrow["{t_g(L_1,L_2) \otimes t_g(L_2,L_3)}"', from=1-1, to=3-1]
	\arrow["{t_g(L_1,L_3)}", from=1-4, to=3-4]
	\arrow["{\omega(gL_1,gL_2,gL_3)}"', from=3-1, to=3-4]
\end{tikzcd}
}%
\]

\item The transport respects group multiplication:%
\[%
{
\begin{tikzcd}
	&& {(L_1 \mid L_2)} && \\
	{(hL_1 \mid hL_2)} &&&& {(ghL_1 \mid ghL_2)}
	\arrow["{t_h(L_1,L_2)}"', from=1-3, to=2-1]
	\arrow["{t_{gh}(L_1,L_2)}", from=1-3, to=2-5]
	\arrow["{t_g(hL_1,hL_2)}"', from=2-1, to=2-5]
\end{tikzcd}
}%
\]

\item $t_{g}(L_{1},L_{1})$ is the identity map on $1_{\mathsf{P}}$.
\end{enumerate}
\end{lemma}

\begin{proof}
We only explicitly check (2). Successively build the following commutative
diagram:%
\[%
{\adjustbox{scale=0.86}{
\begin{tikzcd}
	{(L_1 \mid L_2)} &&&& {(ghL_1 \mid ghL_2)} \\
	\\
	&& {(hL_1 \mid hL_2)} \\
	{(L_1 \mid L_2)_{C}} && {(hL_1 \mid hL_2)_{C}} && {(ghL_1 \mid ghL_2)_{C}} \\
	{(L_1 \mid L_2)_{B}} && {(hL_1 \mid hL_2)_{hB}} && {(ghL_1 \mid ghL_2)_{ghB}}
\\
	&& {\mathcal{D}\left(  \frac{hL_{1}}{hB}\right)^{-1} \otimes\mathcal{D}%
\left(  \frac{hL_{2}}{hB} \right)} \\
	\\
	{\mathcal{D}\left(  \frac{L_{1}}{B}\right)^{-1} \otimes\mathcal{D}%
\left(  \frac{L_{2}}{B} \right)} &&&& {\mathcal{D}\left(  \frac{ghL_{1}}%
{ghB}\right)^{-1} \otimes\mathcal{D}\left(  \frac{ghL_{2}}{ghB} \right)}
	\arrow["\sim", from=5-1, to=5-3]
	\arrow[Rightarrow, no head, from=5-1, to=8-1]
	\arrow[Rightarrow, no head, from=5-3, to=6-3]
	\arrow["{{\mathcal{D}(h)^{-1}\otimes\mathcal{D}(h)}}"{description}%
, from=8-1, to=6-3]
	\arrow["\Phi"', from=4-1, to=5-1]
	\arrow["\Phi"', from=4-3, to=5-3]
	\arrow["\Phi", from=4-1, to=1-1]
	\arrow["\Phi", from=4-3, to=3-3]
	\arrow["{t_h}"', from=1-1, to=3-3]
	\arrow["{{\mathcal{D}(g)^{-1}\otimes\mathcal{D}(g)}}"{description}%
, from=6-3, to=8-5]
	\arrow["\sim", from=5-3, to=5-5]
	\arrow["{t_g}"', from=3-3, to=1-5]
	\arrow["\Phi"', from=4-5, to=5-5]
	\arrow["\Phi", from=4-5, to=1-5]
	\arrow[Rightarrow, no head, from=5-5, to=8-5]
	\arrow["{{\mathcal{D}(gh)^{-1}\otimes\mathcal{D}(gh)}}"{description}%
, from=8-1, to=8-5]
	\arrow["{t_{gh}}"{description}, from=1-1, to=1-5]
\end{tikzcd},}
}%
\]
The left and right wings correspond to copies of Diagram
\ref{l_Diag_Transport}, where a chosen lattice $B$ is compared against $hB$
(for $t_{h}$), $hB$ against $ghB$ (for $t_{g}$), and $B$ against $ghB$ (for
$t_{gh}$). Here $B\leq L_{1},L_{2}$ is fixed and $C\in\operatorname*{Gr}(V)$
is chosen below $B$, $hB$, $ghB$, $\cap_{2}(L_{1},L_{2})$, $\cap_{2}%
(hL_{1},hL_{2})$ and $\cap_{2}(ghL_{1},ghL_{2})$ (Thm. \ref{thm_tatecatprops}
(4)), which is legitimate by the independence of the choices of $B$ and $C$
established above. The top part of the diagram essentially just unravels
definitions, and the commutativity of the lower part relies on the
functoriality of $\mathcal{D}$ and of the AU inverse structure $(-)^{-1}$,
i.e., on $\mathcal{D}(gh)=\mathcal{D}(g)\mathcal{D}(h)$.
\end{proof}

Fix $L\in\operatorname*{Gr}(V)$ and $g\in\operatorname*{Aut}(V)$. By
$(\operatorname*{T5})$ applied to the pair $(gL,L)$, the identification
$\kappa$ of $(\operatorname*{T5})$ yields an isomorphism $j_{g}:=\kappa
\colon(L\mid gL)^{-1}\overset{\sim}{\longrightarrow}(gL\mid L)$ such that%
\begin{equation}%
{
\begin{tikzcd}
	{(L \mid gL) \otimes(gL \mid L)} && {(L \mid L)} \\
	{(L \mid gL) \otimes(L \mid gL)^{-1}} && 1
	\arrow["{\omega(L,gL,L)}", from=1-1, to=1-3]
	\arrow[equals, nfold, from=1-3, to=2-3]
	\arrow["{1 \otimes j_g}", from=2-1, to=1-1]
	\arrow["{p_{(L\mid gL)}}"', from=2-1, to=2-3]
\end{tikzcd}
}
\label{l_hdc3}%
\end{equation}
holds. Since $(L\mid gL)\otimes-$ is an equivalence by Prop. \ref{prop_sinh}
(3), $j_{g}$ is the unique isomorphism with this property.

\subsubsection{Naturality of the Construction\label{subsect_Naturality}}

Finally, all our constructions are natural up to canonical isomorphism, but
natural in a rather involved sense. We spell it out, given the extensive
amount of data that we have accumulated along the way.

Suppose $\varphi\colon\mathcal{C}^{\prime}\rightarrow\mathcal{C}$ is an exact
functor between zero-strict, idempotent complete, exact
categories\footnote{such a functor must send the strict zero of $\mathcal{C}%
^{\prime}$ to the one of $\mathcal{C}$} and $\psi\in\operatorname*{Hom}%
\nolimits^{\otimes}(\mathsf{P}^{\prime},\mathsf{P})$ a morphism of unit-strict
Picard groupoids, such that

\begin{enumerate}
\item the pair $(\varphi,\psi)$ induces a morphism of determinant functors
$\psi\circ\mathcal{D}^{\prime}\rightarrow\mathcal{D}\circ\varphi$ in
$\det(\mathcal{C}^{\prime},\mathsf{P})$, i.e., the diagram%
\[%
{
\begin{tikzcd}
	{\mathcal{C}^{\prime\times}} && {(\mathsf{P}',\otimes')} \\
	{\mathcal{C}^{\times}} && {(\mathsf{P},\otimes)}
	\arrow["{\mathcal{D}'}", from=1-1, to=1-3]
	\arrow["\varphi"', from=1-1, to=2-1]
	\arrow["\psi", from=1-3, to=2-3]
	\arrow["{\mathcal{D}}"', from=2-1, to=2-3]
\end{tikzcd}
}%
\]
commutes up to a natural isomorphism which is compatible with the isomorphisms
of Eq. \ref{lrio1} attached to exact sequences $\Sigma$ and with $z$,

\item $\mathsf{P}^{\prime},\mathsf{P}$ are each equipped with strictly
reflexive AU\ inverse structures, and

\item $\psi$ is natural in the AU\ inverse structures, i.e.,%
\[%
{
\begin{tikzcd}
	{(\mathsf{P}',\otimes')} && {(\mathsf{P}',\otimes'^{\operatorname{op} })}
&& {(\mathsf{P}',\otimes')} \\
	{(\mathsf{P},\otimes)} && {(\mathsf{P},\otimes^{\operatorname{op} })}
&& {(\mathsf{P},\otimes)}
	\arrow["{(-)^{-1}}"', from=1-1, to=1-3]
	\arrow["{\operatorname{id}_{\mathsf{P}' }}%
", shift left=2, curve={height=-12pt}, from=1-1, to=1-5]
	\arrow["\psi"', from=1-1, to=2-1]
	\arrow["{(-)^{-1}}"', from=1-3, to=1-5]
	\arrow["{\psi^{\operatorname{op} }}", from=1-3, to=2-3]
	\arrow["\psi", from=1-5, to=2-5]
	\arrow["{(-)^{-1}}", from=2-1, to=2-3]
	\arrow["{\operatorname{id}_{\mathsf{P} }}%
"', shift right=2, curve={height=12pt}, from=2-1, to=2-5]
	\arrow["{(-)^{-1}}", from=2-3, to=2-5]
\end{tikzcd}
}%
\]
and $\psi$ carries the structure maps $t^{\prime},p^{\prime}$ of the AU
inverse structure of $\mathsf{P}^{\prime}$ to those of $\mathsf{P}$, i.e.,
$t_{\psi X}\circ\kappa_{\psi}=u\circ\psi(t_{X}^{\prime})$ and $p_{\psi X}%
\circ\kappa_{\psi}=u\circ\psi(p_{X}^{\prime})$, where $\kappa_{\psi}$ denotes
the monoidal structure of the functor $\psi$ and $u\colon\psi(1_{\mathsf{P}%
^{\prime}})\overset{\sim}{\rightarrow}1_{\mathsf{P}}$ its unit isomorphism.
\end{enumerate}

By the $2$-functoriality of $\mathsf{Ind}^{a}$ and $\mathsf{Pro}^{a}$, the
exact functor $\varphi$ induces an exact functor $\mathsf{Tate}^{el}%
(\mathcal{C}^{\prime})\rightarrow\mathsf{Tate}^{el}(\mathcal{C})$ \cite[Prop.
5.16]{MR3510209}, still denoted by $\varphi$, which sends lattices to
lattices. Pick $V\in\mathsf{Tate}^{el}(\mathcal{C}^{\prime})$, then there is
an induced map $\operatorname*{Gr}(V)\rightarrow\operatorname*{Gr}(\varphi
V)$, sending a lattice $L\hookrightarrow V$ to $\varphi L\hookrightarrow
\varphi V$ (which is again a lattice), $\operatorname*{Aut}(V)\rightarrow
\operatorname*{Aut}(\varphi V)$, and we get canonical isomorphisms
$\eta_{L_{1},L_{2}}\colon\psi(L_{1}\mid L_{2})^{\prime}\overset{\sim
}{\longrightarrow}(\varphi L_{1}\mid\varphi L_{2})$ such that%
\begin{align*}
\eta\circ\psi(t_{g}^{\prime})  &  =t_{\varphi g}\circ\eta\qquad\text{and}\\
\eta\circ\psi\omega^{\prime}(L_{1},L_{2},L_{3})  &  =\omega(\varphi
L_{1},\varphi L_{2},\varphi L_{3})\circ(\eta\otimes\eta)\circ\kappa_{\psi}%
\end{align*}
for all $g\in\operatorname*{Aut}(V)$ and lattices $L_{1},L_{2},L_{3}%
\in\operatorname*{Gr}(V)$, where $(-\mid-)^{\prime}$, $\omega^{\prime}$,
$t_{g}^{\prime}$ denote the constructions for $V$ with respect to
$\mathcal{D}^{\prime}$. This follows by applying $\psi$ to the construction in
the proof of Proposition \ref{prop_AdCKFunction}: by (1) and (3), $\psi$
carries the maps $\Phi_{A}^{B}$ of Eq. \ref{lwup3b} formed with respect to
$\mathcal{D}^{\prime}$ to those formed with respect to $\mathcal{D}$, up to
the identifications $\psi\mathcal{D}^{\prime}(-)\cong\mathcal{D}(\varphi-)$
and $\varphi(B/A)\cong\varphi B/\varphi A$, so that $\eta$ can be defined over
a common sublattice $K\leq\varphi\cap_{2}^{\prime}(L_{1},L_{2}),\cap
_{2}(\varphi L_{1},\varphi L_{2})$ exactly as in Step 6 of that proof, and the
asserted compatibilities follow from Eq. \ref{lwup7c} and the compatibility of
the $\Phi$-maps with the cancellation of two-sided inverses established there.
Analogously for Lemma \ref{lemma_Transport}.


\subsection{Picard Stacks}

Below, we write $X_{[0,1]}:=(X_{\leq1})_{\geq0}\cong(X_{\geq0})_{\leq1}$ for
the (co-)truncation to degrees $[0,1]$, see \cite[\S 1.2.1 and Prop.
1.2.1.10]{LurieHA}. Truncation and co-truncation commute. We run this
construction on sheaves, but it is equivalent to sheafification of the
sectionwise (co-)truncation intrinsic to spectra $\mathsf{Sp}$ \cite[Example
2.2]{MR4296353}.\footnote{Oftentimes, people write $\tau_{\geq0},\tau_{\leq1}$
instead, but we shall avoid this because we had already used $\tau$ for our
topology.}

Write $\mathsf{PicStk}$ for the $\infty$-category of Picard stacks on perfect
$\mathbb{F}_{q}$-algebras. This refers, equivalently,

\begin{itemize}
\item to $\tau$-sheaves of Picard groupoids, or

\item to $\tau$-sheaves of connective spectra $X$ with $X\simeq X_{[0,1]}$,
i.e., hypercomplete sheaves of $1$-truncated connective spectra.\footnote{For
truncated objects, all sheaves are automatically hypercomplete \cite[Lemma
6.5.2.9]{MR2522659}.}
\end{itemize}

One can, and we will, regard $\mathsf{PicStk}$ as living inside the $\infty
$-category of sheaves of connective spectra $\mathsf{Shv}(\mathsf{Sp}_{\geq
0})$. There, they are the $1$-truncated objects and sections will still be
connective and $1$-truncated, hence Picard groupoids.

\begin{remark}
\label{warning_Connective_Spectra_and_PicGroupoids}If one decides to model
$\mathsf{PicStk}$ inside the category of sheaves of \emph{all} spectra, even a
sheaf whose stalks are concentrated in degrees $[0,1]$ can have sections in
arbitrarily low degrees, so sections cannot always be interpreted as a Picard groupoid.
\end{remark}

For every Picard stack $X$ we get homotopy sheaves $\underline{\pi}_{m}X$ for
$m=0,1$ which are sheaves of abelian groups. For a fiber sequence $X^{\prime
}\rightarrow X\rightarrow X^{\prime\prime}$ of Picard stacks, one obtains an
exact sequence of homotopy sheaves%
\[
0\rightarrow\underline{\pi}_{1}X^{\prime}\rightarrow\underline{\pi}%
_{1}X\rightarrow\underline{\pi}_{1}X^{\prime\prime}\rightarrow\underline{\pi
}_{0}X^{\prime}\rightarrow\underline{\pi}_{0}X\rightarrow\underline{\pi}%
_{0}X^{\prime\prime}%
\]
which has no reason to be exact on the right (for the same reason as in Remark
\ref{warning_Connective_Spectra_and_PicGroupoids}). For every abelian sheaf
$A$, write $HA$ for the Eilenberg--Mac Lane Picard stack. Every $X$ can be
realized as a fiber in the stable $\infty$-category of sheaves of spectra,%
\begin{equation}
X\simeq\operatorname*{fib}\nolimits_{\mathsf{Shv}(\mathsf{Sp})}\left(
\varepsilon\colon H(\underline{\pi}_{0}X)\longrightarrow\Sigma^{2}%
H(\underline{\pi}_{1}X)\right)  \text{,} \label{l_b_1_5}%
\end{equation}
where $\varepsilon$ is the (sheaf-theoretic\footnote{It belongs to the
Postnikov tower intrinsic to \textit{sheaves of} Picard groupoids, while the
ordinary stable $k$-invariant of Definition
\ref{def_Stable_k_invariant_of_a_point}\ is the one intrinsic to Picard
groupoids (or Picard stacks over a single point $\{\ast\}$). Neither is a
stable $\infty$-category, but it is usually called \textquotedblleft
stable\textquotedblright\ because it could be computed in sheaves of all
spectra, and\ to distinguish it from the Postnikov tower of the associated
(sheaves of) \textit{spaces}.}) \emph{stable }$k$\emph{-invariant}. If $A,B$
are abelian sheaves, there is an exact sequence%
\begin{equation}
\operatorname*{Ext}\nolimits_{\mathsf{Shv}(\mathsf{Ab})}^{2}%
(A,B)\longrightarrow\pi_{0}\operatorname*{Hom}\nolimits_{\mathsf{Shv}%
(\mathsf{Sp}_{\geq0})}(HA,\Sigma^{2}HB)\overset{\varepsilon}{\longrightarrow
}\operatorname*{Hom}\nolimits_{\mathsf{Shv}(\mathsf{Ab})}%
(A/2,B)\longrightarrow\operatorname*{Ext}\nolimits_{\mathsf{Shv}(\mathsf{Ab}%
)}^{3}(A,B)\text{,} \label{l_Breen_Seq}%
\end{equation}
following Breen \cite[\S 7.9, 7.9.2]{MR1301844}. The arrow $\varepsilon$ has
several descriptions, and we use two of them. Let $\eta\in\pi_{1}\mathbb{S}$,
i.e., $\Sigma\mathbb{S}\overset{\eta}{\rightarrow}\mathbb{S}$, be the Hopf element:

\begin{itemize}
\item Regard $\varepsilon$ as defining a sheaf of Picard groupoids $X$. Now we
adapt Definition \ref{def_Stable_k_invariant_of_a_point} to the sheaf setting.
Pick $y\in(\underline{\pi}_{0}X)(R)$, locally represented by an object $Y$.
Then $\varepsilon$ sends $y$ to the signature of $Y$: tensor the self-symmetry%
\[
s_{Y,Y}\colon Y\otimes Y\rightarrow Y\otimes Y
\]
with the identity of $(Y\otimes Y)^{-1}$ and transport the resulting
automorphism of $(Y\otimes Y)\otimes(Y\otimes Y)^{-1}$ along $p_{Y\otimes Y}$
to an automorphism of the tensor unit $1_{X(R)}$, as in Eq. \ref{lwup6a}. By
naturality of $s$, this does not depend on the choice of $Y$, and these local
sections glue to a section of $\underline{\pi}_{1}X$.

\item Regard $X$ as a sheaf of spectra. Pick $y\in(\underline{\pi}_{0}X)(R)$
and regard it locally on a suitable cover $(R_{\alpha})$ as a collection of
morphisms $\mathbb{S}\rightarrow X(R_{\alpha})$. Then $\varepsilon$ sends this
to the local sections $\Sigma\mathbb{S}\overset{\eta}{\rightarrow}%
\mathbb{S}\rightarrow X(R_{\alpha})$, glueing to a section of $(\underline{\pi
}_{1}X)(R)$.
\end{itemize}

\begin{example}
If we work in a site with a single point and the trivial topology, the
category of abelian sheaves is just the category of abelian groups and
$\operatorname*{Ext}\nolimits^{m}(A,B)=0$ for all $m\geq2$ so that the stable
$k$-invariant is really just a morphism $A/2\rightarrow B$.
\end{example}

\begin{example}
[Ungraded $A$-torsors]If $A$ is an abelian sheaf, write $\operatorname*{B}A$
for $\Sigma HA$. This has a concrete model:%
\begin{align*}
\operatorname*{B}A\colon\mathsf{Alg}_{\mathbb{F}_{q}}^{\operatorname*{perf}}
&  \longrightarrow\text{Picard groupoids}\\
R  &  \longmapsto(A\text{-torsors},\otimes)
\end{align*}
(1) The value on each $R$ is the category of $\tau$-sheaves $F$ with an
$A$-action%
\[
A\times F\longrightarrow F
\]
(as sheaves) such that $A\times F\rightarrow F\times F$ is an isomorphism and
$F$ admits sections $\tau$-locally, i.e., $F$ is an $A$-torsor, (2) the maps
are $A$-equivariant morphisms, and (3) the symmetric monoidal structure
$F\otimes F^{\prime}$ is defined to be the sheafification of the section-wise
$A(R)$-set $F(R)\times^{A(R)}F^{\prime}(R)$\thinspace$:=\left(  F(R)\times
F^{\prime}(R)\right)  /\sim$ with the anti-diagonal equivalence relation
$(f,f^{\prime})\sim(af,a^{-1}f^{\prime})$ and%
\[
a\times\lbrack f,f^{\prime}]:=[a\cdot f,f^{\prime}]=[f,a\cdot f^{\prime
}]\text{.}%
\]
Its symmetry constraint is the na\"{\i}ve swap of factors%
\begin{align*}
F(R)\times^{A(R)}F^{\prime}(R)  &  \longrightarrow F^{\prime}(R)\times
^{A(R)}F(R)\\
(a,b)  &  \longmapsto(b,a)
\end{align*}

\end{example}

\begin{example}
[$\mathbb{Z}$-graded lines]\label{example_ZGradedPicardLines}Suppose $X$ is a
scheme. Write $\mathcal{P}ic^{\mathbb{Z}}(X)$ for the groupoid whose objects
are pairs $(L,n)$, where $L$ is an invertible sheaf and $n$ a locally constant
$\mathbb{Z}$-valued function, i.e., a section of $H_{\operatorname*{Zar}}%
^{0}(X,\mathbb{Z})$. Morphisms $(L^{\prime},n^{\prime})\rightarrow(L,n)$ only
exist if $n^{\prime}=n$ and are then given by $\mathcal{O}_{X}$-linear
isomorphisms $L^{\prime}\overset{\sim}{\rightarrow}L$. Set up a monoidal
structure by defining%
\[
(L,n)\otimes(L^{\prime},n^{\prime}):=(L\otimes_{\mathcal{O}_{X}}L^{\prime
},n+n^{\prime})
\]
with inverse $(L,n)^{-1}:=(\mathcal{H}om_{\mathcal{O}_{X}}(L,\mathcal{O}%
_{X}),-n)$. A symmetry constraint is provided by%
\begin{align*}
s_{(L,n),(L^{\prime},n^{\prime})}\colon(L,n)\otimes(L^{\prime},n^{\prime})  &
\longrightarrow(L^{\prime},n^{\prime})\otimes(L,n)\\
w\otimes w^{\prime}  &  \longmapsto(-1)^{n\cdot n^{\prime}}\,w^{\prime}\otimes
w\text{,}%
\end{align*}
where $(-1)^{n\cdot n^{\prime}}$ is a locally constant function, possibly
depending on the connected component. The map $\varepsilon$ is $\varepsilon
(L,n)=(-1)^{n^{2}}=(-1)^{n}$.
\end{example}

Now consider $R\mapsto(\mathcal{P}ic^{\mathbb{Z}},\otimes)$ on $\mathsf{Alg}%
_{\mathbb{F}_{q}}^{\operatorname*{perf}}$, equipped with the $\tau$-topology.
By \cite[Prop. 5.2]{MR3674218} this renders $(\mathcal{P}ic^{\mathbb{Z}%
},\otimes)$ a Picard stack for the $v$-topology, hence for $\tau$, with
homotopy sheaves $\underline{\pi}_{0}(\mathcal{P}ic^{\mathbb{Z}},\otimes
)\cong\mathbb{Z}$ and $\underline{\pi}_{1}(\mathcal{P}ic^{\mathbb{Z}}%
,\otimes)\cong\mathbb{G}_{m}$. The signature $\varepsilon$ is a morphism of
sheaves%
\[
\underline{\pi}_{0}(\mathcal{P}ic^{\mathbb{Z}},\otimes)/2\longrightarrow
\left.  _{2}\underline{\pi}_{1}(\mathcal{P}ic^{\mathbb{Z}},\otimes)\right.
\cong\mu_{2}\subset\mathbb{G}_{m}\text{.}%
\]

\begin{proposition}
\label{prop_PicStack_StrictlyReflexive}For a Picard stack $(\mathsf{P}%
,\otimes)$ there is a fiber sequence%
\[
(\widetilde{\mathsf{P}},\widetilde{\otimes})\longrightarrow(\mathsf{P}%
\times\mathsf{P},\otimes_{\mathsf{P}\times\mathsf{P}})\overset{\Phi
}{\longrightarrow}(\mathsf{P},\otimes)\text{,}%
\]
natural in morphisms of Picard stacks,

\begin{enumerate}
\item intrinsic to the $\infty$-category of Picard stacks, and also

\item intrinsic to sheaves of spectra.
\end{enumerate}

The first functor is, section-wise $(X,X^{-1},t_{X},p_{X})\mapsto(X,X^{-1})$.
By $(\widetilde{\mathsf{P}},\widetilde{\otimes})$ we refer to the
sheafification of the construction of Theorem
\ref{thm_Strictification_of_AU_inverse_structure}. The Picard stack
$(\widetilde{\mathsf{P}},\widetilde{\otimes})$ is strictly reflexive in the
sense that double inversion composes to the identity as a morphism of Picard stacks.
\end{proposition}

\begin{proof}
By Prop. \ref{prop_Inversion_strictification_as_a_kernel} we get a
section-wise fiber sequence in Picard groupoids, and sheafification preserves
fiber sequences. In fact, no sheafification is needed: the forgetful functor
$(\widetilde{\mathsf{P}},\widetilde{\otimes})\rightarrow(\mathsf{P},\otimes)$
of Theorem \ref{thm_Strictification_of_AU_inverse_structure} is a section-wise
equivalence of presheaves of Picard groupoids, and descent is invariant under
section-wise equivalences, so $(\widetilde{\mathsf{P}},\widetilde{\otimes})$
is a Picard stack as soon as $(\mathsf{P},\otimes)$ is.
\end{proof}

\subsubsection{Reducing Automorphisms mod $m$%
\label{subsect_Reduce_PicardStack_Pi1Modm}}

For line bundles, one can consider%
\[
\mathbb{Z}/m(1)\longrightarrow\mathbb{G}_{m}\overset{\cdot m}{\longrightarrow
}\mathbb{G}_{m}\text{.}%
\]
If $\tau$ is \'{e}tale (and $m$ coprime to all residue characteristics), fppf
or finer, this is a short exact sequence of sheaves, inducing the first $\tau
$-Chern class $c_{1}\colon H^{1}(R,\mathbb{G}_{m})\longrightarrow
H^{2}(R,\mathbb{Z}/m(1))$. However, in topologies $\tau$ where multiplication
by $m$ is not a sheaf epimorphism onto $\mathbb{G}_{m}$, one can meaningfully
consider $\mathbb{G}_{m}/_{\tau}m\mathbb{G}_{m}$-torsors. If one wishes to
formulate this in terms of Picard stacks, taking $\operatorname*{cofib}%
\nolimits_{\mathsf{PicStk}}(\mathcal{P}ic^{\mathbb{Z}}\overset{\cdot
m}{\longrightarrow}\mathcal{P}ic^{\mathbb{Z}})$ is perhaps stronger than what
one intends to consider. For example, it would also reduce the $\mathbb{Z}%
$-grading to a mere $\mathbb{Z}/m$-grading.

One can, however, merely run the mod $m$ reduction in the $\underline{\pi}%
_{1}$-piece of the Postnikov tower. This amounts to the following functorial operation.

\begin{definition}
\label{def_Reduce_PicardStack_Pi1Modm}Suppose $X$ is a Picard stack on a site
and $m\geq1$ some integer. If it is given as in Eq. \ref{l_b_1_5}, there is a
natural mod $m$ reduction map of the sheaf of abelian groups%
\[
r\colon\underline{\pi}_{1}(X)\longrightarrow\underline{\pi}_{1}(X)/m\text{,}%
\]
inducing a morphism of Eilenberg--Mac Lane sheaves, so that we may
post-compose $\varepsilon$ (of Eq. \ref{l_b_1_5}) with $r$, defining%
\[
\left[  X\right]  _{/m}:=\operatorname*{fib}\nolimits_{\mathsf{Shv}%
(\mathsf{Sp})}\left(  H(\underline{\pi}_{0}X)\overset{r\circ\varepsilon
}{\longrightarrow}\Sigma^{2}H(\underline{\pi}_{1}(X)/m)\right)
\]
along with a natural morphism $r^{\prime}\colon X\longrightarrow\left[
X\right]  _{/m}$. Equivalently, if we write $\delta$ for $\Sigma^{-1}$ of the
connecting map of the fiber in Eq. \ref{l_b_1_5}, one can define the same
object as the pushout%
\[%
{
\begin{tikzcd}
	{\Sigma H(\underline{\pi}_{1}X)} & X \\
	{\Sigma H(\underline{\pi}_{1}(X)/m)} & {\left[  X\right]_{/m}}
	\arrow["\delta", from=1-1, to=1-2]
	\arrow["r"', from=1-1, to=2-1]
	\arrow["{r'}", from=1-2, to=2-2]
	\arrow[from=2-1, to=2-2]
\end{tikzcd}
}%
\]
intrinsic to $\mathsf{PicStk}$, identifying the natural map $r^{\prime}$ as
the pushout of $r$.
\end{definition}

The construction is natural in $X$, and one can also formulate it as an
adjunction between $\mathsf{PicStk}_{/m}\mathsf{\rightleftarrows PicStk}$,
where $\mathsf{PicStk}_{/m}$ is the full subcategory of Picard stacks whose
$\underline{\pi}_{1}$-sheaf is a sheaf of $\mathbb{Z}/m$-modules.

\begin{example}
$\left[  \mathcal{P}ic^{\mathbb{Z}}\right]  _{/m}$ is the sheafification of
the Picard prestack of $\mathbb{Z}$-graded line bundles $(L,n)$ where an
isomorphism $(L^{\prime},n^{\prime})\rightarrow(L,n)$ exists if and only if
$n^{\prime}=n$ and there is an isomorphism $x\colon L^{\prime}\overset{\sim
}{\rightarrow}L$, but we only remember this morphism up to $m$-th powers, so
the automorphism group of a line bundle on a scheme $X$ becomes $(\mathbb{G}%
_{m}/m\mathbb{G}_{m})(X)$ and it depends on $\tau$ whether this is trivial,
e.g. for $\tau=\operatorname*{Zar},\operatorname*{Nis}$ it carries structure,
for the \'{e}tale topology it depends on whether $(m,p)=1$, while for the
$\operatorname*{fppf}$ topology it always vanishes.
\end{example}

\begin{example}
For $G$-torsors $\operatorname*{B}G$ for some commutative group scheme $G$,
the Picard stack $\left[  \operatorname*{B}G\right]  _{/m}$ agrees with
$\operatorname*{cofib}\nolimits_{\mathsf{PicStk}}(\operatorname*{B}%
G\overset{\cdot m}{\longrightarrow}\operatorname*{B}G)$.
\end{example}

\subsection{Central extension for determinant
functors\label{sect_General_Construction_Central_Extension}}

Instead of directly constructing a central extension of the Witt vector loop
group $L\operatorname*{SL}\nolimits_{d}$, we follow the classical path to
construct the extension on a huge surrounding group. In the literature, the
classical loop analogue for $R\mapsto\operatorname*{SL}\nolimits_{d}(R((t)))$
appears under various names, as a Fredholm group like construction or
Heisenberg extension \cite[\S 3]{MR1988970}, \cite[\S 6.6]{MR2181808}. We must
diverge from this a bit as Witt vectors over $R$ are not an $R$-module, so we
shall work with ind-pro limits of finite length Witt vectors. While the
construction fits into the picture of Tate objects, we do not get a Tate
$R$-module in the sense of \cite[\S 2.11]{MR1988970} or \cite[\S 3]{MR2181808}.

Suppose $V\in\mathsf{Tate}^{el}(\mathcal{C})$, and fix a lattice
$L\in\operatorname*{Gr}(V)$, the \emph{standard} (or \emph{reference}%
)\ \emph{lattice}. We keep the setting and the choices of Prop.
\ref{prop_AdCKFunction}.

\begin{definition}
Let $\operatorname*{Aut}\nolimits^{0}(V)\subseteq\operatorname*{Aut}(V)$ be
the subset of automorphisms $g\in\operatorname*{Aut}(V)$ such that $(L\mid
gL)$ is isomorphic to $1_{\mathsf{P}}$.
\end{definition}

\begin{lemma}
\label{lemma_Aut0_is_subgroup_indep_of_L}$\operatorname*{Aut}\nolimits^{0}(V)$
is a subgroup of $\operatorname*{Aut}(V)$ and does not depend on the choice of
$L$ (the choice of the determinant functor $\mathcal{D}\colon\mathcal{C}%
^{\times}\rightarrow(\mathsf{P},\otimes)$ in Prop. \ref{prop_AdCKFunction},
however, plays a big role).
\end{lemma}

\begin{proof}
By $\omega$ and $t_{g}$, the map $g\mapsto\lbrack(L\mid gL)]\in\pi
_{0}(\mathsf{P},\otimes)$ is a group homomorphism, so $\operatorname*{Aut}%
\nolimits^{0}(V)$ is indeed a subgroup, and it does not depend on $L$: for
another lattice $L^{\prime}$ we have $(L^{\prime}\mid gL^{\prime}%
)\cong(L^{\prime}\mid L)\otimes(L\mid gL)\otimes(gL\mid gL^{\prime})$ with
$(gL\mid gL^{\prime})\overset{\sim}{\longrightarrow}(L\mid L^{\prime})$ via
$t_{g}$ and the natural isomorphism $(L^{\prime}\mid L)\otimes(L\mid
L^{\prime})\overset{\sim}{\longrightarrow}1_{\mathsf{P}}$.
\end{proof}

\begin{lemma}
\label{lemma_Sufficient_Criterion_g_in_Aut0}We have $\left\{  \left.
g\in\operatorname*{Aut}(V)\right\vert 1=\overline{g}\in K_{1}(\mathsf{Tate}%
^{el}(\mathcal{C}))\right\}  \subseteq\operatorname*{Aut}\nolimits^{0}(V)$,
i.e., automorphisms of Tate objects which vanish in $K_{1}$ lie in
$\operatorname*{Aut}\nolimits^{0}$.
\end{lemma}

\begin{proof}
We pick an auxiliary lattice $B$ such that $L,gL\leq B$. By
$(\operatorname*{T1})$ we have%
\[
\omega(L,gL,B)\colon(L\mid gL)\otimes\mathcal{D}(B/gL)\overset{\sim
}{\longrightarrow}\mathcal{D}(B/L)
\]
so that $(L\mid gL)$ is isomorphic to $1_{\mathsf{P}}$ if and only if
$\mathcal{D}(B/gL)\cong\mathcal{D}(B/L)$, and since every determinant functor
factors over the universal determinant, truncated $K$-theory, this will surely
hold once%
\begin{equation}
\lbrack B/gL]-[B/L] \label{l_hx6}%
\end{equation}
is the zero class in $K_{0}(\mathcal{C})$, and by Sho Saito's delooping
$K_{0}(\mathcal{C})\cong K_{1}(\mathsf{Tate}^{el}\mathcal{C})$ this happens
iff the class of $[g]$ is zero in $K_{1}(\mathsf{Tate}^{el}\mathcal{C})$, see
\cite[Theorem 1.2]{MR3317759} for the isomorphism and the discussion right
before Example 3.25 in \cite[p. 1077]{MR3782417} for the formula in Eq.
\ref{l_hx6}, computing the $K_{0}$-class from the automorphism $g$.
\end{proof}

If $\pi_{0}(\mathsf{P},\otimes)=0$, so that all objects in $\mathsf{P}$ are
pairwise isomorphic, we have equality $\operatorname*{Aut}\nolimits^{0}%
(V)=\operatorname*{Aut}(V)$.

\begin{definition}
\label{def_Central_Ext_Aut0}Define a group%
\[
\widehat{\operatorname*{Aut}\nolimits^{0}(V)}:=\left\{  (g,\alpha)\left\vert
g\in\operatorname*{Aut}\nolimits^{0}(V),\alpha\colon1_{\mathsf{P}%
}\overset{\sim}{\longrightarrow}(L\mid gL)\right.  \right\}
\]
with $(g,\alpha)(h,\beta):=(gh,\gamma)$, where $\gamma$ is defined so that%
\[%
{
\begin{tikzcd}
	&& {(L \mid gL) \otimes(L \mid hL)} & \\
	{1_{\mathsf{P}} \otimes1_{\mathsf{P}}} &&& {(L \mid gL) \otimes(gL \mid ghL)}
\\
	{1_{\mathsf{P}}} &&& {(L \mid ghL)}
	\arrow["{1 \otimes t_g}", from=1-3, to=2-4]
	\arrow["{\alpha\otimes\beta}", from=2-1, to=1-3]
	\arrow[equals, nfold, from=2-1, to=3-1]
	\arrow["{\omega(L,gL,ghL)}", from=2-4, to=3-4]
	\arrow["\gamma"', from=3-1, to=3-4]
\end{tikzcd}
}%
\]
commutes. The inverse is $(g,\alpha)^{-1}:=(g^{-1},t_{g^{-1}}\circ j_{g}%
\circ\alpha^{-1})$, where $\alpha^{-1}$ is the AU inverse structure applied to
$\alpha$ and $j_{g}$ as in Diagram \ref{l_hdc3},%
\[%
{
\begin{tikzcd}
	{1_{\mathsf{P} }^{-1}} && {(L \mid gL)^{-1}} && {(gL \mid L)} && {(L \mid
g^{-1} L)}.
	\arrow["{\alpha^{-1}}", from=1-1, to=1-3]
	\arrow["{j_g}", from=1-3, to=1-5]
	\arrow["{t_{g^{-1}}}", from=1-5, to=1-7]
\end{tikzcd}
}%
\]
and recall that $1_{\mathsf{P}}^{-1}=1_{\mathsf{P}}$ in our conventions. Thus,
under multiplication $(g,\alpha)(g,\alpha)^{-1}=(e,\operatorname*{id}%
)$.\footnote{In the classical literature, where $(L\mid gL)$ is a determinant
line, the element $\alpha$ of the pair $(g,\alpha)$ is usually chosen to be a
non-zero section of the top exterior power, e.g., Kac--Peterson \cite[\S 5a]%
{MR619827}, Kapranov--Vasserot \cite[(5.3.6)]{MR2332353} or
Arbarello--de\ Concini--Kac \cite[\S 5]{MR1013132} both proceed this way,
writing \textquotedblleft$a\in(A\mid gA),a\neq0$\textquotedblright. The shift
of perspective is that a section exists once one may trivialize the line, and
then choosing a non-zero section generalizes to fixing such a trivialization.
For a determinant line, visualize this as mapping $1$ of the trivial line to
the non-zero section. Brylinski \cite[Prop. 1.2]{MR1474565} already formulates
the extension as we do it here.}
\end{definition}

There is an exact sequence of groups%
\begin{equation}
1\longrightarrow\pi_{1}(\mathsf{P},\otimes)\longrightarrow
\widehat{\operatorname*{Aut}\nolimits^{0}}(V)\longrightarrow
\operatorname*{Aut}\nolimits^{0}(V)\longrightarrow1 \label{l_C6}%
\end{equation}
sending $(g,\alpha)$ to $g$.

\begin{proof}
Associativity of the multiplication follows from $(\operatorname*{T3})$ and
the compatibility of transport with $\omega$, $(\operatorname*{T4})$ gives the
identity $(e,\operatorname*{id})$. The asserted right inverse follows from Eq.
\ref{l_hdc3} and the naturality of $p$, namely
\[
p_{(L\mid gL)}\circ(\alpha\otimes\alpha^{-1})=p_{1_{\mathsf{P}}}%
=\operatorname*{id}\nolimits_{1_{\mathsf{P}}}\text{,}%
\]
where $\alpha^{-1}$ denotes AU inversion as above. An associative monoid in
which every element has a right inverse is a group. Finally, for
$f\in\operatorname*{Aut}_{\mathsf{P}}(1_{\mathsf{P}})$, strict units,
$(\operatorname*{T4})$ and $t_{g}(L,L)=\operatorname*{id}$ give
\[
(e,f)(g,\alpha)=(g,\alpha\circ f)=(g,\alpha)(e,f)\text{.}%
\]
Thus, the extension is indeed central.
\end{proof}

\section{Construction of the Hilbert Picard
stack\label{sect_Construction_of_Hilbert_Picard_Stack}}

Let $\tau$ be any topology on perfect $\mathbb{F}_{q}$-algebras $\mathsf{Alg}%
_{\mathbb{F}_{q}}^{\operatorname*{perf}}$ which is at least as fine as the
Zariski topology and at most as fine as the $v$-topology. As the $v$-topology
is subcanonical, so are all coarser topologies, hence so must be $\tau$.
Below, we use calligraphic letters as in $\mathcal{F}$ to denote the
sheafification of a presheaf $F$, always with respect to the topology $\tau$.
We call sheaves with values in Picard groupoids \emph{Picard stacks},
following Deligne's terminology. \footnote{So we will speak of
\textit{sheafification} where other literature would talk about
\textit{stackification}.}

\subsection{The main computations}

We write $\operatorname*{Perf}_{Z}X$ for the stable $\infty$-category of
perfect complexes on $X$ with support in the closed subset $Z\subseteq X$.
Said differently, these are perfect complexes on $X$ which become acyclic
after pulling them back to the open complement $X\setminus Z$. We also write
$\operatorname*{Perf}X$ if there is no support condition, i.e.,
$\operatorname*{Perf}X=\operatorname*{Perf}_{X}X$, or $\operatorname*{Perf}R$
for $R$ a ring, when it feels cumbersome to introduce notation for its
attached affine scheme $\operatorname*{Spec}R$.

\begin{lemma}
\label{lemma_critical_devissage}Restriction of scalars along the reduction
$W_{\mathcal{O}}(R)\rightarrow R$ modulo $\pi$ induces an isomorphism%
\[
i_{\ast}\colon K(R)\overset{\sim}{\longrightarrow} K_{(\pi)}\left(
W_{\mathcal{O}}(R)\right)  \text{.}%
\]
We write $\Xi$ for its inverse.
\end{lemma}

This generalizes Bhatt--Scholze \cite[Corollary 5.6]{MR3674218}. For $e=1$ or
unramified Witt vectors, we can directly cite Antieau--Mathew--Morrow
\cite[Prop. 5.5]{MR4574230} since then $R\rightarrow W_{\mathcal{O}%
}(R)/pW_{\mathcal{O}}(R)$ is smooth. For $e>1$, we adapt their proof so that
it works for $W_{\mathcal{O}}$ instead of $W$.

\begin{proof}
(1) Non-connective $K$-theory is a localizing invariant in the sense of
\cite{MR3070515}. Let $\mathsf{AffSch}_{R}$ be the category of affine schemes
$f\colon S\rightarrow\operatorname*{Spec}R$. Denote by $\mathcal{F}%
\colon\mathsf{AffSch}_{R}\rightarrow\mathsf{Sp}$ the presheaf of $K$-theory
with supports in $(\pi)$, i.e.,%
\begin{align}
\mathcal{F}\left(  f\colon S\rightarrow\operatorname*{Spec}R\right)   &
:=K_{(\pi)}W_{\mathcal{O}}(S^{1/p^{\infty}})\nonumber\\
&  =K\left(  \operatorname*{Perf}\nolimits_{f^{-1}[(\pi)]}\operatorname*{Spec}%
W_{\mathcal{O}}(S^{1/p^{\infty}})\right)  \text{,}\nonumber\\
&  \cong K\left(  \operatorname*{Perf}\nolimits_{(\pi)}W_{\mathcal{O}%
}(R)\otimes_{\operatorname*{Perf}W_{\mathcal{O}}(R)}\operatorname*{Perf}%
W_{\mathcal{O}}(S^{1/p^{\infty}})\right)  \text{,} \label{l_d_c_1}%
\end{align}
where, in the upper line, $\operatorname*{Perf}_{Z}(-)$ denotes perfect
complexes with support in $Z$, or equivalently, perfect complexes that become
acyclic outside the support of the pullback divisor $f^{-1}[(\pi
)]=(\pi)W_{\mathcal{O}}(S^{1/p^{\infty}})$. Eq. \ref{l_d_c_1} is an
alternative description through \cite[Cor. 7.1.2.11, Prop. 7.1.1.12(e)]%
{LurieSAG}. We have $\operatorname*{Perf}\nolimits_{(\pi)}(-)\left[  \frac
{1}{p}\right]  \simeq0$ (all homology groups of complexes in
$\operatorname*{Perf}\nolimits_{(\pi)}W_{\mathcal{O}}(R)$ are annihilated by a
power of $\pi$, hence a power of $p$). By \cite[Theorem 4.4]{MR4574230} these
properties suffice to ensure that $\mathcal{F}$ extends (uniquely) to a cdh
sheaf on all qcqs $R$-schemes. We moreover claim that $\mathcal{F}$ commutes
with filtering colimits\footnote{This is also known under the name of being a
\emph{finitary} invariant.}. For $S=\underrightarrow{\operatorname*{colim}%
}S_{\alpha}$ a colimit of perfect $R$-algebras, we get%
\begin{align*}
&  \underset{\alpha}{\underrightarrow{\operatorname*{colim}}}\mathcal{F}%
(S_{\alpha})=\underset{\alpha}{\underrightarrow{\operatorname*{colim}}}%
K_{(\pi)}\left(  W_{\mathcal{O}}(S_{\alpha})\right)  \underset{\text{(1)}%
}{=}K_{(\pi)}\left(  \underset{\alpha}{\underrightarrow{\operatorname*{colim}%
}}W_{\mathcal{O}}(S_{\alpha})\right) \\
&  \qquad\qquad\underset{\text{(2)}}{\cong}K_{(\pi)}\left(  \left(
\underset{\alpha}{\underrightarrow{\operatorname*{colim}}}W_{\mathcal{O}%
}(S_{\alpha})\right)  _{\pi}^{\wedge}\right)  \underset{\text{(3)}}{\cong%
}K_{(\pi)}\left(  \underset{n}{\underleftarrow{\lim}}\underset{\alpha
}{\underrightarrow{\operatorname*{colim}}}W_{\mathcal{O}}(S_{\alpha})/\pi
^{n}\right) \\
&  \qquad\qquad\underset{\text{(4)}}{\cong}K_{(\pi)}\left(
\underset{n}{\underleftarrow{\lim}}W_{\mathcal{O}}(S)/\pi^{n}\right)  \cong
K_{(\pi)}\left(  W_{\mathcal{O}}(S)\right)  =\mathcal{F}(S)
\end{align*}
since (1) $K$-theory with support commutes with filtering colimits
\cite[Theorem 7.2]{MR1106918}, (2) has excision \cite[Theorem 7.1]{MR1106918},
(3) makes $\pi$-adic completion explicit, and (4) uses that finite length Witt
vectors commute with colimits. We have only checked that $\mathcal{F}$
commutes with filtering colimits on affine schemes, but being a cdh sheaf
(Zariski would suffice), this implies it in general.\newline(2) For an
$R$-algebra $S$, put $T=S^{1/p^{\infty}}$. Restriction of scalars along
$W_{\mathcal{O}}(T)\rightarrow T$ gives a morphism of cdh sheaves%
\[
i_{\ast}\colon K((-)^{1/p^{\infty}})\longrightarrow\mathcal{F}\text{.}%
\]
Indeed, the two-term resolution of $T$ by multiplication by $\pi$ on
$W_{\mathcal{O}}(T)$ shows that restriction of scalars preserves perfect
complexes and commutes with derived base change in $T$, since $\pi$ remains a
nonzerodivisor by Lemma \ref{lemma_w}. Both $K(-)$ and $K_{(\pi)}%
W_{\mathcal{O}}(-)$ commute with filtering colimits of perfect $\mathbb{F}%
_{q}$-algebras (for the latter, the computation in (1) applies verbatim to any
filtering system of perfect $\mathbb{F}_{q}$-algebras), and $i_{\ast}$ is
compatible with these colimits. As $R$ is the filtering colimit of the
perfections of its finitely generated $\mathbb{F}_{q}$-subalgebras, we may
therefore assume that $R$ is the perfection of a finitely generated
$\mathbb{F}_{q}$-algebra. Then $R$ has finite valuative dimension, so by
\cite[Prop. 4.6]{MR4574230} or \cite[Cor. 2.4.19]{MR4238259}, it suffices to
check this morphism on Henselian valuation rings $S$. Then $T$ is again a
valuation ring, hence weakly regular and stably coherent \cite[Cor.
2.3]{MR4574230}. Thus \cite[Prop. 2.6]{MR4574230} gives the natural fiber
sequence%
\[
K(T)\longrightarrow K(W_{\mathcal{O}}(T))\longrightarrow K(W_{\mathcal{O}%
}(T)\left[  \tfrac{1}{p}\right]  )\text{,}%
\]
whose first map is restriction of scalars. Hence $i_{\ast}\colon
K(T)\overset{\sim}{\longrightarrow} K_{(\pi)}(W_{\mathcal{O}}(T))$ is an
equivalence. This proves the claim for all perfect $\mathbb{F}_{q}$-algebras
$R$.
\end{proof}

\begin{proposition}
\label{prop_LE_and_LSL_sheafify_to_the_same}The presheaves
\[
R\mapsto\operatorname*{E}\left(  W_{\mathcal{O}}(R)\left[  \tfrac{1}%
{p}\right]  \right)  \qquad\text{and}\qquad R\mapsto\operatorname*{SL}\left(
W_{\mathcal{O}}(R)\left[  \tfrac{1}{p}\right]  \right)
\]
on $\mathsf{Alg}_{\mathbb{F}_{q}}^{\operatorname*{perf}}$ have the same $\tau$-sheafification.
\end{proposition}

Of course we always have $\operatorname*{E}\subseteq\operatorname*{SL}$, but
equality is not immediately obvious even when $R$ is local, as $W_{\mathcal{O}%
}(R)\left[  \tfrac{1}{p}\right]  $ is usually not local. Moreover,
$W_{\mathcal{O}}$ does not commute with filtering colimits.

\begin{proof}
For $\tau=\operatorname*{Zar}$, it suffices that any element $x$ of
\[
SK_{1}(W_{\mathcal{O}}(R)[1/p])=\operatorname*{SL}(W_{\mathcal{O}%
}(R)[1/p])/\operatorname*{E}(W_{\mathcal{O}}(R)[1/p])
\]
vanishes after replacing $R$ by $R_{f}$ for some $f$ outside any given prime
$P\subset R$. The localization sequence along with Lemma
\ref{lemma_critical_devissage} produces the exact sequence
\[
K_{1}(W_{\mathcal{O}}(R))\rightarrow K_{1}(W_{\mathcal{O}}(R)\left[  \tfrac
{1}{p}\right]  )\overset{\partial}{\rightarrow}K_{0}(R)\text{,}%
\]
natural in $R$, with $\partial\lbrack\pi]=\pm\lbrack R]$. Since each $K$-group
$K_{m}$ commutes with filtering colimits of rings,
$\mathrm{\operatorname*{colim}}_{f\notin P}\,K_{0}(R_{f})=K_{0}(R_{P}%
)=\mathbb{Z}\cdot\lbrack R_{P}]$. So, after replacing $R$ by a suitable
$R_{f}$, we have $\partial x\in\mathbb{Z}\cdot\lbrack R]$, that is, $\partial
x=\partial\lbrack\pi^{m}]$ for some $m\in\mathbb{Z}$. Hence $x=[u\pi^{m}]+[h]$
with $u\in W_{\mathcal{O}}(R)^{\times}$ and $h\in\operatorname*{SL}%
_{d}(W_{\mathcal{O}}(R))$. Next, $u\pi^{m}=\det(x)=1$ forces $m=0$ and $u=1$,
as $\pi$ is not a unit of $W_{\mathcal{O}}(R)$. Let $\bar{h}\in
\operatorname*{SL}_{d}(R)$ be the reduction of $h$ modulo $\pi$. Its class in
$K_{1}(R_{P})\cong R_{P}^{\times}$ is trivial since $R_{P}$ is local. On
$K_{1}$, we analogously obtain $\mathrm{\operatorname*{colim}}_{f\notin
P}\,K_{1}(R_{f})=K_{1}(R_{P})$. So after replacing $R$ by a suitable $R_{f}$
and possibly enlarging $d$, we have $\bar{h}\in\operatorname*{E}_{d}(R)$.
Lifting its elementary factors to $W_{\mathcal{O}}(R)$, we may assume that $h$
is congruent to $1$ modulo $\pi$. As $1+\pi W_{\mathcal{O}}(R)\subseteq
W_{\mathcal{O}}(R)^{\times}$ (this holds even when $R$ is not local), Gaussian
elimination renders $h$ diagonal of determinant $+1$, hence elementary by
Whitehead's Lemma (in the format of \cite[Ch. III, Lemma 2.4 (2)]%
{MR3076731}\footnote{Weibel refers to `\textit{radical}' ideals as those
contained in the Jacobson ideal (not the other meaning: $\sqrt{I}=I$).}).
Having proven the claim for $\tau=\operatorname*{Zar}$, it follows for any
finer sheafification.
\end{proof}

\begin{corollary}
\label{cor_Sheafy_K1WORp_inverted}The presheaves%
\[
R\mapsto W_{\mathcal{O}}(R)\left[  \tfrac{1}{p}\right]  ^{\times}%
\qquad\text{and}\qquad R\mapsto K_{1}\left(  W_{\mathcal{O}}(R)\left[
\tfrac{1}{p}\right]  \right)
\]
on $\mathsf{Alg}_{\mathbb{F}_{q}}^{\operatorname*{perf}}$ have the same $\tau$-sheafification.
\end{corollary}

\begin{proof}
For every ring $S$ we have a filtration of normal subgroups $\operatorname*{E}%
(S)\subseteq\operatorname*{SL}(S)\subseteq\operatorname*{GL}(S)$, inducing the
short exact sequence%
\[
1\longrightarrow\frac{\operatorname*{SL}(S)}{\operatorname*{E}(S)}%
\longrightarrow\frac{\operatorname*{GL}(S)}{\operatorname*{E}(S)}%
\overset{\det}{\longrightarrow}S^{\times}\longrightarrow1
\]
of abelian groups \cite[Ch. III, \S 1]{MR3076731}, or \cite[Ch. 1]{MR2371852}.
Applied to $S:=W_{\mathcal{O}}(R)\left[  \tfrac{1}{p}\right]  $, Prop.
\ref{prop_LE_and_LSL_sheafify_to_the_same} shows that $\frac
{\operatorname*{SL}(S)}{\operatorname*{E}(S)}$ sheafifies to the trivial
group, and $\frac{\operatorname*{GL}(S)}{\operatorname*{E}(S)}\cong K_{1}(S)$
by definition.
\end{proof}

\begin{corollary}
\label{cor_Sheafy_K1WOs}The presheaves%
\[
R\mapsto W_{\mathcal{O}}^{\left\langle s\right\rangle }(R)^{\times}%
\qquad\text{and}\qquad R\mapsto K_{1}\left(  W_{\mathcal{O}}^{\left\langle
s\right\rangle }(R)\right)
\]
on $\mathsf{Alg}_{\mathbb{F}_{q}}^{\operatorname*{perf}}$ have the same $\tau
$-sheafification. The Zariski stalk at a point $x\in\operatorname*{Spec}R$ is
$(W_{\mathcal{O}}^{\left\langle s\right\rangle })_{x}^{\times}$, the unit
group of the Zariski stalk ring $(W_{\mathcal{O}}^{\left\langle s\right\rangle
})_{x}$.
\end{corollary}

As before, we warn that the Zariski stalk has no reason to agree with
$W_{\mathcal{O}}^{\left\langle s\right\rangle }(R_{x})$ for $x\in
\operatorname*{Spec}R$, as Witt vectors of infinite length do not commute with
filtering colimits.

\begin{proof}
The group $K_{1}$ commutes with filtering colimits and the Zariski stalk
$(W_{\mathcal{O}}^{\left\langle s\right\rangle })_{x}$, see Lemma
\ref{lemma_WOsZariskiStalks}, is a local ring. As $K_{1}(S):=S^{\times}$ for
local rings $S$, the claim follows.
\end{proof}

\begin{lemma}
\label{lemma_K_thy_with_support_of_WOs_is_finitary}The functor $R\mapsto
K_{\mathcal{M}}W_{\mathcal{O}}^{\left\langle s\right\rangle }(R)$ commutes
with filtering colimits in $\mathsf{Alg}_{\mathbb{F}_{q}}%
^{\operatorname*{perf}}$.
\end{lemma}

Why would we believe this to be true? For $s=0$ we have $K_{\mathcal{M}%
}W_{\mathcal{O}}^{\left\langle s\right\rangle }(R)=K_{(\pi)}W_{\mathcal{O}%
}(-)$, and as we have just seen in Lemma \ref{lemma_critical_devissage},
$K_{(\pi)}\left(  W_{\mathcal{O}}(R)\right)  \overset{\sim}{\rightarrow}K(R)$
and the right side commutes with filtering colimits in $R$. So the case $s=0$
is clear and makes it a plausible hope that the same persists for $s\geq1$.
And indeed it does:

\begin{proof}
For $R=\underrightarrow{\operatorname*{colim}}R_{\alpha}$ a colimit of perfect
$\mathbb{F}_{q}$-algebras, we get%
\begin{align*}
&  \underset{\alpha}{\underrightarrow{\operatorname*{colim}}}K_{\mathcal{M}%
(R_{\alpha})}\left(  W_{\mathcal{O}}^{\left\langle s\right\rangle }(R_{\alpha
})\right)  \underset{\text{(1)}}{=}K_{\underset{\alpha
}{\underrightarrow{\operatorname*{colim}}}\mathcal{M}(R_{\alpha})}\left(
\underset{\alpha}{\underrightarrow{\operatorname*{colim}}}W_{\mathcal{O}%
}^{\left\langle s\right\rangle }(R_{\alpha})\right)  \cong K_{\mathcal{M}%
(R)}\left(  \underset{\alpha}{\underrightarrow{\operatorname*{colim}}%
}W_{\mathcal{O}}^{\left\langle s\right\rangle }(R_{\alpha})\right) \\
&  \qquad\qquad\underset{\text{(2)}}{\cong}K_{\mathcal{M}(R)}\left(  \left(
\underset{\alpha}{\underrightarrow{\operatorname*{colim}}}W_{\mathcal{O}%
}^{\left\langle s\right\rangle }(R_{\alpha})\right)  _{p}^{\wedge}\right)
\underset{\text{(3)}}{\cong}K_{\mathcal{M}(R)}\left(
\underset{n}{\underleftarrow{\lim}}\underset{\alpha
}{\underrightarrow{\operatorname*{colim}}}W_{\mathcal{O}}^{\left\langle
s\right\rangle }(R_{\alpha})/p^{n}\right) \\
&  \qquad\qquad\underset{\text{(4)}}{\cong}K_{\mathcal{M}(R)}\left(
\underset{n}{\underleftarrow{\lim}}W_{\mathcal{O}}^{\left\langle
s\right\rangle }(R)/p^{n}\right)  \cong K_{\mathcal{M}(R)}\left(
W_{\mathcal{O}}^{\left\langle s\right\rangle }(R)\right)
\end{align*}
since (1) $K$-theory with support commutes with filtering
colimits\footnote{Our notation hides some subtlety: For $K$-theory
\textit{with supports}, the filtering colimit runs not just over a system of
(affine) schemes with affine transition maps, but also involves changing the
specific closed subset of support along the family, see \cite[Prop.
3.20]{MR1106918}. We have $f_{\alpha\beta}^{-1}\mathcal{M}(R_{\beta
})=\mathcal{M}(R_{\alpha})$. It is always the reduced closed complement of the
open, where $p$ is a unit.} \cite[Theorem 7.2]{MR1106918} (2) has excision
\cite[Theorem 7.1]{MR1106918}, (3) makes $p$-adic completion explicit, Lemma
\ref{lemma_cofinal_filtrations}, and (4) uses that finite length Witt vectors
commute with filtering colimits and this applies to both summands in
$W_{\mathcal{O}}^{\left\langle s\right\rangle }(R)=W(R)+V^{s}W_{\mathcal{O}%
}(R)$ of Eq. \ref{l_h1}.
\end{proof}

Suppose $s\geq0$ is arbitrary. Treating our rings as affine schemes, we get a
closed-open complement decomposition%
\begin{equation}
Z:=\operatorname*{Spec}R\hookrightarrow\operatorname*{Spec}W_{\mathcal{O}%
}^{\left\langle s\right\rangle }(R)\hookleftarrow\operatorname*{Spec}%
W_{\mathcal{O}}^{\left\langle s\right\rangle }(R)\left[  \frac{1}{p}\right]
\label{l_hp1}%
\end{equation}
and its associated localization sequence in non-connective $K$-theory. Here
$Z$ is cut out by the ideal $\mathcal{M}:=\mathcal{M}(R)$ in $W_{\mathcal{O}%
}^{\left\langle s\right\rangle }(R)$, which by Lemma \ref{lemma_BasicPropsWOs}
(9) is isomorphic to $\operatorname*{Spec}R$. Under $W_{\mathcal{O}%
}^{\left\langle s\right\rangle }(R)\subseteq W_{\mathcal{O}}(R)$, we get
compatible arrows of localization sequences, leading to the following
commutative diagram whose rows are fiber sequences:%
\begin{equation}%
{
\begin{tikzcd}
	{K_{(\pi)}(W_{\mathcal{O} }(R))} & {K(W_{\mathcal{O} }(R))} & {K \left
( W_{\mathcal{O}}(R)\left[  \frac{1}{p}\right] \right)} \\
	{K_{\mathcal{M}}(W_{\mathcal{O} }^{\left\langle s\right\rangle}(R))}
& {K(W_{\mathcal{O} }^{\left\langle s\right\rangle}(R))} & {K \left
( W_{\mathcal{O}}^{\left\langle s\right\rangle}(R)\left[  \frac{1}{p}%
\right] \right)}
	\arrow[from=1-1, to=1-2]
	\arrow[from=1-2, to=1-3]
	\arrow["{h_{{\mathcal{M}}}}"', from=2-1, to=1-1]
	\arrow[from=2-1, to=2-2]
	\arrow["h"', from=2-2, to=1-2]
	\arrow[from=2-2, to=2-3]
	\arrow[equals, nfold, from=2-3, to=1-3]
\end{tikzcd}
}
\label{l_Diag_5}%
\end{equation}
In the top row we have used that $(\pi)$ also cuts out a closed subscheme
isomorphic to $\operatorname*{Spec}R$ in $\operatorname*{Spec}W_{\mathcal{O}%
}(R)$. The map $h_{\mathcal{M}}$ is the induced map on $K$-theory with
supports $-$ and there is no reason why this would have to be close to an
isomorphism although the supports both times are copies of
$\operatorname*{Spec}R$.

We conclude that the left square in Diagram \ref{l_Diag_5} is bi-cartesian, so
we obtain a natural (in $R$) equivalence%
\begin{equation}
\operatorname*{fib}(h_{\mathcal{M}})\overset{\sim}{\longrightarrow
}\operatorname*{fib}(h)\text{.} \label{l_d_f_A1}%
\end{equation}

\begin{lemma}
\label{lemma_Invert_p_K2_doesnt_change}For every perfect $\mathbb{F}_{q}%
$-algebra $R$, the natural map%
\begin{equation}
K_{2}\left(  W_{\mathcal{O}}(R)\right)  /p^{r}\longrightarrow K_{2}\left(
W_{\mathcal{O}}(R)\left[  \frac{1}{p}\right]  \right)  /p^{r} \label{l_hu_9}%
\end{equation}
is an isomorphism for all $r\geq1$.
\end{lemma}

Compare for example with \cite[Theorem 0.1]{MR4554468}.


\begin{proof}
(Step 1) The localization sequence in the top row of Diagram \ref{l_Diag_5}
induces the exact excerpt%
\[
K_{2}\left(  W_{\mathcal{O}}(R)\right)  \overset{(\ast)}{\longrightarrow}%
K_{2}\left(  W_{\mathcal{O}}(R)\left[  \frac{1}{p}\right]  \right)
\longrightarrow K_{1}(R)\overset{i_{\ast}}{\longrightarrow}K_{1}%
(W_{\mathcal{O}}(R))\text{,}%
\]
where the arrow $i_{\ast}$ is the zero map. The finite projective resolution%
\[
0\longrightarrow W_{\mathcal{O}}(R)\overset{\cdot\pi}{\longrightarrow
}W_{\mathcal{O}}(R)\longrightarrow R\longrightarrow0
\]
of the $W_{\mathcal{O}}(R)$-module $R$ (through Lemma \ref{lemma_w}) shows
that $[1]\in K_{0}(R)$ pushes forward to $i_{\ast}[1]=[W_{\mathcal{O}%
}(R)]-[W_{\mathcal{O}}(R)]=0$.\footnote{Geometrically interpreted, this is the
standard fact that principal Weil divisors push forward to trivial classes, as
in the standard proof how one can see the Weil divisor class group inside
$K_{0}$.} Given any matrix $M\in\operatorname*{GL}(R)$ with determinant $d\in
R^{\times}$, we may lift its matrix entries to a square matrix $\tilde{M}$
over $W_{\mathcal{O}}(R)$ with determinant $[d]+\pi(\ldots)$, so that the
determinant is still a unit, and $i^{\ast}\tilde{M}=\tilde{M}%
\operatorname{mod}(\pi)=M$. Hence, $i_{\ast}[M]=i_{\ast}i^{\ast}(\tilde
{M}\cdot1)=\tilde{M}\cdot i_{\ast}[1]=0$ by the projection formula. Now, write
$H:=\ker(\ast)$.

(Step 2) We apply the snake lemma to the multiplication by $p^{r}$-map between
the short exact sequences coming from the first step. From the snake diagram%
\begin{equation}%
{
\begin{tikzcd}
	0 & {K_2(W_{\mathcal{O} }(R))/H} && {K_2 \left(W_{\mathcal{O} }%
(R) \left[ \frac{1}{p} \right] \right)} && {K_1(R)} & 0 \\
	\\
	0 & {K_2(W_{\mathcal{O} }(R))/H} && {K_2 \left(W_{\mathcal{O} }%
(R) \left[ \frac{1}{p} \right] \right)} && {K_1(R)} & 0
	\arrow[from=1-1, to=1-2]
	\arrow[from=1-2, to=1-4]
	\arrow["{\cdot p^r}"', from=1-2, to=3-2]
	\arrow["\partial", from=1-4, to=1-6]
	\arrow["{\cdot p^r}", from=1-4, to=3-4]
	\arrow[from=1-6, to=1-7]
	\arrow["{\cdot p^r}", from=1-6, to=3-6]
	\arrow[from=3-1, to=3-2]
	\arrow[from=3-2, to=3-4]
	\arrow[from=3-4, to=3-6]
	\arrow[from=3-6, to=3-7]
\end{tikzcd}
}
\label{l_Diag_6}%
\end{equation}
we deduce that $K_{2}\left(  W_{\mathcal{O}}(R)\right)  /(H,p^{r})\rightarrow
K_{2}\left(  W_{\mathcal{O}}(R)\left[  \frac{1}{p}\right]  \right)  /p^{r}$ is
an isomorphism because $K_{1}(R)$ is uniquely $p$-divisible since $R$ is
perfect, see \cite[Theorem 1.1]{MR4574230} or historically \cite[Cor.
5.5]{MR576604}. Indeed, the right downward arrow in Diagram \ref{l_Diag_6} is
then an isomorphism, so the snake lemma gives both injectivity and
surjectivity. Finally, $K_{2}\left(  W_{\mathcal{O}}(R)\right)  /(H,p^{r}%
)\cong K_{2}\left(  W_{\mathcal{O}}(R)\right)  /p^{r}$ because if we first
quotient by $p^{r}$, the group $H=\operatorname*{im}(K_{2}(R)\rightarrow
K_{2}\left(  W_{\mathcal{O}}(R)\right)  )$ already gets annihilated since
$K_{2}(R)$ is also uniquely $p$-divisible, so all its elements have $p^{r}$-th
roots. This proves our claim.
\end{proof}

We record two consequences for later use. Let $i\colon\operatorname{Spec}%
R\hookrightarrow\operatorname{Spec}W_{\mathcal{O}}(R)$ be the closed
immersion. Zariski-locally every class in $K_{2}(R)$ is a sum of symbols of
units. This follows from \cite[Ch. III, Theorem 5.10.5]{MR3076731} applied to
the local rings, since $K$-theory commutes with filtering colimits. Lifting
the entries by Teichm\"{u}ller representatives, we can therefore write any
such class locally as $i^{\ast}y$ with $y\in K_{2}(W_{\mathcal{O}}(R))$. By
the projection formula and Step 1 of the proof of Lemma
\ref{lemma_Invert_p_K2_doesnt_change}, its pushforward in $K_{2}%
(W_{\mathcal{O}}(R))$ is $i_{\ast}i^{\ast}y=y\cdot i_{\ast}[1]=0$. Thus, after
Zariski sheafification, localization gives an injection $K_{2}(W_{\mathcal{O}%
}(R))\rightarrow K_{2}(W_{\mathcal{O}}(R)[1/p])$ and a surjection
$K_{3}(W_{\mathcal{O}}(R)[1/p])\rightarrow K_{2}(R)$. By Diagram
\ref{l_Diag_5} the latter boundary factors through $\Xi\circ h_{\mathcal{M}}$,
so $h_{\mathcal{M}}$ is surjective on $\underline{\pi}_{2}$ as well. Both
conclusions persist after $\tau$-sheafification.

The following observation goes back to Hasse \cite{MR1581532}, although in the
classical literature this is only discussed for complete discrete valuation
rings.\footnote{Hasse writes \textquotedblleft Unsere Fragestellung kann dann
folgenderma\ss en ausgesprochen werden: Wie h\"{a}ngt diese Kummersche
Erzeugung von $L/l$ mit einer entsprechenden arithmetisch ausgezeichneten
Erzeugung des Restklassenk\"{o}rpers $\mathfrak{L}/\mathfrak{l}$
zusammen?\textquotedblright\ - and all we do here is to transport this story
to ramified Witt vectors.} Textbook discussions of this exchange property
between Kummer and Artin--Schreier--Witt torsors can be found for example in
\cite[Ch. VI, \S 4]{MR1915966}.

\begin{lemma}
\label{lemma_RelateTorsors_ASW_to_Kummer}Suppose $\mathcal{O}$ contains a
primitive $p^{n}$-th root of unity. Suppose $x\in W(R)$.

\begin{enumerate}
\item Then the Kummer $\mathbb{Z}/p^{n}$-torsor of $E^{\ast}(x)$ over
$W_{\mathcal{O}}(R)[\frac{1}{p}]$ is canonically isomorphic to the ramified
Witt vectors of the Artin--Schreier--Witt $\mathbb{Z}/p^{n}$-torsor of $x$
over $R$.%
\[%
{
\begin{tikzcd}
	{\operatorname{Spec} R'} && {\operatorname{Spec} W_{\mathcal{O} }(R')}
&& {\operatorname{Spec} W_{\mathcal{O} }(R')\left[ \frac{1}{p} \right]} \\
	{\operatorname{Spec} R} && {\operatorname{Spec} W_{\mathcal{O} }(R)}
&& {\operatorname{Spec} W_{\mathcal{O} }(R)\left[ \frac{1}{p} \right]}
	\arrow[hook, from=1-1, to=1-3]
	\arrow["{\textnormal{Artin--Schreier--Witt}}"', from=1-1, to=2-1]
	\arrow["{\circlearrowleft\mathbb{Z}/p^n}%
", shift left=3, draw=none, from=1-1, to=2-1]
	\arrow[from=1-3, to=2-3]
	\arrow[hook', from=1-5, to=1-3]
	\arrow["{\textnormal{Kummer}}", from=1-5, to=2-5]
	\arrow["{\mu_{p^n} \circlearrowright}%
"', shift right=3, draw=none, from=1-5, to=2-5]
	\arrow[hook, from=2-1, to=2-3]
	\arrow[hook', from=2-5, to=2-3]
\end{tikzcd}
}%
\]

\item If $R$ is a perfect field, then under%
\[
\left.  _{p^{n}}\operatorname*{Br}(W_{\mathcal{O}}(R)[\frac{1}{p}])\right.
\longrightarrow H_{\mathrm{\acute{e}t}}^{1}(R,\mathbb{Z}/p^{n})\cong
W_{n}(R)/\wp W_{n}(R)
\]
the cyclic algebra $A_{\zeta_{p^{n}}}(\pi,E^{\ast}(x))$ maps to $x$.
\end{enumerate}
\end{lemma}

\begin{proof}
(Step 1) This is modelled after an analogous discussion in \cite[\S 2.3]%
{MR42448}, \cite[\S 2]{MR1581532}. Let $R^{\prime}/R$ be the total space of
the Artin--Schreier--Witt $\mathbb{Z}/p^{n}$-torsor of $x$. Then $R^{\prime}$
is finite \'{e}tale, faithfully flat over $R$ with an element $\xi^{\prime}\in
W_{n}(R^{\prime})$ such that $\wp(\xi^{\prime})=x$ in $W_{n}(R^{\prime}%
)/p^{n}$ and deck transformation action $\sigma_{c}(\xi^{\prime})=\xi^{\prime
}+c$ for $c\in\mathbb{Z}/p^{n}$. We lift $\xi^{\prime}$ to $\tilde{\xi}\in
W(R^{\prime})$ and put $\tilde{x}:=\wp(\tilde{\xi})\in W(R^{\prime})$, so that%
\begin{equation}
\tilde{x}=x+p^{n}\delta,\qquad\delta\in W(R^{\prime})\text{.} \label{l_d5}%
\end{equation}
By Lemma \ref{Estarcl} (6), applied to $(\tilde{x},\tilde{\xi}),$ and by
$\mathbb{Z}_{p}$-linearity of $E^{\ast}$,
\[
E(\tilde{\xi},\tilde{\pi}_{n})^{p^{n}}=E(p^{n}\tilde{\xi},\tilde{\pi}%
_{n})=E^{\ast}(\tilde{x})=E^{\ast}(x)\cdot E^{\ast}(\delta)^{p^{n}}\text{,}%
\]
so that, setting $y:=E(\tilde{\xi},\tilde{\pi}_{n})E^{\ast}(\delta)^{-1}\in
W_{\mathcal{O}}(R^{\prime})^{\times}$, we get $y^{p^{n}}=E^{\ast}(x)$.
Replacing $\tilde{\xi}$ by $\tilde{\xi}+p^{n}e$ changes $\delta$ to
$\delta+\wp(e)$, so $y$ is unchanged by Lemma \ref{Estarcl} (6), since
$E^{\ast}(\wp(e))=E(p^{n}e,\tilde{\pi}_{n})$. Thus $y$ is a canonical solution
of $T^{p^{n}}-E^{\ast}(x)=0$ in $W_{\mathcal{O}}(R^{\prime})$. We compute the
action. Fix $c\in\mathbb{Z}/p^{n}$ and a lift $\tilde{c}\in\mathbb{Z}_{p}$.
Since $\sigma_{c}(\tilde{\xi})$ lifts the element $\xi^{\prime}+c$,
\[
\sigma_{c}(\tilde{\xi})=\tilde{\xi}+\tilde{c}+p^{n}e,\qquad e\in W(R^{\prime
})\text{.}%
\]
Applying $\wp$ and using $\wp(\tilde{c})=F(\tilde{c})-\tilde{c}=0$ (as
$\tilde{c}\in\mathbb{Z}_{p}$ is fixed by the Frobenius), $\sigma_{c}(\tilde
{x})=\tilde{x}+p^{n}\wp(e)$. Now comparing with Eq. \ref{l_d5} and using that
the ring $W(R^{\prime})$ is $p$-torsionfree, $\sigma_{c}(\delta)=\delta
+\wp(e)$. Now, by the additivity of $E(-,\tilde{\pi}_{n})$, Eq. \ref{l_d5} and
$\mathbb{Z}_{p}$-linearity of $E^{\ast}$,
\[
\sigma_{c}(y)=E(\tilde{\xi},\tilde{\pi}_{n})\,E(\tilde{c},\tilde{\pi}%
_{n})\,E(p^{n}e,\tilde{\pi}_{n})\cdot E^{\ast}(\delta)^{-1}E^{\ast}%
(\wp(e))^{-1}\text{.}%
\]
Using Lemma \ref{Estarcl} (6) again, $E^{\ast}(\wp(e))=E(p^{n}e,\tilde{\pi
}_{n})$, so the third and the fifth factor cancel, and by Prop. \ref{tildemap}%
, especially Eq. \ref{tildemap0}, $E(\tilde{c},\tilde{\pi}_{n})=(1-\pi
_{n})^{\tilde{c}}=\zeta_{p^{n}}^{\tilde{c}}=\zeta_{p^{n}}^{\,c}$ since
$\tilde{c}\equiv c\operatorname{mod}p^{n}$. Hence,
\[
\ \sigma_{c}(y)=\zeta_{p^{n}}^{\,c}\cdot y\quad\text{for all }c\in
\mathbb{Z}/p^{n}\text{.}%
\]
So $\operatorname*{Spec}W_{\mathcal{O}}(R^{\prime})[\frac{1}{p}]\rightarrow
\operatorname*{Spec}W_{\mathcal{O}}(R)[\frac{1}{p}]$, with its $\mathbb{Z}%
/p^{n}$-action, is the Kummer torsor of $E^{\ast}(x)$, the identification of
structure groups being $c\mapsto\zeta_{p^{n}}^{c}$.

(Step 2) See the discussion of the comparison maps in \cite[\S 1.4]{MR4304038}.
\end{proof}

\begin{lemma}
\label{lemma_WnModwp_injective_on_integrally_closed_to_field_of_fractions}%
Suppose $R$ is an integrally closed perfect domain and $\kappa
:=\operatorname*{Frac}R$. Then%
\[
W_{n}(R)/\wp W_{n}(R)\longrightarrow W_{n}(\kappa)/\wp W_{n}(\kappa)
\]
is injective.
\end{lemma}

\begin{proof}
Suppose $x\in W_{n}(R)$ lies in the kernel, i.e., $x=\wp(y)$ for some $y\in
W_{n}(\kappa)$. Write%
\[
x=x_{0}+p(\ldots)\qquad\text{and}\qquad y=y_{0}+p(\ldots)\text{.}%
\]
In the first Witt component this means that $x_{0}-(y_{0}^{p}-y_{0})=0$ in
$\kappa$ with $x_{0}\in R$. Since $R$ is integrally closed, it follows that
$y_{0}\in R$. This construction now can be repeated inductively: For the
$r$-th coordinate we obtain the equation%
\[
y_{r}^{p}-y_{r}=x_{r}+P(x_{0},x_{1},\ldots,x_{r-1},y_{0},\ldots,y_{r-1})
\]
in the field $\kappa$, where $x_{r}\in R$ and $P$ is an integral polynomial,
evaluating to a value in $R$ since all $x_{i}$ and the previous $y_{j}$ lie in
$R$. Again since $R$ is integrally closed, $y_{r}\in R$.
\end{proof}

\begin{remark}
One can also prove this rather differently: By the Artin--Schreier--Witt
sequence for the \'{e}tale topology, the map can be identified with
$H_{\mathrm{\acute{e}t}}^{1}(R,\mathbb{Z}/p^{n})\rightarrow H_{\mathrm{\acute
{e}t}}^{1}(\kappa,\mathbb{Z}/p^{n})$, and this is the subgroup of unramified
$\mathbb{Z}/p^{n}$-valued characters among all $\mathbb{Z}/p^{n}$-valued characters.
\end{remark}

\begin{proposition}
\label{prop_EDiamond_Map}Suppose $\mathcal{O}$ contains a primitive $p^{n}$-th
root of unity. Each morphism%
\begin{align}
E^{\Diamond}\colon W_{n}(R)/\wp W_{n}(R)  &  \longrightarrow K_{2}\left(
W_{\mathcal{O}}(R)\right)  /p^{n}\label{l_hd1}\\
x  &  \longmapsto\ell\left\langle \pi,E^{\ast}(x)\right\rangle \nonumber
\end{align}
is injective and $E^{\Diamond}$ sheafifies to an isomorphism in any topology
at least as fine as the Zariski topology. Post-composing $E^{\Diamond}$ with
the map in Eq. \ref{l_hu_9}, we also have $\ell\left\langle \pi,E^{\ast
}(x)\right\rangle =\{\pi,E^{\ast}(x)\}$.
\end{proposition}

The latter means that once we take the $\tau$-sheafification of $R\mapsto
E^{\Diamond}(R)$, it induces an isomorphism of sheaves.

\begin{proof}
(Step 1) First of all, we just consider the map $E^{\Diamond}$ of Eq.
\ref{l_hd1} without sheafification. By our assumption, $\mathbb{Z}_{p}%
[\zeta_{p^{n}}]\subseteq\mathcal{O}$. Therefore, by Lemma \ref{Estarcl}
(5)+(6) there is a well-defined morphism of groups%
\[
E^{\ast}\colon W(R)\longrightarrow W_{\mathbb{Z}_{p}[\zeta_{p^{n}}%
]}(R)^{\times}\subseteq W_{\mathcal{O}}(R)^{\times}%
\]
such that $E^{\ast}(\wp W(R))\subseteq W_{\mathcal{O}}(R)^{\times p^{n}}$. By
Theorem \ref{thmlsymbol} the $\ell$-symbol $\ell\left\langle \pi,E^{\ast
}(x)\right\rangle $ is well-defined and multiplicative since $E^{\ast}(x)\in
U(\pi)$, Eq. \ref{def_U_set}. Hence,
\[
x\longmapsto\ell\left\langle \pi,E^{\ast}(x)\right\rangle
\]
is a well-defined group morphism to $K_{2}\left(  W_{\mathcal{O}}(R)\right)
/p^{n}$.

(Step 2) Next, we claim that $E^{\Diamond}$ is injective if $R$ is a perfect
field. In the following argument we might feel haunted a bit by the sign
conventions in Galois cohomology vs. our convention from Remark
\ref{rmk_K_boundary_signs}, but note that for solely checking that our map is
injective, the particular signs do not matter. We take%
\[
L:=W_{\mathcal{O}}(R)\left[  \tfrac{1}{p}\right]  \qquad\text{and}\qquad
\kappa:=R
\]

so that $L$ is a complete discrete valuation field with residue field
$\kappa=R$. Now we assemble the following commutative diagram:%
\[%
{
\begin{tikzcd}
	& {W_n(\kappa)/\wp W_n(\kappa)} & {_{p^n} \operatorname{Br}(\kappa) \oplus
H^1_{\mathrm{\acute{e}t}}(\kappa,\mathbb{Z}/p^n)} & \\
	{K_2(L)/p^n} &&& {_{p^n} \operatorname{Br}(L)} \\
	& {H^2_{\mathrm{\acute{e}t}}(L,\mathbb{Z}/p^n(2))} & {H^2_{\mathrm{\acute
{e}t}}(L,\mathbb{Z}/p^n(1))}
	\arrow["{(1)}"', from=1-2, to=2-1]
	\arrow["{(*)}", from=1-3, to=1-2]
	\arrow["{(2)}", from=2-1, to=3-2]
	\arrow["{(4)}"', from=2-4, to=1-3]
	\arrow["{\cdot\zeta_{p^n}^{-1}}", from=3-2, to=3-3]
	\arrow["{(3)}", from=3-3, to=2-4]
\end{tikzcd}
}%
\]
The arrow (1) is $E^{\Diamond}$ followed by localization as in Eq.
\ref{l_hu_9}. The map (2) is the Galois symbol. It is an isomorphism by the
Merkurjev--Suslin isomorphism, see \cite[Ch. VI, Cor. 4.1.1]{MR3076731} or
\cite[Theorem 8.6.5]{MR3727161} (even with a proof). The bottom horizontal
arrow is induced by the isomorphism $\mu_{p^{n}}\otimes\mu_{p^{n}%
}\overset{\sim}{\longrightarrow}\mu_{p^{n}}$ obtained by identifying the
second factor with $\mathbb{Z}/p^{n}$ via $\zeta_{p^{n}}\mapsto1$%
.\footnote{Whenever a primitive $p^{n}$-th root of unity is available in a
scheme, the \'{e}tale sheaf powers $\mu_{p^{n}}^{\otimes s}$ are isomorphic
for any two $s$.} The arrow (3) comes from the short exact sequence
$\mu_{p^{n}}\longrightarrow\mathbb{G}_{m}\longrightarrow\mathbb{G}_{m}$ of
\'{e}tale sheaves, and its connecting morphism%
\[
0=H_{\mathrm{\acute{e}t}}^{1}(L,\mathbb{G}_{m})\longrightarrow
H_{\mathrm{\acute{e}t}}^{2}(L,\mu_{p^{n}})\longrightarrow H_{\mathrm{\acute
{e}t}}^{2}(L,\mathbb{G}_{m})\overset{\cdot p^{n}}{\longrightarrow
}H_{\mathrm{\acute{e}t}}^{2}(L,\mathbb{G}_{m})
\]
and the identification $H_{\mathrm{\acute{e}t}}^{2}(L,\mathbb{G}_{m}%
)\cong\operatorname*{Br}(L)$. It identifies $H_{\mathrm{\acute{e}t}}^{2}%
(L,\mu_{p^{n}})$ with the $p^{n}$-torsion elements in the Brauer group
\cite[Cor. 4.4.5]{MR3727161}. So, (3) is also an isomorphism. We can trace the
map so far:%
\[
W_{n}(\kappa)/\wp W_{n}(\kappa)\longrightarrow\left.  _{p^{n}}%
\operatorname*{Br}(L)\right.
\]
sends $x$ to $\ell\left\langle \pi,E^{\ast}(x)\right\rangle =\{\pi,E^{\ast
}(x)\}$ and thus to the cyclic algebra $A_{\zeta_{p^{n}}}(\pi,E^{\ast}(x))$
\cite[Prop. 4.7.1]{MR3727161}.\footnote{We stress that we only use this
comparison for $R$ a perfect \textit{field}.} Next, by a theorem of Witt
\cite[Cor. 6.3.5]{MR3727161} (or for a wider discussion \cite[\S 1.4]%
{MR4304038}),%
\begin{equation}
0\longrightarrow\operatorname*{Br}(\kappa)\longrightarrow\operatorname*{Br}%
(L)\overset{r}{\longrightarrow}H_{\mathrm{\acute{e}t}}^{1}(\kappa
,\mathbb{Q}/\mathbb{Z})\longrightarrow0 \label{h_l1}%
\end{equation}
is exact. An element in $\left.  _{p^{n}}\operatorname*{Br}(L)\right.  $ in
the kernel of $r$ therefore must be a $p$-primary torsion element of
$\operatorname*{Br}(\kappa)$, but by Kato $\left.  _{p}\operatorname*{Br}%
(\kappa)\right.  $ is a quotient of $\Omega_{\kappa,\mathbb{Z}}^{1}=0$, which
is zero since $\kappa$ is perfect. Hence, $\left.  _{p}\operatorname*{Br}%
(\kappa)\right.  =0$, and $\operatorname*{Br}(\kappa)$ must be $p$%
-torsionfree. Since the sequence in Eq. \ref{h_l1} is split, $r$ induces an
isomorphism $\left.  _{p^{n}}\operatorname*{Br}(L)\right.  \cong
H_{\mathrm{\acute{e}t}}^{1}(\kappa,\mathbb{Z}/p^{n})$, defining arrow (4).
Finally, the arrow $(\ast)$ stems from the Artin--Schreier--Witt sequence
$\mathbb{Z}/p^{n}\longrightarrow W_{n}\overset{\wp}{\longrightarrow}W_{n}$ of
\'{e}tale sheaves, and its connecting morphism%
\begin{equation}
\cdots\longrightarrow W_{n}(\kappa)\overset{\wp}{\longrightarrow}W_{n}%
(\kappa)\longrightarrow H_{\mathrm{\acute{e}t}}^{1}(\kappa,\mathbb{Z}%
/p^{n})\longrightarrow H_{\mathrm{\acute{e}t}}^{1}(\kappa,W_{n})\text{.}
\label{l_ASW}%
\end{equation}
We have $H_{\mathrm{\acute{e}t}}^{1}(\kappa,W_{n})=0$ by applying additive
Hilbert 90, $H_{\mathrm{\acute{e}t}}^{1}(\kappa,\mathbb{G}_{a})=0$,
successively to the filtration of $W_{n}$ with quotients $\mathbb{G}_{a}$. The
compatibility of the residual Artin--Schreier--Witt torsor over the residue
field $\kappa$ vs. the Kummer torsor of $E^{\ast}(x)$ is Lemma
\ref{lemma_RelateTorsors_ASW_to_Kummer}.

(Step 3) Next, we claim that $E^{\Diamond}(R)$ is injective if $R$ is an
integrally closed domain. Consider the commutative diagram%
\begin{equation}%
{
\begin{tikzcd}
	{W_n(\kappa)/\wp W_n(\kappa)} && {K_2(W_{\mathcal{O} }(\kappa))/p^n}
&& {K_2 \left(W_{\mathcal{O} }(\kappa)\left[\frac{1}{p} \right] \right)/p^n}
\\
	\\
	{W_n(R)/\wp W_n(R)} && {K_2(W_{\mathcal{O} }(R))/p^n} && {K_2 \left
(W_{\mathcal{O} }(R)\left[\frac{1}{p} \right] \right)/p^n,}
	\arrow["{E^{\Diamond}(\kappa)}", from=1-1, to=1-3]
	\arrow["{(c)}", shift left=3, curve={height=-24pt}, hook, from=1-1, to=1-5]
	\arrow["\sim"', from=1-3, to=1-5]
	\arrow["{(d)}"{description}, shift left=3, draw=none, from=1-3, to=1-5]
	\arrow["{(a)}", hook, from=3-1, to=1-1]
	\arrow["{E^{\Diamond}(R)}"', from=3-1, to=3-3]
	\arrow["{(b)}"', shift right=2, curve={height=24pt}, from=3-1, to=3-5]
	\arrow[from=3-3, to=1-3]
	\arrow["\sim", from=3-3, to=3-5]
	\arrow["{(d)}"', draw=none, from=3-3, to=3-5]
	\arrow[from=3-5, to=1-5]
\end{tikzcd}
}
\label{l_Diag_7}%
\end{equation}
where both rows arise from composing $E^{\Diamond}$ with the ring map to the
localization inverting $p$. As we assume that $R$ is a domain, we may take
$\kappa:=\operatorname*{Frac}R$ to be its field of fractions. The arrow (a) is
injective by Lemma
\ref{lemma_WnModwp_injective_on_integrally_closed_to_field_of_fractions}. The
arrows (d) are isomorphisms by Lemma \ref{lemma_Invert_p_K2_doesnt_change}.
The arrow (c) is injective since $\kappa$ is a perfect field, so we may use
Step 2. We first check that $E^{\Diamond}(R)$ is injective: Suppose $x\in
W_{n}(R)/\wp W_{n}(R)$ maps to zero under $E^{\Diamond}(R)$. Then clearly
(a)\ and $E^{\Diamond}(\kappa)$ also map it to zero, and since (d) is an
isomorphism and (c), (a) injective, it follows that $x$ was zero to start with.

(Step 4) Now we claim that $E^{\Diamond}(R)$ is injective for all perfect
$\mathbb{F}_{q}$-algebras $R$. This is a universal ring construction,
factoring a presentation by generators and relations over suitable integrally
closed domains. See \S \ref{subsect_Universal_Domain_for_WOR} where we first
had used such a strategy. As $\pi$ lies in the Jacobson radical of
$W_{\mathcal{O}}(R)$, the relative group $K_{2}\left(  W_{\mathcal{O}}(R),\pi
W_{\mathcal{O}}(R)\right)  $ is generated by the Dennis--Stein symbols
$\left\langle a,b\right\rangle $ with $a$ or $b$ in $\pi W_{\mathcal{O}}(R)$,
subject only to the relations (D1), (D2), (D3) \cite[Ch. III, Theorem
5.11.1]{MR3076731}. As $K_{2}(R)$ and $K_{3}(R)$ are uniquely $p$-divisible
\cite[Theorem 1.1]{MR4574230}, the exact sequence%
\[
K_{3}(R)\longrightarrow K_{2}\left(  W_{\mathcal{O}}(R),\pi W_{\mathcal{O}%
}(R)\right)  \longrightarrow K_{2}\left(  W_{\mathcal{O}}(R)\right)
\longrightarrow K_{2}(R)
\]
of \cite[Ch. IV, 1.11.1]{MR3076731} shows that%
\begin{equation}
K_{2}\left(  W_{\mathcal{O}}(R),\pi W_{\mathcal{O}}(R)\right)  /p^{n}%
\longrightarrow K_{2}\left(  W_{\mathcal{O}}(R)\right)  /p^{n} \label{l_hd2}%
\end{equation}
is injective. It sends each generator into the image of $E^{\Diamond}(R)$: By
(D1) we may assume $b\in\pi W_{\mathcal{O}}(R)$. Write $a=[a_{0}]+\pi a_{1}$
with $a_{0}\in R$. Then (D1) and (D2) give%
\[
\left\langle a,b\right\rangle =\left\langle [a_{0}],b\right\rangle
+\left\langle \pi a_{1}^{\prime},b\right\rangle \qquad\text{with}\qquad
a_{1}^{\prime}:=\frac{a_{1}}{1-[a_{0}]b}\text{.}%
\]
As $R$ is perfect, $[a_{0}]$ is a $p^{n}$-th power, so the first summand lies
in $p^{n}K_{2}\left(  W_{\mathcal{O}}(R)\right)  $ by (D1) and Lemma
\ref{lemma_MultiplicativeDennisSteinSymbol}. By Eq. \ref{lgdda2a} the second
summand is a $\mathbb{Z}$-linear combination of symbols $\{u,v\}$ with
$u,v\in1+\pi W_{\mathcal{O}}(R)$, which lie in the image of $E^{\Diamond}(R)$
by Theorem \ref{thmAB} and Lemma \ref{lemma_Invert_p_K2_doesnt_change}. Hence,
if $R$ is an integrally closed domain, by Step 3 there is a unique group
morphism%
\[
I_{R}\colon K_{2}\left(  W_{\mathcal{O}}(R),\pi W_{\mathcal{O}}(R)\right)
\longrightarrow W_{n}(R)/\wp W_{n}(R)
\]
such that $E^{\Diamond}(R)\circ I_{R}$ is the natural map to $K_{2}\left(
W_{\mathcal{O}}(R)\right)  /p^{n}$, and $I_{R}$ is natural in such $R$. For
arbitrary $R$ and a generator $\left\langle a,\pi b\right\rangle $ (the
generators $\left\langle \pi a,b\right\rangle $ are treated analogously), by
the adjunction in Eq. \ref{l_hx_0_b}, there is a unique morphism%
\[
g\colon\tilde{R}:=\mathbb{F}_{q}[A_{0},A_{1},\ldots,B_{0},B_{1},\ldots
]^{1/p^{\infty}}\longrightarrow R
\]
sending each $A_{i}$ (resp. $B_{i}$) to the $i$-th Witt coordinate of $a$
(resp. $b$), and $\tilde{R}$ is an integrally closed domain as in
\S \ref{subsect_Universal_Domain_for_R}. With $A:=\sum[A_{i}]\pi^{i}$,
$B:=\sum[B_{i}]\pi^{i}$ we define%
\[
I_{R}\left\langle a,\pi b\right\rangle :=g\left(  I_{\tilde{R}}\left\langle
A,\pi B\right\rangle \right)  \text{.}%
\]
Every instance of (D1), (D2), (D3) in $K_{2}\left(  W_{\mathcal{O}}(R),\pi
W_{\mathcal{O}}(R)\right)  $ is the image of the same relation between
universal symbols over a ring of the same shape as $\tilde{R}$ (with a third
family of variables), and the latter is preserved by $I$, being a natural
group morphism on integrally closed domains. Thus, $I_{R}$ is a well-defined
group morphism on $K_{2}\left(  W_{\mathcal{O}}(R),\pi W_{\mathcal{O}%
}(R)\right)  $, natural in $R$. For $x\in W(R)$ the symbol $\ell\left\langle
\pi,E^{\ast}(x)\right\rangle $, regarded in $K_{2}\left(  W_{\mathcal{O}%
}(R),\pi W_{\mathcal{O}}(R)\right)  $, maps to $E^{\Diamond}(R)(x)$ under Eq.
\ref{l_hd2}. Hence,%
\[
I_{R}\left(  \ell\left\langle \pi,E^{\ast}(x)\right\rangle \right)  =x\text{,}%
\]
first by Step 3 if $R$ is an integrally closed domain, e.g., for the universal
Witt vector over $\mathbb{F}_{q}[X_{0},X_{1},\ldots]^{1/p^{\infty}}$, and then
by naturality for all $R$. Finally, if $E^{\Diamond}(R)(x)=0$, the injectivity
of Eq. \ref{l_hd2} shows that $\ell\left\langle \pi,E^{\ast}(x)\right\rangle $
is divisible by $p^{n}$ in $K_{2}\left(  W_{\mathcal{O}}(R),\pi W_{\mathcal{O}%
}(R)\right)  $. Applying $I_{R}$ gives $x=0$ in $W_{n}(R)/\wp W_{n}(R)$. Thus,
$E^{\Diamond}(R)$ is injective.

(Step 5) Finally, we sheafify. As we have shown injectivity on all perfect
$\mathbb{F}_{q}$-algebras, the sheafification of%
\[
E^{\Diamond}\colon W_{n}(R)/\wp W_{n}(R)\longrightarrow K_{2}\left(
W_{\mathcal{O}}(R)\right)  /p^{n}%
\]
is a monomorphism. We claim that surjectivity holds on Zariski stalks, and
thus also in all finer topologies. The presheaf $R\mapsto K_{2}\left(
W_{\mathcal{O}}(R)\right)  /p^{n}$ has Zariski stalk $K_{2}((W_{\mathcal{O}%
})_{x})/p^{n}$ at a point $x\in\operatorname*{Spec}R$. As $(W_{\mathcal{O}%
})_{x}$ is a local ring, the $K_{2}$-group is generated by symbols $\{A,B\}$
with $A,B\in(W_{\mathcal{O}})_{x}^{\times}$. Hence, the counterpart of the
arrow (b) in Diagram \ref{l_Diag_7} is surjective by our version of
Shafarevich's reciprocity law, Theorem \ref{thmAB}. It shows that all symbols
$\{A,B\}$ are of the shape $\{\pi,E^{\ast}(x)\}=\ell\left\langle \pi,E^{\ast
}(x)\right\rangle $ for suitable $x$. As (d) induces an isomorphism of
sheafifications, this, along with Step 4, proves our claim.

(Step 6) Use that $\ell\left\langle \pi,E^{\ast}(x)\right\rangle
=\{\pi,E^{\ast}(x)\}$ in $K_{2}\left(  W_{\mathcal{O}}(R)\left[  \frac{1}%
{p}\right]  \right)  $ by Theorem \ref{thmlsymbol} (\ref{thmlsymbol5}).
\end{proof}

\begin{example}
By the Artin--Schreier--Witt exact sequence, the preceding proposition and
Lemma~\ref{lemma_Invert_p_K2_doesnt_change} imply that the sheafifications of
both $K_{2}(W_{\mathcal{O}}(-))/p^{n}$ and $K_{2}(W_{\mathcal{O}%
}(-)[1/p])/p^{n}$ vanish for the \'{e}tale topology and every finer topology.
\end{example}

\subsection{The key lemma}

\begin{lemma}
[Swallowing of pinched $K_{2}$-classes]\label{lemma_Swallow_Pinched_K2Classes}%
Suppose $q\geq6$ is odd (so $p$ is odd) and $\mathcal{O}$ contains a primitive
$p^{n}$-th root of unity. Suppose $s>\frac{e}{p-1}+ne$ (or $s\geq0$ if $n=0$),
then on Zariski stalks the presheaf morphism%
\[
K_{2}(W_{\mathcal{O}}^{\left\langle s\right\rangle }(R))\longrightarrow
K_{2}\left(  W_{\mathcal{O}}(R)\right)
\]
factors over $p^{n}K_{2}\left(  W_{\mathcal{O}}(R)\right)  $. Said
differently: On Zariski stalks, every class in the image can be written as a
$p^{n}$-th multiple.
\end{lemma}

\begin{proof}
This proof generalizes \cite[Lemma 4.14]{MR4575940}. For $n=0$ there is
nothing to show, so let $n\geq1$ and thus $s>0$. For a ring $S$, we use the
Milnor $K_{2}$-group%
\[
K_{2}^{\operatorname*{M}}(S):=\frac{S^{\times}\otimes_{\mathbb{Z}}S^{\times}%
}{\mathbb{Z}\left\langle a\otimes(1-a)\mid a,1-a\in S^{\times}\right\rangle
}\text{,}%
\]
where $\left\langle \ldots\right\rangle $ in the denominator refers to the
abelian subgroup generated by the Steinberg elements $a\otimes(1-a)$. The ring
inclusion $W_{\mathcal{O}}^{\left\langle s\right\rangle }(R)\subseteq
W_{\mathcal{O}}(R)$ induces a morphism
\[
K_{2}^{\operatorname*{M}}(W_{\mathcal{O}}^{\left\langle s\right\rangle
}(R))\longrightarrow K_{2}\left(  W_{\mathcal{O}}(R)\right)
\]
and by Lemma \ref{lemma_units_WOs} we have $W_{\mathcal{O}}^{\left\langle
s\right\rangle }(R)^{\times}=W(R)^{\times}\cdot U_{s}(R)$. Thus, the image of
any pure symbol in $K_{2}^{\operatorname*{M}}(W_{\mathcal{O}}^{\left\langle
s\right\rangle }(R))$ can be written as a finite sum of terms of the following
types:%
\[
\text{(A) }\{w,w^{\prime}\}\qquad\qquad\text{(B) }\{w,v\}\qquad\qquad\text{(C)
}\{u,v\}
\]
with $w,w^{\prime}\in W(R)^{\times}$ and $u,v\in U_{s}(R)$. We prove the claim
individually for these types. By Proposition~\ref{prop_Vanishing_K2WRModpn},
each symbol of type (A) is a $p^{n}$-th multiple in $K_{2}(W(R))$, hence also
in $K_{2}(W_{\mathcal{O}}(R))$. For (B) and (C), by our Witt vector analogues
of Hasse's $p$-power estimates, Corollary
\ref{cor_Us_in_U1pPower_Estimate_HasseStyle} guarantees that $U_{s}%
(R)\subseteq U_{1}(R)^{p^{n}}$, so $v=v_{0}^{p^{n}}$ for some $v_{0}\in
U_{1}(R)\subset W_{\mathcal{O}}(R)^{\times}$, so that $\{w,v\}=\{w,v_{0}%
^{p^{n}}\}=p^{n}\{w,v_{0}\}$ with $\{w,v_{0}\}\in K_{2}\left(  W_{\mathcal{O}%
}(R)\right)  $, and analogously for type (C). This settles our claim for the
images of Milnor symbols. Finally, by van der Kallen \cite[Cor. 8.5]{MR506170}
(for a bit more context, see \cite[\S 3, leading to Theorem 3.7]{MR3144583}),
once all residue fields have $\geq6$ elements and $\tau$ is at least as fine
as Zariski, Milnor and Quillen $K_{2}$-groups agree on local rings. So, for
stalks at a point $x\in\operatorname*{Spec}R$ and the notation
$(W_{\mathcal{O}}^{\left\langle s\right\rangle })_{x}$ as in Lemma
\ref{lemma_WOsZariskiStalks} we get isomorphisms%
\[
K_{2}^{\operatorname*{M}}((W_{\mathcal{O}}^{\left\langle s\right\rangle }%
)_{x})\overset{\sim}{\longrightarrow}K_{2}((W_{\mathcal{O}}^{\left\langle
s\right\rangle })_{x})\qquad\text{and}\qquad K_{2}^{\operatorname*{M}%
}((W_{\mathcal{O}})_{x})\overset{\sim}{\longrightarrow}K_{2}((W_{\mathcal{O}%
})_{x})\text{,}%
\]
thus proving our claim.
\end{proof}

\begin{remark}
The introduction to \cite[Lemma 4.14]{MR4575940} discusses a hierarchy of
rings $\mathcal{R}_{i}$ inside the ring of integers, on which the wild Hilbert
symbol is only partially visible. Suzuki \cite{MR1958068} discusses similar
rings $R_{F}(k)$. Either hierarchy corresponds philosophically to our
filtration $W_{\mathcal{O}}^{\left\langle s\right\rangle }$ of ramified Witt
vectors, specialized to finite residue fields.
\end{remark}

\subsection{The Hilbert Picard stack}

\begin{definition}
\label{def_Hilb_PicardStack}We write $\mathcal{H}ilb$ for the $\tau
$-sheafification of the Picard prestack%
\[
R\mapsto\left(  K_{\mathcal{M}}(W_{\mathcal{O}}^{\left\langle s\right\rangle
}(R))\right)  _{[0,1]}%
\]
and $\mathcal{E}$ for the fiber of $h_{\mathcal{M}}\colon\mathcal{H}%
ilb\longrightarrow\mathcal{P}ic^{\mathbb{Z}}$ in $\mathsf{PicStk}$. By the
observation following Lemma \ref{lemma_Invert_p_K2_doesnt_change}, the map of
spectra $h_{\mathcal{M}}$ in Diagram \ref{l_Diag_5} is surjective on
$\underline{\pi}_{2}$ after $\tau$-sheafification. The long exact sequence of
homotopy sheaves therefore identifies $\mathcal{E}$ with the $\tau
$-sheafification of the $[0,1]$-truncation of either fiber in Eq.
\ref{l_d_f_A1}.
\end{definition}

\bigskip Said differently: The sheaf of spectra $K_{\mathcal{M}}%
(W_{\mathcal{O}}^{\left\langle s\right\rangle }(R))$ in the Zariski
topology\footnote{and also for the Nisnevich topology (by Thomason--Trobaugh
\cite[\S 10]{MR1106918} under Noetherian assumptions and \cite[The beginning
of the proof of Theorem A.4]{MR4071324} in general) as well as for cdh, by
Antieau--Mathew--Morrow \cite[Theorem 4.4]{MR4574230} as we had already used
above (see the proof of Lemma \ref{lemma_critical_devissage}). As a presheaf,
we can consider non-connective $K$-theory on all perfect $\mathbb{F}_{q}%
$-algebras (or qcqs schemes), so sheafification would be available anyway,
irrespective of what descent properties $K$-theory brings to the table
itself.}, (co-)truncated to be concentrated in degrees $[0,1]$, is sheafified
for the $\tau$-topology. There is, by construction, a fiber sequence%
\begin{equation}%
{
\begin{tikzcd}
	{\mathcal{E}} && {\mathcal{H}ilb} && {\mathcal{P}ic^{\mathbb{Z}}}
	\arrow[from=1-1, to=1-3]
	\arrow["{h_{\mathcal{M}}}", from=1-3, to=1-5]
\end{tikzcd}
}
\label{l_hx_7}%
\end{equation}
in $\mathsf{PicStk}$.

As a preparation for the next proof, we need a simplified (albeit non-sheaf)
model for graded lines:

\begin{definition}
\label{def_prestack_triv_lines}For each $R$, define $Pic_{\mathrm{triv}%
}^{\mathbb{Z}}(R)$ as the sub-Picard groupoid of $\mathcal{P}ic^{\mathbb{Z}%
}(R)$ whose underlying line is the free rank one module $R\cdot1$ (the trivial
line, not just up to isomorphism, but on the nose). This defines sectionwise a
sub-Picard groupoid and write $\mathcal{P}ic_{\mathrm{triv}}^{\mathbb{Z}}$ for
its $\tau$-sheafification.
\end{definition}

The inclusion, after sheafification, induces a natural morphism of Picard
stacks $\mathcal{P}ic_{\mathrm{triv}}^{\mathbb{Z}}\rightarrow\mathcal{P}%
ic^{\mathbb{Z}}$, which must be an isomorphism because $\tau$ is at least as
fine as the Zariski topology, and already Zariski-locally each invertible
module is free of rank one.

\begin{theorem}
\label{thm_SimplifiedModPnHilbertPicStack}Suppose $\mathcal{O}$ contains a
primitive $p^{n}$-th root of unity for some $n\geq0$. Suppose $q\geq6$ and
$s>\frac{e}{p-1}+ne$ (or $s\geq0$ if $n=0$).

\begin{enumerate}
\item Fixing a uniformizer $\pi$, the fiber sequence in Eq. \ref{l_hx_7} has a
right splitting. In particular, there is an isomorphism%
\[
\mathcal{H}ilb\overset{\sim}{\longrightarrow}\mathcal{P}ic^{\mathbb{Z}}%
\oplus\mathcal{E}%
\]
only depending on $\pi$.

\item For the mod $p^{n}$ reduction of the automorphisms of $\mathcal{E}$ (as
in \S \ref{subsect_Reduce_PicardStack_Pi1Modm}), this pins down a morphism%
\begin{equation}
\mathcal{H}ilb\longrightarrow\mathcal{P}ic^{\mathbb{Z}}\oplus\left[
\mathcal{E}\right]  _{/p^{n}} \label{l_d_c_3}%
\end{equation}
with $\underline{\pi}_{1}\left[  \mathcal{E}\right]  _{/p^{n}}\cong W_{n}/\wp
W_{n}$.
\end{enumerate}
\end{theorem}

\begin{proof}
For any perfect $\mathbb{F}_{q}$-algebra $R$, we get the following commutative
diagram of solid arrows.%
\begin{equation}%
{
\adjustbox{max width=\textwidth}{
\begin{tikzcd}
	&& {K_{m+1} \left( W_{\mathcal{O}}(R)\left[  \frac{1}{p}\right] \right) }
&&& \\
	\cdots& {\pi_{m} \operatorname{fib}(h)} & {K_{\mathcal{M},m}W_{\mathcal{O}%
}^{\left\langle s\right\rangle}(R)} & {K_{(\pi),m}W_{\mathcal{O}}(R)}
& {\pi_{m-1} \operatorname{fib}(h)} & \cdots\\
	&& {K_{m}W_{\mathcal{O}}^{\left\langle s\right\rangle}(R)} & {K_m(R)} \\
	&& {K_{m} \left( W_{\mathcal{O}}(R)\left[  \frac{1}{p}\right] \right)}
	\arrow[from=1-3, to=2-3]
	\arrow[from=2-1, to=2-2]
	\arrow[from=2-2, to=2-3]
	\arrow["{h_{\mathcal{M}}}", from=2-3, to=2-4]
	\arrow[from=2-3, to=3-3]
	\arrow[from=2-4, to=2-5]
	\arrow["\Xi", equals, nfold, from=2-4, to=3-4]
	\arrow[from=2-5, to=2-6]
	\arrow[from=3-3, to=4-3]
	\arrow[dashed, from=3-4, to=2-3]
\end{tikzcd}}
}
\label{l_diag_P2}%
\end{equation}
Ignore the dashed arrow for the moment. The downward exact column stems from
the localization sequence in non-connective $K$-theory for
$\operatorname*{Spec}W_{\mathcal{O}}^{\left\langle s\right\rangle }(R)$, the
reduced closed subscheme cut out by the ideal $\mathcal{M}(R)$, and the open
complement, where $p$ is a unit. The horizontal row is also exact and stems
from the fiber of $h_{\mathcal{M}}$ and Eq. \ref{l_d_f_A1}. In order to get
the dashed section, we consider Zariski stalks and run through all open
neighbourhoods of a point. By Lemma
\ref{lemma_K_thy_with_support_of_WOs_is_finitary} all three vertices of the
triangle are functors commuting with filtering colimits in $R$ (this is not
necessarily true for other terms in Diagram \ref{l_diag_P2}). We get the
commutative diagram of homotopy groups%
\begin{equation}%
{
\begin{tikzcd}
	{K_{m}(W_{\mathcal{O} }(R))} & {K_m \left(W_{\mathcal{O}}(R)\left[  \frac
{1}{p}\right]\right)} & {K_{m-1}(R)} & \cdots\\
	{K_{m}(W_{\mathcal{O} }^{\left\langle s\right\rangle}(R))} & {K_m \left
(W_{\mathcal{O}}^{\left\langle s\right\rangle}(R)\left[  \frac{1}{p}%
\right]\right)} & {K_{\mathcal{M},m-1}(W_{\mathcal{O} }^{\left\langle
s\right\rangle}(R))} & \cdots\arrow[from=1-1, to=1-2]
	\arrow["{\partial}^{\prime}", from=1-2, to=1-3]
	\arrow[from=1-3, to=1-4]
	\arrow["h"', from=2-1, to=1-1]
	\arrow[from=2-1, to=2-2]
	\arrow[equals, nfold, from=2-2, to=1-2]
	\arrow["\partial"', from=2-2, to=2-3]
	\arrow["{\Xi\circ h_{{\mathcal{M}}}}"', from=2-3, to=1-3]
	\arrow[from=2-3, to=2-4]
\end{tikzcd}
}
\label{l_d_c_2}%
\end{equation}
whose rows are exact. For $R$ local and $m=1,2$, the boundary maps
$\partial^{\prime}$ in Diagram \ref{l_d_c_2} are split surjective: The
$K$-group simplifies to only seeing rank or units (\cite[Ch.\ II, Lemma 2.1,
Ch. III, Lemma 1.4]{MR3076731}), and%
\begin{equation}%
{
\begin{tikzcd}
	{K_0(R)} & {K_1 \left(W_{\mathcal{O}}(R)\left[  \frac{1}{p}\right]\right)}
&& {K_1(R)} & {K_2 \left(W_{\mathcal{O}}(R)\left[  \frac{1}{p}\right]\right)}
\\
	{\mathbb{Z}} &&& {R^{\times}}
	\arrow[from=1-1, to=1-2]
	\arrow[equals, nfold, from=1-1, to=2-1]
	\arrow[from=1-4, to=1-5]
	\arrow[equals, nfold, from=1-4, to=2-4]
	\arrow["{n\mapsto\pi^n}"', from=2-1, to=1-2]
	\arrow["{x \mapsto\{\pi, [x]\}}"', from=2-4, to=1-5]
\end{tikzcd}
}
\label{l_b_1_3}%
\end{equation}
so $n\mapsto\partial\{\pi^{n}\}$ resp. $x\mapsto\partial\{\pi,[x]\}$ are
explicit splittings on the level of Zariski stalks, and thus after $\tau
$-sheafification (here we use our convention from Remark
\ref{rmk_K_boundary_signs}\footnote{but, if the reader prefers the opposite
sign conventions, one just has to swap the sign of this splitting accordingly,
so it is not really an issue.}). Thus, the arrow $\Xi\circ h_{\mathcal{M}}$
induces, after truncating the spectra to $[0,1]$,
\[
K_{\mathcal{M}}(W_{\mathcal{O}}^{\left\langle s\right\rangle }(R))_{[0,1]}%
\longrightarrow K(R)_{[0,1]}%
\]
and by Deligne $K(R)_{[0,1]}\longrightarrow\mathcal{P}ic^{\mathbb{Z}}(R)$
becomes an equivalence on Zariski stalks. We claim that the splittings on
homotopy groups can be promoted to a splitting%
\[
\mathcal{P}ic^{\mathbb{Z}}\longrightarrow K_{\mathcal{M}}(W_{\mathcal{O}%
}^{\left\langle s\right\rangle }(-))_{[0,1]}%
\]
of Picard stacks. We construct this via the auxiliary Picard prestack
$Pic_{\mathrm{triv}}^{\mathbb{Z}}$ of Definition \ref{def_prestack_triv_lines}%
. Also for presheaves of Picard groupoids (=\ Picard prestacks) we have the
fiber presentation%
\begin{equation}%
{
\begin{tikzcd}
	{Pic^{\mathbb{Z} }_{\mathrm{triv}}(R)} && {H(\mathbb{Z}(R))} && {\Sigma
^2 H(\mathbb{G}_m(R))} \\
	{K_{\mathcal M}W_{\mathcal O}^{\langle s\rangle}(R)_{ [0,1]}} && {H(\pi
_0 K_{\mathcal M}W_{\mathcal O}^{\langle s\rangle}(R))} && {\Sigma
^2 H(\pi_1 K_{\mathcal M}W_{\mathcal O}^{\langle s\rangle}(R))}
	\arrow[from=1-1, to=1-3]
	\arrow[dashed, from=1-1, to=2-1]
	\arrow[from=1-3, to=1-5]
	\arrow["{n\mapsto\partial\{\pi^n\}}"', from=1-3, to=2-3]
	\arrow["{x\mapsto\partial\{\pi, [x]\}}", from=1-5, to=2-5]
	\arrow[from=2-1, to=2-3]
	\arrow[from=2-3, to=2-5]
\end{tikzcd}
}
\label{l_b_1_4}%
\end{equation}
\`{a} la Eq. \ref{l_b_1_5}, producing both rows in the above diagram. The
solid downward arrows stem from our homotopy-level splitting maps, as
constructed in Eq. \ref{l_b_1_3}. To check commutativity of the right square,
recall that the unit map $\mathbb{S}\longrightarrow K(R)$ sends the Hopf
element $\eta\in\pi_{1}\mathbb{S}$ to the class of $-1$ in $K_{1}(R)$. The
same holds over $W_{\mathcal{O}}(R)[1/p]$, where $[-1]=-1$ since $p$ is odd.
Write%
\[
\sigma\colon R^{\times}\longrightarrow K_{\mathcal{M},1}(W_{\mathcal{O}%
}^{\left\langle s\right\rangle }(R)),\qquad x\longmapsto\partial\{\pi,[x]\}
\]
for the section on units in Eq. \ref{l_b_1_4}. Since $\partial$ is a boundary
map of spectra, we obtain%
\[
\eta\partial\{\pi^{n}\}=\partial\{[-1],\pi^{n}\}=n\partial\{\pi,[-1]\}=n\sigma
(-1)=\sigma((-1)^{n}).
\]
The sign from skew-symmetry disappears since the symbol is killed by $2$. Thus
the result is the image under $\sigma$ of the Koszul sign for the
self-symmetry of a graded line of degree $n$, since $(-1)^{n^{2}}=(-1)^{n}$.

This consideration extends to Picard stacks: Here we may restrict to the
subprestack of trivial graded lines of constant degree, since this does not
change its sheafification. Thus the upper middle term in Eq. \ref{l_b_1_4} is
the constant presheaf $H\mathbb{Z}$. As $\mathbb{F}_{q}$ is initial among
perfect $\mathbb{F}_{q}$-algebras, maps from this constant presheaf are
determined by evaluation at $\mathbb{F}_{q}$. Hence, by Eq. \ref{l_Breen_Seq}
and the vanishing of $\operatorname{Ext}^{i}_{\mathbb{Z}}(\mathbb{Z},-)$ for
$i>0$, the above calculation suffices to establish commutativity up to
homotopy of the right square in the $\infty$-category of presheaves of spectra.

Thus, we get an induced map on the fibers, the dashed downward arrow all on
the left. Upon sheafification, the diagram transforms into%
\[%
{
\begin{tikzcd}
	{\mathcal{P}ic^{\mathbb{Z} }} && {H\mathbb{Z}} && {\Sigma^2 H\mathbb{G}_m} \\
	{\mathcal{H}ilb} && {H\underline{\pi}_0 K_{\mathcal M}W_{\mathcal O}^{\langle
s\rangle}} && {\Sigma^2 H\underline{\pi}_1 K_{\mathcal M}W_{\mathcal
O}^{\langle s\rangle}}
	\arrow[from=1-1, to=1-3]
	\arrow[dashed, from=1-1, to=2-1]
	\arrow[from=1-3, to=1-5]
	\arrow["{n\mapsto\partial\{\pi^n\}}"', from=1-3, to=2-3]
	\arrow["{x\mapsto\partial\{\pi, [x]\}}", from=1-5, to=2-5]
	\arrow[from=2-1, to=2-3]
	\arrow[from=2-3, to=2-5]
\end{tikzcd}
}%
\]
because $Pic_{\mathrm{triv}}^{\mathbb{Z}}$ was a prestack model for
$\mathcal{P}ic^{\mathbb{Z}}$. We have the fiber sequence Eq. \ref{l_hx_7},
where $\mathcal{E}$ is the fiber of the morphism $h_{\mathcal{M}}$, and thanks
to the split epimorphism in $\mathsf{PicStk}$, we may write $\mathcal{H}%
ilb\overset{\sim}{\longrightarrow}\mathcal{P}ic^{\mathbb{Z}}\oplus\mathcal{E}%
$. We now want to compute the homotopy sheaves of $\mathcal{H}ilb$. To this
end, we study the pullback between the localization sequences of Eq.
\ref{l_hp1} and its counterpart for $s=0$, as in Eq. \ref{l_d_c_2}. We obtain
the excerpt
\begin{equation}%
{
\adjustbox{max width=\textwidth}{
\begin{tikzcd}
	& {K_1(R)} &&& {K_0(R)} &&& \\
	\cdots& {K_{(\pi),1} W_{\mathcal{O}}(R) } & {K_{1} W_{\mathcal{O}}(R) }
& {K_{1} W_{\mathcal{O}}(R)\left[  \tfrac{1}{p}\right]} & {K_{(\pi),0}
W_{\mathcal{O}}(R) } & {K_{0} W_{\mathcal{O}}(R) } & {K_{0} W_{\mathcal{O}%
}(R)\left[  \tfrac{1}{p}\right]} & \cdots\\
	\cdots& {K_{\mathcal{M},1} W_{\mathcal{O}}^{\left\langle s\right\rangle}(R)}
& {K_{1} W_{\mathcal{O}}^{\left\langle s\right\rangle}(R)} & {K_{1}
W_{\mathcal{O}}^{\left\langle s\right\rangle}(R)\left[  \tfrac{1}{p}\right]}
& {K_{\mathcal{M},0} W_{\mathcal{O}}^{\left\langle s\right\rangle}(R)}
& {K_{0} W_{\mathcal{O}}^{\left\langle s\right\rangle}(R)} & {K_{0}
W_{\mathcal{O}}^{\left\langle s\right\rangle}(R)\left[  \tfrac{1}{p}\right]}
& \cdots\arrow[from=2-1, to=2-2]
	\arrow["\Xi"', equals, nfold, from=2-2, to=1-2]
	\arrow["{(*)}", from=2-2, to=2-3]
	\arrow[from=2-3, to=2-4]
	\arrow["{[\heartsuit]}"{description}, draw=none, from=2-3, to=3-4]
	\arrow["{\partial'}", from=2-4, to=2-5]
	\arrow["\Xi"', equals, nfold, from=2-5, to=1-5]
	\arrow["{(*)}", from=2-5, to=2-6]
	\arrow[from=2-6, to=2-7]
	\arrow["{[\diamondsuit]}"{description}, draw=none, from=2-6, to=3-7]
	\arrow[from=2-7, to=2-8]
	\arrow[from=3-1, to=3-2]
	\arrow["{h_{\mathcal{M} }}", from=3-2, to=2-2]
	\arrow["{(*)}"', from=3-2, to=3-3]
	\arrow["h"', from=3-3, to=2-3]
	\arrow[from=3-3, to=3-4]
	\arrow[equals, nfold, from=3-4, to=2-4]
	\arrow["\partial"', from=3-4, to=3-5]
	\arrow["{h_{\mathcal{M} }}", from=3-5, to=2-5]
	\arrow["{(*)}"', from=3-5, to=3-6]
	\arrow["h"', from=3-6, to=2-6]
	\arrow[from=3-6, to=3-7]
	\arrow[equals, nfold, from=3-7, to=2-7]
	\arrow[from=3-7, to=3-8]
\end{tikzcd}
}
}
\label{l_hp4}%
\end{equation}
We first contemplate what will happen to $[\heartsuit]$ and $[\diamondsuit]$
under Zariski sheafification. We claim that we get something like%
\begin{equation}%
{
\adjustbox{scale=0.7}{
\begin{tikzcd}
	{{W_{\mathcal{O}}(R) }^{\times}} && {W_{\mathcal{O}}(R)\left[  \tfrac{1}%
{p}\right]^{\times}} &&& {\mathbb{Z}} && {(\ldots)} \\
	\\
	{{W_{\mathcal{O}}^{\left\langle s\right\rangle}(R) }^{\times}}
&& {W_{\mathcal{O}}^{\left\langle s\right\rangle}(R)\left[  \tfrac{1}{p}%
\right]^{\times}} &&& {\mathbb{Z}} && {(\ldots)}
	\arrow[hook, from=1-1, to=1-3]
	\arrow["{[\heartsuit]}"{description}, draw=none, from=1-1, to=3-3]
	\arrow[hook, from=1-6, to=1-8]
	\arrow["{[\diamondsuit]}"{description}, draw=none, from=1-6, to=3-8]
	\arrow[hook, from=3-1, to=1-1]
	\arrow[hook, from=3-1, to=3-3]
	\arrow[equals, nfold, from=3-3, to=1-3]
	\arrow[from=3-6, to=1-6]
	\arrow[hook, from=3-6, to=3-8]
	\arrow[equals, nfold, from=3-8, to=1-8]
\end{tikzcd}}
}
\label{l_hp3}%
\end{equation}
and we now elaborate on what we mean:

$[\diamondsuit]$ Although Witt vectors do not commute with filtering colimits,
their Zariski stalk is a local ring by Lemma~\ref{lemma_WOsZariskiStalks} (2).
Hence, since $K_{0}$ commutes with filtering colimits, the Zariski stalk of
$K_{0}(W_{\mathcal{O}}^{\left\langle s\right\rangle }(R))$ is $K_{0}(\left(
W_{\mathcal{O}}^{\langle s\rangle}\right)  _{x})\cong\mathbb{Z}$ as $K_{0}$ of
local rings is $\mathbb{Z}$ (on a local ring, all finitely generated
projective modules are free, and then take their free rank \cite[Example
1.1]{MR2371852}). The ring $S:=W_{\mathcal{O}}(R)\left[  \frac{1}{p}\right]  $
will usually not be local, but for each connected component, we still get
$\mathbb{Z}$-valued rank functionals $K_{0}(S)\rightarrow\prod_{P}%
K_{0}(\operatorname*{Frac}S_{P})\cong\prod_{P}\mathbb{Z}$, where $P$ runs
through the minimal primes of $S$ (which must be non-empty as $p$ is a
nonzerodivisor in $W_{\mathcal{O}}(R)$, \ref{lemma_w}). Thus, whatever the
$K_{0}$-group of $S$ may be, the square $[\diamondsuit]$ sheafifies to what is
depicted in Diagram \ref{l_hp3} above on the right, with the horizontal arrows
injective in Zariski stalks.

$[\heartsuit]$ Cor. \ref{cor_Sheafy_K1WOs} (used for both $s$ itself and
$s=0$) and Cor. \ref{cor_Sheafy_K1WORp_inverted} show that the square
$[\heartsuit]$ sheafifies to what is depicted in Diagram \ref{l_hp3} above on
the left. Again, as $p$ is a nonzerodivisor \ref{lemma_w}, the maps between
unit groups of rings are all injective on Zariski stalks.

We conclude that in Diagram \ref{l_hp4} all arrows $(\ast)$ become zero maps
on Zariski stalks, and therefore also after $\tau$-sheafification. Hence, the
$K_{0}$-column in Diagram \ref{l_hp4} can be understood as follows: After
$\tau$-sheafification, all dashed arrows below on the right%
\begin{equation}%
{
\begin{tikzcd}
	{\mathbb{G}_m} && {K_1(R)} \\
	{\frac{K_2 W_{\mathcal{O}}(R)\left[  \tfrac{1}{p}\right]}{K_2 W_{\mathcal{O}%
}(R)}} && {K_{(\pi),1} W_{\mathcal{O}}(R) } \\
	{\frac{K_2W_{\mathcal{O}}(R)\left[  \tfrac{1}{p}\right]}{K_2W_{\mathcal{O}%
}^{\left\langle s\right\rangle}(R)}} && {K_{\mathcal{M},1} W_{\mathcal{O}%
}^{\left\langle s\right\rangle}(R)}
	\arrow[dashed, from=1-1, to=1-3]
	\arrow[dashed, from=2-1, to=1-1]
	\arrow[dashed, from=2-1, to=2-3]
	\arrow["\Xi"', equals, nfold, from=2-3, to=1-3]
	\arrow[from=3-1, to=2-1]
	\arrow[dashed, from=3-1, to=3-3]
	\arrow["{h_{\mathcal{M} }}"', two heads, from=3-3, to=2-3]
\end{tikzcd}
}%
\qquad\qquad%
{
\begin{tikzcd}
	{\mathbb{Z}} && {K_0(R)} \\
	{\frac{W_{\mathcal{O}}(R)\left[  \tfrac{1}{p}\right]^{\times}}{W_{\mathcal
{O}}(R)^{\times}}} && {K_{(\pi),0} W_{\mathcal{O}}(R) } \\
	{\frac{W_{\mathcal{O}}(R)\left[  \tfrac{1}{p}\right]^{\times}}{W_{\mathcal
{O}}^{\left\langle s\right\rangle}(R)^{\times}}} && {K_{\mathcal{M},0}
W_{\mathcal{O}}^{\left\langle s\right\rangle}(R)}
	\arrow[dashed, from=1-1, to=1-3]
	\arrow[dashed, from=2-1, to=1-1]
	\arrow[dashed, from=2-1, to=2-3]
	\arrow["\Xi"', equals, nfold, from=2-3, to=1-3]
	\arrow[from=3-1, to=2-1]
	\arrow[dashed, from=3-1, to=3-3]
	\arrow["{h_{\mathcal{M} }}"', two heads, from=3-3, to=2-3]
\end{tikzcd}
}
\label{l_hp5}%
\end{equation}
become isomorphisms (ignore the left diagram for the moment). The left upward
solid arrow turns into an epimorphism. As $\mathcal{E}$ is defined as the
fiber of the $[0,1]$-truncation of the $K_{\mathcal{M}}$-sheaf, we deduce
$\underline{\pi}_{0}\mathcal{E}\cong W_{\mathcal{O}}(-)^{\times}%
/W_{\mathcal{O}}^{\left\langle s\right\rangle }(-)^{\times}$. The $K_{1}%
$-column can be studied in the same fashion. By the observation following
Lemma \ref{lemma_Invert_p_K2_doesnt_change}, the localization map on
$K_{2}(W_{\mathcal{O}}(R))$ is injective after $\tau$-sheafification. The
kernel of the leftmost vertical quotient map in Diagram \ref{l_hp5}, namely
$\underline{\pi}_{1}\mathcal{E}$, is therefore the $\tau$-sheafification of
$R\mapsto K_{2}(W_{\mathcal{O}}(R))/ \operatorname*{im}K_{2}(W_{\mathcal{O}%
}^{\left\langle s\right\rangle }(R))$. Thus, $\underline{\pi}_{1}\left[
\mathcal{E}\right]  _{/p^{n}}$ (by the construction in Definition
\ref{def_Reduce_PicardStack_Pi1Modm}) is the $\tau$-sheafification of%
\begin{equation}
R\mapsto\frac{K_{2}\left(  W_{\mathcal{O}}(R)\right)  }{\operatorname*{im}%
K_{2}(W_{\mathcal{O}}^{\left\langle s\right\rangle }(R))+p^{n}K_{2}\left(
W_{\mathcal{O}}(R)\right)  }\text{.} \label{l_b1}%
\end{equation}
However, by Lemma \ref{lemma_Swallow_Pinched_K2Classes} and our assumptions
$q\geq6$ and $s>\frac{e}{p-1}+ne$ (or $s\geq0$ if $n=0$) we have%
\[
\operatorname*{im}K_{2}(W_{\mathcal{O}}^{\left\langle s\right\rangle
}(R))\subseteq p^{n}K_{2}\left(  W_{\mathcal{O}}(R)\right)
\]
on Zariski stalks, so that Eq. \ref{l_b1} simplifies to being the
sheafification of%
\begin{equation}
R\mapsto K_{2}\left(  W_{\mathcal{O}}(R)\right)  /p^{n}\text{.} \label{l_b2}%
\end{equation}
Note, in particular, that there is no longer any dependence of $\underline{\pi
}_{1}\left[  \mathcal{E}\right]  _{/p^{n}}$ on $s$. Finally, the
sheafification of Eq. \ref{l_b2} is isomorphic to the sheafification of
$R\mapsto W_{n}(R)/\wp W_{n}(R)$ by Proposition \ref{prop_EDiamond_Map}.
\end{proof}

\section{Central extension via infinite wedge
representation\label{sect_CentralExt}}

\textit{Running Convention for the Section:} Suppose $q\geq6$ is odd (so $p$
is odd) and $\mathcal{O}$ contains a primitive $p^{n}$-th root of unity.
Suppose $s>\frac{e}{p-1}+ne$ (or $s\geq0$ if $n=0$) and $d\geq2$.\medskip

Now we connect the formalism of \S \ref{sect_PicardStacks} with Witt vector
loop groups.

\begin{definition}
\label{def_Perf_LengthOne}Write $\operatorname*{Perf}\nolimits_{\mathcal{M}%
(R)}^{\operatorname*{pd}\leq1}W_{\mathcal{O}}^{\left\langle s\right\rangle
}(R)$ for the exact category of $\mathcal{M}(R)$-torsion $W_{\mathcal{O}%
}^{\left\langle s\right\rangle }(R)$-modules $M$ which admit a finite
resolution%
\begin{equation}
0\longrightarrow P_{1}\overset{g}{\longrightarrow}P_{0}\longrightarrow
M\longrightarrow0\text{,} \label{l_hu_8}%
\end{equation}
where $P_{i}$ are finitely generated projective $W_{\mathcal{O}}^{\left\langle
s\right\rangle }(R)$-modules. Equivalently, this is the exact category of
$W_{\mathcal{O}}^{\left\langle s\right\rangle }(R)$-modules

\begin{enumerate}
\item[(P1)] admitting a length one finite projective resolution, and

\item[(P2)] supported on $\mathcal{M}(R)$, or equivalently: after inverting
$p$, $P_{1}\left[  \frac{1}{p}\right]  \overset{g}{\longrightarrow}%
P_{0}\left[  \frac{1}{p}\right]  $ becomes an isomorphism.
\end{enumerate}
\end{definition}

\begin{proof}
This is an idempotent complete exact category by \cite[Ch. II, Def.
7.7]{MR3076731}. It is actually not difficult to see: Inside the abelian
category of all $W_{\mathcal{O}}^{\left\langle s\right\rangle }(R)$-modules
the condition (P1) is closed under extension by the horseshoe lemma, and (P2)
is closed since the support of the middle term of a short exact sequence is
always the union of the supports of the outer terms, now use \cite[Lemma
10.20]{MR2606234}. Both conditions are also closed under splitting off a
direct summand.
\end{proof}

\begin{lemma}
\label{lemma_identify_K_theory}If $\operatorname*{Perf}\nolimits_{\mathcal{M}%
(R)}W_{\mathcal{O}}^{\left\langle s\right\rangle }(R)$ denotes the exact
category of $\mathcal{M}(R)$-torsion $W_{\mathcal{O}}^{\left\langle
s\right\rangle }(R)$-modules that admit a quasi-isomorphism to a perfect
complex, then the inclusion%
\begin{equation}
\operatorname*{Perf}\nolimits_{\mathcal{M}(R)}^{\operatorname*{pd}\leq
1}W_{\mathcal{O}}^{\left\langle s\right\rangle }(R)\longrightarrow
\operatorname*{Perf}\nolimits_{\mathcal{M}(R)}W_{\mathcal{O}}^{\left\langle
s\right\rangle }(R) \label{l_blubb4}%
\end{equation}
induces

\begin{enumerate}
\item an equivalence in $K$-theory, and

\item an equivalence between their universal determinant functors\footnote{The
underlying triangulated category of $\operatorname*{D}\nolimits_{\infty}%
^{b}\operatorname*{Perf}\nolimits_{\mathcal{M}(R)}W_{\mathcal{O}%
}^{\left\langle s\right\rangle }(R)$ also has a universal determinant functor.
It is less clear to us whether this also yields the same determinant functor.
We have not pursued this.}, and

\item the derived stable $\infty$-category $\operatorname*{D}\nolimits_{\infty
}^{b}\operatorname*{Perf}\nolimits_{\mathcal{M}(R)}W_{\mathcal{O}%
}^{\left\langle s\right\rangle }(R)$ is a model for the stable $\infty
$-category of perfect complexes on $\operatorname*{Spec}W_{\mathcal{O}%
}^{\left\langle s\right\rangle }(R)$ with support in $\mathcal{M}(R)$.
\end{enumerate}
\end{lemma}

\begin{proof}
(1) is essentially \cite[Ch. V, Cor. 3.2.1]{MR3076731} or \cite[\S 5, Exercise
5.7]{MR1106918}. (2) follows from (1) since the target Picard groupoid of
virtual objects is the spectrum of the $[0,1]$-truncation $K(-)_{[0,1]}$. As
the $K$-theory agrees, so does their $1$-truncation, and thus the functor of
Eq. \ref{l_blubb4} induces a symmetric monoidal equivalence of Picard
groupoids, showing that either is universal \cite{MR3302579}. (3) depends on
whatever definition of perfect complexes the reader feels is standard. It is,
for example, well-known that the Thomason--Trobaugh approach is compatible to Lurie's.
\end{proof}

\subsection{Construction of functorial Tate objects}

For any perfect $\mathbb{F}_{q}$-algebra $R$, the ring $W_{\mathcal{O}%
}(R)\left[  \frac{1}{p}\right]  =W_{\mathcal{O}}^{\left\langle s\right\rangle
}(R)\left[  \frac{1}{p}\right]  $ carries some additional structure: It can
also be understood as an ind-pro limit of perfect complexes on the scheme
$\operatorname*{Spec}W_{\mathcal{O}}^{\left\langle s\right\rangle }(R)$,
supported on the closed subset of $\mathcal{M}(R)$, as defined in Eq.
\ref{l_h1}:
\begin{equation}
W_{\mathcal{O}}(R)\left[  \frac{1}{p}\right]
=\underset{i}{\underrightarrow{\operatorname*{colim}}}%
\underset{m}{\underleftarrow{\lim}}\left.  \frac{1}{p^{i}}W_{\mathcal{O}%
}^{\left\langle s\right\rangle }(R)\right/  p^{m}W_{\mathcal{O}}^{\left\langle
s\right\rangle }(R)\in\mathsf{Tate}^{el}(\operatorname*{Perf}%
\nolimits_{\mathcal{M}(R)}^{\operatorname*{pd}\leq1}W_{\mathcal{O}%
}^{\left\langle s\right\rangle }(R))\text{.} \label{l_hupp_1}%
\end{equation}
For each quotient,%
\[
0\longrightarrow p^{m}W_{\mathcal{O}}^{\left\langle s\right\rangle
}(R)\longrightarrow\frac{1}{p^{i}}W_{\mathcal{O}}^{\left\langle s\right\rangle
}(R)\longrightarrow\left.  \frac{1}{p^{i}}W_{\mathcal{O}}^{\left\langle
s\right\rangle }(R)\right/  p^{m}W_{\mathcal{O}}^{\left\langle s\right\rangle
}(R)\longrightarrow0
\]
exhibits the resolution required to exist in Eq. \ref{l_hu_8} as $p$ is a
nonzerodivisor, Lemma \ref{lemma_w}, so the first two terms are rank one free.

This construction is natural in $R$: For any ring morphism $f\colon
R\rightarrow R^{\prime}$ we get an induced exact functor%
\begin{align}
f^{\ast}\colon\operatorname*{Perf}\nolimits_{\mathcal{M}(R)}%
^{\operatorname*{pd}\leq1}W_{\mathcal{O}}^{\left\langle s\right\rangle }(R)
&  \longrightarrow\operatorname*{Perf}\nolimits_{\mathcal{M}(R^{\prime}%
)}^{\operatorname*{pd}\leq1}W_{\mathcal{O}}^{\left\langle s\right\rangle
}(R^{\prime})\label{l_hx_2}\\
X  &  \longmapsto X\otimes_{W_{\mathcal{O}}^{\left\langle s\right\rangle }%
(R)}W_{\mathcal{O}}^{\left\langle s\right\rangle }(R^{\prime})\text{.}%
\nonumber
\end{align}
This sends the exact sequence
\[
0\longrightarrow P_{1}\overset{g}{\longrightarrow}P_{0}\longrightarrow
M\longrightarrow0
\]
to the exact sequence%
\begin{equation}
0\longrightarrow\operatorname*{Tor}\nolimits_{1}^{W_{\mathcal{O}%
}^{\left\langle s\right\rangle }(R)}(M,W_{\mathcal{O}}^{\left\langle
s\right\rangle }(R^{\prime}))\overset{c}{\longrightarrow}f^{\ast}%
P_{1}\overset{f^{\ast}g}{\longrightarrow}f^{\ast}P_{0}\longrightarrow f^{\ast
}M\longrightarrow0\text{.} \label{l_hu_10}%
\end{equation}
As $f^{\ast}g\left[  \frac{1}{p}\right]  $ is an isomorphism by (P2) of
Definition \ref{def_Perf_LengthOne}, $\ker(f^{\ast}g)$ is $p$-power torsion as
an abelian group. As $f^{\ast}P_{1}$ is a projective $W_{\mathcal{O}%
}^{\left\langle s\right\rangle }(R^{\prime})$-module, it can be arranged to
sit inside a free $W_{\mathcal{O}}^{\left\langle s\right\rangle }(R^{\prime}%
)$-module and thus has no non-trivial $p$-torsion, Lemma \ref{lemma_w}. It
follows that the map $c$ in Sequence \ref{l_hu_10} is zero, showing that
$f^{\ast}M\in\operatorname*{Perf}\nolimits_{\mathcal{M}(R^{\prime}%
)}^{\operatorname*{pd}\leq1}W_{\mathcal{O}}^{\left\langle s\right\rangle
}(R^{\prime})$.

Thus, $f^{\ast}$ is a well-defined exact functor. This in turn induces an
exact functor of the respective Tate categories \cite[Prop. 5.16]{MR3510209},
and this functor sends $W_{\mathcal{O}}^{\left\langle s\right\rangle
}(R)\left[  \frac{1}{p}\right]  \rightarrow W_{\mathcal{O}}^{\left\langle
s\right\rangle }(R^{\prime})\left[  \frac{1}{p}\right]  $, as the ind-pro
limit of Eq. \ref{l_hupp_1}.

\begin{remark}
If the reader wonders why we chose to work with $\operatorname*{Perf}%
\nolimits_{\mathcal{M}(-)}^{\operatorname*{pd}\leq1}$ instead of all perfect
complexes, it is precisely the above convenient construction to render the
exact category natural in $R$. The pullback $f^{\ast}$ is compatible with the
one on $\operatorname*{Perf}\nolimits_{\mathcal{M}(R)}W_{\mathcal{O}%
}^{\left\langle s\right\rangle }(R)$, the computation in Eq. \ref{l_hu_10}
essentially shows that there is no difference between conventional and derived
pullback%
\[
X\otimes_{W_{\mathcal{O}}^{\left\langle s\right\rangle }(R)}W_{\mathcal{O}%
}^{\left\langle s\right\rangle }(R^{\prime})\cong X\otimes_{W_{\mathcal{O}%
}^{\left\langle s\right\rangle }(R)}^{\mathbb{L}}W_{\mathcal{O}}^{\left\langle
s\right\rangle }(R^{\prime})\text{.}%
\]

\end{remark}

Now, by Deligne's Theorem \ref{thm_deligne_universal_characterization} and the
identification of $K$-theory through Lemma \ref{lemma_identify_K_theory} and
Definition \ref{def_Hilb_PicardStack}, for each $R$ the universal determinant
functor of $\operatorname*{Perf}\nolimits_{\mathcal{M}(R)}^{\operatorname*{pd}%
\leq1}W_{\mathcal{O}}^{\left\langle s\right\rangle }(R)$ takes values in the
Picard groupoid $\left(  K_{\mathcal{M}}(W_{\mathcal{O}}^{\left\langle
s\right\rangle }(R))\right)  _{[0,1]}$, and composing it with the canonical
morphism to the $\tau$-sheafification $\mathcal{H}ilb(R)$ gives a determinant
functor%
\[
\operatorname*{Perf}\nolimits_{\mathcal{M}(R)}^{\operatorname*{pd}\leq
1}W_{\mathcal{O}}^{\left\langle s\right\rangle }(R)^{\times}\longrightarrow
\left(  \mathcal{H}ilb(R),\otimes_{\mathcal{H}ilb(R)}\right)  \text{.}%
\]
Post-composing with the symmetric monoidal functor $\mathcal{H}%
ilb\longrightarrow\mathcal{P}ic^{\mathbb{Z}}\oplus\left[  \mathcal{E}\right]
_{/p^{n}}$ of Theorem \ref{thm_SimplifiedModPnHilbertPicStack}
(2)\footnote{This theorem has a list of requirements to hold. We get all of
them from the running conventions of this section. But in particular, $s$ is
not arbitrary here if $n\geq1$!}, this yields our input for the determinant
functor in the machinery of
\S \ref{sect_General_Construction_Central_Extension}:%
\[
\operatorname*{Det}\colon\operatorname*{Perf}\nolimits_{\mathcal{M}%
(R)}^{\operatorname*{pd}\leq1}W_{\mathcal{O}}^{\left\langle s\right\rangle
}(R)^{\times}\longrightarrow\left(  \mathcal{P}ic^{\mathbb{Z}}\oplus\left[
\mathcal{E}\right]  _{/p^{n}}\right)  (R)\text{.}%
\]

The machinery of \S \ref{sect_General_Construction_Central_Extension} was set
up under strictness assumptions (Proposition \ref{prop_AdCKFunction}). They
can be imposed without loss of generality: (a) We identify all zero objects of
$\operatorname*{Perf}\nolimits_{\mathcal{M}(R)}^{\operatorname*{pd}\leq
1}W_{\mathcal{O}}^{\left\langle s\right\rangle }(R)$ with a single one. Then
this category is zero-strict and $f^{\ast}$ of Eq. \ref{l_hx_2} preserves the
zero object. (b) Section-wise, we replace the Picard groupoid of sections of
$\mathcal{P}ic^{\mathbb{Z}}\oplus\left[  \mathcal{E}\right]  _{/p^{n}}$ over
$R$ by a unit-strict one (Remark \ref{rmk_UnitStrict}), and then by
$(\widetilde{\mathsf{P}},\widetilde{\otimes})$ as in Proposition
\ref{prop_PicStack_StrictlyReflexive}. By Theorem
\ref{thm_Strictification_of_AU_inverse_structure} it is again unit-strict and
carries a strictly reflexive AU\ inverse structure. For $f\colon R\rightarrow
R^{\prime}$ the restriction functor $\psi$ induces the functor $(X,X^{-1}%
,t_{X},p_{X})\mapsto(\psi X,\psi(X^{-1}),\psi(t_{X}),\psi(p_{X}))$ on
$(\widetilde{\mathsf{P}},\widetilde{\otimes})$, where we suppress the monoidal
structure maps of $\psi$. It commutes with the swapping functors and preserves
the maps $t,p$, so Conditions (2) and (3) of \S \ref{subsect_Naturality} hold.
(c) We replace $\operatorname*{Det}$ by an isomorphic determinant functor with
$\operatorname*{Det}(0)=1_{\mathsf{P}}$ and $z=\operatorname*{id}$, and
compose it with a quasi-inverse of the forgetful functor as in the footnote
before Proposition \ref{prop_AdCKFunction}. Condition (1) of
\S \ref{subsect_Naturality} holds for $f^{\ast}$ by the naturality of
$K$-theory. None of these replacements changes $\underline{\pi}_{0}$ or
$\underline{\pi}_{1}$.

\subsection{Central extension of auxiliary group}

\begin{lemma}
\label{lemma_b0}Taking $V$ in Definition \ref{def_Central_Ext_Aut0} to be
$(-)^{\oplus d}$ of the ind-pro limit of Eq. \ref{l_hupp_1}\footnote{We may
take the pro-object $L:=W_{\mathcal{O}}^{\left\langle s\right\rangle
}(R)^{\oplus d}$ as the standard lattice inside $V$ (it is a pro-subobject
with the ind-quotient $\underset{i}{\underrightarrow{\operatorname*{colim}}%
}\left.  \frac{1}{p^{i}}W_{\mathcal{O}}^{\left\langle s\right\rangle
}(R)^{\oplus d}\right/  W_{\mathcal{O}}^{\left\langle s\right\rangle
}(R)^{\oplus d}$. This is an inductive limit of $W_{\mathcal{O}}^{\left\langle
s\right\rangle }(R)$-modules, supported on $(p)$ and of finite projective
dimension). However, as recorded in
Lemma\ \ref{lemma_Aut0_is_subgroup_indep_of_L}, the group $\operatorname*{Aut}%
\nolimits^{0}$ does not depend on the choice of $L$ anyway.}, we get, for each
$R$,
\[
\operatorname*{SL}\nolimits_{d}\left(  W_{\mathcal{O}}(R)\left[  \frac{1}%
{p}\right]  \right)  \hookrightarrow\operatorname*{Aut}\left(  V\right)
\]
This group morphism is natural in $R$. After $\tau$-sheafification in $R$, the
morphism factors over the subgroup $\operatorname*{Aut}^{0}$.
\end{lemma}

\begin{proof}
This is analogous to \cite[Cor. 4.6]{MR1289330}. We need to argue why matrices
from $\operatorname*{SL}\nolimits_{d}$ lie in $\operatorname*{Aut}%
\nolimits^{0}(V)$. For $\mathcal{H}ilb\rightarrow\mathcal{P}ic^{\mathbb{Z}}$,
the morphism on $\underline{\pi}_{0}$ is%
\[
\operatorname*{SL}\nolimits_{d}\ni g\mapsto\operatorname*{rk}%
(gL/B)-\operatorname*{rk}(L/B)=-\operatorname*{ord}\left(  \det(g)\right)
\]
for any lattice $B$ such that $B\leq L,gL$ with the order function of Prop.
\ref{prop_unit_sequences}. Thus, while on $\operatorname*{GL}\nolimits_{d}$ it
would not need to be trivial, it indeed trivializes on $\operatorname*{SL}%
\nolimits_{d}$. This is the classical argument. For $\mathcal{H}ilb$ it is not
sufficient to just control the rank (the $\pi_{0}$-part of $\mathcal{P}%
ic^{\mathbb{Z}}$), but we need to control the full $\pi_{0}$-part of
$\mathcal{H}ilb$. Thankfully, Lemma \ref{lemma_Sufficient_Criterion_g_in_Aut0}
shows that it is enough to check that the $K_{1}$-class of the automorphism
$g$ is trivial. We can guarantee this, at the very least after $\tau
$-sheafification\footnote{and, as the proof shows, already Zariski
sheafification suffices}. Consider%
\begin{equation}%
{
\begin{tikzcd}
	{\operatorname{SL}_{d  }\left(  W_{\mathcal{O}}(R)\left[  \frac{1}{p}%
\right]  \right)} & \\
	{K_{1}\left(  W_{\mathcal{O}}(R)\left[  \frac{1}{p}\right]  \right)}
& {K_{1}\left(  \mathsf{Tate}^{el}(\operatorname*{Perf} \nolimits_{\mathcal
{M}(R)}W_{\mathcal{O}}^{\left\langle s\right\rangle}(R))\right)}
	\arrow[from=1-1, to=2-1]
	\arrow[dashed, from=1-1, to=2-2]
	\arrow[from=2-1, to=2-2]
\end{tikzcd}
}
\label{l_diag_c3}%
\end{equation}
As $S:=W_{\mathcal{O}}(R)\left[  \tfrac{1}{p}\right]  $ is a ring, the $K_{1}%
$-group on the lower left can be written as $K_{1}(S)=\operatorname*{GL}%
(S)/\operatorname*{E}(S)$ for $\operatorname*{E}$ the elementary matrices.
However, by Proposition \ref{prop_LE_and_LSL_sheafify_to_the_same} after
$\tau$-sheafification $\operatorname*{E}=\operatorname*{SL}$, so that the
downward arrow in Diagram \ref{l_diag_c3} vanishes on stalks. It follows that
the dashed arrow is zero on stalks, and thus the $K_{1}$-class of $g$ vanishes.
\end{proof}

\begin{definition}
\label{def_Gd}Write $V_{d}$ for the Tate object of Lemma \ref{lemma_b0},
$L_{d}$ for its standard lattice, and%
\begin{equation}
G_{d}(R)\subseteq\operatorname*{SL}\nolimits_{d}\left(  W_{\mathcal{O}%
}(R)\left[  \tfrac{1}{p}\right]  \right)  \label{l_hu_7}%
\end{equation}
for the preimage of $\operatorname*{Aut}\nolimits^{0}(V_{d})$.
\end{definition}

Now pull back the central extension along the inclusion of Lemma
\ref{lemma_b0}.
\begin{equation}%
{
\begin{tikzcd}
	1 & {\underline{\pi}_{1}(\mathcal{P}ic^{\mathbb{Z}}\oplus\left[  \mathcal
{E}\right]  _{/p^{n}})(R)} & {\widehat{G}_{d}\left(  R  \right) }
& {G_d\left(  R  \right) } & 1 \\
	\\
	1 & {\underline{\pi}_{1}(\mathcal{P}ic^{\mathbb{Z}}\oplus\left[  \mathcal
{E}\right]  _{/p^{n}})(R)} & {\widehat{\operatorname*{Aut}\nolimits^{0}}%
\left(  V_d  \right) } & {\operatorname*{Aut}\nolimits^{0}\left(  V_d  \right
)} & 1
	\arrow[from=1-1, to=1-2]
	\arrow[from=1-2, to=1-3]
	\arrow[equals, nfold, from=1-2, to=3-2]
	\arrow[from=1-3, to=1-4]
	\arrow[from=1-3, to=3-3]
	\arrow[from=1-4, to=1-5]
	\arrow[hook, from=1-4, to=3-4]
	\arrow[from=3-1, to=3-2]
	\arrow[from=3-2, to=3-3]
	\arrow[from=3-3, to=3-4]
	\arrow[from=3-4, to=3-5]
\end{tikzcd}
}
\label{l_h}%
\end{equation}
This entire construction is natural in $R$ by Eq. \ref{l_hx_2}.

\begin{theorem}
[Construction]\label{thm_MAIN_Construction}Under sheafification as $\tau
$-sheaves of groups, the presheaves%
\[
R\mapsto G_{d}(R)\qquad\text{and}\qquad R\mapsto\operatorname*{SL}%
\nolimits_{d}\left(  W_{\mathcal{O}}(R)\left[  \tfrac{1}{p}\right]  \right)
\]
become isomorphic. Under this identification, the top row in Diagram \ref{l_h}
defines a central extension%
\begin{equation}
1\longrightarrow\mathbb{G}_{m}\oplus(W_{n}/\wp W_{n})\longrightarrow
\widehat{L\operatorname*{SL}\nolimits_{d}}\longrightarrow L\operatorname*{SL}%
\nolimits_{d}\longrightarrow1 \label{l_hupv1}%
\end{equation}
of $\tau$-sheaves.
\end{theorem}

\begin{proof}
By Lemma \ref{lemma_b0}, after sheafification, $\operatorname*{SL}%
\nolimits_{d}\left(  W_{\mathcal{O}}(R)\left[  \tfrac{1}{p}\right]  \right)  $
is contained in $G_{d}(R)$, so that Eq. \ref{l_hu_7} must be an equality of
groups. Use Definition \ref{def_Central_Ext_Aut0}, Eq. \ref{l_C6}, relying on
the computation $\underline{\pi}_{1}(\mathsf{P},\otimes)\cong\mathbb{G}%
_{m}\oplus(W_{n}/\wp W_{n})$ of Theorem
\ref{thm_SimplifiedModPnHilbertPicStack}. By the initial sentence of the
proof, we may from now on write $\operatorname*{SL}\nolimits_{d}$ instead of
$G_{d}$.
\end{proof}

One could also approach this differently and construct the central extension
through setting up the classifying map $\operatorname*{B}\left(
L\operatorname*{SL}\nolimits_{d}\right)  \rightarrow\operatorname*{B}%
^{2}\mathbb{G}_{m}\oplus\operatorname*{B}^{2}(W_{n}/\wp W_{n})$ first, a bit
more as in \cite{MR4294267}.

\begin{remark}
For a general perfect $\mathbb{F}_{q}$-algebra, we have no tools to check
whether Eq. \ref{l_hu_7} is an equality, but by Lemma \ref{lemma_b0}, $\tau
$-sheafification turns this inclusion into an isomorphism of sheaves, and thus
the central extension of Theorem \ref{thm_MAIN_Construction} is the $\tau
$-sheafification of the pullback $\widehat{G}_{d}(R)$ of Eq. \ref{l_C6} to
$G_{d}(R)$.
\end{remark}

\subsection{Splitting}

While for the tame metaplectic central extension it is well-known that it
splits over the standard positive loop group $L^{+}\operatorname*{SL}%
\nolimits_{d}$, this is manifestly false for the full (wild) metaplectic
central extension once $n\geq1$ and $\tau$ at most as fine as the Nisnevich
topology. This phenomenon is well-known already in the classical theory for
$p$-adic groups, and it can exist in our setting of Witt vector loop groups,
sharply depending on the topology $\tau$. One must then work with a finer
subgroup than $L^{+}\operatorname*{SL}\nolimits_{d}$, and concretely we can
take the following:

\begin{theorem}
[Splitting]\label{thm_MAIN_Central_Extension_Splits}The central extension
splits over the subgroup $L^{\left\langle s\right\rangle }\operatorname*{SL}%
\nolimits_{d}\subseteq L\operatorname*{SL}\nolimits_{d}$.
\end{theorem}

\begin{proof}
For $gL=L$ use $(g,\operatorname{id}_{1})$ under $(L\mid L)\simeq1$. Transport
on the zero quotient is trivial, so these lifts are multiplicative by
Definition~\ref{def_Central_Ext_Aut0} and natural in $R$.\footnote{This
theorem requires a number of hypotheses. We get all of them from the running
conventions of this section. But in particular, $s$ is not arbitrary here if
$n\geq1$. For too small $s$, the splitting will truly fail!}
\end{proof}

Recall that while $\mathbb{G}_{m}$ is representable and therefore unaffected
by the choice of our topology $\tau$, the quotient $W_{n}/\wp W_{n}$ must be
taken intrinsic to $\tau$-sheaves. It agrees with the sheafification of
$R\mapsto W_{n}(R)/\wp W_{n}(R)$. If $\tau$ is the \'{e}tale topology or
finer, this sheafification is zero.

Suppose $\tau\in\{\operatorname*{Zar},\operatorname*{Nis}\}$ and we pick $n$
maximal such that $\mathcal{O}$ contains a primitive $p^{n}$-th root of unity
$\zeta_{p^{n}}$. Then on $\mathbb{F}_{q}$-valued points, the central extension
of sheaves of groups in Eq. \ref{l_hupv1} specializes to a central extension
of abstract groups%
\begin{equation}
1\longrightarrow\mathbb{G}_{m}(\mathbb{F}_{q})\oplus(W_{n}/_{\tau}\wp
W_{n})(\mathbb{F}_{q})\longrightarrow\widehat{L\operatorname*{SL}%
\nolimits_{d}}(\mathbb{F}_{q})\longrightarrow L\operatorname*{SL}%
\nolimits_{d}(\mathbb{F}_{q})\longrightarrow1\text{.} \label{l_hu}%
\end{equation}
Here%
\[
L\operatorname*{SL}\nolimits_{d}(\mathbb{F}_{q})=\operatorname*{SL}%
\nolimits_{d}\left(  W_{\mathcal{O}}(\mathbb{F}_{q})\left[  \frac{1}%
{p}\right]  \right)  =\operatorname*{SL}\nolimits_{d}\left(  \mathcal{O}%
\left[  \frac{1}{p}\right]  \right)  =\operatorname*{SL}\nolimits_{d}\left(
F\right)
\]
with $F$ as in \S \ref{sect_Conventions}. Since $F/\mathbb{Q}_{p}$ is a finite
extension, $\operatorname*{SL}\nolimits_{d}\left(  F\right)  $ is a $p$-adic
group. It carries a canonical locally compact totally disconnected group
topology by the construction of Example \ref{ex_Topology_on_Groups}. We have
$\mathbb{G}_{m}(\mathbb{F}_{q})=\mathbb{F}_{q}^{\times}$ and%
\[
W_{n}(\mathbb{F}_{q})/\wp W_{n}(\mathbb{F}_{q})\cong H_{\mathrm{\acute{e}t}%
}^{1}(\operatorname*{Spec}\mathbb{F}_{q},\mathbb{Z}/p^{n}\mathbb{Z}%
)\cong\mathbb{Z}/p^{n}\mathbb{Z}\text{.}%
\]
Thus, we get an identification%
\[
\mathbb{G}_{m}(\mathbb{F}_{q})\oplus(W_{n}/_{\tau}\wp W_{n})(\mathbb{F}%
_{q})\cong\mathbb{F}_{q}^{\times}\oplus\mathbb{Z}/p^{n}\cong\mu(F)
\]
with all roots of unity of $F$ and Eq. \ref{l_hu} can be rephrased as a
central extension of abstract groups
\begin{equation}
1\longrightarrow\mu(F)\longrightarrow\widehat{L\operatorname*{SL}%
\nolimits_{d}}(\mathbb{F}_{q})\longrightarrow\operatorname*{SL}\nolimits_{d}%
\left(  F\right)  \longrightarrow1\text{.} \label{l_hu_top}%
\end{equation}

\subsection{Agreement}

We now compare the central extension of Theorem \ref{thm_MAIN_Construction}
with the conventional construction of the introduction.

\begin{theorem}
[Agreement]\label{thm_MAIN_Comparison_Two_Constructions}Suppose
$\operatorname*{Zar}\leq\tau\leq v$. Then the central extension of Theorem
\ref{thm_MAIN_Construction} is isomorphic to the restriction to
$L\operatorname*{SL}\nolimits_{d}$ of the $\tau$-sheafification of the pushout
of the Steinberg extension along $H$ in Diagram \ref{l_blubb2}: This is the
map which arises as the direct sum of the tame symbol and the inverse of
$E^{\Diamond}$ of Prop. \ref{prop_EDiamond_Map} (materializing our hope from
Eq. \ref{l_blubb1} in the Introduction).
\end{theorem}

For $R$ a perfect field, the second component of $H$ is the morphism of Eq.
\ref{l_blubb1b}, followed by the map to the sections of the $\tau$-sheafification.

\begin{proof}
(Step 1) We shall first study the effect of increasing $d$ for $G_{d}(R)$ as
in Definition \ref{def_Gd} and its central extension (before sheafification)
as in Diagram \ref{l_h}. On the level of the underlying Tate object, we have
$V_{d+1}=V_{d}\oplus V_{1}$ and $L_{d+1}=L_{d}\oplus L_{1}$. For lattices
$L\leq L^{\prime}$ of $V_{d}$, the quotient of $L\oplus L_{1}\leq L^{\prime
}\oplus L_{1}$ in $V_{d+1}$ is $L^{\prime}/L$. Hence, analogously to the
naturality of the construction in \S \ref{sect_PicardStacks}, there are
canonical isomorphisms $(L\mid L^{\prime})\overset{\sim}{\rightarrow}(L\oplus
L_{1}\mid L^{\prime}\oplus L_{1})$ for all lattices $L,L^{\prime}$ of $V_{d}$,
compatible with $\omega$ and intertwining $t_{g}$ with $t_{g\oplus1}$. Thus,
$g\mapsto g\oplus1$ lifts to a morphism $\widehat{G}_{d}(R)\rightarrow
\widehat{G}_{d+1}(R)$ which is the identity on the kernels. In the colimit
over $d$ we obtain a central extension $\widehat{G}(R)$ of
$G(R):=\mathrm{\operatorname*{colim}}_{d}\,G_{d}(R)$ by $(\mathbb{G}_{m}\oplus
W_{n}/\wp W_{n})(R)$, natural in $R$, whose pullback to $G_{d}(R)$ is
$\widehat{G}_{d}(R)$.

(Step 2) The map $g\mapsto\lbrack(L_{d}\mid gL_{d})]$ is a group homomorphism
to an abelian group, see the proof of Lemma
\ref{lemma_Aut0_is_subgroup_indep_of_L}, so it is trivial on perfect
subgroups. For $d\geq3$ the group $\operatorname*{E}\nolimits_{d}\left(
W_{\mathcal{O}}(R)\left[  \tfrac{1}{p}\right]  \right)  $ is perfect \cite[Ch.
III, Lemma 1.3.2]{MR3076731}, so it lies in $G_{d}(R)$. Hence,
$\operatorname*{E}\left(  W_{\mathcal{O}}(R)\left[  \tfrac{1}{p}\right]
\right)  \subseteq G(R)$. As the Steinberg group is the universal central
extension of $\operatorname*{E}$ with kernel $K_{2}$ \cite[Ch. III, Definition
5.2 and Theorem 5.5]{MR3076731}, there is a \textit{unique} morphism from the
Steinberg extension to the pullback of $\widehat{G}(R)$ to $\operatorname*{E}%
\left(  W_{\mathcal{O}}(R)\left[  \tfrac{1}{p}\right]  \right)  $. It
restricts to a morphism%
\[
\varphi\colon K_{2}\left(  W_{\mathcal{O}}(R)\left[  \tfrac{1}{p}\right]
\right)  \longrightarrow(\mathbb{G}_{m}\oplus W_{n}/\wp W_{n})(R)\text{,}%
\]
natural in $R$ (by uniqueness), and exhibits this pullback as the pushout of
the Steinberg extension along $\varphi$.

(Step 3) Write $\lambda\colon K_{\mathcal{M},1}(W_{\mathcal{O}}^{\left\langle
s\right\rangle }(R))\rightarrow(\mathbb{G}_{m}\oplus W_{n}/\wp W_{n})(R)$ for
the morphism which the determinant functor $\operatorname*{Det}$ induces on
$K_{1}$, i.e., for $\pi_{1}$ of the morphism of Eq. \ref{l_d_c_3}. We claim
that $\varphi$ is the composition%
\begin{equation}
K_{2}\left(  W_{\mathcal{O}}(R)\left[  \tfrac{1}{p}\right]  \right)
\overset{\partial}{\longrightarrow}K_{\mathcal{M},1}(W_{\mathcal{O}%
}^{\left\langle s\right\rangle }(R))\overset{\lambda}{\longrightarrow
}(\mathbb{G}_{m}\oplus W_{n}/\wp W_{n})(R) \label{l_h8}%
\end{equation}
with $\partial$ as in Diagram \ref{l_d_c_2}. We first compute $\varphi$ on
pure symbols $\{a,b\}$ with $a\in W_{\mathcal{O}}(R)\left[  \tfrac{1}%
{p}\right]  ^{\times}$ and $b\in W_{\mathcal{O}}(R)^{\times}$. Let%
\[
D:=\mathcal{O}\otimes_{\mathcal{O}_{0}}W_{\mathcal{O}}^{\left\langle
s\right\rangle }(R)\text{.}%
\]
A basis of the free $\mathcal{O}_{0}$-module $\mathcal{O}$ is a basis of $D$
over $W_{\mathcal{O}}^{\left\langle s\right\rangle }(R)$ and of $D\left[
\tfrac{1}{p}\right]  $ over $W_{\mathcal{O}}(R)\left[  \tfrac{1}{p}\right]  $.
This identifies $D\left[  \tfrac{1}{p}\right]  ^{\oplus3}$ with $V_{3e}$ and
$D^{\oplus3}$ with $L_{3e}$, and thus $\operatorname*{GL}\nolimits_{3}\left(
D\left[  \tfrac{1}{p}\right]  \right)  $ with a subgroup of
$\operatorname*{GL}\nolimits_{3e}\left(  W_{\mathcal{O}}(R)\left[  \tfrac
{1}{p}\right]  \right)  $, where elementary matrices become products of
elementary matrices. Stably, this homomorphism induces on $K_{2}$ the transfer
\cite[Ch. III, Cor. 5.6.3]{MR3076731}. As $F/F_{0}$ is separable, the
multiplication map $F\otimes_{F_{0}}F\rightarrow F$ is the projection to a
factor of the ring $F\otimes_{F_{0}}F$. Tensoring with $W_{\mathcal{O}%
}(R)\left[  \tfrac{1}{p}\right]  $ over $F$, we get a ring isomorphism%
\[
D\left[  \tfrac{1}{p}\right]  =F\otimes_{F_{0}}W_{\mathcal{O}}(R)\left[
\tfrac{1}{p}\right]  \cong W_{\mathcal{O}}(R)\left[  \tfrac{1}{p}\right]
\times D^{\prime}%
\]
whose first component is $f\otimes w\mapsto fw$, and the transfer is the
identity on the corresponding direct summand $K_{2}\left(  W_{\mathcal{O}%
}(R)\left[  \tfrac{1}{p}\right]  \right)  $ of $K_{2}\left(  D\left[
\tfrac{1}{p}\right]  \right)  $ \cite[Ch. III, Cor. 5.6.2]{MR3076731}. Let
$x:=(a,1)\in D\left[  \tfrac{1}{p}\right]  ^{\times}$, and let $y\in
D^{\times}$ be the image of $b$ under the morphism $W_{\mathcal{O}%
}(R)\rightarrow D$ which the inclusion $W(R)\subseteq W_{\mathcal{O}%
}^{\left\langle s\right\rangle }(R)$ induces by Eq. \ref{lf1}. The first
component of $y$ is $b$, and the second component of $x$ is $1$. Hence, the
transfer sends $\{x,y\}$ to $\{a,b\}$. By \cite[Ch. III, Definition
5.10]{MR3076731} or \cite{MR506170}, $\{x,y\}$ is the commutator $\tilde
{g}\tilde{h}\tilde{g}^{-1}\tilde{h}^{-1}$ of any lifts to the Steinberg group
of%
\[
g:=\operatorname*{diag}(x,x^{-1},1)\qquad\text{and}\qquad
h:=\operatorname*{diag}(y,1,y^{-1})\text{.}%
\]
As the transfer is induced by the above homomorphism, $\{a,b\}$ is the same
commutator for $g$ and $h$ as elements of $\operatorname*{E}\nolimits_{3e}%
\left(  W_{\mathcal{O}}(R)\left[  \tfrac{1}{p}\right]  \right)  $. So, by Step
2, $\varphi\{a,b\}$ is the commutator of any lifts of $g$ and $h$ to
$\widehat{G}_{3e}(R)$. As $hL_{3e}=L_{3e}$ and $gh=hg$, Definition
\ref{def_Central_Ext_Aut0}, $(\operatorname*{T4})$ and Lemma
\ref{lemma_Transport} give%
\[
(g,\alpha)(h,\operatorname*{id})=(gh,\alpha)\qquad\text{and}\qquad
(h,\operatorname*{id})(g,\alpha)=(gh,t_{h}\circ\alpha)
\]

with $t_{h}\colon(L_{3e}\mid gL_{3e})\overset{\sim}{\rightarrow}(L_{3e}\mid
gL_{3e})$, so this commutator is the inverse of the class of $t_{h}$ in
$\pi_{1}$. Let $r\geq0$ be large enough to ensure that $p^{r}D\subseteq xD\cap
x^{-1}D$, and $B:=p^{r}L_{3e}$, so that $B\leq L_{3e},gL_{3e}$ and $hB=B$.
Computing $t_{h}$ with $B$ as in Diagram \ref{l_Diag_Transport}, this inverse
is $\lambda$ applied to $[L_{3e}/B,h]-[gL_{3e}/B,h]$. The second and third
diagonal entries of $g$ and $h$ do not contribute to this difference, so%
\begin{equation}
\varphi\{a,b\}=\lambda\left(  \left[  D/p^{r}D,y\right]  -\left[
xD/p^{r}D,y\right]  \right)  \text{,} \label{l_h9}%
\end{equation}
where $D/p^{r}D$ and $xD/p^{r}D$ are regarded as $W_{\mathcal{O}%
}^{\left\langle s\right\rangle }(R)$-modules.

(Step 4) We recall our convention from Remark \ref{rmk_K_boundary_signs}. We
claim that the right side of Eq. \ref{l_h9} is $\lambda\partial\{a,b\}$. As in
Eq. \ref{l_hp1}, the ring $D$ has a localization sequence with boundary maps
$\partial_{D}\colon K_{m}\left(  D\left[  \tfrac{1}{p}\right]  \right)
\rightarrow K_{(p),m-1}(D)$ to the $K$-theory with support in the vanishing
locus of $p$. Forgetting the $D$-module structure maps it to the localization
sequence of Eq. \ref{l_hp1}, and induces the transfer on $K_{2}\left(
D\left[  \tfrac{1}{p}\right]  \right)  $. Hence, by Step 3, $\partial\{a,b\}$
is the image of $\partial_{D}\{x,y\}$. The perfect complexes of $D$-modules
act by the tensor product on all terms of the localization sequence of $D$, so
it is a sequence of $K_{\ast}(D)$-modules, exactly as in \cite[Ch. V,
Application 6.1]{MR3076731}. Let $t\in D$ be a nonzerodivisor which becomes a
unit of $D\left[  \tfrac{1}{p}\right]  $. Then $\{t,y\}$ is the product of the
classes of $t$ and $y$ in $K_{1}$ \cite[Ch. IV, Example 1.10.1]{MR3076731},
and $\partial_{D}[t]=\pm\lbrack D/tD]$ \cite[Ch. III, Cor. 3.1.1]{MR3076731}.
So, as in the proof of \cite[Ch. V, Cor. 6.3.1]{MR3076731},%
\[
\partial_{D}\{t,y\}=\pm\partial_{D}[t]\cdot\lbrack y]=\pm\left[
D/tD,y\right]  \text{,}%
\]
where $\left[  D/tD,y\right]  $ is the class of the automorphism $y$ of
$D/tD$, i.e., the product of $[D/tD]$ with $[y]$. The sign only depends on the
sign conventions for products and boundary maps in $K$-theory. As
$x=p^{r}\cdot(p^{r}x^{-1})^{-1}$, and as multiplication by $x$ is an
isomorphism $D/p^{r}x^{-1}D\overset{\sim}{\rightarrow}xD/p^{r}D$ which
commutes with $y$, we get%
\[
\partial_{D}\{x,y\}=\pm\left(  \left[  D/p^{r}D,y\right]  -\left[
D/p^{r}x^{-1}D,y\right]  \right)  =\pm\left(  \left[  D/p^{r}D,y\right]
-\left[  xD/p^{r}D,y\right]  \right)  \text{.}%
\]
So, the right side of Eq. \ref{l_h9} is $\pm\lambda\partial\{a,b\}$. The
formula for $\partial_{D}\{t,y\}$ holds, with the same sign, for the
localization sequence of $W_{\mathcal{O}}(R)$ in the top row of Diagram
\ref{l_d_c_2}: for $v\in R^{\times}$ it gives $\partial^{\prime}%
\{\pi,[v]\}=\pm\lbrack v]$ in $K_{1}(R)$, as $\Xi$ sends the class of the
automorphism $[v]$ of $W_{\mathcal{O}}(R)/\pi W_{\mathcal{O}}(R)$ to $[v]$.
Evaluating on a generator $v$ of $\mathbb{F}_{q}^{\times}\subseteq R^{\times}%
$, for which $v\neq v^{-1}$ as $q\geq6$, we see that the sign is $+1$. So,
$\varphi\{a,b\}=\lambda\partial\{a,b\}$ for all $a$, $b$ as in Step 3.

(Step 5) Both $\varphi$ and $\lambda\circ\partial$ are natural in $R$, and
their target is a sheaf. So, to prove Eq. \ref{l_h8}, it suffices to show that
they agree on generators of the Zariski stalks of $R\mapsto K_{2}\left(
W_{\mathcal{O}}(R)\left[  \tfrac{1}{p}\right]  \right)  $. By the exact top
row of Diagram \ref{l_d_c_2} and the splitting of Diagram \ref{l_b_1_3}, such
a stalk is generated by the symbols $\{\pi,[u]\}$ for units $u$ and by the
image of the stalk of $R\mapsto K_{2}(W_{\mathcal{O}}(R))$. As in Step 5 of
the proof of Prop. \ref{prop_EDiamond_Map}, the latter stalk is the $K_{2}%
$-group of a local ring (Lemma \ref{lemma_WOZariskiStalks}), so it is
generated by symbols $\{a,b\}$ of units \cite[Ch. III, Theorem 5.10.5]%
{MR3076731}. All these are symbols as in Step 3, so Step 4 proves Eq.
\ref{l_h8}.

(Step 6) We claim that $\lambda\circ\partial=H$. As the target is a sheaf,
this can be checked Zariski-locally. For the $\mathbb{G}_{m}$-components, it
holds by Diagram \ref{l_d_c_2}. By the proof of Theorem
\ref{thm_SimplifiedModPnHilbertPicStack}, the other component of $\lambda$ is
the projection of $\underline{\pi}_{1}\mathcal{H}ilb$ onto $\underline{\pi
}_{1}\mathcal{E}$ along the image of the splitting $x\mapsto\partial
\{\pi,[x]\}$, followed by the reduction to $\underline{\pi}_{1}\left[
\mathcal{E}\right]  _{/p^{n}}$ and its identification with $W_{n}/\wp W_{n}$
through $\partial$, Eq. \ref{l_b1}, Eq. \ref{l_b2} and $E^{\Diamond}$. So,
Zariski-locally, where $\partial^{\prime}z=[x]$ for a unit $x$, it sends
$\partial z$ to the class of $z-\{\pi,[x]\}$ (we correct it by the term caught
by the plain graded line) in $K_{2}\left(  W_{\mathcal{O}}(R)\left[  \tfrac
{1}{p}\right]  \right)  /p^{n}$, read in $W_{n}/\wp W_{n}$ as in the
definition of $H$. As $R$ is perfect, $\{\pi,[x]\}=p^{n}\{\pi,[x^{1/p^{n}}%
]\}$, so this is the class of $z$.

(Step 7) By Proposition \ref{prop_LE_and_LSL_sheafify_to_the_same}, the
inclusions $\operatorname*{E}\left(  W_{\mathcal{O}}(R)\left[  \tfrac{1}%
{p}\right]  \right)  \subseteq G(R)\subseteq\operatorname*{SL}\left(
W_{\mathcal{O}}(R)\left[  \tfrac{1}{p}\right]  \right)  $ induce isomorphisms
of $\tau$-sheafifications. As sheafification is exact, the Steps 2 to 6 show
that the $\tau$-sheafification of $\widehat{G}$ is the $\tau$-sheafification
of the pushout of the Steinberg extension along $H$. By Step 1, its
restriction to $L\operatorname*{SL}\nolimits_{d}$ is the $\tau$-sheafification
of $\widehat{G_{d}}$, i.e., the central extension of Theorem
\ref{thm_MAIN_Construction}.
\end{proof}

\begin{theorem}
[Classicality]\label{thm_MAIN_Classicality}For $n$ chosen maximally such that
$\mathcal{O}$ contains a primitive $p^{n}$-th root of unity, Eq. \ref{l_hu}
evaluates on $\mathbb{F}_{q}$-points to the universal topological central
extension
\[
1\rightarrow\mu(F)\rightarrow\widehat{L\operatorname{SL}_{d}}(\mathbb{F}%
_{q})\rightarrow\operatorname{SL}_{d}(F)\rightarrow1
\]
in the category of locally compact topological groups. It splits continuously
over the compact open subgroup $\operatorname{SL}_{d}(\mathcal{O}_{0}+\pi
^{s}\mathcal{O})$ inside $\operatorname{SL}_{d}(F)$.
\end{theorem}

For earlier splitting results of this shape, see \cite[\S ~7]{MR4575940} and
\cite[Prop.~7]{MR1958068}.

\begin{proof}
By Lemma~\ref{lemma_units_WOs} applied to $R=\mathbb{F}_{q}$ (or \cite[Lemma
4.1]{MR4575940}), the ring $A:=\mathcal{O}_{0}+\pi^{s}\mathcal{O}$ is local,
so $K_{1}(A)=A^{\times}\hookrightarrow F^{\times}$. Thus $\partial_{A}$ in Eq.
\ref{l_h8} is onto, as is $\lambda_{A}$ since covers split. Put $m=(q-1)p^{n}%
$. By Moore's theorem \cite[III, 6.2.4]{MR3076731}, $K_{2}(F)/m$ has order $m$
and the Hilbert symbol identifies it with $\mu(F)$. Hence the surjection
$K_{2}(F)/m\rightarrow\mu(F)$ is an isomorphism. Thus, the Steinberg cocycle
is the Hilbert symbol by \cite[Lemma~5.4(c)]{MR240214} for the roots $12,13$.
This remains true in size two by restriction from size three, since the
defining word uses only the two opposite root groups and their additive lifts
are unique by divisibility of $(F,+)$. Transport the topology of the universal
extension by \cite[Theorems~5.10, 8.2 and 12.1]{MR240214}, with the usual
$p$-adic topology on the base. See also \cite[\S ~8.3, Theorem~8.4]{MR1441007}
and \cite{MR2020658}.
\end{proof}

\begin{remark}
For the proof of Theorem \ref{thm_MAIN_Classicality} we rely on the
characterization of Eq. \ref{l_hu_top} as the universal central extension in
the category of topological groups. However, the same question can be asked in
different settings:

\begin{enumerate}
\item The universal central extension of $\operatorname*{SL}\nolimits_{d}%
\left(  F\right)  $ for $d\geq3$ in the category of all groups is genuinely
larger and has kernel $K_{2}(F)$. By work of Carroll, Moore and Merkurjev,
culminating in \cite{MR717828}, there is an isomorphism $K_{2}(F)\cong%
\mu(F)\oplus\mathbb{Q}^{\oplus I}$ for an uncountable set $I$. The summand
$\mu(F)$ corresponds to the continuous central extensions, and we would
advocate regarding $\mathbb{Q}^{\oplus I}$ as \textquotedblleft
noise\textquotedblright, using discontinuous cocycles constructed from
un-topological transcendence bases of $F$.

\item The universal central extension of $\operatorname*{SL}\nolimits_{d}%
\left(  F\right)  $ for $d=2$ belongs to the root system $(\operatorname*{A}%
_{1})$ of symplectic type, where the universal central extension should have
kernel $K_{2}^{\operatorname*{MW}}(F)$, but for a $p$-adic field,
$K_{2}^{\operatorname*{MW}}(F)=K_{2}(F)$ \cite{MR506170}.

\item The universal central extension of $\operatorname*{SL}\nolimits_{d}$ for
$d\geq3$ as a Zariski sheaf is by the Zariski-sheafified $\mathcal{K}_{2}$ by
Brylinski--Deligne \cite{MR1896177}, and analogously in $\mathbb{A}^{1}%
$-homotopy theory by Morel--Sawant \cite{MR4656524}. Only after a pushout to
$\mathbb{G}_{m}$ by the tame symbol, one obtains representable group functors
(nothing with a center $\mathcal{K}_{2}$ can be representable by a scheme as
Zariski-sheafified $\mathcal{K}_{2}$ still does not satisfy fpqc
descent\footnote{already \'{e}tale descent fails}).
\end{enumerate}

For the present text, we omit a discussion of root systems other than
$(\operatorname*{A}_{d-1})$ or non-split maximal tori. See \cite{MR1896177},
\cite{MR4656524}, or more recently \cite{MR3769731,MR4322626} for the general setting.
\end{remark}

\subsection{The pinched affine Grassmannian}

We return to functors on perfect $\mathbb{F}_{q}$-algebras with an arbitrary
topology $\operatorname*{Zar}\leq\tau\leq v$. The central extension in Eq.
\ref{l_hupv1} trivializes (= splits) over $L^{\left\langle s\right\rangle
}\operatorname*{SL}\nolimits_{d}$ by Theorem
\ref{thm_MAIN_Central_Extension_Splits}. Thus, Eq. \ref{l_hupv1} also defines
a $\mathbb{G}_{m}\oplus(W_{n}/\wp W_{n})$-torsor on the affine Grassmannian%
\[
\mathbb{G}_{m}\oplus(W_{n}/\wp W_{n})\longrightarrow\left.
\widehat{L\operatorname*{SL}\nolimits_{d}}\right/  _{\tau}L^{\left\langle
s\right\rangle }\operatorname*{SL}\nolimits_{d}\longrightarrow\left.
L\operatorname*{SL}\nolimits_{d}\right/  _{\tau}L^{\left\langle s\right\rangle
}\operatorname*{SL}\nolimits_{d}\text{.}%
\]
Suppose $\tau^{\prime}$ is a topology that is at least as fine as $\tau$ and
$\tau^{\prime}$ is at most as fine as the $v$-topology. Then there is a
natural change-of-topology morphism%
\begin{equation}
\left.  \widehat{L\operatorname*{SL}\nolimits_{d}}\right/  _{\tau
}L^{\left\langle s\right\rangle }\operatorname*{SL}\nolimits_{d}%
\longrightarrow a_{\tau}^{\ast}\left.  \widehat{L\operatorname*{SL}%
\nolimits_{d}}\right/  _{\tau^{\prime}}L^{\left\langle s\right\rangle
}\operatorname*{SL}\nolimits_{d} \label{l_hupv5}%
\end{equation}
from the quotient as $\tau$-sheaves to the quotient as $\tau^{\prime}$-sheaves
(and regarding the latter as a $\tau$-sheaf).

The following result generalizes \cite[\S 1.2.1]{MR3612002}, \cite[Prop.
9.5]{MR3674218} in the Witt vector loop group setting, but specifically for
$\operatorname*{SL}\nolimits_{d}$ really goes back to Beauville--Laszlo
\cite[Prop. 2.3]{MR1289330} and Kreidl \cite[Def. 4]{MR3175163}, especially
the determinant condition is taken literally from their formulation.

Recall that we write $(-)^{1/p^{\infty}}$ for perfection as in Eq.
\ref{l_hx_0}. This is a functor on algebras, but also compatible under Zariski
descent, so it extends uniquely to a functor from $\mathbb{F}_{q}$-schemes to
perfect $\mathbb{F}_{q}$-schemes.

\begin{theorem}
\label{thm_Lattice_Interpretation_Squilt_Groups}Suppose $d\geq1$.

\begin{enumerate}
\item The quotient $L\operatorname*{SL}\nolimits_{d}/L^{\left\langle
s\right\rangle }\operatorname*{SL}\nolimits_{d}$, taken as sheaves of sets for
the topology $\tau$, agrees with the $\tau$-sheafification of the functor
$\mathcal{F}$ sending a perfect $\mathbb{F}_{q}$-algebra $R$ to the set of
free $W_{\mathcal{O}}^{\left\langle s\right\rangle }(R)$-submodules $L\subset
W_{\mathcal{O}}(R)\left[  \frac{1}{p}\right]  ^{\oplus d}$ of rank $d$ such
that the $d$-th exterior power of the inclusion,
\begin{align*}
\det\nolimits_{L}\colon\bigwedge\nolimits_{W_{\mathcal{O}}^{\left\langle
s\right\rangle }(R)}^{d}L  &  \longrightarrow\bigwedge
\nolimits_{W_{\mathcal{O}}(R)\left[  \frac{1}{p}\right]  }^{d}W_{\mathcal{O}%
}(R)\left[  \frac{1}{p}\right]  ^{\oplus d}=W_{\mathcal{O}}(R)\left[  \frac
{1}{p}\right]  \text{,}\\
l_{1}\wedge\cdots\wedge l_{d}  &  \longmapsto\det(l_{1},\ldots,l_{d}),
\end{align*}
is an isomorphism onto the submodule $W_{\mathcal{O}}^{\left\langle
s\right\rangle }(R)$, under its standard inclusion into $W_{\mathcal{O}%
}(R)\left[  \frac{1}{p}\right]  $. Here $\varphi\colon R\rightarrow R^{\prime
}$ sends $L$ to the $W_{\mathcal{O}}^{\left\langle s\right\rangle }(R^{\prime
})$-submodule $\varphi_{\ast}L\subset W_{\mathcal{O}}(R^{\prime})\left[
\frac{1}{p}\right]  ^{\oplus d}$ generated by $\varphi(L)$.

\item The functor $L^{\left\langle s\right\rangle }\operatorname*{SL}%
\nolimits_{d}$ is perfectly representable by a perfect affine scheme.

\item The $\tau$-sheaf quotient $\left.  L\operatorname*{SL}\nolimits_{d}%
\right/  _{\tau}L^{\left\langle s\right\rangle }\operatorname*{SL}%
\nolimits_{d}$ is perfectly ind-representable: there are quasi-projective
(finite type) $\mathbb{F}_{q}$-schemes $(Y_{\beta})_{\beta\in\mathbb{Z}%
_{\geq0}}$ along closed immersions, such that%
\[
\left.  L\operatorname*{SL}\nolimits_{d}\right/  _{\tau}L^{\left\langle
s\right\rangle }\operatorname*{SL}\nolimits_{d}\cong\operatorname*{colim}%
_{\beta\in\mathbb{Z}_{\geq0}}Y_{\beta}^{1/p^{\infty}}%
\]
as $v$-sheaves (or in the ind-category of perfect $\mathbb{F}_{q}$-schemes).

\item If $s$ is big enough such that the central extension of Eq.
\ref{l_hupv1} splits over $L^{\left\langle s\right\rangle }\operatorname*{SL}%
\nolimits_{d}$, it defines a torsor on $L\operatorname*{SL}\nolimits_{d}%
/L^{\left\langle s\right\rangle }\operatorname*{SL}\nolimits_{d}$.
\end{enumerate}
\end{theorem}

\begin{proof}
(1) We leave this to the reader. The basic identification is true already
without a sheafification, so the result is harmless. Imposing further descent
along $\tau$ can refine both sides of the equivalence, but since we have
agreement before sheafification, it will remain isomorphic after
sheafification as well.\newline(2, 3) Temporarily pick the $v$-topology
$\tau=v$. Then these statements are already in Bhatt--Scholze \cite[\S 9]%
{MR3674218}: The ring extension%
\[
\operatorname*{Spec}W_{\mathcal{O}}^{\left\langle s\right\rangle }%
(\mathbb{F}_{q})\longrightarrow\operatorname*{Spec}W(\mathbb{F}_{q})
\]
is finite, since $\mathcal{O}/\mathcal{O}_{0}$ is finite free and
$W_{\mathcal{O}}(R)\cong W(R)\otimes_{\mathcal{O}_{0}}\mathcal{O}$, Eq.
\ref{lf1}, so both $W(R)$ and $\pi^{s}W_{\mathcal{O}}(R)$ are finite free over
$W(R)$ and thus, so is $W_{\mathcal{O}}^{\left\langle s\right\rangle }(R)$.
Define%
\[
\mathcal{G}:=\operatorname*{Res}_{\left.  W_{\mathcal{O}}^{\left\langle
s\right\rangle }(\mathbb{F}_{q})\right/  W(\mathbb{F}_{q})}\operatorname*{SL}%
\nolimits_{d,W_{\mathcal{O}}^{\left\langle s\right\rangle }(\mathbb{F}_{q}%
)}\text{,}%
\]
the Weil restriction of $\operatorname*{SL}\nolimits_{d}$ over $W_{\mathcal{O}%
}^{\left\langle s\right\rangle }(\mathbb{F}_{q})$ to $W(\mathbb{F}_{q})$. Then
$\mathcal{G}/W(\mathbb{F}_{q})$ is a smooth affine group scheme with reductive
generic fiber.\footnote{As Weil restriction preserves open immersions, the
generic fiber is itself a Weil restriction, namely $\operatorname*{Res}%
_{\left.  W_{\mathcal{O}}(\mathbb{F}_{q})[\frac{1}{p}]\right/  W(\mathbb{F}%
_{q})[\frac{1}{p}]}\operatorname*{SL}\nolimits_{d}$. The latter will usually
\textit{not} be some $\operatorname*{SL}\nolimits_{m}$ anymore, but will still
be reductive \cite[\S 25.39, use separability]{MR3729270}.} Then $\mathcal{G}$
meets the condition for an integral model of \cite[\S 9]{MR3674218}.\ For this
choice, we get (2)\ from \cite[Prop. 9.2]{MR3674218} and (3)\ from \cite[Cor.
9.6]{MR3674218}. If we now switch back to allowing for $\tau$ any topology
$\operatorname*{Zar}\leq\tau\leq v$, we can use the same right side (the
colimits of perfect schemes)\ and need to show that they still model the
left-hand side quotient. It remains to show that%
\[
\left.  L\operatorname*{SL}\nolimits_{d}\right/  _{\tau}L^{\left\langle
s\right\rangle }\operatorname*{SL}\nolimits_{d}\longrightarrow a^{\ast}\left.
L\operatorname*{SL}\nolimits_{d}\right/  _{v}L^{\left\langle s\right\rangle
}\operatorname*{SL}\nolimits_{d}%
\]
is an isomorphism of $\tau$-sheaves, where $a^{\ast}$ is the forgetful functor
from the $v$- to the $\tau$-topology. It suffices to prove this for
$\tau=\operatorname*{Zar}$, since then by sandwiching, it shows it for any
intermediate topology. We leave the details to the reader.

(4) is by construction.\ The connecting homomorphism of the central extension
pins down a morphism to the classifying space of the central term, defining a torsor.
\end{proof}

\subsection{Other groups $G$}

If $G$ is a linear algebraic group, one can choose some faithful
representation $G\longrightarrow\operatorname*{GL}\nolimits_{d-1}$ and by
post-composing with%
\[
X\mapsto%
\begin{pmatrix}
X & \\
& (\det X)^{-1}%
\end{pmatrix}
\]
obtain a representation $G\longrightarrow\operatorname*{SL}\nolimits_{d}$.
This induces a morphism of group functors%
\[
LG\longrightarrow L\operatorname*{SL}\nolimits_{d}%
\]
and one may pull back the central extension along this arrow. This is a quick
construction of (a version) of the central extension for the Witt vector loop
group $LG$. However, it is usually a multiple of the basic central extension
and the pullback of the line bundle is, even for simple groups $G$, usually
not a $\mathbb{Z}[\frac{1}{p}]$-module generator in the Picard group of the
affine Grassmannian $LG/L^{+}G$.

\begin{example}
The analogous construction also works for Laurent loop groups. We may replace
Eq. \ref{l_hupp_1} by%
\[
R[[t]]\left[  t^{-1}\right]
=\underset{i}{\underrightarrow{\operatorname*{colim}}}%
\underset{m}{\underleftarrow{\lim}}\left.  \frac{1}{t^{i}}R[[t]]\right/
t^{m}R[[t]]\in\mathsf{Tate}^{el}(\operatorname*{Perf}\nolimits_{(t)R[[t]]}%
R[[t]])\text{.}%
\]
However, in the equicharacteristic case, each $R[[t]]$-module is canonically
also an $R$-module. This special situation has no counterpart for Witt vector
loop groups. The approach in Beauville--Laszlo \cite[\S 4.1]{MR1289330} is
closer to regarding $R[[t]]\left[  t^{-1}\right]  $ as an ind-pro limit inside
$\mathsf{Tate}^{el}(\operatorname*{Perf}R)$. As the machinery in
\S \ref{sect_General_Construction_Central_Extension} is entirely general, one
can also construct%
\[
1\longrightarrow\mathbb{G}_{m}\longrightarrow\widehat{L\operatorname*{SL}%
\nolimits_{d}}\longrightarrow L\operatorname*{SL}\nolimits_{d}\longrightarrow
1
\]
where exceptionally, and contradicting our general convention, we wrote $L$
for Laurent loop groups $LG(R):=G\left(  R[[t]][t^{-1}]\right)  $. Work on the
site of all rings (or all $k$-algebras for any field $k$), equipped with the
fpqc topology. As the determinant functor on $\operatorname*{Perf}R$ one can
take the universal determinant functor of Deligne, or $\mathbb{Z}$-graded
Picard lines.
\end{example}

\begin{example}
Bouthier and \v{C}esnavi\v{c}ius \cite{MR4911610,MR4553656} make the inspiring
point that there are many variations of loop groups, which often exhibit the
same affine Grassmannian. For their Henselian loop group $LG(R):=G(R\left\{
t\right\}  \left[  \frac{1}{t}\right]  )$ \cite[\S 2.1.2]{MR4553656} there is
a ring morphism $R\left\{  t\right\}  \left[  \frac{1}{t}\right]  \rightarrow
R[[t]][t^{-1}]$, natural in $R$, so that $\operatorname*{SL}\nolimits_{d}%
(R\left\{  t\right\}  \left[  \frac{1}{t}\right]  )\hookrightarrow
\operatorname*{SL}\nolimits_{d}(R((t)))$, and we can pull back the central extension.
\end{example}

\begin{acknowledgement}
We thank Michael Groechenig and Jesse Wolfson. Joint projects in
\cite{MR3782417,MR4294267} have considerably influenced this text. We thank
Mikhail Kapranov for sharing unpublished ideas/manuscripts. The key
philosophy, to force the Hilbert symbol to be a boundary map and to think in
terms of Contou-Carr\`{e}re symbols comes from Kapranov--Vasserot
\cite{MR2332353}. We thank Matthias Wendt for numerous conversations and
e-mails, mostly touching on the metaplectic coverings for other root systems
(a subject eventually omitted in this text). This text originated from a pair
of successive reading seminars at Uni Wuppertal, in summer 2022 on
\cite{MR3674218} and thereafter on automorphic forms, O.B. had just joined Uni
Wuppertal at the time.
\end{acknowledgement}

\appendix

\section{$p$-adic convergence}

Throughout this appendix, $A$ denotes a $p$-torsion-free ring which is
$p$-adically separated and complete, and $v_{p}\colon A[\frac{1}%
{p}]\rightarrow\mathbb{R}\cup\{+\infty\}$ denotes a function such that%
\begin{align*}
v_{p}(x+y)  &  \ge\min\{v_{p}(x),v_{p}(y)\}\text{,}\qquad v_{p}(xy)\ge
v_{p}(x)+v_{p}(y)\text{,}\\
v_{p}(x^{k})  &  =k\,v_{p}(x)\text{,}\qquad v_{p}(cx)=v_{p}(c)+v_{p}(x)
\end{align*}
for all $x,y\in A[\frac{1}{p}]$, $k\ge1$ and $c\in\mathbb{Q}_{p}^{\times}$
(with the usual $p$-adic valuation of $c$), and such that, for every
$m\in\mathbb{Z}$, $v_{p}(x)\ge m$ holds if and only if $x\in p^{m}A$. We do
not require $v_{p}(xy)=v_{p}(x)+v_{p}(y)$. In the main text, $A$ is a ring of
ramified Witt vectors of a perfect ring, such as $W_{\mathcal{O}}(R)$ or
$W_{\mathbb{Z}_{p}[\zeta_{p^{n}}]}(R^{\prime})$, and $v_{p}$ is the function
$v$ of Eq. \ref{l_valuation}, divided by the absolute ramification index and
extended to $A[\frac{1}{p}]$ by $v_{p}(p^{-k}x):=v_{p}(x)-k$. The above
properties then follow as in the proof of Lemma \ref{val}, using Lemma
\ref{lemma_R_is_reduced} for $v_{p}(x^{k})=k\,v_{p}(x)$.

\begin{lemma}
[$p$-adic convergence]\label{padicconv} \label{convvsdenomcancel} Let $A$ and
$v_{p}$ be as at the beginning of this appendix. Let $f(T) = \sum
_{i=0}^{\infty}c_{i} T^{i} \in A[\frac{1}{p}][[T]]$ be a formal power series
and $x \in A$. Then the following are equivalent:

\begin{enumerate}
\item $\lim_{i \to\infty} v_{p}(c_{i} x^{i}) = \infty$.

\item (Analytic Convergence): The series $f(x) = \sum_{i=0}^{\infty}c_{i}
x^{i}$ converges to a well-defined element in $A[\frac{1}{p}]$.

\item (Asymptotic Denominator Cancellation): For every integer $m \ge1$, there
exists an integer $N \ge0$ such that for all $i \ge N$, $c_{i} x^{i} \in p^{m}
A$.
\end{enumerate}

Furthermore, if $v_{p}(c_{i} x^{i}) \ge0$ for all $i \ge0$, then the absolute
cancellation of denominators is achieved globally, and the convergent limit
$f(x)$ lies strictly in the integral ring $A$.
\end{lemma}

\begin{proof}
This is a fundamental property of complete non-Archimedean spaces. In such a
space, a sequence of partial sums converges if and only if its general term
tends to zero. Condition (3) is precisely the definition of $c_{i} x^{i} \to0$
in the $p$-adic topology of $A[\frac{1}{p}]$, which is equivalent to Condition
(1) in terms of the valuation.

If $v_{p}(c_{i} x^{i}) \ge0$ for all $i \ge0$, every partial sum $S_{n} =
\sum_{i=0}^{n} c_{i} x^{i}$ is a finite sum of elements in $A$. Because $A$ is
$p$-adically complete and separated, it is a closed subspace of $A[\frac{1}%
{p}]$, hence the limit $f(x)$ must also lie strictly in $A$.
\end{proof}

\begin{lemma}
\label{expconvpadic} For $X\in A[\frac{1}{p}]$, the series $\exp(X) =
\sum_{k=0}^{\infty}\frac{X^{k}}{k!}$ converges $p$-adically if and only if
$v_{p}(X) > \frac{1}{p-1}$.
\end{lemma}

\begin{proof}
By Lemma~\ref{padicconv}, the series converges if and only if $\lim_{k
\to\infty} v_{p}\left(  \frac{X^{k}}{k!}\right)  = \infty$. By Legendre's
Formula, the $p$-adic valuation of $k!$ is $v_{p}(k!) = \frac{k - S_{p}%
(k)}{p-1}$, where $S_{p}(k)$ is the sum of the base-$p$ digits of $k$. Thus,
the valuation of the general term is:
\[
v_{p}\left(  \frac{X^{k}}{k!}\right)  = k \cdot v_{p}(X) - \frac{k - S_{p}%
(k)}{p-1} = k \left(  v_{p}(X) - \frac{1}{p-1} \right)  + \frac{S_{p}%
(k)}{p-1}
\]
Because $S_{p}(k) \ge1$ for all $k \ge1$, and $S_{p}(p^{j})=1$ for any $j
\ge0$, the term $\frac{S_{p}(k)}{p-1}$ is bounded below by $\frac{1}{p-1}$ and
contains a bounded subsequence. Thus, as $k \to\infty$, the valuation
$v_{p}(X^{k}/k!)$ goes to $+\infty$ if $v_{p}(X) > \frac{1}{p-1}$, goes to
$-\infty$ if $v_{p}(X) < \frac{1}{p-1}$, and contains a bounded subsequence if
$v_{p}(X) = \frac{1}{p-1}$. Therefore, the general term goes to zero if and
only if $v_{p}(X) > \frac{1}{p-1}$.
\end{proof}

\begin{lemma}
\label{Lconvpadic} Fix an $\alpha\in W(R)$. The series
\[
L(\alpha, X) = -\sum_{r=0}^{\infty}\frac{F^{r}(\alpha)}{p^{r}} X^{p^{r}}
\]
converges for every $X\in W_{\mathcal{O}}(R)$ with $v_{p}(X)>0$.
\end{lemma}

\begin{proof}
Let $c_{p^{r}} = -\frac{F^{r}(\alpha)}{p^{r}}$ be the coefficient of
$X^{p^{r}}$. As $\alpha\in W(R)$, its Frobenius twists satisfy $v_{p}%
(F^{r}(\alpha)) \ge0$. The valuation of the $r$-th term is:
\[
v_{p}(c_{p^{r}} X^{p^{r}}) \ge v_{p}(F^{r}(\alpha)) - r + p^{r} v_{p}(X) \ge
p^{r} v_{p}(X) - r
\]
Because $p^{r}$ grows exponentially while $r$ grows linearly, this lower bound
tends to $+\infty$ as $r \to\infty$ whenever $v_{p}(X) > 0$. By
Lemma~\ref{padicconv}, the series converges in this case.
\end{proof}

\begin{proposition}
[Substitution Theorem for $p$-adic Power Series]\label{SubstThm} Let $A$ and
$v_{p}$ be as at the beginning of this appendix. Let
\[
B(X) = \sum_{n=0}^{\infty}b_{n} X^{n} \in A[\frac{1}{p}][[X]] \quad\text{and}
\quad C(T) = \sum_{m=1}^{\infty}c_{m} T^{m} \in A[\frac{1}{p}][[T]]
\]
Let $F(T) = B(C(T)) = \sum_{k=0}^{\infty}f_{k} T^{k}$ be their formal
composition in $A[\frac{1}{p}][[T]]$. Let $t \in A$ be an evaluation point.

Suppose there exists a real number $\rho$ such that:

\begin{enumerate}
\item $v_{p}(c_{m} t^{m}) \ge\rho$ for all $m \ge1$, and $\lim_{m\to\infty}
v_{p}(c_{m} t^{m}) = \infty$.

\item $\lim_{n\to\infty} (v_{p}(b_{n}) + n\rho) = \infty$.
\end{enumerate}

Then the element $x = C(t)$ converges $p$-adically with $v_{p}(x) \ge\rho$.
Furthermore, both $B(x)$ and $F(t)$ converge, and we have the equality:
\[
F(t) = B(C(t)).
\]

\end{proposition}

\begin{proof}
By expanding $B(C(t))$, we obtain a double sum where the general term is
\[
\Delta= b_{n} \cdot(c_{m_{1}} t^{m_{1}}) \dots(c_{m_{n}} t^{m_{n}}).
\]
By the properties of $v_{p}$, the valuation of this term satisfies
\[
v_{p}(\Delta) \ge v_{p}(b_{n}) + v_{p}(c_{m_{1}} t^{m_{1}}) + \dots+
v_{p}(c_{m_{n}} t^{m_{n}}).
\]
By condition (1), each inner term has valuation at least $\rho$, so
$v_{p}(\Delta) \ge v_{p}(b_{n}) + n\rho$. By condition (2), as $n \to\infty$,
$v_{p}(\Delta) \to\infty$. Furthermore, because $v_{p}(c_{m} t^{m}) \to\infty$
as $m \to\infty$, there are only finitely many combinations of indices $(n,
m_{1}, \dots, m_{n})$ where $v_{p}(\Delta)$ is below any given bound. Hence,
$\Delta\to0$ in the $p$-adic topology.

In a complete non-Archimedean ring, if the terms of a multiple sum tend to
zero, the sum converges absolutely and any rearrangement of the sum converges
to the same limit.

\begin{itemize}
\item Grouping the terms by fixing $n$ and summing over all $m_{i}$ yields
$B(C(t))$.

\item Grouping the terms by the total degree $k = m_{1} + \dots+ m_{n}$
matches the formal expansion of $F(T)$, yielding $F(t)$.
\end{itemize}

Therefore, both evaluations converge and are strictly equal.
\end{proof}

\bibliographystyle{amsalpha}
\bibliography{bibliography}

\def\cprime{$'$} \def\polhk#1{\setbox0=\hbox{#1}{\ooalign{\hidewidth
  \lower1.5ex\hbox{`}\hidewidth\crcr\unhbox0}}} \def\cprime{$'$}
  \def\cprime{$'$} \def\cprime{$'$} \def\cprime{$'$}
\providecommand{\bysame}{\leavevmode\hbox to3em{\hrulefill}\thinspace}
\providecommand{\MR}{\relax\ifhmode\unskip\space\fi MR }
\providecommand{\MRhref}[2]{%
  \href{http://www.ams.org/mathscinet-getitem?mr=#1}{#2}
}
\providecommand{\href}[2]{#2}
\begin{thebibliography}{CMNN20}

\bibitem[ADCK89]{MR1013132}
E.~Arbarello, C.~De~Concini, and V.~G. Kac, \emph{The infinite wedge
  representation and the reciprocity law for algebraic curves}, Theta
  functions---{B}owdoin 1987, {P}art 1 ({B}runswick, {ME}, 1987), Proc. Sympos.
  Pure Math., vol.~49, Amer. Math. Soc., Providence, RI, 1989, pp.~171--190.
  \MR{1013132 (90i:22034)}

\bibitem[AMM22]{MR4574230}
B.~Antieau, A.~Mathew, and M.~Morrow, \emph{The {K}-theory of perfectoid
  rings}, Doc. Math. \textbf{27} (2022), 1923--1952. \MR{4574230}

\bibitem[AN09]{MR2511036}
E.~Aldrovandi and B.~Noohi, \emph{Butterflies. {I}. {M}orphisms of 2-group
  stacks}, Adv. Math. \textbf{221} (2009), no.~3, 687--773. \MR{2511036}

\bibitem[BBE02]{MR1988970}
A.~Beilinson, S.~Bloch, and H.~Esnault, \emph{{$\epsilon$}-factors for
  {G}auss-{M}anin determinants}, Mosc. Math. J. \textbf{2} (2002), no.~3,
  477--532, Dedicated to Yuri I. Manin on the occasion of his 65th birthday.
  \MR{1988970}

\bibitem[B{\v{C}}22]{MR4553656}
A.~Bouthier and K.~{\v{C}}esnavi{\v{c}}ius, \emph{Torsors on loop groups and
  the {H}itchin fibration}, Ann. Sci. \'{E}c. Norm. Sup\'{e}r. (4) \textbf{55}
  (2022), no.~3, 791--864. \MR{4553656}

\bibitem[BD01]{MR1896177}
J.-L. Brylinski and P.~Deligne, \emph{Central extensions of reductive groups by
  {$\mathcal{K}_2$}}, Publ. Math. Inst. Hautes \'{E}tudes Sci. (2001), no.~94,
  5--85. \MR{1896177}

\bibitem[BGT13]{MR3070515}
A.~Blumberg, D.~Gepner, and G.~Tabuada, \emph{A universal characterization of
  higher algebraic {$K$}-theory}, Geom. Topol. \textbf{17} (2013), no.~2,
  733--838. \MR{3070515}

\bibitem[BGW16]{MR3510209}
O.~Braunling, M.~Groechenig, and J.~Wolfson, \emph{Tate objects in exact
  categories}, Mosc. Math. J. \textbf{16} (2016), no.~3, 433--504, With an
  appendix by Jan {\v{S}}{\v{t}}ov{\'{\i}}{\v{c}}ek and Jan Trlifaj.
  \MR{3510209}

\bibitem[BGW18]{MR3782417}
\bysame, \emph{The index map in algebraic {$K$}-theory}, Selecta Math. (N.S.)
  \textbf{24} (2018), no.~2, 1039--1091. \MR{3782417}

\bibitem[BGW21]{MR4294267}
\bysame, \emph{A generalized {C}ontou-{C}arr\`ere symbol and its reciprocity
  laws in higher dimensions}, Trans. Amer. Math. Soc. Ser. B \textbf{8} (2021),
  679--753. \MR{4294267}

\bibitem[BHT21]{MR4231549}
T.~Br\"{u}stle, S.~Hassoun, and A.~Tattar, \emph{Intersections, sums, and the
  {J}ordan-{H}\"{o}lder property for exact categories}, J. Pure Appl. Algebra
  \textbf{225} (2021), no.~11, Paper No. 106724, 35. \MR{4231549}

\bibitem[BL94]{MR1289330}
A.~Beauville and Y.~Laszlo, \emph{Conformal blocks and generalized theta
  functions}, Comm. Math. Phys. \textbf{164} (1994), no.~2, 385--419.
  \MR{1289330 (95k:14011)}

\bibitem[Blo77]{MR488288}
S.~Bloch, \emph{Algebraic {$K$}-theory and crystalline cohomology}, Inst.
  Hautes \'{E}tudes Sci. Publ. Math. (1977), no.~47, 187--268 (1978).
  \MR{488288}

\bibitem[Bra23]{MR4575940}
O.~Braunling, \emph{Hilbert reciprocity using {$K$}-theory localization}, Pure
  Appl. Math. Q. \textbf{19} (2023), no.~2, 409--450. \MR{4575940}

\bibitem[Bra26]{lcavf_lines}
\bysame, \emph{Without real vector spaces all regulators are rational}, The
  Quarterly Journal of Mathematics (2026), haag035.

\bibitem[Bre94]{MR1301844}
L.~Breen, \emph{On the classification of {$2$}-gerbes and {$2$}-stacks},
  Ast\'{e}risque (1994), no.~225, 160. \MR{1301844}

\bibitem[Bre11]{MR2842932}
M.~Breuning, \emph{Determinant functors on triangulated categories}, J.
  K-Theory \textbf{8} (2011), no.~2, 251--291. \MR{2842932}

\bibitem[Bry97]{MR1474565}
J.-L. Brylinski, \emph{Central extensions and reciprocity laws}, Cahiers
  Topologie G\'eom. Diff\'erentielle Cat\'eg. \textbf{38} (1997), no.~3,
  193--215. \MR{1474565 (2000f:11150)}

\bibitem[BS17]{MR3674218}
B.~Bhatt and P.~Scholze, \emph{Projectivity of the {W}itt vector affine
  {G}rassmannian}, Invent. Math. \textbf{209} (2017), no.~2, 329--423.
  \MR{3674218}

\bibitem[B{\"u}h10]{MR2606234}
T.~B{\"u}hler, \emph{Exact categories}, Expo. Math. \textbf{28} (2010), no.~1,
  1--69. \MR{2606234 (2011e:18020)}

\bibitem[CC94]{MR1272340}
C.~Contou-Carr\`ere, \emph{Jacobienne locale, groupe de bivecteurs de {W}itt
  universel, et symbole mod\'{e}r\'{e}}, C. R. Acad. Sci. Paris S\'{e}r. I
  Math. \textbf{318} (1994), no.~8, 743--746. \MR{1272340}

\bibitem[CM21]{MR4296353}
D.~Clausen and A.~Mathew, \emph{Hyperdescent and \'{e}tale {$K$}-theory},
  Invent. Math. \textbf{225} (2021), no.~3, 981--1076. \MR{4296353}

\bibitem[CMNN20]{MR4071324}
D.~Clausen, A.~Mathew, N.~Naumann, and J.~Noel, \emph{Descent in algebraic
  {$K$}-theory and a conjecture of {A}usoni-{R}ognes}, J. Eur. Math. Soc.
  (JEMS) \textbf{22} (2020), no.~4, 1149--1200. \MR{4071324}

\bibitem[CTS21]{MR4304038}
J.-L. Colliot-Th\'{e}l\`ene and A.~N. Skorobogatov, \emph{The
  {B}rauer-{G}rothendieck group}, Ergebnisse der Mathematik und ihrer
  Grenzgebiete. 3. Folge. A Series of Modern Surveys in Mathematics [Results in
  Mathematics and Related Areas. 3rd Series. A Series of Modern Surveys in
  Mathematics], vol.~71, Springer, Cham, [2021] \copyright 2021. \MR{4304038}

\bibitem[Del87]{MR902592}
P.~Deligne, \emph{Le d\'{e}terminant de la cohomologie}, Current trends in
  arithmetical algebraic geometry ({A}rcata, {C}alif., 1985), Contemp. Math.,
  vol.~67, Amer. Math. Soc., Providence, RI, 1987, pp.~93--177. \MR{902592}

\bibitem[Dri06]{MR2181808}
V.~G. Drinfeld, \emph{Infinite-dimensional vector bundles in algebraic
  geometry: an introduction}, The unity of mathematics, Progr. Math., vol. 244,
  Birkh\"auser Boston, Boston, MA, 2006, pp.~263--304. \MR{2181808
  (2007d:14038)}

\bibitem[EF24]{MR4695965}
D.~Eriksson and G.~{Freixas i Montplet}, \emph{Deligne-{R}iemann-{R}och and
  intersection bundles}, J. \'{E}c. polytech. Math. \textbf{11} (2024),
  247--361. \MR{4695965}

\bibitem[EGNO15]{MR3242743}
P.~Etingof, S.~Gelaki, D.~Nikshych, and V.~Ostrik, \emph{Tensor categories},
  Mathematical Surveys and Monographs, vol. 205, American Mathematical Society,
  Providence, RI, 2015. \MR{3242743}

\bibitem[EHIK21]{MR4238259}
E.~Elmanto, M.~Hoyois, R.~Iwasa, and S.~Kelly, \emph{Cdh descent, cdarc
  descent, and {M}ilnor excision}, Math. Ann. \textbf{379} (2021), no.~3-4,
  1011--1045. \MR{4238259}

\bibitem[FV02]{MR1915966}
I.~B. Fesenko and S.~V. Vostokov, \emph{Local fields and their extensions},
  second ed., Translations of Mathematical Monographs, vol. 121, American
  Mathematical Society, Providence, RI, 2002, With a foreword by I. R.
  Shafarevich. \MR{1915966 (2003c:11150)}

\bibitem[GGK26]{MR5032972}
F.~Gao, N.~Gurevich, and E.~Karasiewicz, \emph{Genuine pro-{$p$}
  {I}wahori-{H}ecke algebras, {G}elfand-{G}raev representations, and some
  applications}, J. Eur. Math. Soc. (JEMS) \textbf{28} (2026), no.~3,
  925--1008. \MR{5032972}

\bibitem[GK14]{MR3177367}
N.~Ganter and M.~Kapranov, \emph{Symmetric and exterior powers of categories},
  Transform. Groups \textbf{19} (2014), no.~1, 57--103. \MR{3177367}

\bibitem[GL18]{MR3769731}
D.~Gaitsgory and S.~Lysenko, \emph{Parameters and duality for the metaplectic
  geometric {L}anglands theory}, Selecta Math. (N.S.) \textbf{24} (2018),
  no.~1, 227--301. \MR{3769731}

\bibitem[GS17]{MR3727161}
P.~Gille and T.~Szamuely, \emph{{C}entral simple algebras and {G}alois
  cohomology}, Cambridge Studies in Advanced Mathematics, vol. 165, Cambridge
  University Press, Cambridge, 2017, Second edition of [MR2266528].
  \MR{3727161}

\bibitem[Has37]{MR1581532}
H.~Hasse, \emph{Die {G}ruppe der {$p^n$}-prim\"{a}ren {Z}ahlen f\"{u}r einen
  {P}rimteiler {$\mathfrak{p}$} von {$p$}}, J. Reine Angew. Math. \textbf{176}
  (1937), 174--183. \MR{1581532}

\bibitem[Has51]{MR42448}
\bysame, \emph{Zur {A}rbeit von {I}. {R}. {S}afarevi\v{c} \"{u}ber das
  allgemeine {R}eziprozit\"{a}tsgesetz}, Math. Nachr. \textbf{5} (1951),
  301--327. \MR{42448}

\bibitem[HSW21]{MR4535277}
S.~Hassoun, A.~Shah, and S.-A. Wegner, \emph{Examples and non-examples of
  integral categories and the admissible intersection property}, Cah. Topol.
  G\'{e}om. Diff\'{e}r. Cat\'{e}g. \textbf{62} (2021), no.~3, 329--354.
  \MR{4535277}

\bibitem[Ill79]{MR565469}
L.~Illusie, \emph{Complexe de de {R}ham-{W}itt et cohomologie cristalline},
  Ann. Sci. \'{E}cole Norm. Sup. (4) \textbf{12} (1979), no.~4, 501--661.
  \MR{565469}

\bibitem[JS93]{MR1250465}
A.~Joyal and R.~Street, \emph{{B}raided {T}ensor {C}ategories}, Adv. Math.
  \textbf{102} (1993), no.~1, 20--78. \MR{1250465}

\bibitem[Kne51]{MR46387}
M.~Kneser, \emph{Zum expliziten {R}eziprozit\"{a}tsgesetz von {I}. {R}.
  \v{S}afarevi\v{c}}, Math. Nachr. \textbf{6} (1951), 89--96. \MR{46387}

\bibitem[Knu02]{MR1914072}
F.~Knudsen, \emph{Determinant functors on exact categories and their extensions
  to categories of bounded complexes}, Michigan Math. J. \textbf{50} (2002),
  no.~2, 407--444. \MR{1914072 (2003k:18015a)}

\bibitem[Koc97]{MR1474965}
H.~Koch, \emph{{A}lgebraic {N}umber {T}heory}, {R}ussian ed., Springer-Verlag,
  Berlin, 1997, {R}eprint of the 1992 translation. \MR{1474965}

\bibitem[KP81]{MR619827}
V.~G. Kac and D.~H. Peterson, \emph{Spin and wedge representations of
  infinite-dimensional {L}ie algebras and groups}, Proc. Nat. Acad. Sci. U.S.A.
  \textbf{78} (1981), no.~6, part 1, 3308--3312. \MR{619827 (82j:17019)}

\bibitem[KP84]{MR743816}
D.~Kazhdan and S.~Patterson, \emph{Metaplectic forms}, Inst. Hautes \'{E}tudes
  Sci. Publ. Math. (1984), no.~59, 35--142. \MR{743816}

\bibitem[KR87]{MR1021978}
V.~G. Kac and A.~K. Raina, \emph{Bombay lectures on highest weight
  representations of infinite-dimensional {L}ie algebras}, Advanced Series in
  Mathematical Physics, vol.~2, World Scientific Publishing Co. Inc., Teaneck,
  NJ, 1987. \MR{1021978 (90k:17013)}

\bibitem[Kra80]{MR576604}
C.~Kratzer, \emph{{$\lambda $}-structure en {$K$}-th\'{e}orie alg\'{e}brique},
  Comment. Math. Helv. \textbf{55} (1980), no.~2, 233--254. \MR{576604}

\bibitem[Kre14]{MR3175163}
M.~Kreidl, \emph{On {$p$}-adic lattices and {G}rassmannians}, Math. Z.
  \textbf{276} (2014), no.~3-4, 859--888. \MR{3175163}

\bibitem[Kub69]{MR0255490}
T.~Kubota, \emph{On automorphic functions and the reciprocity law in a number
  field}, Lectures in Mathematics, Department of Mathematics, Kyoto University,
  No. 2, Kinokuniya Book-Store Co., Ltd., Tokyo, 1969. \MR{0255490}

\bibitem[KV07]{MR2332353}
M.~Kapranov and E.~Vasserot, \emph{Formal loops. {II}. {A} local
  {R}iemann-{R}och theorem for determinantal gerbes}, Ann. Sci. \'{E}cole Norm.
  Sup. (4) \textbf{40} (2007), no.~1, 113--133. \MR{2332353}

\bibitem[LM23]{MR4554468}
M.~L\"{u}ders and M.~Morrow, \emph{Milnor {$K$}-theory of {$p$}-adic rings}, J.
  Reine Angew. Math. \textbf{796} (2023), 69--116. \MR{4554468}

\bibitem[Lur09]{MR2522659}
J.~Lurie, \emph{Higher topos theory}, Annals of Mathematics Studies, vol. 170,
  Princeton University Press, Princeton, NJ, 2009. \MR{2522659}

\bibitem[Lur17]{LurieHA}
\bysame, \emph{Higher algebra}, unpublished, 2017.

\bibitem[Lur18]{LurieSAG}
\bysame, \emph{Spectral algebraic geometry}, 2018, Draft dated February 3,
  2018.

\bibitem[Mat69]{MR240214}
H.~Matsumoto, \emph{Sur les sous-groupes arithm\'{e}tiques des groupes
  semi-simples d\'{e}ploy\'{e}s}, Ann. Sci. \'{E}cole Norm. Sup. (4) \textbf{2}
  (1969), 1--62. \MR{240214}

\bibitem[Mer83]{MR717828}
A.~S. Merkurjev, \emph{On the torsion in {$K_{2}$} of local fields}, Ann. of
  Math. (2) \textbf{118} (1983), no.~2, 375--381. \MR{717828 (85c:11121)}

\bibitem[Mil71]{MR349811}
J.~Milnor, \emph{Introduction to algebraic {$K$}-theory}, Annals of Mathematics
  Studies, No. 72, Princeton University Press, Princeton, NJ; University of
  Tokyo Press, Tokyo, 1971. \MR{349811}

\bibitem[Mil17]{MR3729270}
J.~S. Milne, \emph{{A}lgebraic {G}roups}, Cambridge Studies in Advanced
  Mathematics, vol. 170, Cambridge University Press, Cambridge, 2017, The
  theory of group schemes of finite type over a field. \MR{3729270}

\bibitem[Moo68]{MR244258}
C.~Moore, \emph{Group extensions of {$p$}-adic and adelic linear groups}, Inst.
  Hautes \'{E}tudes Sci. Publ. Math. (1968), no.~35, 157--222. \MR{244258}

\bibitem[Mor14]{MR3144583}
M.~Morrow, \emph{{$K_2$} of localisations of local rings}, J. Algebra
  \textbf{399} (2014), 190--204. \MR{3144583}

\bibitem[MS23]{MR4656524}
F.~Morel and A.~Sawant, \emph{Cellular {$\mathbb{A}^1$}-homology and the
  motivic version of {M}atsumoto's theorem}, Adv. Math. \textbf{434} (2023),
  Paper No. 109346, 110. \MR{4656524}

\bibitem[MTW15]{MR3302579}
F.~Muro, A.~Tonks, and M.~Witte, \emph{On determinant functors and
  {$K$}-theory}, Publ. Mat. \textbf{59} (2015), no.~1, 137--233. \MR{3302579}

\bibitem[OSS89]{MR1011987}
F.~Oort, T.~Sekiguchi, and N.~Suwa, \emph{On the deformation of
  {A}rtin-{S}chreier to {K}ummer}, Ann. Sci. \'{E}cole Norm. Sup. (4)
  \textbf{22} (1989), no.~3, 345--375. \MR{1011987}

\bibitem[PR96]{MR1441007}
G.~Prasad and A.~S. Rapinchuk, \emph{Computation of the metaplectic kernel},
  Inst. Hautes \'{E}tudes Sci. Publ. Math. (1996), no.~84, 91--187 (1997).
  \MR{1441007}

\bibitem[Pra04]{MR2020658}
G.~Prasad, \emph{Deligne's topological central extension is universal}, Adv.
  Math. \textbf{181} (2004), no.~1, 160--164. \MR{2020658}

\bibitem[PS86]{MR900587}
A.~Pressley and G.~Segal, \emph{{L}oop {G}roups}, Oxford Mathematical
  Monographs, The Clarendon Press Oxford University Press, New York, 1986,
  Oxford Science Publications. \MR{900587 (88i:22049)}

\bibitem[Ros96]{MR1418952}
M.~Rost, \emph{Chow groups with coefficients}, Doc. Math. \textbf{1} (1996),
  No. 16, 319--393 (electronic). \MR{1418952 (98a:14006)}

\bibitem[Sai15]{MR3317759}
S.~Saito, \emph{On {P}revidi's delooping conjecture for {$K$}-theory}, Algebra
  Number Theory \textbf{9} (2015), no.~1, 1--11. \MR{3317759}

\bibitem[Sat89]{MR1013125}
M.~Sato, \emph{The {KP} hierarchy and infinite-dimensional {G}rassmann
  manifolds}, Theta functions---{B}owdoin 1987, {P}art 1 ({B}runswick, {ME},
  1987), Proc. Sympos. Pure Math., vol.~49, Amer. Math. Soc., Providence, RI,
  1989, pp.~51--66. \MR{1013125}

\bibitem[Sch17]{MR3702016}
P.~Schneider, \emph{Galois representations and {$(\varphi,\Gamma)$}-modules},
  Cambridge Studies in Advanced Mathematics, vol. 164, Cambridge University
  Press, Cambridge, 2017. \MR{3702016}

\bibitem[Ser79]{MR554237}
J.-P. Serre, \emph{Local fields}, Graduate Texts in Mathematics, vol.~67,
  Springer-Verlag, New York-Berlin, 1979, Translated from the French by Marvin
  Jay Greenberg. \MR{554237}

\bibitem[S{\'{\i}}n75]{sinh}
H.~X. S{\'{\i}}nh, \emph{{$Gr$-cat\'egories (thesis, handwritten manuscript)}},
  Universit\'e Paris 7,
  https://pnp.mathematik.uni-stuttgart.de/lexmath/kuenzer/sinh.html, 1975.

\bibitem[SR72]{MR338002}
N.~Saavedra~Rivano, \emph{Cat\'{e}gories {T}annakiennes}, Lecture Notes in
  Mathematics, Vol. 265, Springer-Verlag, Berlin-New York, 1972. \MR{338002}

\bibitem[Sri08]{MR2371852}
V.~Srinivas, \emph{Algebraic {$K$}-theory}, second ed., Modern Birkh\"{a}user
  Classics, Birkh\"{a}user Boston, Inc., Boston, MA, 2008. \MR{2371852}

\bibitem[Suz02]{MR1958068}
T.~Suzuki, \emph{A maximal isotropic ring of a local field and spherical
  functions on a metaplectic group}, Ryukyu Math. J. \textbf{15} (2002),
  71--100. \MR{1958068}

\bibitem[Suz06]{MR2293361}
\bysame, \emph{Gauss sums related to the {H}ilbert symbol}, Ryukyu Math. J.
  \textbf{19} (2006), 105--128. \MR{2293361}

\bibitem[Suz11]{MR2774311}
\bysame, \emph{On the theta series of {$p$}-th order}, J. Reine Angew. Math.
  \textbf{651} (2011), 1--95. \MR{2774311}

\bibitem[Suz12]{MR3052658}
\bysame, \emph{On the {F}ourier coefficients of metaplectic forms}, Ryukyu
  Math. J. \textbf{25} (2012), 21--106. \MR{3052658}

\bibitem[SW85]{MR783348}
G.~Segal and G.~Wilson, \emph{Loop groups and equations of {K}d{V} type}, Inst.
  Hautes \'{E}tudes Sci. Publ. Math. (1985), no.~61, 5--65. \MR{783348}

\bibitem[TT90]{MR1106918}
R.~W. Thomason and T.~Trobaugh, \emph{Higher algebraic {$K$}-theory of schemes
  and of derived categories}, The {G}rothendieck {F}estschrift, {V}ol.\ {III},
  Progr. Math., vol.~88, Birkh\"auser Boston, Boston, MA, 1990, pp.~247--435.
  \MR{1106918 (92f:19001)}

\bibitem[TZ21]{MR4322626}
J.~Tao and Y.~Zhao, \emph{Central extensions by {$\rm K_2$} and factorization
  line bundles}, Math. Ann. \textbf{381} (2021), no.~1-2, 769--805.
  \MR{4322626}

\bibitem[\v{C}25]{MR4911610}
K.~\v{C}esnavi\v{c}ius, \emph{The affine {G}rassmannian as a presheaf
  quotient}, C. R. Math. Acad. Sci. Paris \textbf{363} (2025), 523--532.
  \MR{4911610}

\bibitem[vdK77]{MR506170}
W.~van~der Kallen, \emph{The {$K_{2}$} of rings with many units}, Ann. Sci.
  \'{E}cole Norm. Sup. (4) \textbf{10} (1977), no.~4, 473--515. \MR{506170}

\bibitem[Vit02]{MR1935985}
E.~Vitale, \emph{A {P}icard-{B}rauer exact sequence of categorical groups}, J.
  Pure Appl. Algebra \textbf{175} (2002), no.~1-3, 383--408, Special volume
  celebrating the 70th birthday of Professor Max Kelly. \MR{1935985}

\bibitem[\v{S}50]{MR31944}
I.~R. \v{S}afarevi\v{c}, \emph{A general reciprocity law}, Mat. Sbornik N.S.
  \textbf{26(68)} (1950), 113--146. \MR{31944}

\bibitem[Wei13]{MR3076731}
C.~Weibel, \emph{The {$K$}-book}, Graduate Studies in Mathematics, vol. 145,
  American Mathematical Society, Providence, RI, 2013, An introduction to
  algebraic $K$-theory. \MR{3076731}

\bibitem[Zhu17]{MR3612002}
X.~Zhu, \emph{Affine {G}rassmannians and the geometric {S}atake in mixed
  characteristic}, Ann. of Math. (2) \textbf{185} (2017), no.~2, 403--492.
  \MR{3612002}

\end{thebibliography}

\end{document}